\documentclass[11pt]{amsart}
\usepackage[a4paper,margin=30mm]{geometry}
\usepackage[T1]{fontenc}
\usepackage{lmodern}
\usepackage{mathtools,amssymb}
\usepackage{mathrsfs}
\usepackage[expansion=false]{microtype}
\usepackage{xcolor}
\usepackage[colorlinks=true,linkcolor=blue!45!black,citecolor=blue!45!black,
  urlcolor=blue!45!black]{hyperref}
\hypersetup{pdftitle={Classification of Lagrangian translators with a two-plane blow-down},
  pdfauthor={Huazheng Yuan}}

\newtheorem{theorem}{Theorem}[section]
\newtheorem{proposition}[theorem]{Proposition}
\newtheorem{lemma}[theorem]{Lemma}
\newtheorem{corollary}[theorem]{Corollary}
\theoremstyle{definition}
\newtheorem{definition}[theorem]{Definition}
\theoremstyle{remark}
\newtheorem{remark}[theorem]{Remark}
\numberwithin{equation}{section}

\newcommand{\R}{\mathbb R}
\newcommand{\C}{\mathbb C}
\newcommand{\dd}{\mathrm d}

\newcommand{\JLT}{\mathcal J}
\newcommand{\Lawlor}{\mathcal N}

\newcommand{\spt}{\operatorname{spt}}
\newcommand{\supp}{\operatorname{supp}}
\newcommand{\tr}{\operatorname{tr}}

\newcommand{\dist}{\operatorname{dist}}
\newcommand{\Crit}{\operatorname{Crit}}

\DeclareMathOperator{\osc}{osc}

\title[Classification of Lagrangian translators]{Classification of Lagrangian translators\protect\\
with a two-plane blow-down}
\author{Huazheng Yuan}
\address{University of Science and Technology of China,
  Hefei, Anhui 230026, China}
\email{yuanhuazheng@mail.ustc.edu.cn}
\date{December 9, 2026}

\begin{document}
\begin{abstract}
For \(n\ge2\), we classify complete, connected, properly embedded
Lagrangian translators \(L\subset\C^n\) without boundary. We assume that
\(L\) is exact and almost calibrated and that, as \(\rho\to\infty\),
the rescalings \(\rho^{-1}L\) converge as varifolds to the union of two
prescribed Lagrangian planes \(P_0\) and \(P_1\) intersecting along a line
\(\ell\). In dimensions \(n\ge4\),
if \(P_0\) and \(P_1\) have distinct Lagrangian angles modulo \(\pi\),
we also assume that \(|H|\) is uniformly continuous on \(L\).
Up to translation, each such translator is either a Joyce--Lee--Tsui
translator or the product of an \((n-1)\)-dimensional Lawlor neck with
\(\ell\). Our methods draw on geometric measure theory, elliptic and
parabolic estimates, and Floer theory.
\end{abstract}

\maketitle
\clearpage
\tableofcontents
\clearpage
\section{Introduction}

Ancient solutions arise as Type II blow-ups in Lagrangian mean curvature
flow. Lotay, Schulze and Sz\'ekelyhidi \cite[Theorem~1.1]{lss} consider
smoothly immersed ancient Lagrangian Brakke flows in \(\C^n\) that are
exact and zero Maslov, have uniformly bounded area ratios and a uniformly
bounded Lagrangian angle, and are almost calibrated when \(n\ge3\).
They show that such a flow is a translator if a parabolic blow-down at
\(-\infty\) is the static union of two Lagrangian planes \(P_1\) and \(P_2\)
that intersect along a line and have distinct Lagrangian angles.
They note that static unions of translates of \(P_1\) and \(P_2\), as well
as the nontrivial translators constructed by Joyce, Lee and Tsui
\cite[Corollary~I]{jlt}, can occur, and ask whether there are any other
possibilities.

In this paper we classify Lagrangian translators whose spatial blow-down
is the union of two prescribed Lagrangian planes intersecting along a line.
For an asymptotic cone consisting of two transverse Lagrangian planes,
Lotay and Neves \cite[Theorem~B]{ln} proved a uniqueness theorem for
zero-Maslov self-expanders in \(\C^2\). In \(\C^m\) for \(m\ge3\), Imagi,
Joyce and Oliveira dos Santos \cite[Theorems~1.1 and~1.2]{ijo} classified
closed, embedded, exact self-expanders and special Lagrangians with
these asymptotics as Joyce--Lee--Tsui self-expanders and Lawlor necks,
respectively. As in their uniqueness proof for self-expanders, we use
the degrees of the endpoints of a holomorphic strip supplied by Floer
theory to estimate its area and obtain a contradiction. For the comparison
with a Joyce--Lee--Tsui translator, the area bound uses the fact that the
difference of the two graph potentials tends to zero at infinity. The
analysis of the parabolic blow-downs gives the smooth convergence and the
limiting values of the grading needed for the estimates at infinity.

Let \(L\subset\C^n\), \(n\ge2\), be a complete, connected, properly
embedded, exact Lagrangian translator without boundary.
Let \(V\ne0\) be its translating velocity, so that \(H=V^\perp\).
We assume that
\begin{equation}\label{eq:class-assumptions}
 |\rho^{-1}L|\rightharpoonup |P_1|+|P_2|
 \qquad(\rho\to\infty).
\end{equation}
Here \(|M|\) denotes the multiplicity-one unoriented varifold of \(M\),
and \(P_1,P_2\) are Lagrangian planes whose intersection
\(\ell=P_1\cap P_2\) is a line. By first variation, the translating
velocity \(V\) lies in \(\ell\). We rescale space by \(|V|\) to normalize
the speed to one and choose unitary coordinates
\(\C^n=\C_z^m\times\C_{X+iY}\), \(m=n-1\), in which the velocity is
\(e_X\) and \(\ell=\R_X\). Write the ordered limiting planes in these
coordinates as \((P_0,P_\delta)\), where
\begin{equation}\label{eq:plane-pair}
 \begin{gathered}
 Q_0=\R^m,\qquad
 Q_\delta=e^{i\delta_1}\R\times\cdots\times e^{i\delta_m}\R,\qquad
 S=\sum_{j=1}^m\delta_j,\\
 P_0=Q_0\times\R_X,\qquad P_\delta=Q_\delta\times\R_X.
 \end{gathered}
\end{equation}

Here \(\delta\in(0,\pi)^m\) gives the characteristic angles of the
ordered transverse pair \((Q_0,Q_\delta)\). Let \(\mathcal T_\delta\)
consist of the almost calibrated translators with velocity \(e_X\)
satisfying \eqref{eq:class-assumptions} with limiting planes \(P_0,P_\delta\).
For \(L\in\mathcal T_\delta\), choose a real grading \(\theta\) as in
Section~\ref{subsec:lagrangian-geometry}. For \(j\in\{0,\delta\}\), let
\(\theta_j\) be the unique representative in \([\inf_L\theta,\sup_L\theta]\)
of the Lagrangian angle of \(P_j\).

When \(S<\pi\), write \(\JLT_\delta\subset\C^n\) for the unit-speed
Joyce--Lee--Tsui translator defined by \eqref{eq:jlt-parametrization}.
When \(S=\pi\), write \(\Lawlor_\delta\subset\C^m\) for the
normalized Lawlor neck of Corollary~\ref{cor:lawlor-neck}.
The spatial blow-down of each of \(\JLT_\delta\) and
\(\Lawlor_\delta\times\R_X\) is \(|P_0|+|P_\delta|\).

Define
\(\delta^\vee_j=\pi-\delta_j\), \(S^\vee=m\pi-S\), and
\[
 U_\delta^z z=(e^{i\delta_j}z_j)_{j=1}^m,\qquad
 U_\delta(z,\zeta)=(U_\delta^z z,\zeta).
\]
This map fixes \(e_X\) and sends the ordered pair
\((P_0,P_{\delta^\vee})\) to \((P_\delta,P_0)\).

\begin{samepage}
\begin{theorem}\label{thm:classification}
\label{thm:high-classification}\label{thm:surface-classification}
Let \(n\ge2\), \(m=n-1\), and \(\delta\in(0,\pi)^m\).
Set \(S=\sum_{j=1}^m\delta_j\) and let \(L\in\mathcal T_\delta\).
\begin{enumerate}
\item[\textup{(i)}] If \(S<\pi\) or \(S>(m-1)\pi\), assume in addition,
when \(m\ge3\), that \(|H_L|\) is uniformly continuous on \(L\).
Then for some \(b\in\C^n\), either
\[
 \begin{aligned}
 &S<\pi,\qquad L=\JLT_\delta+b,\qquad \theta_\delta-\theta_0=S-\pi,\\
 \text{or}\quad
 &S>(m-1)\pi,\qquad L=U_\delta\JLT_{\delta^\vee}+b,\qquad
 \theta_\delta-\theta_0=S-(m-1)\pi.
 \end{aligned}
\]
\item[\textup{(ii)}] If \(S=\pi\) or \(S=(m-1)\pi\), then for some
\(r>0\) and \(b\in\C^n\), either
\[
 \begin{aligned}
 &S=\pi,\qquad L=(r\Lawlor_\delta\times\R_X)+b,\\
 \text{or}\quad
 &S=(m-1)\pi,\qquad L=U_\delta(r\Lawlor_{\delta^\vee}\times\R_X)+b.
 \end{aligned}
\]
\item[\textup{(iii)}] If \(\pi<S<(m-1)\pi\), assume in addition, when
\(S\notin\pi\mathbb Z\), that \(|H_L|\) is uniformly continuous on \(L\).
Then no such \(L\) exists.
\end{enumerate}
\end{theorem}
\end{samepage}

In Section~\ref{sec:translators} we recall the mean curvature flow
estimates used in the proof and describe the Joyce--Lee--Tsui translators
and Lawlor necks. In Section~\ref{sec:parabolic} we determine the parabolic
blow-down limits and classify the special Lagrangian translators. The
results of that section give Theorem~\ref{thm:classification}\textup{(ii)}
and \textup{(iii)}.
In Section~\ref{sec:asymptotic}, we show that a translator satisfying the
hypotheses of Theorem~\ref{thm:asymptotic-structure} is the graph of an
exact one-form over the complement of a compact subset of an open strip.
After an ambient translation and a choice of additive constant,
the difference of the potentials for the two graphs, for this
translator and for \(\JLT_\delta\), tends to zero at infinity.
In Section~\ref{sec:rigidity}, we use this decay to construct closed exact
truncations and apply Floer theory to complete the proof of
Theorem~\ref{thm:classification}\textup{(i)}.
Appendix~\ref{sec:symplectic} collects
the Floer-theoretic results used in Sections~\ref{sec:parabolic}
and~\ref{sec:rigidity}.

\section{Preliminaries}
\label{sec:translators}

We fix the geometric conventions and record the estimates for mean
curvature flow used below. We then describe the Joyce--Lee--Tsui examples
and Lawlor necks.

\subsection{Lagrangian geometry and mean curvature flow}
\label{subsec:lagrangian-geometry}

In \(\C^n\) we use the standard coordinates \(w_j=u_j+iv_j\), complex
structure \(J=i\), and forms
\[
 \omega=\sum_{j=1}^n\dd u_j\wedge\dd v_j,\qquad
 \Omega=\dd w_1\wedge\cdots\wedge\dd w_n.
\]
Define the Liouville forms by
\[
 \lambda_0=\tfrac12\sum_{j=1}^n(u_j\dd v_j-v_j\dd u_j),\qquad
 \Lambda=2\lambda_0.
\]
Then \(\dd\lambda_0=\omega\). We use the same conventions in the
transverse space \(\C^m\).

Let \(K\subset\C^n\) be Lagrangian, so \(\omega|_K=0\). We call
\(K\) \emph{exact} if the closed form \(\lambda_0|_K\) has a primitive
\(f_K\). Replacing the Liouville form by \(\lambda_0+\dd\chi\) changes
the corresponding primitive to \(f_K+\chi|_K\). For exact \(K\) we
also write \(\dd\beta=\Lambda|_K\), so \(\beta/2\) is a primitive of
\(\lambda_0|_K\).

Near each point of \(K\), one can choose unitary coordinates in which
\(K\) is given by \(x+i\nabla f(x)\) for a smooth function \(f\) on an
open subset of \(\R^n\). The function \(f\) is called a \emph{potential}
for the graph.

For an oriented Lagrangian \(K\), define its \emph{phase} \(u\) by
\[
 \Omega|_K=u\operatorname{vol}_K,
\]
where \(\operatorname{vol}_K\) is the induced volume form. Since \(\Omega\)
has unit modulus on unit Lagrangian \(n\)-vectors, \(u\) takes values in
\(S^1\). The \emph{Lagrangian angle} is the map
\(\theta:K\to\R/2\pi\mathbb Z\) defined by \(e^{i\theta}=u\).
Reversing the orientation adds \(\pi\) to the angle. Thus the angle of
an unoriented Lagrangian plane \(P\) is defined modulo \(\pi\). Set
\[
 \alpha(P)=\Omega(\xi)^2,
\]
where \(\xi\) is either unit \(n\)-vector spanning \(P\).

A \emph{grading} is a continuous real-valued lift \(\theta_K\) of this
angle modulo \(\pi\), so \(e^{2i\theta_K(x)}=\alpha(T_xK)\). We call \(K\)
\emph{zero Maslov} if it admits a grading. A grading
orients \(K\) by choosing the unit tangent \(n\)-vector \(\xi\) with
\(\Omega(\xi)=e^{i\theta_K}\). On a connected \(K\), any two gradings
differ by an integer multiple of \(\pi\).

Let \(A\) be the second fundamental form of \(K\) and \(H=\tr A\) its
mean curvature vector. Differentiating the phase in a tangent
orthonormal frame \((e_j)\) and using the symmetry of
\(\langle A(v,w),Ju\rangle\) gives, for any local lift of the angle,
\[
 \dd\theta(v)=\sum_j\langle A(v,e_j),Je_j\rangle
             =\langle H,Jv\rangle.
\]
Consequently \(H=J\nabla\theta\) and
\((\iota_H\omega)|_K=-\dd\theta\). The position vector \(x\) satisfies
\(\iota_x\omega=\Lambda\), so
\((\iota_{x^\perp}\omega)|_K=\Lambda|_K\).

On a connected Lagrangian, \(H=0\) if and only if the Lagrangian angle
is constant. An oriented Lagrangian of constant phase \(e^{i\theta_*}\)
is \emph{special Lagrangian of angle \(\theta_*\)}. The form
\(\operatorname{Re}(e^{-i\theta_*}\Omega)\) then restricts to
\(\operatorname{vol}_K\) and calibrates \(K\). A graded Lagrangian is
\emph{almost calibrated} if
\(\osc_K\theta_K=\sup_K\theta_K-\inf_K\theta_K<\pi\). For connected
\(K\), this is equivalent to the existence of \(\theta_*\in\R\)
and \(\varepsilon>0\) such that
\(\cos(\theta_K-\theta_*)\ge\varepsilon\) on \(K\).

A smooth family of Lagrangian immersions \(F_t:L\to\C^n\) evolves by
Lagrangian mean curvature flow if
\[
 (\partial_t F_t)^\perp=H_t,\qquad H_t=\tr_{g_t}A_t,
\]
where \(g_t\) and \(A_t\) are the induced metric and the second
fundamental form. Gradients and Laplacians use the induced metric.

In the coordinates fixed in the introduction, a Lagrangian
\(L\subset\C^n\) is a \emph{translator} with velocity \(e_X\) if
\(H=e_X^\perp\) on \(L\). A Lagrangian \(E\subset\C^n\) is a
\emph{self-expander} if \(H=\tfrac12 x^\perp\) on \(E\). In this case,
\(\sqrt t\,E\) evolves by mean curvature flow for \(t>0\).
Since \(H=\tfrac12 x^\perp\) on \(E\),
\[
 \dd\theta=-(\iota_H\omega)|_E=-\tfrac12\Lambda|_E=-\lambda_0|_E.
\]

\begin{proposition}\label{prop:translator-identities}
On a connected graded Lagrangian translator of velocity \(e_X\),
\[
 \theta+Y=\text{constant},\qquad
 |\nabla X|^2+|\nabla Y|^2=1,\qquad |H|=|\nabla Y|\le1.
\]
For the drift operator \(\mathcal D=\Delta+\langle\nabla X,\nabla\cdot\rangle\)
and every constant ambient vector \(W\),
\[
 \mathcal D\langle x,W\rangle=\langle e_X,W\rangle .
\]
In particular, \(\mathcal DX=1\), \(\mathcal DY=0\), \(\mathcal Dz_j=0\),
and \(\mathcal D\theta=0\).
\end{proposition}

\begin{proof}
Since \(J\) interchanges tangent and normal spaces,
\[
 \nabla X=e_X^\top,\qquad
 \nabla Y=(Je_X)^\top=Je_X^\perp=-\nabla\theta .
\]
Thus \(\nabla(\theta+Y)=0\), and
\(|\nabla X|^2+|\nabla Y|^2=|e_X^\top|^2+|e_X^\perp|^2=1\).
Since \(H=e_X^\perp\), we have \(|H|=|\nabla Y|\). Also,
\[
 \mathcal D\langle x,W\rangle
 =\langle H,W\rangle+\langle e_X^\top,W^\top\rangle
 =\langle e_X,W\rangle .
\]
The coordinate identities follow by choosing \(W\) in the
corresponding coordinate directions, and
\(\mathcal D\theta=-\mathcal DY=0\).
\end{proof}

Once the grading is fixed, we choose the origin of \(Y\) so that
\(\theta=-Y\).
Write \(T_t(F)=F+te_X\) and set
\[
 L_t=T_t(L),\qquad L_t^\rho=\rho^{-1}L_{\rho^2t},\qquad \rho>0 .
\]
Define the gradings \(\theta_t\) on \(L_t\) and \(\theta_t^\rho\) on \(L_t^\rho\) by
\[
 \theta_t(T_tF)=\theta(F),\qquad
 \theta_t^\rho(x)=\theta(\rho x-\rho^2t e_X)=-\rho Y(x)
 \quad (x\in L_t^\rho).
\]

Write \(\partial_t^\perp\) for differentiation in a parametrization
of velocity \(H_t\). Since \(T_t\) has velocity \(H_t+e_X^\top\),
\[
 0=\frac{\dd}{\dd t}\theta_t(T_tF)
 =(\partial_t^\perp\theta_t)(T_tF)
   +\langle\nabla_{L_t}\theta_t,e_X^\top\rangle(T_tF).
\]
The drift identity on \(L_t\) gives
\(\partial_t^\perp\theta_t=\Delta_{L_t}\theta_t\).
In the flow equations below, \(\partial_t\) denotes this normal
derivative. For every \(f\in C^2(\R)\),
\begin{equation}\label{eq:phase-chain-rule}
 (\partial_t-\Delta_{L_t})f(\theta_t)
 =-f''(\theta_t)|\nabla_{L_t}\theta_t|^2
 =-f''(\theta_t)|H_t|^2 .
\end{equation}
For \(s=\rho^2t\) and \(y=\rho x\in L_s\), the normal time derivative and the
Laplacian of \(f(\theta_t^\rho)\) at \(x\) are \(\rho^2\) times those of
\(f(\theta_s)\) at \(y\). Since \(H_t^\rho(x)=\rho H_s(y)\),
\eqref{eq:phase-chain-rule} also holds on \(L_t^\rho\).

To integrate \eqref{eq:phase-chain-rule} against a backward heat kernel,
we use Huisken's weighted monotonicity formula. For \(p\in\C^n\) and
\(\sigma>0\), put
\[
 G^{(k)}_{p,\sigma}(x)=(4\pi\sigma)^{-k/2}
       e^{-|x-p|^2/(4\sigma)},\qquad
 \mathcal F_{p,\sigma}(\mu)=\int G^{(n)}_{p,\sigma}\,\dd\mu .
\]
For a smooth \(k\)-dimensional mean curvature flow \(M_s\) in \(\C^n\),
write \(\mu_s^M=\mathcal H^k|_{M_s}\). For a fixed pole \((p,T)\), set
\(\Phi_{p,T}(x,s)=G^{(k)}_{p,T-s}(x)\) for \(s<T\).

\begin{theorem}[Huisken's monotonicity formula]
Let \(M_s\) be a smooth proper mean curvature flow without boundary
and let \(f_s\) be a smooth family of functions on \(M_s\), with
compact spatial support on compact time intervals. With the time
derivative taken in a parametrization \(\partial_s F=H\), one has
\[
 \begin{aligned}
 \frac{\dd}{\dd s}\int_{M_s} f_s\Phi_{p,T}\,\dd\mu_s^M
 &=\int_{M_s}(\partial_s-\Delta_{M_s})f_s\,
                 \Phi_{p,T}\,\dd\mu_s^M\\
 &\quad-\int_{M_s}f_s
       \left|H+\frac{(x-p)^\perp}{2(T-s)}\right|^2
                 \Phi_{p,T}\,\dd\mu_s^M .
 \end{aligned}
\]
Here \((x-p)^\perp\) is the normal projection at \(x\in M_s\).
\end{theorem}

We use the weighted formula in \cite[Theorem 3.2]{neves-recent},
cf. \cite{huisken}. For flows with bounded area ratios, the corresponding
time-integrated inequality holds for weights without compact support if
\(f_s\) is integrable against \(\Phi_{p,T}\,\dd\mu_s^M\) at both time
endpoints and \(f_s^2+|(\partial_s-\Delta_{M_s})f_s|\) is integrable against
\(\Phi_{p,T}\,\dd\mu_s^M\,\dd s\) over the interval below \(T\)
\cite[Proposition A.3]{lss}. Bounded area ratios make the Gaussian tails uniformly
integrable on compact time intervals below \(T\). Thus, for \(f_s=1\), the
integral
\(\int\Phi_{p,T}\,\dd\mu_s^M\) is nonincreasing in \(s<T\).

For a spacetime pole \((y,T)\) and a radius \(r>0\), the Gaussian
density ratio is
\[
 \Theta_M(y,T;r)
 =\int G^{(k)}_{y,r^2}\,\dd\mu^M_{T-r^2},
\]
provided the slice at \(T-r^2\) lies in the time domain of the flow.

\begin{theorem}[White's local regularity theorem]
There is \(\varepsilon_W>0\) depending only on \(n,k\).
For \(R>0\), let \(M_s\) be a smooth proper \(k\)-dimensional mean curvature flow
in \(\C^n\) for \(a\le s\le a+R^2\), with
\(\partial M_s\cap B_{2R}(p)=\varnothing\) on this interval.
Suppose
\[
 \Theta_M(y,T;r)\le 1+\varepsilon_W
 \quad\text{for }y\in B_{2R}(p),\quad
 a<T\le a+R^2,\quad 0<r<\sqrt{T-a}.
\]
Then for \(a<s\le a+R^2\) and \(x\in M_s\cap B_R(p)\),
\[
 |A_{M_s}(x)|\le\frac{C}{\sqrt{s-a}} .
\]
At such a point, translate \((x,s)\) to the origin and rescale lengths
by \((s-a)^{-1/2}\) and times by \((s-a)^{-1}\). The rescaled flow has
a graphical representation over a \(k\)-plane on a backward parabolic
cylinder of radius \(c>0\), with bounded parabolic \(C^{2,\alpha}\) norm.
For fixed \(0<\alpha<1\), the constants in these estimates are uniform
in the flow and depend only on \(n,k,\alpha\).
\end{theorem}

This is the cylinder form of
\cite[Theorem 3.1 and Remark 3.3]{white}, also stated using slice
Gaussian integrals in \cite[Theorem 3.1]{neves-recent}. Parabolic
interior estimates give higher derivative bounds on smaller cylinders.

On open spacetime cylinders we use White's interior estimate and graphical
compactness \cite[Sections~2.5--2.6 and Theorem 3.1]{white}.
In an open spacetime set \(U\), let \(d_U(y,T)\) be the parabolic
distance to its complement, equivalently the largest radius of a
parabolic cylinder centered at \((y,T)\) and contained in \(U\).
For smooth proper embedded mean curvature flows \(M^i_t\) without
boundary in \(U\), the interior density ratio bound is
\[
 \Theta_{M^i}(y,T;\sigma)\le1+\varepsilon_W
 \quad\text{for }(y,T)\in U,\ y\in M_T^i,\ 0<\sigma<d_U(y,T).
\]
On compact subsets of \(U\), the bound gives graphs of uniform radius on time
intervals about their center times. Write \(\mathcal M^i=\{(x,t)\in U:x\in
M^i_t\}\) for the spacetime tracks. Any subsequence has a further local Hausdorff
limit in \(U\), with convergence near every point of that limit as single graphs,
first in parabolic \(C^2\) and then smoothly by interior estimates. Thus the area
measures converge on each fixed time slice along this subsequence. If the weak
area limit at \(t_0\) is \(\mathcal H^k\llcorner\Sigma\) near \(p_0\in\Sigma\),
with \(\Sigma\) smooth and embedded there, take \(p_i\in M^i_{t_0}\) tending to
\(p_0\). Every subsequential track limit has slice \(\Sigma\) near \(p_0\) at time
\(t_0\), so \(T_{p_i}M^i_{t_0}\to T_{p_0}\Sigma\). In a common smaller cylinder
about \((p_0,t_0)\), we can therefore use \(T_{p_0}\Sigma\) as the base plane for
the graphs and apply the same smooth compactness.

\begin{corollary}\label{cor:white-local-convergence}
Let \(M^i_t\) be smooth proper embedded \(k\)-dimensional mean curvature
flows without boundary in a common open spacetime cylinder \(U=B\times I\),
satisfying the interior density ratio bound above. Suppose their area
measures converge locally weakly in \(B\) to \(\mu_t\) for every fixed
\(t\in I\). Let \((p_0,t_0)\in U\). If \(\mu_{t_0}=\mathcal H^k\llcorner\Sigma\)
near \(p_0\in\Sigma\) for a smooth embedded \(\Sigma\), the flows
converge locally smoothly with multiplicity one in a smaller spacetime
cylinder about \((p_0,t_0)\). There they are single graphs over \(T_{p_0}\Sigma\),
with convergence of all spatial
and time derivatives on compact subsets of the graph domain. If
\(\mu_{t_0}\) vanishes near \(p_0\), there are \(r,\tau>0\) such that \(M_t^i\cap
B_r(p_0)=\varnothing\) for all sufficiently large \(i\) and \(|t-t_0|<\tau\).
\end{corollary}

\begin{proof}
By the graphical compactness above, the slices of every subsequential
track limit have area measures \(\mu_t\) for all \(t\in I\). Their
supports determine the whole track, so the limits agree. In the first
case the common graph charts give smooth convergence of the whole
sequence on the smaller cylinder.
In the second case the track omits \((p_0,t_0)\). Relative closedness
and local Hausdorff convergence give eventual absence in a smaller
cylinder.
\end{proof}

\subsection{Joyce--Lee--Tsui solitons and Lawlor necks}

For \(S<\pi\), we describe the Joyce--Lee--Tsui translator and self-expander
associated with \((Q_0,Q_\delta)\) and write the translator as the graph of an
exact one-form over \(\R^m\times(0,\pi-S)\). For \(S=\pi\), we give the
Lawlor neck formula.

For \(a=(a_1,\ldots,a_m)\in(0,\infty)^m\), define
\begin{equation}\label{eq:jlt-functions}
 \begin{aligned}
 P_a(y)&=\frac{e^{y^2}\prod_{j=1}^m(1+a_jy^2)-1}{y^2},
 & b_a(y)&=P_a(y)^{-1/2},\\
 \lambda_j(y)&=(y^2+a_j^{-1})^{1/2},
 &\phi_j(y)&=\int_{-\infty}^y\frac{b_a(s)}{\lambda_j(s)^2}\,\dd s.
 \end{aligned}
\end{equation}
These functions extend smoothly across \(y=0\), with
\(P_a(0)=1+\sum_j a_j\). The dependence of \(\lambda_j\) and
\(\phi_j\) on \(a\) is suppressed. Choose \(\arg(y+ib_a(y))\in(0,\pi)\) and set
\[
 \theta_a(y)=\sum_j\phi_j(y)+\arg(y+ib_a(y))-\pi.
\]
The Joyce--Lee--Tsui translator is parametrized by
\begin{equation}\label{eq:jlt-parametrization}
 F_a(x,y)=\left(
 (x_j\lambda_j(y)e^{i\phi_j(y)})_{j=1}^m,
 \frac{y^2-|x|^2}{2}-i\theta_a(y)\right),
 \qquad (x,y)\in\R^m\times\R.
\end{equation}

Set \(\delta_j=\phi_j(+\infty)\) and \(S=\sum_j\delta_j\).
The angle map \(a\mapsto\delta\) is a bijection onto
\(\{\delta_j>0:\sum_j\delta_j<\pi\}\), by
\cite[Theorem D and Corollary I]{jlt}. Thus \(\JLT_\delta=F_a(\R^n)\) for the unique \(a\) with
\(\phi_j(+\infty)=\delta_j\) for every \(j\).

\begin{proposition}\label{prop:jlt-model}
The map \(F_a\) is a proper Lagrangian embedding of \(\R^n\).
Its image \(\JLT_\delta\) is complete, exact, and graded, and
translates with velocity \(e_X\). The grading \(\theta_a\) satisfies
\[
 \theta_a'(y)=-b_a(y),\qquad
 \theta_a(-\infty)=0,\qquad
 \theta_a(+\infty)=S-\pi.
\]
\end{proposition}

\begin{proof}
The closed embedded image, translation vector, and formula for the grading follow
from \cite[Corollary~I]{jlt} after rotating the transverse coordinates so that
\(\phi_j(-\infty)=0\) and translating in \(Y\) so that
\(Y=-\theta_a\). Thus the embedding is proper and the induced
metric is complete. Exactness follows from
\(H^1(\R^n;\R)=0\).

Write \(P=P_a\) and \(b=b_a\).
Differentiating \(1+y^2P=e^{y^2}\prod_j(1+a_jy^2)\) gives
\[
 2P+yP'=2(1+y^2P)\left(1+\sum_j\lambda_j^{-2}\right),\qquad
 \frac{yb'-b}{y^2+b^2}
   =-b\left(1+\sum_j\lambda_j^{-2}\right).
\]
Adding \(\sum_j\phi_j'=b\sum_j\lambda_j^{-2}\) to the derivative
of \(\arg(y+ib)\) gives \(\theta_a'=-b\). The arguments at
\(-\infty\) and \(+\infty\) tend to \(\pi\) and \(0\), respectively.
\end{proof}

\begin{proposition}\label{prop:jlt-curvature}
The second fundamental form of \(\JLT_\delta\) is bounded.
\end{proposition}
\begin{proof}
All constants in this proof may depend on \(a\) and \(m\).
Write \(b=b_a\), \(k=\sum_jx_j^2/\lambda_j^2\), and
\(g_a=F_a^*g_{\mathrm{Euc}}\).
Set \(w_j=\lambda_j e^{i\phi_j}\). Direct differentiation gives
\[
 w_j'=\frac{e^{i\phi_j}(y+ib)}{\lambda_j},\qquad
 w_j''=e^{i\phi_j}\left(
 \frac{a_j^{-1}-b^2}{\lambda_j^3}+\frac{ib'}{\lambda_j}\right).
\]
The metric \(g_a\) is
\begin{equation}\label{eq:model-metric}
 (g_a)_{xx}=\operatorname{diag}(\lambda_j^2)+xx^{\mathsf T},\quad
 (g_a)_{xy}=0,\quad (g_a)_{yy}=(y^2+b^2)(1+k).
\end{equation}
For \(|y|\ge1\), the explicit expression is
\[
 b(y)=|y|e^{-y^2/2}\prod_j(1+a_jy^2)^{-1/2}
       \left(1-e^{-y^2}\prod_j(1+a_jy^2)^{-1}\right)^{-1/2}.
\]
Differentiation bounds \(|b|+|b'|\) by
\(C(1+|y|)^{m+3}e^{-y^2/2}\) there. On \([-1,1]\), smoothness
and positivity give the remaining bounds. Consequently
\[
 |b|+|b'|\le C,\qquad y^2+b^2\ge c>0,\qquad
 |w_j'|+|\lambda_jw_j''|\le C.
\]
For \(U,V\in T_{(x,y)}(\R^m\times\R)\) with \(|U|_{g_a}=|V|_{g_a}=1\),
\eqref{eq:model-metric} gives
\( |U_x|\le C\), \( |U_y|\le C(1+k)^{-1/2}\), and the same
bounds for \(V\). The second derivatives are
\[
 F_{x_jx_k}=-\delta_{jk}e_X,\qquad
 F_{x_jy}=(w_j'e_j,0),\qquad
 F_{yy}=((x_jw_j'')_j,1+ib').
\]
Since \(\sum_j|x_jw_j''|^2\le Ck\),
\[
 \begin{split}
 |D^2F_a[U,V]|\le C\bigl(&|U_x||V_x|+|U_x||V_y|
       +|U_y||V_x|\\
       &+(1+k^{1/2})|U_y||V_y|\bigr)\le C'.
 \end{split}
\]
Normal projection gives the uniform bound on the full second
fundamental form.

\end{proof}

\begin{proposition}\label{prop:jlt-spatial-blowdown}
As \(\rho\to\infty\),
\[
 |\rho^{-1}\JLT_\delta|\rightharpoonup |P_0|+|P_\delta|.
\]
\end{proposition}

\begin{proof}
The identity
\begin{equation}\label{eq:model-norm}
 \sum_j|x_j\lambda_j|^2+\frac14(y^2-|x|^2)^2
 =\frac14(y^2+|x|^2)^2+\sum_j a_j^{-1}x_j^2
\end{equation}
implies
\[
 |F_a(x,y)|\le R\quad\Longrightarrow\quad |x|^2+y^2\le2R.
\]
Set \((x,y)=\sqrt\rho\,(u,v)\) and \(w_j=\lambda_je^{i\phi_j}\).

Away from \(v=0\), the rescaled maps
\[
 (u,v)\longmapsto\rho^{-1}F_a(\sqrt\rho u,\sqrt\rho v)
\]
converge locally in \(C^1\) to
\[
 \left((|v|u_je^{i\phi_j(\operatorname{sgn}(v)\infty)})_j,
             \frac{v^2-|u|^2}{2}\right).
\]
On either half-space \(v>0\) or \(v<0\), the limit map restricted
to \(u\ne0\) is a diffeomorphism onto the corresponding plane away
from its axis. Indeed, for a point of that plane with nonzero transverse
coordinate \(p\) in the real basis of the plane and \(X=A\), the equations
\(p=|v|u\) and \(A=(v^2-|u|^2)/2\) give
\[
 v^2=A+\sqrt{A^2+|p|^2}>0,
\]
which determines \(u\) and the sign of \(v\). The axis has zero
\(n\)-dimensional measure.
Identity \eqref{eq:model-norm} confines the rescaled preimage of
each compact ambient set to a fixed bounded parameter set. On that set, writing \(F_\rho=\rho^{-1}F_a(\sqrt\rho u,\sqrt\rho v)\),
\[
 \partial_{u_j}F_\rho=(\rho^{-1/2}w_j(\sqrt\rho v)e_j,-u_j),\qquad
 \partial_vF_\rho=((u_jw_j'(\sqrt\rho v))_j,
                         v+i\rho^{-1/2}b(\sqrt\rho v)).
\]
These derivatives and the parameter Jacobian \(J_nF_\rho\) are
uniformly bounded for \(\rho\ge1\). For any continuous compactly
supported varifold test \(\psi\), the contribution of \(|v|<\varepsilon\)
is at most \(C_\psi\varepsilon\). The same bound holds for the two
limiting half-space maps on \(|v|<\varepsilon\), since their Jacobians
are bounded on the bounded parameter set. On \(|v|\ge\varepsilon\),
the area formula gives convergence to the varifolds of the images of the two
limiting maps on \(\{|v|\ge\varepsilon\}\). Each map is injective on its
half-space away from \(u=0\), so these images have multiplicity one.
Thus
\[
 \limsup_{\rho\to\infty}
 \left|\int\psi\,\dd|\rho^{-1}\JLT_\delta|
       -\int\psi\,\dd(|P_0|+|P_\delta|)\right|
 \le C_\psi\varepsilon.
\]
Letting \(\varepsilon\downarrow0\) gives the varifold limit.
\end{proof}

The corresponding Joyce--Lee--Tsui self-expander is
\begin{equation}\label{eq:model-expander}
 E_\delta=\left\{
 (\sqrt2\,\xi_j\lambda_j(y)e^{i\phi_j(y)})_{j=1}^m:
 \xi\in S^{m-1},\ y\in\R\right\}\subset\C^m.
\end{equation}

\begin{proposition}\label{prop:transverse-model}
The submanifold \(E_\delta\) is properly embedded, exact, and graded,
and satisfies \(H=z^\perp/2\). A grading is \(\theta_a(y)\), and
\(|\rho^{-1}E_\delta|\rightharpoonup |Q_0|+|Q_\delta|\) as \(\rho\to\infty\).
For \(m\ge2\) it is connected and diffeomorphic to
\(S^{m-1}\times\R\). For \(m=1\) it is the disjoint union of two
smooth complete expanding curves, corresponding to \(\xi=\pm1\).
\end{proposition}
\begin{proof}
Set
\(\bar\phi_j=\int_0^\infty b_a(y)\lambda_j(y)^{-2}\,\dd y
=\delta_j/2\), so \(\sum_j\bar\phi_j=S/2<\pi/2\), and choose the
phase constants \(\psi_j=\bar\phi_j\) in
\cite[Theorems C and D]{jlt}. Since \(b_a/\lambda_j^2\) is even,
their angle functions then agree with \(\phi_j\) in
\eqref{eq:jlt-functions}. With \(\alpha=1\), those theorems give
the closed embedded Lagrangian parametrization
\[
 \Psi_0(\xi,y)=(\xi_j\lambda_j(y)e^{i\phi_j(y)})_j.
\]
Its equation is \(H=z^\perp\).
The Lagrangian angle for this orientation is
\(\sum_j\phi_j+\arg(y+ib_a)=\theta_a+\pi\). Thus \(\theta_a\) is a
real lift of the angle modulo \(\pi\) and defines a grading.
The map \(\Psi=\sqrt2\,\Psi_0\) parametrizes
\eqref{eq:model-expander} and satisfies \(H=z^\perp/2\).
The limits \(\phi_j(-\infty)=0\) and
\(\phi_j(+\infty)=\delta_j\) give the limiting planes and the convergence of the
tangent planes. More precisely,
\(\lambda_j=|y|+O(|y|^{-1})\),
\(\lambda_j'=\operatorname{sgn}y+O(|y|^{-2})\). For some \(C,c>0\),
both \(|\phi_j(y)-\phi_j(\pm\infty)|\) and \(|\phi_j'(y)|\) are
bounded by \(Ce^{-cy^2}\) for sufficiently large \(\pm y\). After setting
\(y=\pm\rho r/\sqrt2\), the rescaled maps
\(\rho^{-1}\Psi(\xi,\pm\rho r/\sqrt2)\) converge in \(C^1\) on
compact \(r\)-intervals in \((0,\infty)\) to
\((r\xi_je^{i\phi_j(\pm\infty)})_j\). Each parametrizes its
limiting plane once away from the origin. If the spatial support
of the test function is contained in \(B_R\), the inequality
\(\lvert\rho^{-1}\Psi(\xi,\pm\rho r/\sqrt2)\rvert\ge r\)
restricts the integral to \(r\le R\).
With respect to the product
measure on \(S^{m-1}\times\R\), the parametrization Jacobian is at
most \(C(1+|y|)^{m-1}\). Consequently the region
\(|y|<\varepsilon\rho\) has rescaled mass at most
\(C\varepsilon^m+C\rho^{-m}\). First taking \(\rho\to\infty\)
off this region and then \(\varepsilon\downarrow0\) proves
multiplicity one.

Write \(\lambda_{0,z}=\tfrac12\langle Jz,\dd z\rangle\) for the
Liouville form on \(\C_z^m\). Since \(H=z^\perp/2\) on \(E_\delta\),
\[
 \lambda_{0,z}|_{E_\delta}=-\dd\theta_a,
\]
because, for every tangent vector \(V\),
\[
 \dd\theta_a(V)=-\tfrac12\langle Jz^\perp,V\rangle
              =-\tfrac12\langle Jz,V\rangle=-\lambda_{0,z}(V).
\] This also proves exactness.
For \(m\ge2\), the parameter sphere is connected. For \(m=1\),
its two points give two disjoint complete curves.
\end{proof}

\begin{corollary}\label{cor:lawlor-neck}
Let \(m\ge2\) and \(a\in(0,\infty)^m\). With \(\lambda_j\) as in
\eqref{eq:jlt-functions}, set
\[
 P_{a,0}(y)=\frac{\prod_{j=1}^m(1+a_jy^2)-1}{y^2}\quad(y\ne0),
 \qquad
 \phi_{a,j}^0(y)=\int_{-\infty}^{y}
       \frac{\dd s}{\lambda_j(s)^2\sqrt{P_{a,0}(s)}} .
\]
Here \(P_{a,0}\) is extended by \(P_{a,0}(0)=\sum_j a_j\).
The map
\[
 F_a^0(\xi,y)=\bigl(\xi_j\lambda_j(y)e^{i\phi_{a,j}^0(y)}\bigr)_{j=1}^m,
 \qquad (\xi,y)\in S^{m-1}\times\R,
\]
parametrizes a closed embedded special Lagrangian diffeomorphic to
\(S^{m-1}\times\R\). We call these submanifolds and their unitary
images \emph{Lawlor necks} \cite[\S6 and Lemma~8]{lawlor}. The
asymptotic cone of the image is \(Q_0\cup Q_{\delta^0(a)}\), where
\(\delta_j^0(a)=\phi_{a,j}^0(+\infty)\). The angle map
\(a\mapsto\delta^0(a)\) has image
\(\{\delta\in(0,\pi)^m:\sum_j\delta_j=\pi\}\). The fibre through
\(a\) is \(\{ta:t>0\}\), and
\[
 F_{ta}^0(\xi,y)=t^{-1/2}F_a^0(\xi,\sqrt t\,y).
\]
For each \(\delta\) in the image, let \(a(\delta)\) be the parameter
satisfying \(\delta^0(a(\delta))=\delta\) and \(\sum_j a_j(\delta)=1\).
The normalized Lawlor neck with ordered asymptotic planes
\((Q_0,Q_\delta)\) is
\[
 \Lawlor_\delta=F_{a(\delta)}^0(S^{m-1}\times\R).
\]
\end{corollary}
\begin{proof}
Apply \cite[Theorems C and D]{jlt} with \(\alpha=0\) and
\(\psi_j=\bar\phi_j\) in their notation. Then
\(\phi_{a,j}^0(-\infty)=0\) and \(\delta_j^0(a)=2\bar\phi_j\).
The formulas \(\lambda_{ta,j}(y)=t^{-1/2}\lambda_{a,j}(\sqrt t\,y)\)
and \(P_{ta,0}(y)=tP_{a,0}(\sqrt t\,y)\) give, by a change of
variable, \(\phi_{ta,j}^0(y)=\phi_{a,j}^0(\sqrt t\,y)\). Substitution in
\(F_{ta}^0\) proves the scaling formula.
\end{proof}

Under \(F_a^0\), the transverse Liouville form \(\lambda_{0,z}\)
pulls back to
\[
 \tfrac12\sum_j \xi_j^2\lambda_j(y)^2(\phi_{a,j}^0)'(y)\,\dd y
 =\frac{\dd y}{2\sqrt{P_{a,0}(y)}} .
\]
This form has a primitive depending only on \(y\), so the image of
\(F_a^0\) is exact. In particular, \(r\Lawlor_\delta\) is exact for
every \(r>0\). As \(y\to\pm\infty\),
\(\lambda_j(y)/|y|\to1\), \(\lambda_j'(y)\to\pm1\), and
\(|y|(\phi_{a,j}^0)'(y)\to0\). Thus \(y=\pm\rho s\), with
\(s\) in compact subsets of \((0,\infty)\), gives \(C^1\) convergence
of the dilated parametrizations to polar parametrizations of \(Q_0\)
and \(Q_\delta\). The radial derivative of the original parametrization is
bounded and its angular derivatives are \(O(1+|y|)\).
The region \(|y|\le\varepsilon\rho\) therefore contributes at most
\(C(\varepsilon^m+\rho^{-m})\) to the dilated volume. Sending
\(\varepsilon\downarrow0\) proves convergence as varifolds with
multiplicity one on each plane.

For the Joyce--Lee--Tsui translator \(\JLT_\delta\), set \(w=\pi-S\)
and \(q=-\theta_a(y)\). Use the unitary coordinates
\[
 p_j+iv_j=e^{-i\delta_j/2}z_j,\qquad q+i\eta=-i(X+iY),
 \quad\text{so }\eta=-X.
\]
The map \(y\mapsto q\) is a
diffeomorphism from \(\R\) to \((0,w)\); denote its inverse by
\(y=y(q)\). Put \(\varphi_j^*(q)=\phi_j(y(q))-\delta_j/2\), and define
\begin{equation}\label{eq:model-strip-potential}
 B(q)=\operatorname{diag}\bigl(\tan\varphi_j^*(q)\bigr),
 \qquad g(p,q)=\frac12p^{\mathsf T}B(q)p+h(q),
 \qquad h'(q)=-\frac12y(q)^2.
\end{equation}
Choose any additive constant for \(h\).

\begin{proposition}\label{prop:model-strip}
In the coordinates \((p,q)+i(v,-X)\), \(\JLT_\delta\) is the graph
\(v=g_p\), \(X=-g_q\) over \(D=\R^m\times(0,w)\). The diagonal
entries of \(B\) extend
continuously to \([0,w]\), with
\[
 B_j'(q)=\lambda_j(y(q))^{-2}
 \sec^2\varphi_j^*(q)>0,
 \qquad
 X_*(p,q)=\frac12y(q)^2-\frac12p^{\mathsf T}B'(q)p.
\]
Moreover, \(\int_0^w y(q)^2\,\dd q<\infty\). Thus \(h\) and \(g\) extend
continuously to \(q=0,w\), locally uniformly in \(p\).
Taking the principal arctangent of each eigenvalue of \(D^2g\) gives
\[
 \tr\arctan D^2g=\frac{w}{2}-q.
\]
\end{proposition}
\begin{proof}
The identity \(\theta_a'=-b_a\) gives \(\dd q/\dd y=b_a>0\).
Consequently
\[
 \frac{\dd}{\dd q}\phi_j(y(q))=\lambda_j(y(q))^{-2},
 \qquad B_j'(q)=\lambda_j(y(q))^{-2}\sec^2\varphi_j^*(q).
\]
On \(\JLT_\delta\), \(p_j=x_j\lambda_j\cos\varphi_j^*\) gives
\(v=B(q)p\), and
\[
 X=\frac12\bigl(y^2-\sum_jx_j^2\bigr)
   =\frac12y(q)^2-\frac12p^{\mathsf T}B'(q)p=-g_q.
\]
Since \(|\varphi_j^*(q)|\le\delta_j/2<\pi/2\), the limits of \(\varphi_j^*\) at
\(q=0,w\) give a continuous extension of \(B\) to \([0,w]\). The explicit
expression for \(b_a\)
has Gaussian decay at infinity, and hence
\[
 \int_0^w y(q)^2\,\dd q
 =\int_{\R}y^2b_a(y)\,\dd y<\infty.
\]
For \(e\in\{0,w\}\), absolute integrability gives a finite one-sided
limit \(h(e)=\lim_{q\to e}h(q)\), with
\[
 |h(q)-h(e)|\le\tfrac12\left|\int_e^q y(s)^2\,\dd s\right|
          \longrightarrow0.
\]
Therefore for every finite \(R\),
\[
 \sup_{|p|\le R}|g(p,q)-g(p,e)|
 \le\tfrac12R^2\|B(q)-B(e)\|+|h(q)-h(e)|\longrightarrow0.
\]
This proves the asserted locally uniform boundary continuity.

For a Lagrangian graph \(s+i\nabla g(s)\), its phase in the principal
branch is \(\tr\arctan D^2g\). In the complex graph coordinates
\((p,q)+i(v,-X)\), the graph phase and \(w/2-q\) agree modulo \(\pi\).
At \(p=0\) the Hessian
is diagonal, with transverse block \(B\) and last entry
\(h''=-y/b_a\). Its sum of principal arctangents is
\[
 \sum_j\bigl(\phi_j-\delta_j/2\bigr)
   +\arg(y+ib_a)-\frac\pi2
 =\frac{\pi-S}{2}-q.
\]
The difference \(\tr\arctan D^2g-(w/2-q)\) is continuous on \(D\), takes values in
\(\pi\mathbb Z\), and vanishes at \(p=0\). Hence it vanishes on \(D\).
\end{proof}

These coordinates will also be used for the original translator.
For \(n=2\) and \((\theta_0,\theta_\delta)=(0,\delta)\), use the ordered pair
\((U_\delta^{-1}P_\delta,U_\delta^{-1}P_0)=(P_0,P_{\pi-\delta})\) after applying
\(U_\delta^{-1}\). The new characteristic angle is \(\pi-\delta\), so \(w=\delta\).

\section{Parabolic blow-down limits}\label{sec:parabolic}

We use the rescaled flows \(L_t^\rho\) and gradings \(\theta_t^\rho\)
from Section~\ref{subsec:lagrangian-geometry}, with \(\theta_0=0\).
At \(t=0\), \(L_0^\rho=\rho^{-1}L\) gives the spatial blow-down.
Theorem~\ref{thm:backward-identification} gives convergence for \(t\le0\).
Theorem~\ref{thm:forward-identification} identifies the limit for \(t>0\)
when \(S<\pi\).

\begin{samepage}
\begin{theorem}\label{thm:backward-identification}
Let \(L\in\mathcal T_\delta\) and \(t<0\).
As \(\rho\to\infty\),
\[
 |L_t^\rho|\rightharpoonup |P_0|+|P_\delta| .
\]
The varifold convergence also holds at \(t=0\). For each compactly
supported continuous varifold test function it is uniform on compact
time intervals in \((-\infty,0]\). Away from the common line \(\R_X\)
the convergence is locally smooth with multiplicity one on \(t\le0\).
\end{theorem}

\begin{theorem}\label{thm:forward-identification}
Let \(L\in\mathcal T_\delta\) and suppose \(S<\pi\).
If \(m\ge3\), assume in addition that \(|H_L|\) is uniformly continuous on \(L\).

If \(m\ge2\), then
\begin{equation}\label{eq:forward-phase-oscillation}
 \theta_\delta=\inf_L\theta=S-\pi,\qquad \sup_L\theta=0,
 \qquad \osc_L\theta=\pi-S,
\end{equation}
and
\begin{equation}\label{eq:whole-forward-identification}
 L_t^\rho\longrightarrow \sqrt t\,E_\delta\times\R_X .
\end{equation}
If \(m=1\), then \(\theta_\delta=\delta-\pi\) or \(\theta_\delta=\delta\).
For \(\theta_\delta=\delta-\pi\),
\[
 \osc_L\theta=\pi-\delta,\qquad
 L_t^\rho\longrightarrow \sqrt t\,E_\delta\times\R_X .
\]
For \(\theta_\delta=\delta\),
\[
 \osc_L\theta=\delta,\qquad
 L_t^\rho\longrightarrow \sqrt t\,(e^{i\delta}E_{\pi-\delta})\times\R_X .
\]
When \(m=1\), the transverse factor at time one consists of two
disjoint complete embedded curves. In all cases, \(L_t^\rho\) converges
as \(\rho\to\infty\) locally smoothly with multiplicity one on
\(\C^n\times(0,\infty)\).
\end{theorem}
\end{samepage}

\subsection{The blow-down limit for \texorpdfstring{\(t\le0\)}{t <= 0}}
\label{subsec:weak-flow-conventions}

We first prove varifold convergence to \(|P_0|+|P_\delta|\) for \(t\le0\)
with tests depending on \(\theta_t^\rho\), adapting the blow-up argument
of Neves~\cite{neves}. We use this convergence and Huisken's monotonicity
formula to bound the Gaussian area. White's theorem then gives smooth
convergence away from \(\R_X\). We also use the convergence to determine
\(\inf_L\theta\) and \(\sup_L\theta\).

Put \(I=[\inf_L\theta,\sup_L\theta]\) and \(w=\osc_L\theta\).
The tangent planes of every \(L_0^\rho\) satisfy \(\alpha(P)\in e^{2iI}\).
The Lagrangian planes satisfying this condition form a closed subset
of the Grassmannian, so \eqref{eq:class-assumptions} gives
\(\alpha(P_j)\in e^{2iI}\) for
\(j\in\{0,\delta\}\). Since \(w<\pi\), the map \(r\mapsto e^{2ir}\)
is injective on \(I\). Thus each \(\alpha(P_j)\) determines a unique
\(\theta_j\in I\). A shift of the grading by \(k\pi\), \(k\in\mathbb Z\),
shifts \(I\) and both representatives by \(k\pi\).

With \(\theta_0=0\), we have \(|\theta|\le w<\pi\).
Write \(L_s=L+s e_X\),
\(\mu_s=\mathcal H^n|_{L_s}\), and \(\nu_t^\rho=\mathcal H^n|_{L_t^\rho}\).
Let \(B_r\) be the Euclidean ball of radius \(r\) centered at the origin.

Write \([M]\) for the integration current of an oriented submanifold
\(M\), \(\|C\|\) for the mass measure of a current \(C\), and
\(\|V\|\) for the weight measure of a varifold \(V\). Write
\(\Theta_V(p)\) for its density at \(p\). Let \(\omega_k\) be the volume of the unit
\(k\)-ball.

\begin{lemma}\label{lem:parabolic-mass}
For \(q>n/2\) and \(T\ge0\), there is \(C_{T,q}<\infty\) such that
\begin{equation}\label{eq:parabolic-weighted-mass}
 \sup_{\rho\ge1,\ |t|\le T}
 \int (1+|x|^2)^{-q}\,\dd\nu_t^\rho(x)\le C_{T,q}.
\end{equation}
\end{lemma}

\begin{proof}
Take \(\psi\in C_c^\infty(\C^n)\) with \(\psi\ge \mathbf 1_{B_1}\)
and \(\psi\ge0\). By \eqref{eq:class-assumptions},
\[
 \ell^{-n}\mu_0(B_\ell)\le \int\psi\,\dd\nu_0^\ell
 \longrightarrow \int\psi\,\dd(\mathcal H^n|_{P_0}+\mathcal H^n|_{P_\delta}).
\]
Properness gives \(\mu_0(B_{\ell_0})<\infty\) at any fixed
\(\ell_0\ge1\). Hence \(\mu_0(B_\ell)\le C\ell^n\) for all
\(\ell\ge1\). Translation yields
\begin{equation}\label{eq:translator-origin-growth}
 \sup_{|s|\le A}\mu_s(B_\ell)\le \mu_0(B_{\ell+A})
 \le C(1+A)^n\ell^n\qquad (\ell\ge1).
\end{equation}
Put \(\varphi_r(x)=(1+|x|^2/r^2)^{-q}\) for \(r\ge1\). In
particular,
\[
 \int\varphi_r\,\dd\mu_0
 \le \mu_0(B_r)+\sum_{j\ge0}2^{-2qj}\mu_0(B_{2^{j+1}r})
 \le Cr^n.
\]

For \(f\in C^\infty(\R)\) and \(\eta\in C_c^\infty(\C^n)\), evaluate \(f,f',f''\)
at the grading \(\theta_s\) in the integrands.

Using the phase chain rule \eqref{eq:phase-chain-rule},
\(\partial_s\eta=\langle D\eta,H\rangle\), and
\(\partial_s(\dd\mu_s)=-|H|^2\,\dd\mu_s\), we differentiate the
integral, move \(\Delta_{L_s}\) from \(f\) to \(\eta\) by integration by
parts, and substitute
\(\Delta_{L_s}\eta=\tr_{TL_s}D^2\eta+\langle D\eta,H\rangle\)
to obtain
\begin{equation}\label{pf:sec4:cosine-identity}
 \frac{\dd}{\dd s}\int\eta f\,\dd\mu_s
 =\int\left[f\tr_{TL_s}D^2\eta+2f\langle D\eta,H\rangle
             -\eta(f''+f)|H|^2\right]\dd\mu_s .
\end{equation}

Direct differentiation gives
\[
 |D^2\varphi_r|+\frac{|D\varphi_r|^2}{\varphi_r}
 \le Cr^{-2}\varphi_r.
\]
To use \(\eta=\varphi_r\), take \(\chi_R(x)=\chi(x/R)\), where
\(\chi\) is a smooth cutoff equal to one on \(B_1\) and zero
outside \(B_2\), with \(0\le\chi\le1\). For \(R\ge1\) and
\(0\le j\le2\), the product rule gives
\(\big|D^j((\chi_R-1)\varphi_r)\big|
 \le C_r\varphi_r\mathbf 1_{\C^n\setminus B_R}\).
By \eqref{eq:translator-origin-growth}, for fixed \(A,r\) and
\(R\ge r\),
\[
 \sup_{|s|\le A}\int_{\C^n\setminus B_R}\varphi_r\,\dd\mu_s
 \le C_{A,r}\sum_{j\ge0}(2^jR)^{n-2q}
 \le C'_{A,r}R^{n-2q}\longrightarrow0.
\]
Since \(|H|\le1\) and \(f,f''\) are bounded on \(I\), time integration
of \eqref{pf:sec4:cosine-identity} with \(\eta=\chi_R\varphi_r\)
followed by \(R\to\infty\) gives \eqref{pf:sec4:cosine-identity} integrated in
time with \(\eta=\varphi_r\).

Let \(\theta_*\) be the midpoint of \(I\) and
\(a=\tfrac12\cos(w/2)>0\). Set
\(f_\pm(\theta)=\cos(\theta-\theta_*)\pm a\) and
\(I_\pm(s)=\int\varphi_r f_\pm\,\dd\mu_s\).
Then \(a\le f_\pm\le1+a\) and \(f_\pm''+f_\pm=\pm a\). Young's inequality gives
\[
 2f_\pm|\langle D\varphi_r,H\rangle|
 \le \frac a2\varphi_r|H|^2
       +\frac{2f_\pm^2}{a}\frac{|D\varphi_r|^2}{\varphi_r}
 \le \frac a2\varphi_r|H|^2+Cr^{-2}\varphi_r f_\pm.
\]
The Hessian term in \eqref{pf:sec4:cosine-identity} is bounded in
absolute value by \(Cr^{-2}I_\pm(s)\). Thus the locally absolutely
continuous functions \(I_\pm\) satisfy
\[
 I_+'(s)\le Cr^{-2}I_+(s),\qquad I_-'(s)\ge-Cr^{-2}I_-(s)
\]
almost everywhere. Integrating from zero yields
\(I_\pm(s)\le e^{C|s|/r^2}I_\pm(0)\) for \(\pm s\ge0\).
Since \(a\le f_\pm\le1+a\) and
\(\int\varphi_r\,\dd\mu_0\le Cr^n\), we obtain
\(\int\varphi_r\,\dd\mu_s\le Cr^n e^{C|s|/r^2}\).
Taking \(r=\rho\) and \(s=\rho^2t\)
therefore yields
\[
 \int(1+|x|^2)^{-q}\,\dd\nu_t^\rho
 =\rho^{-n}\int\varphi_\rho\,\dd\mu_{\rho^2t}
 \le Ce^{C|t|}.
\]
\end{proof}

\begin{lemma}\label{lem:backward-energy}
For \(a<b<0\),
\begin{equation}\label{eq:backward-gaussian-energy}
 \lim_{\rho\to\infty}\int_a^b
 \int |H_t^\rho|^2G^{(n)}_{0,-t}\,\dd\nu_t^\rho\,\dd t=0,
\end{equation}
where \(H_t^\rho\) is the mean curvature of \(L_t^\rho\).
\end{lemma}

\begin{proof}
For \(s<0\), write \(G_s=G^{(n)}_{0,-s}\) and set
\(M(s)=\int_{L_s}\theta^2G_s\,\dd\mu_s\).
The phase chain rule \eqref{eq:phase-chain-rule} gives
\[
 (\partial_s-\Delta_{L_s})\theta^2=-2|H_s|^2.
\]
We first apply the weighted Huisken formula with a spatial cutoff.
Let \(\chi_R(x)=\chi(x/R)\), where \(\chi\) is smooth, equals one on
\(B_1\), and vanishes outside \(B_2\). Since the time derivative is
taken in a normal parametrization,
\[
 (\partial_s-\Delta_{L_s})\chi_R=-\tr_{TL_s}D^2\chi_R.
\]
The terms involving derivatives of \(\chi_R\) in
\((\partial_s-\Delta_{L_s})(\chi_R\theta^2)\) are therefore
\[
 -\theta^2\tr_{TL_s}D^2\chi_R
 -2\langle\nabla_{L_s}\chi_R,\nabla_{L_s}\theta^2\rangle.
\]
On any fixed interval \([s_1,s_2]\subset(-\infty,0)\), the absolute value
of their integral against \(G_s\,\dd\mu_s\) is bounded by
\[
 C(R^{-2}+R^{-1})R^n e^{-R^2/(4(-s_1))}.
\]
Here we used the bounds on \(\theta\) and \(|\nabla\theta|=|H_s|\le1\),
the area growth bound \(\mu_s(B_{2R})\le CR^n\) from
\eqref{eq:translator-origin-growth}, and the support of the cutoff
derivatives in \(B_{2R}\setminus B_R\). For the endpoint integrals and the
integrals without derivatives of \(\chi_R\), the Gaussian tails tend uniformly to
zero on \([s_1,s_2]\). Indeed, \eqref{eq:translator-origin-growth} bounds the tail
of \((1+|x|^2)G_s\,\dd\mu_s\) by a constant times
\(\sum_{j\ge0}(2^jR)^{n+2}e^{-c(2^jR)^2}\) for \(R\ge1\) and some \(c>0\).
Integrating the
weighted formula in time and letting \(R\to\infty\) gives
\[
 M(s_1)-M(s_2)
 =\int_{s_1}^{s_2}\int_{L_s}
 \left(2|H_s|^2+\theta^2\left|H_s+\frac{x^\perp}{2(-s)}\right|^2\right)
 G_s\,\dd\mu_s\,\dd s.
\]
In particular, \(M\) is nonincreasing.

For \(s\le-1\), put \(r=\sqrt{-s}\). Since \(r^{-1}L_s=L_{-1}^{r}\),
a change of variables gives
\[
 M(s)=\int_{L_{-1}^{r}}(\theta_{-1}^{r})^2G^{(n)}_{0,1}\,\dd\nu_{-1}^{r}.
\]
For any \(q>n/2\), the boundedness of the phase and the estimate
\(G^{(n)}_{0,1}(x)\le C_q(1+|x|^2)^{-q}\) allow us to apply
Lemma~\ref{lem:parabolic-mass} at time \(-1\). This bounds \(M(s)\)
uniformly for \(s\le-1\). Hence \(M_-=\lim_{s\to-\infty}M(s)\) exists
and is finite.

Now take \(s_1=a\rho^2\) and \(s_2=b\rho^2\). Under \(s=\rho^2t\)
and \(y=\rho x\), \(G_s(y)=\rho^{-n}G^{(n)}_{0,-t}(x)\), \(\dd\mu_s(y)=\rho^n\dd\nu_t^\rho(x)\),
\(H_t^\rho(x)=\rho H_s(y)\), and \(\dd t=\rho^{-2}\,\dd s\).
Dropping the nonnegative square in the integrated identity thus gives
\[
 0\le 2\int_a^b\int_{L_t^\rho}|H_t^\rho|^2G^{(n)}_{0,-t}\,\dd\nu_t^\rho\,\dd t
 \le M(a\rho^2)-M(b\rho^2).
\]
Since \(a<b<0\), both terms on the right tend to \(M_-\) as
\(\rho\to\infty\).
\end{proof}

\begin{lemma}\label{lem:compact-parabolic-dissipation}
For \(\chi\in C_c^\infty(\C^n)\),
\begin{equation}\label{eq:compact-source-energy}
 \frac{\dd}{\dd t}\nu_t^\rho(\chi^2)
 \le-\frac12\int\chi^2|H_t^\rho|^2\,\dd\nu_t^\rho
       +2\nu_t^\rho(|D\chi|^2).
\end{equation}
In particular, for \(T>0\) and \(-T\le u<v\le T\),
\[
 \sup_{\rho\ge1}\int_u^v\int\chi^2|H_t^\rho|^2\,\dd\nu_t^\rho\,\dd t
 \le C_{\chi,T}(1+v-u).
\]
\end{lemma}

\begin{proof}
The first variation of area gives
\[
 \frac{\dd}{\dd t}\nu_t^\rho(\chi^2)
 =\int (2\chi\langle D\chi,H_t^\rho\rangle-\chi^2|H_t^\rho|^2)
        \,\dd\nu_t^\rho .
\]
Apply \(2ab\le a^2/2+2b^2\) with \(a=|\chi H_t^\rho|\)
and \(b=|D\chi|\). The time integral of
\eqref{eq:compact-source-energy} has right-hand side bounded by
\(\nu_u^\rho(\chi^2)+2\int_u^v\nu_t^\rho(|D\chi|^2)\,\dd t\)
after moving the curvature term to the left and omitting
\(-\nu_v^\rho(\chi^2)\). Bound both integrals using
\eqref{eq:parabolic-weighted-mass}.
\end{proof}

On the closed set of Lagrangian planes \(P\) with \(\alpha(P)\in e^{2iI}\),
let \(\vartheta(P)\in I\) be the unique representative of its angle given by
\[
 e^{2i\vartheta(P)}=\alpha(P).
\]
The inverse of \(r\mapsto e^{2ir}\) on \(I\) is continuous, so
\(\vartheta\) is continuous. Orient \(P\) by the unit \(n\)-vector
\(\xi(P)\) satisfying \(\Omega(\xi(P))=e^{i\vartheta(P)}\).
This gives a continuous choice of orientation. In particular,
\(\vartheta(T_xL_t^\rho)=\theta_t^\rho(x)\) and
\(\vartheta(P_j)=\theta_j\).

Write \(C_t^\rho=[L_t^\rho]\) with this orientation and set
\(C_0=[P_0]_{\theta_0}+[P_\delta]_{\theta_\delta}\), where
\([P_j]_{\theta_j}\) uses \(\xi(P_j)\). For
\(\zeta\in C_c^\infty(\C^n;\Lambda^n)\), we have
\[
 C_t^\rho(\zeta)=\int\zeta_x(\xi(P))\,\dd |L_t^\rho|(x,P).
\]
The integrand is continuous on \(\{P:\alpha(P)\in e^{2iI}\}\),
so \eqref{eq:class-assumptions} gives \(C_0^\rho\rightharpoonup C_0\).
For finite \(u<v\), Cartan's formula and \(\partial C_t^\rho=0\) give
\begin{equation}\label{pf:sec4:current-time-formula}
 C_v^\rho(\zeta)-C_u^\rho(\zeta)
   =\int_u^v\int_{L_t^\rho}\iota_{H_t^\rho}\dd\zeta\,\dd t .
\end{equation}
Set \(K=\supp\dd\zeta\). For \(T>0\), let
\(M_{K,T}=\sup_{\rho\ge1,\ |t|\le T}\nu_t^\rho(K)<\infty\).
In the following estimate take \(-T\le u<v\le T\).
By Cauchy--Schwarz,
\begin{equation}\label{eq:current-time-bound}
 |C_v^\rho(\zeta)-C_u^\rho(\zeta)|
 \le\|\dd\zeta\|_\infty
 \left(M_{K,T}(v-u)\int_u^v\int_K|H_t^\rho|^2
                         \,\dd\nu_t^\rho\,\dd t\right)^{1/2}.
\end{equation}
Using \eqref{eq:compact-source-energy} with \(\chi=1\) on \(K\)
gives a bound \(C_{\zeta,T}|v-u|^{1/2}\).

For the varifolds considered here, convergence of the weight measures and the
currents determines the varifold limit. Let \(W_i,W\) be locally finite varifolds
supported on Lagrangian planes \(P\) satisfying
\(\alpha(P)\in e^{2iI}\), and suppose \(W\) is integral. For such a varifold \(V\), the continuous choice of unit
simple \(n\)-vector \(\xi(P)\) defines the current
\[
 C_V(\zeta)=\int\zeta_x(\xi(P))\,\dd V(x,P).
\]
If \(\|W_i\|\rightharpoonup\|W\|\) and
\(C_{W_i}\rightharpoonup C_W\), then \(W_i\rightharpoonup W\).
In fact, the local mass bounds give a varifold limit \(U\) along a
subsequence. Disintegrate \(U(\dd x,\dd P)=\|W\|(\dd x)\eta_x(\dd P)\),
where \(\eta_x\) is a probability measure. Testing with \(n\)-forms and using
continuity of \(P\mapsto\xi(P)\) gives
\[
 \int\xi(P)\,\dd\eta_x(P)=\xi(T_xW)
 \qquad\text{for \(\|W\|\)-almost every \(x\)}.
\]
The vector on the right has unit length since an integral varifold
has one approximate tangent plane almost everywhere. It follows that
\[
 \int|\xi(P)-\xi(T_xW)|^2\,\dd\eta_x(P)=0 .
\]
The unit \(n\)-vector determines its plane, so \(U=W\).
This identifies every subsequential limit.

\begin{proposition}\label{prop:backward-blowdown}
For every compact interval \(J\subset(-\infty,0]\),
\(\psi\in C_c(\C^n\times\operatorname{Gr}(n,2n))\), and \(f\in C(I)\),
\begin{equation}\label{eq:backward-weighted-convergence}
 \lim_{\rho\to\infty}\ \sup_{t\in J}
 \left|
 \int \psi(x,T_xL_t^\rho) f(\theta_t^\rho(x))\,\dd\nu_t^\rho(x)
 -\sum_{j\in\{0,\delta\}}f(\theta_j)
       \int_{P_j}\psi(x,P_j)\,\dd\mathcal H^n(x)
 \right|=0 .
\end{equation}
\end{proposition}

\begin{proof}
For a compact \(K\subset\C^n\), an interval \(J\Subset(-\infty,0)\),
and \(T>0\), write
\[
 D_\rho(K,J)=\int_J\int_K|H_t^\rho|^2\,\dd\nu_t^\rho\,\dd t,
 \qquad M_{K,T}=\sup_{\rho\ge1,\,-T\le t\le0}\nu_t^\rho(K).
\]
The kernel in \eqref{eq:backward-gaussian-energy} is bounded below
on \(K\times J\), so \(D_\rho(K,J)\to0\).
Fix \(\zeta\in C_c^\infty(\C^n;\Lambda^n)\) and
\(K=\operatorname{supp}\dd\zeta\). By \eqref{eq:current-time-bound},
for \(0<\varepsilon<T\),
\[
 \sup_{-T\le t\le-\varepsilon}|C_t^\rho(\zeta)-C_0(\zeta)|
 \le \|\dd\zeta\|_\infty
      \bigl(TM_{K,T}D_\rho(K,[-T,-\varepsilon])\bigr)^{1/2}
      +C_{\zeta,T}\sqrt{\varepsilon}
      +|C_0^\rho(\zeta)-C_0(\zeta)|.
\]
For \(-\varepsilon\le t\le0\), the same bound holds with the first
term omitted, since \(|C_t^\rho(\zeta)-C_0^\rho(\zeta)|\le
C_{\zeta,T}\sqrt{\varepsilon}\) by \eqref{eq:current-time-bound}. Taking
\(\rho\to\infty\) and then
\(\varepsilon\downarrow0\) gives uniform current convergence on
\([-T,0]\).

Consider the average varifold
\(\overline V^\rho=\int_{-2}^{-1}|L_t^\rho|\,\dd t\).
By Lemma~\ref{lem:parabolic-mass}, it has locally bounded mass. Any
weak limit \(W\) along a subsequence is stationary, since for a
compactly supported smooth field \(Z\) on \(K\),
\[
 |\delta\overline V^\rho(Z)|\le
  \|Z\|_\infty\bigl(M_{K,2}D_\rho(K,[-2,-1])\bigr)^{1/2}.
\]
Uniform convergence of \(C_t^\rho\) and continuity of \(P\mapsto\xi(P)\) give
\(\int\zeta_x(\xi(P))\,\dd W(x,P)=C_0(\zeta)\).
For \(\theta_*\) the midpoint of \(I\), set
\(\alpha=\operatorname{Re}(e^{-i\theta_*}\Omega)\). Then for every
nonnegative \(\chi\in C_c^\infty(\C^n)\),
\[
 \cos(w/2)\int\chi\,\dd\|W\|
 \le C_0(\chi\alpha)
 =\sum_{j\in\{0,\delta\}}\cos(\theta_j-\theta_*)
                        \int_{P_j}\chi\,\dd\mathcal H^n .
\]
Thus \(\|W\|\) is supported on \(P_0\cup P_\delta\) and gives zero
mass to the common line. For \(j\ne k\), take
\(Z(x)=\chi(x)\pi_{P_j^\perp}x\) with \(\chi\ge0\) supported away
from \(P_k\). On the support of \(W\) where \(\chi\ne0\),
\(\operatorname{div}_P Z=\chi\,\operatorname{tr}_P\pi_{P_j^\perp}\).
Stationarity and nonnegativity give \(P=P_j\) for \(W\)-almost
every \((x,P)\) with \(x\in P_j\setminus P_k\). Testing again with
\(\chi\alpha\) away from \(P_k\) gives
\(\|W\|\llcorner(P_j\setminus P_k)=\mathcal H^n|_{P_j\setminus P_k}\).
Consequently \(W=|P_0|+|P_\delta|\), which identifies all limits
of the averages.

Let \(\chi\in C_c^\infty(\C^n)\) be supported in \(K\).
First variation on a compact interval \(J\subset[-T,0)\)
gives
\[
 \sup_{t,s\in J}|\nu_t^\rho(\chi)-\nu_s^\rho(\chi)|
 \le \|D\chi\|_\infty
       \bigl(|J|M_{K,T}D_\rho(K,J)\bigr)^{1/2}
      +\|\chi\|_\infty D_\rho(K,J).
\]
Taking \(J\) to contain \([-2,-1]\) shows that
\(\nu_t^\rho\rightharpoonup\|C_0\|\) uniformly on compact intervals
in \(t<0\). At \(t=0\) use \eqref{eq:class-assumptions}. For
\(\chi\in C_c^\infty(\C^n)\) and \(-\varepsilon\le t\le0\), with
\(0<\varepsilon\le1\), integrate \eqref{eq:compact-source-energy}
on \([t,0]\) and \([-\varepsilon,t]\) to obtain
\[
 \nu_0^\rho(\chi^2)-C_\chi\varepsilon
 \le \nu_t^\rho(\chi^2)
 \le \nu_{-\varepsilon}^\rho(\chi^2)+C_\chi\varepsilon,
 \qquad C_\chi=2M_{\supp\chi,1}\|D\chi\|_\infty^2 .
\]
Letting \(\rho\to\infty\) and then \(\varepsilon\downarrow0\) gives
\(\nu_t^\rho(\chi^2)\to\|C_0\|(\chi^2)\) uniformly for \(t\in[-T,0]\). For a smooth
compactly supported test \(g\), choose \(\eta\in C_c^\infty(\C^n)\)
equal to one on \(\supp g\) and use
\(4g=(\eta+g)^2-(\eta-g)^2\). The local mass bound extends the
convergence to continuous compactly supported tests.

Along every \(\rho_i\to\infty\), \(t_i\in[-T,0]\), we have
\(C_{t_i}^{\rho_i}\rightharpoonup C_0\) and
\(\nu_{t_i}^{\rho_i}\rightharpoonup\|C_0\|\).
The tangent-plane criterion gives varifold convergence to
\(|P_0|+|P_\delta|\). The function
\((x,P)\mapsto\psi(x,P)f(\vartheta(P))\) is continuous on \(\{P:\alpha(P)\in
e^{2iI}\}\), so testing this convergence proves
\eqref{eq:backward-weighted-convergence}.
\end{proof}

\begin{proposition}\label{prop:translator-entropy}
For \(p\in\C^n\), \(\sigma,r>0\), \(t\in\R\), and \(\rho>0\),
\begin{equation}\label{eq:translator-gaussian-area-bound}
 \mathcal F_{p,\sigma}(\nu_t^\rho)\le 2,\qquad
 \nu_t^\rho(B_r(p))\le 2e^{1/4}(4\pi)^{n/2}r^n .
\end{equation}
\end{proposition}

\begin{proof}
Huisken monotonicity gives
\[
 \mathcal F_{p,\sigma}(\mu_0)
 \le\mathcal F_{p,\sigma+\rho^2}(\mu_{-\rho^2})
 =\mathcal F_{p/\rho,1+\sigma/\rho^2}(\nu_{-1}^\rho).
\]
The cutoff justification is as in the proof of
Lemma~\ref{lem:backward-energy}, with \(\theta^2\) replaced by \(1\).
Choose \(q>n/2\). For \(\rho\) large, \(p/\rho\in B_1\) and
\(1+\sigma/\rho^2\in[1,2]\). On \(\C^n\setminus B_R\), \(R\ge2\),
\[
 \int_{\C^n\setminus B_R}G^{(n)}_{p/\rho,1+\sigma/\rho^2}\,\dd\nu_{-1}^\rho
 \le C_{1,q}\sup_{u\ge R}(1+u^2)^q e^{-u^2/32}
 \longrightarrow0
\]
by \eqref{eq:parabolic-weighted-mass}. Using
\eqref{eq:backward-weighted-convergence} at \(t=-1\) and uniform
kernel convergence on compact sets gives the limit
\(\sum_j\int_{P_j}G^{(n)}_{0,1}\,\dd\mathcal H^n=2\).
The scaling formula
\[
 \mathcal F_{p,\sigma}(\nu_t^\rho)
 =\mathcal F_{\rho p-\rho^2t e_X,\rho^2\sigma}(\mu_0)
\]
proves the first inequality in \eqref{eq:translator-gaussian-area-bound}.
Finally \(G^{(n)}_{p,r^2}\ge (4\pi r^2)^{-n/2}e^{-1/4}\) on \(B_r(p)\).
\end{proof}

\begin{corollary}\label{cor:backward-off-axis-smooth}
Let \(p\in P_j\setminus\R_X\) and \(t_0\le0\). For some \(r>0\),
the slices \(L_t^\rho\) in \(B_r(p)\) are single graphs over \(P_j\)
for \(|t-t_0|<r^2\) and all sufficiently large \(\rho\).
Their graph functions tend to zero smoothly for \(t\le0\) in this
cylinder, and their spatial derivatives of every order tend to zero
along any \(t_\rho\to0\) when \(t_0=0\). If \(p\notin P_0\cup P_\delta\)
and \(t_0\le0\), some cylinder \(B_r(p)\times(t_0-r^2,t_0+r^2)\)
is disjoint from \(\{(x,t):x\in L_t^\rho\}\) for all sufficiently
large \(\rho\).
\end{corollary}

\begin{proof}
Use the threshold \(\varepsilon_W\) in White's theorem above.
For \(p\in P_j\setminus\R_X\), set
\(d=\dist(p,P_{j'})>0\), where \(j'\ne j\). Choose \(r<d/4\)
so that \(\exp(-(d-r)^2/(20r^2))<\varepsilon_W/4\), and also
require \(r^2<-t_0\) when \(t_0<0\). Set
\(s_*=t_0-4r^2<0\). For \(q\in B_r(p)\) and
\(T\in[t_0-r^2,t_0+r^2]\),
\[
 \int G^{(n)}_{q,T-s_*}\,\dd\|C_0\|
 =\sum_{i\in\{0,\delta\}}
    \exp\!\left(-\frac{\dist(q,P_i)^2}{4(T-s_*)}\right)
 \le 1+\varepsilon_W/4 .
\]
Equation \eqref{eq:backward-weighted-convergence} at \(s_*\)
implies uniform convergence of
\(\mathcal F_{q,T-s_*}(\nu_{s_*}^\rho)\) to this expression on
\(\overline B_r(p)\times[t_0-r^2,t_0+r^2]\). Indeed
\eqref{eq:parabolic-weighted-mass} bounds the integrals outside \(B_R\)
by \(C\sup_{u\ge R}(1+u^2)^\ell e^{-cu^2}\) for any
\(\ell>n/2\), uniformly in the centers and variances. On \(B_R\)
the kernels form a compact family in the uniform norm.
Consequently for all sufficiently large \(\rho\),
\[
 \mathcal F_{q,T-s}(\nu_s^\rho)
 \le\mathcal F_{q,T-s_*}(\nu_{s_*}^\rho)
 \le1+\varepsilon_W/2\qquad(s_*\le s<T).
\]
This gives the interior density ratio bound on
\(U=B_r(p)\times(t_0-r^2,t_0+r^2)\), since \(T-\sigma^2>s_*\) for
\(0<\sigma<d_U(q,T)\). On \(B_r(p)\), the area measures at times
\(t\le0\) converge to the multiplicity-one measure on \(P_j\) by
\eqref{eq:backward-weighted-convergence}. When \(t_0<0\), the cylinder
lies in negative time, so Corollary~\ref{cor:white-local-convergence}
gives the asserted smooth convergence. When \(t_0=0\), the density-ratio
bound holds on \(B_r(p)\times(-r^2,r^2)\). By White's local estimates and
the multiplicity-one limit at \(t=0\), the flows are single graphs over
\(P_j\) on a smaller cylinder containing \(t=0\), with uniform derivative
bounds on compact subsets. Every smooth subsequential
limit of the graph functions is zero for \(t\le0\). Hence the graph
functions converge smoothly to zero on that part of the cylinder.
If \(t_\rho\to0\), any subsequence has a further subsequence of graphs converging
smoothly on the common cylinder. Each limiting spatial derivative at \(t=0\)
vanishes, so the spatial derivatives at \(t_\rho\) converge to zero locally
uniformly.

If \(p\notin P_0\cup P_\delta\), choose \(r\) so that the sum
of the two planar integrals above is less than \(1/2\) in the
cylinder. The same uniform convergence and monotonicity imply
\(\mathcal F_{q,T-s}(\nu_s^\rho)\le3/4\) for \(s_*\le s<T\).
For \(q\in L_T^\rho\), the limit as \(s\uparrow T\) is \(1\).
Thus \(L_T^\rho\cap B_r(p)=\varnothing\) for the stated times.
\end{proof}

\begin{proof}[Proof of Theorem~\ref{thm:backward-identification}]
Take \(f=1\) in Proposition~\ref{prop:backward-blowdown}.
Corollary~\ref{cor:backward-off-axis-smooth} gives the smooth
convergence away from \(\R_X\).
\end{proof}

\begin{lemma}\label{lem:end-phase-bounds}
Put \(\theta_-=\min\{\theta_0,\theta_\delta\}\) and
\(\theta_+=\max\{\theta_0,\theta_\delta\}\). Then
\[
 \inf_L\theta=\theta_-,\qquad \sup_L\theta=\theta_+.
\]
\end{lemma}

\begin{proof}
Let \(f(r)\) be either \((r-\theta_+)_+\) or \((\theta_--r)_+\), and
fix \(p\in L=L_0\). Choose nonnegative smooth convex approximations
\(f_\varepsilon\to f\) uniformly on \(I\), with \(|f_\varepsilon'|\le1\).
The phase chain rule \eqref{eq:phase-chain-rule} gives
\[
 (\partial_s-\Delta_{L_s})f_\varepsilon(\theta)
 =-f_\varepsilon''(\theta)|H_s|^2\le0.
\]
The weighted Huisken formula with pole \((p,0)\) therefore makes
\(\int_{L_s}f_\varepsilon(\theta)G^{(n)}_{p,-s}\,\dd\mu_s\) nonincreasing.
The cutoff argument of Lemma~\ref{lem:backward-energy} applies because
\(f_\varepsilon\) and \(f_\varepsilon'\) are uniformly bounded on \(I\).
Passing to the uniform limit gives the same monotonicity for \(f\).

By smoothness and multiplicity one, the weighted integral tends to
\(f(\theta(p))\) as \(s\uparrow0\). Comparing with \(s=-\rho^2\) and
dilating by \(\rho^{-1}\) gives
\[
 0\le f(\theta(p))\le
 \int_{L_{-1}^{\rho}} f(\theta_{-1}^{\rho})
 G^{(n)}_{p/\rho,1}\,\dd\nu_{-1}^{\rho}.
\]
The kernels converge uniformly on compact sets to \(G^{(n)}_{0,1}\).
Lemma~\ref{lem:parabolic-mass} controls the tails uniformly because
\(G^{(n)}_{p/\rho,1}(x)\le Ce^{-c|x|^2}\) for \(\rho\ge1\).
Proposition~\ref{prop:backward-blowdown} thus gives the limit
\[
 \sum_{j\in\{0,\delta\}} f(\theta_j)\int_{P_j}G^{(n)}_{0,1}\,\dd\mathcal H^n=0.
\]
The two choices of \(f\) yield \(\theta_-\le\theta(p)\le\theta_+\) for
all \(p\in L\). Since \(\theta_0,\theta_\delta\in I=[\inf_L\theta,\sup_L\theta]\),
it follows that \(I=[\theta_-,\theta_+]\).
\end{proof}

\begin{remark}\label{rem:backward-sparse-blowdown}
For the results through Lemma~\ref{lem:end-phase-bounds}, suppose that \(L\) is
complete, connected, without boundary, properly embedded, exact, and graded, is a
translator with velocity \(e_X\), and satisfies \(\osc_L\theta<\pi\). Replace only
\eqref{eq:class-assumptions} by
\[
 \mu_0(B_R)\le C R^n\quad(R\ge1),\qquad
 |\rho_i^{-1}L|\rightharpoonup |P_0|+|P_\delta|
 \quad\text{for one sequence }\rho_i\to\infty .
\]
Then Proposition~\ref{prop:backward-blowdown} and
Corollary~\ref{cor:backward-off-axis-smooth} hold along this sequence.
The Gaussian-area bound and the
phase endpoint bounds follow by comparison along the same sequence.
In the proof of Lemma~\ref{lem:parabolic-mass}, the bound on \(\mu_0(B_R)\)
is used at the radii \(2^{j+1}r\). In the rest of the paper we assume
\eqref{eq:class-assumptions}.
\end{remark}

\subsection{Weak blow-down limits for \texorpdfstring{\(t>0\)}{t > 0}}

Given any sequence \(\rho_i\to\infty\), we show that, after passing to a
subsequence, \(|L_t^{\rho_i}|\rightharpoonup V_t\) for \(t>0\). We prove
that \(V_t\rightharpoonup |P_0|+|P_\delta|\) as \(t\downarrow0\) and
that \(V_t=\Sigma_t\times|\R_X|\). If \(\theta_0\ne\theta_\delta\),
then \(V_t\) depends on \(t\).

Following Neves and Tian~\cite[proof of Theorem 3.1]{neves-tian}, we use
the function \(u_t^\rho\) defined below to estimate
\(H_t^\rho-x^\perp/(2t)\) for \(t>0\).

Fix \(\beta:L\to\R\) with \(\dd\beta=\Lambda|_L\).
Since \(T_t^*\Lambda=\Lambda+t\,\dd Y\), define the primitive
\(\beta_t\) on \(L_t\) and the function \(u_t\) by
\[
 \beta_t(T_tF)=\beta(F)+tY(F)\quad(F\in L),\qquad
 u_t=\beta_t+2t\theta_t .
\]
In particular, \(\beta_0=\beta\) and \(\dd\beta_t=\Lambda|_{L_t}\).
For \(x\in L_t^\rho\) and \(F=\rho x-\rho^2t e_X\in L\), put
\begin{equation}\label{eq:rescaled-liouville-heat}
 \begin{aligned}
 \beta_t^\rho(x)&=\rho^{-2}\beta_{\rho^2t}(\rho x)
                 =\rho^{-2}\beta(F)+tY(F),\\
 u_t^\rho(x)&=\beta_t^\rho(x)+2t\theta_t^\rho(x)
              =\rho^{-2}u_{\rho^2t}(\rho x)
              =\rho^{-2}\beta(F)+t\theta(F).
 \end{aligned}
\end{equation}
Since dilation by \(\rho^{-1}\) pulls back \(\Lambda\) to
\(\rho^{-2}\Lambda\), \(\dd\beta_t^\rho=\Lambda|_{L_t^\rho}\).

\begin{proposition}\label{prop:liouville-heat}
For \(u_t^\rho\) as defined above,
\begin{equation}\label{eq:liouville-heat-identities}
 \begin{gathered}
 (\partial_t-\Delta_{L_t^\rho})u_t^\rho=0,\qquad
 \nabla_{L_t^\rho}u_t^\rho=J(x^\perp-2tH_t^\rho),\\
 (\partial_t-\Delta_{L_t^\rho})(u_t^\rho)^2
 =-2|x^\perp-2tH_t^\rho|^2 .
 \end{gathered}
\end{equation}
Here \(x^\perp\) denotes the projection of \(x\) onto the normal space
of the slice at \(x\).
\end{proposition}

\begin{proof}
From \(\dd\beta_t=\Lambda|_{L_t}\) we have
\(\nabla_{L_t}\beta_t=(Jx)^\top\). Taking the divergence in a tangent
orthonormal frame \((e_i)\) gives
\[
 \Delta_{L_t}\beta_t
 =\sum_i\langle Je_i,e_i\rangle+\langle Jx,H_t\rangle
 =\langle Jx,H_t\rangle .
\]
At \(x=T_tF\), the translating parametrization has velocity
\(e_X=H_t+e_X^\top\). Since
\(\frac{\dd}{\dd t}\beta_t(T_tF)=Y(F)\), the normal time derivative
satisfies
\[
 (\partial_t-\Delta_{L_t})\beta_t(x)
 =Y(F)-\langle Jx,e_X^\top\rangle-\langle Jx,H_t\rangle
 =2Y(F)=-2\theta_t(x),
\]
where \(\langle Jx,e_X\rangle=-Y(F)\). This is the Liouville
evolution identity of \cite[Proposition 6.1]{neves}. The phase heat
equation gives
\[
 (\partial_t-\Delta_{L_t})u_t
 =-2\theta_t+2\theta_t+2t(\partial_t-\Delta_{L_t})\theta_t=0.
\]
Since \((Jx)^\top=Jx^\perp\) and \(\nabla_{L_t}\theta_t=-JH_t\),
we obtain \(\nabla_{L_t}u_t=J(x^\perp-2tH_t)\). The square
identity follows from
\((\partial_t-\Delta_{L_t})u_t^2=-2|\nabla_{L_t}u_t|^2\).

Under \(x\mapsto\rho x\) from \(L_t^\rho\) to \(L_s\),
where \(s=\rho^2t\), the metric on \(L_t^\rho\) is the pullback
of \(\rho^{-2}g_{L_s}\), and
\(H_t^\rho(x)=\rho H_s(\rho x)\).
The factors \(\rho^{-2}\) in \(u_t^\rho\) and \(\rho^2\)
in each of \(\partial_t\) and \(\Delta_{L_t^\rho}\) cancel, so
\[
 \begin{aligned}
 (\partial_t-\Delta_{L_t^\rho})u_t^\rho(x)
    &=\bigl((\partial_s-\Delta_{L_s})u_s\bigr)(\rho x)=0,\\
 \nabla_{L_t^\rho}u_t^\rho(x)
    &=\rho^{-1}\nabla_{L_s}u_s(\rho x)
      =J(x^\perp-2tH_t^\rho(x)).
 \end{aligned}
\]
Applying the chain rule to \((u_t^\rho)^2\) gives the last identity
in \eqref{eq:liouville-heat-identities}.
\end{proof}

The intrinsic volume bound below lets us compare \(\beta\) at points
near the axis with its values away from the axis.

\begin{lemma}\label{lem:intrinsic-volume-lower}
Let \(L\subset\C^n\) be a complete embedded graded Lagrangian without
boundary, with grading \(\theta\) and \(w=\osc_L\theta<\pi\). There is
\(c=c(n,w)>0\) such that
\begin{equation}\label{pf:sec4:intrinsic-volume-lower}
 \mathcal H^n(B_s^L(p))\ge c s^n
 \qquad (p\in L,\ s>0),
\end{equation}
where \(B_s^L(p)\) is the intrinsic ball. The same constant works
for translations and dilations of \(L\).
\end{lemma}

\begin{proof}
Set \(\theta_c=(\inf_L\theta+\sup_L\theta)/2\) and let \(\xi_L\)
be the oriented unit tangent \(n\)-vector. Then
\[
 \operatorname{Re}(e^{-i\theta_c}\Omega)(\xi_L)
 =\cos(\theta-\theta_c)\ge\cos(w/2)>0.
\]
By the isoperimetric inequality for almost calibrated Lagrangians
\cite[Lemma 3.10(i)]{neves-recent}, every relatively compact domain
\(U\subset L\) with rectifiable boundary satisfies
\[
 \mathcal H^n(U)^{(n-1)/n}\le C(n,w)\mathcal H^{n-1}(\partial_L U).
\]
For \(V_p(s)=\mathcal H^n(B_s^L(p))\), coarea and
\(|\nabla_L d_L(p,\cdot)|=1\) almost everywhere give local absolute
continuity of \(V_p\); for almost every \(s>0\), the level set is
rectifiable and
\[
 V_p'(s)=\mathcal H^{n-1}(\{d_L(p,\cdot)=s\})
 \ge\mathcal H^{n-1}(\partial_L B_s^L(p)).
\]
Completeness and Hopf--Rinow make the closure of \(B_s^L(p)\)
compact. Thus \((V_p^{1/n})'(s)\ge 1/(nC(n,w))\) for almost every
\(s>0\). Integrate from \(s_0\) to \(s\); since
\(V_p(s_0)\to0\) as \(s_0\downarrow0\), this gives
\(V_p(s)^{1/n}\ge s/(nC(n,w))\). Under a dilation of factor
\(\lambda>0\), an intrinsic ball of radius \(s\) becomes one of
radius \(\lambda s\) and its volume is multiplied by \(\lambda^n\).
\end{proof}

\begin{lemma}\label{lem:liouville-growth}
The primitive \(\beta\) on \(L\) satisfies
\begin{equation}\label{eq:initial-global-subquadratic}
 \lim_{R\to\infty} R^{-2}\sup_{F\in L\cap B_R}|\beta(F)|=0.
\end{equation}
\end{lemma}

\begin{proof}
Set \(b(R)=\sup_{L\cap\overline B_R}|\beta|\), which is finite by
properness. Fix \(0<\eta<1\) and let \(c\) be the constant in
\eqref{pf:sec4:intrinsic-volume-lower}. Choose \(0<\delta'<1\)
so that \(8\omega_m(\delta')^m<c\eta^n\). By weak convergence in
the spatial blow-down, the limsup of the rescaled masses of
\(\overline B_2\cap\{|z|\le\delta'\}\) is at most its limiting mass:
\[
 \limsup_{R\to\infty}R^{-n}
   \mathcal H^n(L\cap\overline B_{2R}\cap\{|z|\le\delta'R\})
 \le\sum_{j\in\{0,\delta\}}\mathcal H^n
       (P_j\cap\overline B_2\cap\{|z|\le\delta'\})
 \le8\omega_m(\delta')^m .
\]
Thus, for all sufficiently large \(R\), every \(p\in L\cap\overline B_R\)
has \(q\in B_{\eta R}^L(p)\) with \(|z(q)|>\delta'R\), since the
intrinsic ball lies in \(B_{2R}\) and has mass at least \(c(\eta R)^n\).
Integrating \(|\nabla_L\beta|\le|F|\) along an intrinsic path of
length less than \(\eta R\) yields
\[
 |\beta(p)-\beta(q)|\le2\eta R^2 .
\]

If \(q\notin B_{R/2}\), Corollary~\ref{cor:backward-off-axis-smooth}
places \(q\) on a normal graph over one of the planes in the annular
sector
\[
 \tfrac14 R<|x|<3R,\qquad |z(x)|>\tfrac14\delta'|x| .
\]
The local graphs agree where they overlap. Write \(q=x_q+h_{j,R}(x_q)\), with
\(|x_q|\ge R/2-o_\eta(R)>R/3\). The base segment \(r x_q/|x_q|\), \(R/3\le r\le
|x_q|\), after division by \(R\), lies in a fixed compact subset of the displayed
sector. Indeed \(|q|\le2R\), \(|z(q)|>\delta'R\), and \(|q-x_q|=o_\eta(R)\), so
the segment has radii between \(1/3\) and \(5/2\) after scaling and lies strictly
away from the angular boundary of the sector. Along this segment,
\(\sup(|h_{j,R}|/R+|Dh_{j,R}|)=o_\eta(1)\). Its graph has length \(O(R)\) and its
point over the base radius \(R/3\) lies in \(B_{R/2}\). For \(F=x+h_{j,R}(x)\)
along this path,
\[
 |F^\perp|
 \le |h_{j,R}(x)|+|Dh_{j,R}(x)\,x|=o_\eta(R),
\]
by subtracting the tangent vector \(x+Dh_{j,R}(x)x\).
Since \(\nabla_L\beta=JF^\perp\), the change of \(\beta\) on the
path is \(o_\eta(R^2)\). If \(q\in B_{R/2}\), the bound
\(|\beta(q)|\le b(R/2)\) applies directly. Taking the supremum
over \(p\) gives
\[
 b(R)\le b(R/2)+(2\eta+o_\eta(1))R^2.
\]
Choose \(R_\eta\) so the error in parentheses is at most \(3\eta\)
for all \(R\ge R_\eta\). Iterating down to radius at most \(R_\eta\)
gives \(b(R)\le b(R_\eta)+4\eta R^2\). Let \(R\to\infty\) and
then \(\eta\downarrow0\).
\end{proof}

\begin{lemma}\label{lem:forward-liouville-uniform-decay}
For \(T,A>0\),
\begin{equation}\label{eq:forward-liouville-uniform-decay}
 \lim_{\rho\to\infty}
 \sup_{\substack{0\le t\le T\\x\in L_t^\rho\cap B_A}}
       |u_t^\rho(x)|=0 .
\end{equation}
\end{lemma}

\begin{proof}
The subquadratic growth in Lemma~\ref{lem:liouville-growth} implies that,
for every \(\varepsilon>0\), there is \(C_\varepsilon<\infty\) such that
\[
 |\beta(F)|\le \varepsilon |F|^2+C_\varepsilon\qquad(F\in L).
\]
Consequently
\[
 |u_0^\rho(x)|=|\beta_0^\rho(x)|
 \le \varepsilon |x|^2+C_\varepsilon\rho^{-2}.
\]
For fixed \(\rho,T\), the formula
\(u_t^\rho(x)=\rho^{-2}\beta(\rho x-\rho^2t e_X)+t\theta(\rho x-\rho^2t e_X)\)
and the quadratic growth of \(\beta\) give
\(|u_t^\rho(x)|\le C_{\rho,T}(1+|x|^2)\) on \(0\le t\le T\).
On a mean-curvature flow,
\[
 (\partial_t-\Delta)|x|^2=-2n,
 \qquad
 (\partial_t-\Delta)(1+|x|^2)^2
 =-4n(1+|x|^2)-8|x^T|^2.
\]
Thus \(|x|^2+2nt\) is caloric, and
\(e^{Ct}(1+|x|^2)^2\) is supercaloric for \(C\ge4n+8\).
For fixed \(\varepsilon,\rho,\eta>0\), compare both \(u^\rho\) and
\(-u^\rho\) with
\[
 Q(x,t)=\varepsilon(|x|^2+2nt)+C_\varepsilon\rho^{-2}
       +\eta e^{Ct}(1+|x|^2)^2 .
\]
The initial bound gives \(Q(x,0)\ge|u_0^\rho(x)|\). For fixed
\(\rho,\varepsilon,\eta,T\), the quartic term gives \(Q(x,t)\ge
C_{\rho,T}(1+|x|^2)\) for all sufficiently large \(|x|\), uniformly for \(0\le
t\le T\). The maximum principle on the flow intersected with large balls gives
\(|u_t^\rho(x)|\le Q(x,t)\) for \(0\le t\le T\).
On \(B_A\), first let \(\rho\to\infty\), then \(\eta\downarrow0\), and
finally \(\varepsilon\downarrow0\). This proves
\eqref{eq:forward-liouville-uniform-decay}.
\end{proof}

\begin{proposition}\label{prop:liouville-forward-energy}
For \(0<a<b\) and \(A>0\),
\begin{equation}\label{eq:forward-expander-defect-decay}
 \lim_{\rho\to\infty}\int_a^b\int_{L_t^\rho\cap B_A}
       \left|H_t^\rho-\frac{x^\perp}{2t}\right|^2
       \,\dd\nu_t^\rho\,\dd t=0 .
\end{equation}
\end{proposition}

\begin{proof}
Choose \(\chi\in C_c^\infty(\C^n)\) with \(\chi=1\) on \(B_A\).
Write \(u=u_t^\rho\) and \(H=H_t^\rho\). Since
\((\partial_t-\Delta)u=0\), first variation and integration by parts give
\[
 \frac{\dd}{\dd t}\int\chi^2u^2\,\dd\nu_t^\rho
 =\int\left[-2\chi^2|\nabla u|^2
     -4\chi u\langle\nabla\chi,\nabla u\rangle
     +u^2\bigl(2\chi\langle D\chi,H\rangle-\chi^2|H|^2\bigr)\right]
     \dd\nu_t^\rho .
\]
Young's inequality bounds the mixed gradient term by
\(\chi^2|\nabla u|^2+4u^2|D\chi|^2\). The curvature term is
at most \(u^2|D\chi|^2\). Hence
\[
 \frac{\dd}{\dd t}\int\chi^2u^2\,\dd\nu_t^\rho
 +\int\chi^2|\nabla u|^2\,\dd\nu_t^\rho
 \le 5\int u^2|D\chi|^2\,\dd\nu_t^\rho .
\]
Integrate from \(0\) to \(b\) and discard the nonnegative terminal term.
On \(\operatorname{supp}\chi\),
\(u_0^\rho=\rho^{-2}\beta(\rho x)\to0\) uniformly by
Lemma~\ref{lem:liouville-growth}; the local area bound therefore makes the
initial term tend to zero. The right-hand side tends to zero by
\eqref{eq:forward-liouville-uniform-decay} and the uniform local area bound.
Hence
\[
 \int_0^b\int\chi^2|\nabla u_t^\rho|^2\,\dd\nu_t^\rho\,\dd t
 \longrightarrow0 .
\]
Since \(\nabla u=J(x^\perp-2tH_t^\rho)\), on \([a,b]\) we have
\[
 \left|H_t^\rho-\frac{x^\perp}{2t}\right|^2
 =\frac{|\nabla u_t^\rho|^2}{4t^2}
 \le\frac{|\nabla u_t^\rho|^2}{4a^2},
\]
which proves \eqref{eq:forward-expander-defect-decay}.
\end{proof}

By \eqref{eq:forward-expander-defect-decay}, the time oscillations of
\(\widehat\mu_t^\rho(\psi)\) and \(\widehat C_t^\rho(\zeta)\) for
\(M_t^\rho=t^{-1/2}L_t^\rho\) tend to zero on compact intervals in \((0,\infty)\),
for every fixed smooth compactly supported test \(\psi\) and \(\zeta\).
An integral varifold limit of one such rescaled slice then determines
the limit at every positive time along the same subsequence.

\begin{lemma}\label{lem:similarity-mass}
For \(t>0\) let \(M_t^\rho=t^{-1/2}L_t^\rho\), with weight measure
\(\widehat\mu_t^\rho=\mathcal H^n\llcorner M_t^\rho\), integration current
\(\widehat C_t^\rho=[M_t^\rho]\) and mean curvature
\(\widehat H_t^\rho\). Set \(D_t^\rho(y)=\widehat H_t^\rho(y)-y^\perp/2\), where \(y^\perp\)
is the projection of \(y\) onto the normal space of \(M_t^\rho\).
For \(0<a<b\) and \(R>0\), put
\[
 E_{\rho,R}=\int_a^b\int_{M_t^\rho\cap B_R}|D_t^\rho|^2
                         \,\dd\widehat\mu_t^\rho\,\dd t .
\]
Then \(E_{\rho,R}\to0\). For a smooth function \(\psi\) and a smooth
\(n\)-form \(\zeta\), both compactly supported in \(B_R\), there is
\(C<\infty\) independent of \(\rho\) such that
\[
 \begin{aligned}
 \int_a^b\left|\frac{\dd}{\dd t}\widehat\mu_t^\rho(\psi)\right|\dd t
 &\le C(E_{\rho,R}^{1/2}+E_{\rho,R}),\\
 \int_a^b\left|\frac{\dd}{\dd t}\widehat C_t^\rho(\zeta)\right|\dd t
 &\le C E_{\rho,R}^{1/2}.
 \end{aligned}
\]
\end{lemma}

\begin{proof}
Writing \(x=\sqrt t\,y\), we have
\(\widehat H_t^\rho(y)=\sqrt t\,H_t^\rho(x)\). Hence
\[
 E_{\rho,R}=\int_a^b t^{1-n/2}
    \int_{L_t^\rho\cap B_{\sqrt t R}}
       \left|H_t^\rho-\frac{x^\perp}{2t}\right|^2
                              \,\dd\nu_t^\rho\,\dd t
 \longrightarrow0
\]
by Proposition~\ref{prop:liouville-forward-energy}. The normal
velocity of \(M_t^\rho\) is \(v=D_t^\rho/t\). First variation and
Cartan's formula, using \(\partial\widehat C_t^\rho=0\), give
\[
 \begin{aligned}
 \frac{\dd}{\dd t}\widehat\mu_t^\rho(\psi)
 &=\int\left(D\psi\cdot v-\psi\,\widehat H_t^\rho\cdot v\right)
                                    \,\dd\widehat\mu_t^\rho,\\
 \frac{\dd}{\dd t}\widehat C_t^\rho(\zeta)
 &=\widehat C_t^\rho(\iota_v\dd\zeta).
 \end{aligned}
\]
The contraction of \(\dd\zeta\) by a tangential velocity vanishes
when restricted to the tangent \(n\)-plane. On the supports of
the tests, \(|\widehat H_t^\rho|\le |D_t^\rho|+R/2\).
The area bound \eqref{eq:translator-gaussian-area-bound} is invariant
under dilation, so \(\int_a^b\widehat\mu_t^\rho(B_R)\,\dd t\le C\).
Cauchy--Schwarz gives
\(\int_a^b\int_{B_R}|D_t^\rho|\,\dd\widehat\mu_t^\rho\,\dd t
\le C E_{\rho,R}^{1/2}\). Substitution in the two formulas proves
the estimates.
\end{proof}

We use the integrated formulation of integral Brakke flow from
\cite[Definition 2.1]{stuvard-tonegawa}. For \(D_a(x)=ax\),
\((D_a)_\#\) denotes varifold push-forward, and \((D_a)_*\) denotes measure
push-forward. For an \(n\)-varifold \(V\), \(\|(D_a)_\#V\|=a^n(D_a)_*\|V\|\).

\begin{proposition}\label{prop:weak-forward-limit}
For every sequence \(\rho_i\to\infty\), after passing to a
subsequence and relabeling it \(\rho_i\), there are an integral
Lagrangian Brakke flow \(V_t\) for \(t>0\) and locally integral
currents \(C_t\) for \(t\ge0\), with \(\partial C_t=0\). They satisfy
\begin{equation}\label{eq:weak-forward-self-similarity}
 V_t=(D_{\sqrt t})_\#V_1,\qquad
 H_{V_t}=\frac{x^\perp}{2t},\qquad \|C_t\|=\|V_t\|\qquad(t>0).
\end{equation}
For every sequence \(t_i>0\) with \(t_i\to t>0\),
\[
 |L_{t_i}^{\rho_i}|\rightharpoonup V_t .
\]
For every \(T>0\) and \(\zeta\in C_c^\infty(\C^n;\Lambda^n)\),
\[
 \sup_{0\le t\le T}|C_t^{\rho_i}(\zeta)-C_t(\zeta)|
       \longrightarrow0 .
\]
\end{proposition}

\begin{proof}
Fix an arbitrary sequence \(\rho_i\to\infty\). By
Proposition~\ref{prop:liouville-forward-energy}, for every integer
\(j\ge1\),
\[
 E_{i,j}:=\int_1^2\int_{M_t^{\rho_i}\cap B_j}|D_t^{\rho_i}|^2
                       \,\dd\widehat\mu_t^{\rho_i}\,\dd t
 \longrightarrow0 .
\]
Choose integers \(j(i)\to\infty\) slowly enough that
\(E_{i,j(i)}\to0\). Averaging over the unit interval gives
\(s_i\in[1,2]\) with
\[
 \int_{M_{s_i}^{\rho_i}\cap B_{j(i)}}|D_{s_i}^{\rho_i}|^2
                  \,\dd\widehat\mu_{s_i}^{\rho_i}
 \le 2E_{i,j(i)}\longrightarrow0 .
\]
Thus \(\int_{M_{s_i}^{\rho_i}\cap
B_R}|D_{s_i}^{\rho_i}|^2\,\dd\widehat\mu_{s_i}^{\rho_i}\to0\) for each fixed
\(R\). On \(B_R\), the \(L^2\) norm of
\(\widehat H_{s_i}^{\rho_i}\) is bounded by the defect estimate,
\(|y^\perp|\le R\), and the area bound. Cauchy--Schwarz gives a local
bound for the total first variation of \(|M_{s_i}^{\rho_i}|\). By Allard compactness
\cite{allard}, along a subsequence these varifolds converge to an
integral varifold \(W\). For a smooth vector field \(Z\) supported
in \(B_R\),
\[
 \left|\delta |M_{s_i}^{\rho_i}|(Z)
        +\frac12\int\langle y^\perp,Z\rangle
                          \,\dd\widehat\mu_{s_i}^{\rho_i}\right|
 \le \|Z\|_\infty \widehat\mu_{s_i}^{\rho_i}(B_R)^{1/2}
       \left(\int_{B_R}|D_{s_i}^{\rho_i}|^2
                         \,\dd\widehat\mu_{s_i}^{\rho_i}\right)^{1/2}
 \longrightarrow0 .
\]
Both \(\operatorname{div}_P Z\) and
\(\langle\pi_{P^\perp}y,Z\rangle\) are continuous varifold tests.
Thus \(H_W=y^\perp/2\).

The Lagrangian planes \(P\) satisfying \(\alpha(P)\in e^{2iI}\) form a
closed set, and on it \(P\mapsto\xi(P)\) is continuous. Consequently
\[
 \widehat C_{s_i}^{\rho_i}(\zeta)\longrightarrow
 C_W(\zeta):=\int\zeta_y(\xi(P))\,\dd W(y,P).
\]
Since \(W\) is integral, it has an integer multiplicity and one
approximate tangent plane at \(\|W\|\)-almost every \(y\). Thus \(C_W\)
is locally integral, \(\|C_W\|=\|W\|\), and \(\partial C_W=0\) since
\(\partial\widehat C_{s_i}^{\rho_i}=0\).
On any compact positive time interval, Lemma~\ref{lem:similarity-mass}
applied on a larger interval containing \([1,2]\) gives
\[
 \widehat\mu_t^{\rho_i}\rightharpoonup\|W\|,\qquad
 \widehat C_t^{\rho_i}\rightharpoonup C_W
\]
uniformly against each compactly supported smooth test. The
local area bounds extend the convergence to continuous tests.

The tangent-plane criterion preceding
Proposition~\ref{prop:backward-blowdown} now gives
\(|M_{t_i}^{\rho_i}|\rightharpoonup W\) whenever the times \(t_i\)
lie in a compact positive interval.

Set \(V_t=(D_{\sqrt t})_\#W\) and \(C_t=(D_{\sqrt t})_\#C_W\)
for \(t>0\). If \(t_i\to t>0\), the convergence just proved gives
\(|L_{t_i}^{\rho_i}|\rightharpoonup V_t\), since
\(t_i^{n/2}\psi(\sqrt{t_i}\,y,P)\to t^{n/2}\psi(\sqrt t\,y,P)\) uniformly, with
all these tests supported in a common compact set. Testing with the
continuous orientation gives \(C_{t_i}^{\rho_i}\rightharpoonup C_t\).
At zero we have \(C_0^\rho\rightharpoonup C_0\) by
Section~\ref{subsec:weak-flow-conventions}.
For \(0\le t\le T\), \eqref{eq:current-time-bound} and
\eqref{eq:compact-source-energy} give
\(|C_t^\rho(\zeta)-C_0^\rho(\zeta)|\le C_{\zeta,T}\sqrt t\).
This proves convergence to \(C_0\) along times \(t_i\to0\), and,
by passing to the limit at fixed \(t>0\), continuity of \(C_t\) at
zero. The dilation formula gives continuity for \(t>0\).
Compactness of \([0,T]\) now gives the asserted uniform current
convergence for each test \(\zeta\).

Dilation gives \(H_{V_t}=x^\perp/(2t)\) for every \(t>0\).
For a smooth spacetime test \(\phi\) of compact spatial support
on \([a,b]\subset(0,\infty)\), differentiate the dilation formula:
\[
 \frac{\dd}{\dd t}\|V_t\|(\phi_t)
 =\int\left(\partial_t\phi+\frac{x}{2t}\cdot D\phi+
                         \frac{n}{2t}\phi\right)\,\dd\|V_t\|.
\]
First variation with \(Z=\phi_t x/(2t)\) gives
\[
 \int\left(\frac{x^\top}{2t}\cdot D\phi+\frac{n}{2t}\phi\right)
               \,\dd\|V_t\|
 =-\int\phi\left\langle H_{V_t},\frac{x}{2t}\right\rangle\,\dd\|V_t\|
 =-\int\phi|H_{V_t}|^2\,\dd\|V_t\|.
\]
Thus
\[
 \frac{\dd}{\dd t}\|V_t\|(\phi_t)
 =\int(\partial_t\phi+D\phi\cdot H_{V_t}-\phi|H_{V_t}|^2)
                            \,\dd\|V_t\|.
\]
On \(B_R\times[a,b]\) the local masses are bounded and
\(|H_{V_t}|\le R/(2a)\). Integrating the identity in time gives
the integrated Brakke inequality with equality.
\end{proof}

\begin{proposition}\label{prop:forward-initial-trace}
For the subsequence and limit in Proposition~\ref{prop:weak-forward-limit},
\[
 V_t\rightharpoonup |P_0|+|P_\delta|,\qquad
 C_t\rightharpoonup C_0\qquad(t\downarrow0).
\]
If \(t_i\ge0\) and \(t_i\to0\), then
\[
 |L_{t_i}^{\rho_i}|\rightharpoonup |P_0|+|P_\delta| .
\]
\end{proposition}

\begin{proof}
By the current estimate in Proposition~\ref{prop:weak-forward-limit},
\begin{equation}\label{eq:forward-current-trace}
 |C_t^\rho(\zeta)-C_0^\rho(\zeta)|\le C_{\zeta,T}\sqrt t,
 \qquad |C_t(\zeta)-C_0(\zeta)|\le C_{\zeta,T}\sqrt t
 \qquad(0\le t\le T).
\end{equation}
In particular, \(C_{t_i}^{\rho_i}\rightharpoonup C_0\) when \(t_i\to0\).
For \(\chi\in C_c^\infty(\C^n)\), integrate
\eqref{eq:compact-source-energy} from zero and use the uniform
local mass bound to get
\[
 \nu_t^\rho(\chi^2)\le \nu_0^\rho(\chi^2)+C_\chi t .
\]
Passing to the limit at fixed \(t>0\) also gives
\(\|V_t\|(\chi^2)\le\|C_0\|(\chi^2)+C_\chi t\).
For \(\lambda_i=\nu_{t_i}^{\rho_i}\) with \(t_i\ge0\) tending to zero, and for \(\lambda_i=\|V_{t_i}\|\) with \(t_i>0\) tending to zero, we have \(\limsup_i\lambda_i(\chi^2)\le\|C_0\|(\chi^2)\). The corresponding currents
\(C_{t_i}^{\rho_i}\) and \(C_{t_i}\) both converge to \(C_0\), and their mass
measures are \(\nu_{t_i}^{\rho_i}\) and \(\|V_{t_i}\|\), respectively. Lower
semicontinuity gives \(\|C_0\|(\chi^2)\le\liminf_i\lambda_i(\chi^2)\).
Approximating square roots of nonnegative continuous compactly supported tests by
smooth functions gives \(\lambda_i\rightharpoonup\|C_0\|\).
The tangent-plane criterion preceding
Proposition~\ref{prop:backward-blowdown} now applies to each family with the integral varifold
\(|P_0|+|P_\delta|\) and its current \(C_0\). This gives both
varifold limits at zero.
\end{proof}

\begin{lemma}\label{lem:forward-axis-splitting}
For each \(V_t\) given by Proposition~\ref{prop:weak-forward-limit},
there is an integral Lagrangian
\(m\)-varifold \(\Sigma_t\) in \(\C^m\) such that
\[
 V_t=\Sigma_t\times|\R_X|,\qquad
 \Sigma_t=(D_{\sqrt t})_\#\Sigma_1,\qquad
 H_{\Sigma_t}=\frac{z^\perp}{2t}.
\]
The family \(\Sigma_t\) is an integral Brakke flow and
\(\Sigma_t\rightharpoonup |Q_0|+|Q_\delta|\) as \(t\downarrow0\).
Orient each approximate tangent plane \(P'\) using the angle
\(\vartheta(P'\oplus\R e_X)\in I\). The locally integral current \(S_t\) with
this orientation satisfies \(\partial S_t=0\) and
\(\|S_t\|=\|\Sigma_t\|\).
\end{lemma}

\begin{proof}
Since \(|Y|\le\|\theta\|_\infty/\rho_i\) on \(L_t^{\rho_i}\),
\(\operatorname{spt}\|V_t\|\subset\{Y=0\}\). For \(a\in\R\),
\[
 L_{t+a/\rho_i}^{\rho_i}=L_t^{\rho_i}+a e_X .
\]
Both times tend to \(t>0\). Proposition~\ref{prop:weak-forward-limit}
gives \(\|V_t\|=(x\mapsto x+a e_X)_*\|V_t\|\). For each
\(\varphi\in C_c(\C^m)\), the resulting translation-invariant
measure \(h\mapsto\int\varphi(z)h(X)\,\dd\|V_t\|\) on \(\R\)
is a multiple of Lebesgue measure. Fixing \(h\in C_c^\infty(\R)\),
\(h\ge0\), with \(\int h\,\dd X=1\), we obtain
\[
 \|V_t\|=\mu_t^\perp\otimes\mathcal L^1,\qquad
 \mu_t^\perp(\varphi)=\int\varphi(z)h(X)\,\dd\|V_t\|.
\]
For almost every tangent plane \(P\) of \(V_t\), \(P\subset\{Y=0\}\)
and \(\omega(e_X,\cdot)|_P=\dd Y|_P=0\). Since \(P\) is
Lagrangian, \(e_X\in P\) and \(P=P'\oplus\R e_X\), with
\(P'\subset\C^m\) Lagrangian.

Write \(\|V_t\|=\ell\,\mathcal H^n|_M\) with \(M\) rectifiable
and \(\ell\) integer-valued. The tangential Jacobian of \(X\) is
one, since \(e_X\in P\). Coarea and the product measure formula
give, for almost every \(a\),
\[
 \mu_t^\perp(\varphi)=
 \int_{M\cap\{X=a\}}\ell(x)\varphi(z)\,\dd\mathcal H^m(x)
 \qquad(\varphi\in C_c(\C^m)).
\]
One can take the same full-measure set of \(a\) for all \(\varphi\)
by using a countable dense family of tests. The section is
rectifiable with tangent plane \(P'\), and \(\pi_z\) restricts to an isometry on
\(\{X=a,Y=0\}\). This gives an integral \(m\)-varifold
\(\Sigma_t\) with \(\|\Sigma_t\|=\mu_t^\perp\).
The integral varifolds \(\Sigma_t\times|\R_X|\) and \(V_t\)
have the same measure, hence agree.

With the slicing convention \(dX\wedge\eta\) for a transverse
\(m\)-form \(\eta\), put
\[
 S_t=(-1)^m(\pi_z)_\#\langle C_t,X,a\rangle
\]
for almost every \(a\), where \(\pi_z(z,X+iY)=z\). The sign comes from
\[
 (\dd X\wedge\eta)(v_1,\ldots,v_m,e_X)
 =(-1)^m\eta(v_1,\ldots,v_m).
\]
Thus the unit orientation \(\xi'\) of \(S_t\) satisfies
\(\xi'\wedge e_X=\xi(P)\). For
\(\Omega_m=\dd z_1\wedge\cdots\wedge\dd z_m\), this gives
\(\Omega_m(\xi')=\Omega(\xi(P))=e^{i\vartheta(P)}\).
Coarea gives \(\|S_t\|=\mu_t^\perp\), and the boundary identity
\[
 \partial\langle C_t,X,a\rangle
 =-\langle\partial C_t,X,a\rangle=0
\]
gives \(\partial S_t=0\).

For a compactly supported transverse vector field \(Z\), use
\(h(X)Z(z)\) in first variation, with a compactly supported
smooth \(Y\)-cutoff equal to one near zero. On \(Y=0\),
\[
 \operatorname{div}_P(h(X)Z(z))=h(X)\operatorname{div}_{P'}Z(z),
 \qquad x^\perp=(z^\perp,0).
\]
The product formula yields
\[
 \delta\Sigma_t(Z)
 =-\int\left\langle z^\perp/(2t),Z\right\rangle\,\dd\mu_t^\perp .
\]
For a nonnegative transverse spacetime test \(\varphi\), use
\(h(X)\varphi(z,t)\) with the same \(Y\)-cutoff in the integrated
Brakke formula for \(V_t\). Since \(H_{V_t}=(H_{\Sigma_t},0)\),
this gives
\[
 \left.\mu_t^\perp(\varphi_t)\right|_{t_1}^{t_2}
 =\int_{t_1}^{t_2}\int
   \bigl(\partial_t\varphi+D_z\varphi\cdot H_{\Sigma_t}
                       -\varphi|H_{\Sigma_t}|^2\bigr)
                                      \,\dd\mu_t^\perp\,\dd t.
\]
Since \((D_{\sqrt t})_\#|\R_X|=|\R_X|\),
\eqref{eq:weak-forward-self-similarity} gives
\[
 \Sigma_t\times|\R_X|
 =\bigl((D_{\sqrt t})_\#\Sigma_1\bigr)\times|\R_X|.
\]
Testing this identity with \(\psi(z,P')h(X)\) gives
\(\Sigma_t=(D_{\sqrt t})_\#\Sigma_1\), since \(\int h\,\dd X=1\).

Finally, for \(\psi\in C_c(\C^m\times\operatorname{Gr}(m,2m))\)
and \(f\in C(I)\), test Proposition~\ref{prop:forward-initial-trace}
with \(h(X)\psi(z,P')f(\vartheta(P'\oplus\R e_X))\), using the
same \(Y\)-cutoff. This is a continuous test on the closed set
of planes of the form \(P'\oplus\R e_X\) satisfying \(\alpha(P'\oplus\R e_X)\in
e^{2iI}\), and extends to a continuous compactly supported test on
\(\C^n\times\operatorname{Gr}(n,2n)\). It gives
\[
 \lim_{t\downarrow0}\int\psi(z,P')f(\vartheta(P'\oplus\R e_X))
                              \,\dd\Sigma_t(z,P')
 =\sum_{j\in\{0,\delta\}} f(\theta_j)
            \int_{Q_j}\psi(z,Q_j)\,\dd\mathcal H^m(z).
\]
Taking \(f=1\) gives \(\Sigma_t\rightharpoonup |Q_0|+|Q_\delta|\) as \(t\downarrow0\).
\end{proof}

When \(\theta_0\ne\theta_\delta\), the decay of \(u_t^\rho\) at
negative times controls the location of the intermediate phase level
sets on \(L\). For a regular value \(c\) strictly between \(\theta_0\) and
\(\theta_\delta\), points of \(\theta^{-1}(c)\cap\{X=-\rho^2\}\) give points where
\(\theta_1^\rho=c\). On intrinsic balls about these points,
\(\theta_1^\rho\) stays a fixed positive distance from
\(\{\theta_0,\theta_\delta\}\). The volume lower bound on these balls
excludes convergence to the stationary pair of planes.

Let \(c_{\mathrm{vol}}\) denote the constant in
\eqref{pf:sec4:intrinsic-volume-lower}.

\begin{lemma}\label{lem:negative-liouville-decay}
For \(a<b<0\) and \(A>0\),
\begin{equation}\label{pf:sec4:negative-heat-pointwise}
 \lim_{\rho\to\infty}\sup_{\substack{a\le t\le b\\x\in L_t^\rho\cap B_A}}
        |u_t^\rho(x)|=0 .
\end{equation}
\end{lemma}

\begin{proof}
We first prove decay away from the common axis. Fix \(A,T,\eta>0\).
For \(j\in\{0,\delta\}\), let
\[
 K_j=\{(v,\xi)\in Q_j\times\R: |(v,\xi)|\le A+1,\ |v|\ge\eta/2\}.
\]
By Corollary~\ref{cor:backward-off-axis-smooth}, for large \(\rho\)
the flow over each \(K_j\times[-T,0]\) is a single graph
\[
 x_\rho(v,\xi,s)=\bigl(v+g_\rho(v,\xi,s),\ \xi+i h_\rho(v,\xi,s)\bigr)
 \in L_s^\rho,
 \qquad g_\rho\in Q_j^\perp .
\]
The charts agree on overlaps. Every point of
\(L_t^\rho\cap B_A\cap\{|z|\ge\eta\}\), \(-T\le t\le0\), lies in
one of these graphs for large \(\rho\), since
Corollary~\ref{cor:backward-off-axis-smooth} gives one graph near each \(P_j\) and
excludes points on compact subsets disjoint from \(P_0\cup P_\delta\).

At fixed \((v,\xi)\in K_j\), let \(V_\rho=(\partial_s x_\rho)^\top\).
The normal velocity of the graph is \(H_s^\rho\), so the heat
equation for \(u_s^\rho\) gives
\[
 \frac{\dd}{\dd s}u_s^\rho(x_\rho(v,\xi,s))
 =\Delta_{L_s^\rho}u_s^\rho(x_\rho(v,\xi,s))
   +\langle\nabla u_s^\rho,V_\rho\rangle(x_\rho(v,\xi,s)).
\]
The smooth convergence to \(P_j\) gives \(|V_\rho|=O(1)\)
and \(\|\nabla u_s^\rho\|_{C^1}=o(1)\) on these charts, since
\(\nabla u_s^\rho=J(x^\perp-2sH_s^\rho)\). At \(s=0\),
\[
 u_0^\rho(x_\rho(v,\xi,0))
 =\rho^{-2}\beta(\rho x_\rho(v,\xi,0))\longrightarrow0
\]
uniformly by Lemma~\ref{lem:liouville-growth}. Integrating
the derivative from \(0\) to \(t\) gives
\begin{equation}\label{eq:negative-heat-off-axis}
 \lim_{\rho\to\infty}
 \sup_{\substack{-T\le t\le0\\x\in L_t^\rho\cap B_A,\ |z(x)|\ge\eta}}
        |u_t^\rho(x)|=0 .
\end{equation}

We next bound \(|u_t^\rho(x)|\) by \(C_T(1+|x|^2)\) for \(-T\le t\le0\).
By \eqref{eq:backward-weighted-convergence}, for each \(A,\eta>0\),
\[
 \limsup_{\rho\to\infty}\sup_{-T\le t\le0}
 \nu_t^\rho(\overline B_A\cap\{|z|\le\eta\})
 \le 4A\omega_m\eta^m .
\]
Choose \(\eta\) so that \(8\omega_m\eta^m<c_{\mathrm{vol}}/2\).
For large \(\rho\), every intrinsic unit ball centered in
\(L_t^\rho\cap\overline B_1\), \(-T\le t\le0\), contains a point
\(q\) with \(|z(q)|>\eta\): its volume is at least
\(c_{\mathrm{vol}}\), whereas \(\nu_t^\rho(\overline
B_2\cap\{|z|\le\eta\})<c_{\mathrm{vol}}\). A path of length less than one from its
center to \(q\) stays in
\(B_2\). The identity \(u_t^\rho=\beta_t^\rho+2t\theta_t^\rho\) and
\(|\nabla\beta_t^\rho|\le|x|\) then give
\[
 \sup_{\substack{-T\le t\le0\\x\in L_t^\rho\cap\overline B_1}}
 |u_t^\rho(x)|\le C_T .
\]
The scaling identities
\[
 L_t^\rho=k L_{t/k^2}^{k\rho},\qquad
 u_t^\rho(x)=k^2u_{t/k^2}^{k\rho}(x/k)
\]
with \(k=\max\{1,|x|\}\) yield, for all sufficiently large \(\rho\),
\begin{equation}\label{eq:negative-liouville-quadratic-growth}
 |u_t^\rho(x)|\le C_T(1+|x|^2)
 \qquad(x\in L_t^\rho,\ -T\le t\le0).
\end{equation}

Fix \(R\ge1\), \(\delta_0>0\), and set \(s_0=a-1\). Choose \(T>1-a\).
For \(\tau\ge0\), put \(d=\delta_0^2+4\tau\) and
\[
 \psi_{\delta_0}(z,\tau)=\left(\frac{\delta_0^2}{d}\right)^{m/2}
                         e^{-|z|^2/d}.
\]
By \eqref{eq:negative-heat-off-axis},
\[
 \varepsilon_\rho:=
 \sup_{\substack{s_0\le s\le0\\x\in L_s^\rho\cap B_R,\ |z(x)|\ge\delta_0}}
 |u_s^\rho(x)|\longrightarrow0 .
\]
For \(x\in L_{s_0}^\rho\), the off-axis bound, the quadratic bound
\eqref{eq:negative-liouville-quadratic-growth}, and
\(\psi_{\delta_0}(z,0)=e^{-|z|^2/\delta_0^2}\) imply
\begin{equation}\label{eq:negative-heat-initial-envelope}
 |u_{s_0}^\rho(x)|\le \varepsilon_\rho
   +eC_T(1+R^2)\psi_{\delta_0}(z,0)
   +\frac{C_T}{1+R^2}(1+|x|^2)^2 .
\end{equation}
On \(|x|\le R,\ |z|<\delta_0\), we have \(e\psi_{\delta_0}(z,0)\ge1\). On
\(|x|>R\), we have \((1+|x|^2)^2/(1+R^2)\ge1+|x|^2\).

If \(P\subset\C^m\times\C\) is Lagrangian, then
\(P\oplus JP=\C^{m+1}\) orthogonally. Since \(\pi_z\) commutes with
\(J\) and has real trace \(2m\), this gives
\(\operatorname{tr}_P\pi_z=m\). Direct differentiation yields
\[
 \partial_\tau\psi_{\delta_0}
   =\left(-\frac{2m}{d}+\frac{4|z|^2}{d^2}\right)\psi_{\delta_0},
 \qquad
 \operatorname{tr}_P D_z^2\psi_{\delta_0}
   =\left(-\frac{2m}{d}+\frac{4|\pi_Pz|^2}{d^2}\right)\psi_{\delta_0}.
\]
The normal time derivative and the intrinsic Laplacian have the
same mean-curvature term, which cancels in \((\partial_t-\Delta_{L_t^\rho})\psi_{\delta_0}\). Therefore
\[
 (\partial_\tau-\Delta_{L_{s_0+\tau}^\rho})\psi_{\delta_0}
  =\frac{4|\pi_{P^\perp}z|^2}{d^2}\psi_{\delta_0}\ge0,
  \qquad P=T_xL_{s_0+\tau}^\rho .
\]
Also
\[
 (\partial_t-\Delta_{L_t^\rho})(1+|x|^2)^2
 =-4n(1+|x|^2)-8|x^T|^2,
\]
so \(e^{C\tau}(1+|x|^2)^2\) is supercaloric when \(C\ge4n+8\).
The right-hand side below is supercaloric and bounds \(|u^\rho_{s_0}|\) by
\eqref{eq:negative-heat-initial-envelope}. By
\eqref{eq:negative-liouville-quadratic-growth}, it also bounds \(|u^\rho_t|\) for
all sufficiently large \(|x|\), uniformly on \([s_0,b]\). The maximum principle
gives
\[
 |u_t^\rho(x)|\le \varepsilon_\rho
   +eC_T(1+R^2)\psi_{\delta_0}(z,t-s_0)
   +\frac{C_Te^{C(t-s_0)}}{1+R^2}(1+|x|^2)^2 .
\]
For \(a\le t\le b\), \(t-s_0\ge1\), and hence
\[
 \sup_{\substack{a\le t\le b\\x\in L_t^\rho\cap B_A}}|u_t^\rho(x)|
 \le \varepsilon_\rho
   +eC_T(1+R^2)\left(\frac{\delta_0^2}{\delta_0^2+4}\right)^{m/2}
   +\frac{C_Te^{C(1+b-a)}}{1+R^2}(1+A^2)^2 .
\]
Take \(\rho\to\infty\), then \(\delta_0\downarrow0\), and finally
\(R\to\infty\). This proves \eqref{pf:sec4:negative-heat-pointwise}.
\end{proof}

\begin{lemma}\label{lem:negative-phase-concentration}
For \(A>0\),
\begin{equation}\label{eq:negative-phase-concentration}
 \lim_{\rho\to\infty}\sup_{p\in L_{-1}^\rho\cap B_A}
 \dist(\theta_{-1}^\rho(p),\{\theta_0,\theta_\delta\})=0 .
\end{equation}
\end{lemma}

\begin{proof}
Let \(D=\{\theta_0,\theta_\delta\}\). Suppose
\(\dist(\theta_{-1}^{\rho_i}(p_i),D)\ge d>0\) for some
\(\rho_i\to\infty\) and \(p_i\in L_{-1}^{\rho_i}\cap B_A\).
For \(q\in B_r^{L_{-1}^{\rho_i}}(p_i)\), the identity
\(-2\theta_{-1}^{\rho_i}=u_{-1}^{\rho_i}-\beta_{-1}^{\rho_i}\)
and \(|\nabla\beta_{-1}^{\rho_i}|\le |x|\) imply
\[
 |\theta_{-1}^{\rho_i}(q)-\theta_{-1}^{\rho_i}(p_i)|
 \le \sup_{L_{-1}^{\rho_i}\cap B_{A+r}}|u_{-1}^{\rho_i}|
                 +\frac{(A+r)r}{2}.
\]
Choose \(0<r<1\) so that \((A+1)r/2<d/4\).
By \eqref{pf:sec4:negative-heat-pointwise} the first term is at
most \(d/4\) for large \(i\). Thus
\(\dist(\theta_{-1}^{\rho_i}(q),D)\ge d/2\) on the whole
intrinsic ball. For \(0\le\chi\in C_c^\infty(\C^n)\) equal to one
on \(B_{A+1}\), \eqref{pf:sec4:intrinsic-volume-lower} gives
\[
 \int\chi\,\dist(\theta_{-1}^{\rho_i},D)^2\,\dd\nu_{-1}^{\rho_i}
 \ge (d/2)^2 c_{\mathrm{vol}} r^n .
\]
The same integral tends to \(\sum_{j\in\{0,\delta\}}
\dist(\theta_j,D)^2\int_{P_j}\chi\,\dd\mathcal H^n=0\), by
\eqref{eq:backward-weighted-convergence} with the test
\((x,P)\mapsto\chi(x)\dist(\vartheta(P),D)^2\).
\end{proof}

\begin{lemma}\label{lem:interior-phase-localization}
Let \(K\) be a compact subset of
\((\min\{\theta_0,\theta_\delta\},\max\{\theta_0,\theta_\delta\})\).
Then for some \(C_K<\infty\),
\[
 |z(F)|\le C_K\sqrt{1+|X(F)|}\qquad(\theta(F)\in K),
\]
and \(\{F\in L:\theta(F)\in K,\ X(F)\ge0\}\) is compact.
\end{lemma}

\begin{proof}
For \(F_i\in L\) and \(\rho_i>0\), put
\[
 t_i=-X(F_i)/\rho_i^2,\qquad
 p_i=\rho_i^{-1}\bigl(F_i-X(F_i)e_X\bigr)\in L_{t_i}^{\rho_i}.
\]
Then \(X(p_i)=0\), \(z(p_i)=z(F_i)/\rho_i\),
\(Y(p_i)=Y(F_i)/\rho_i\), and
\(\theta_{t_i}^{\rho_i}(p_i)=\theta(F_i)\).

If \(|z(F_i)|^2/(1+|X(F_i)|)\to\infty\) with \(\theta(F_i)\in K\),
take \(\rho_i=|z(F_i)|\). Then \(\rho_i\to\infty\),
\(t_i\to0\), \(|z(p_i)|=1\), and \(Y(p_i)\to0\).
After a subsequence \(p_i\to p\notin\R_X\).
By Corollary~\ref{cor:backward-off-axis-smooth} at \(t=0\),
\(p\in P_j\setminus\R_X\) for some \(j\), and
\(T_{p_i}L_{t_i}^{\rho_i}\to P_j\). Hence
\(\theta(F_i)=\vartheta(T_{p_i}L_{t_i}^{\rho_i})\to\theta_j\),
contradicting \(\dist(K,\{\theta_0,\theta_\delta\})>0\).
This proves the bound on \(z\).

If instead \(X(F_i)\to+\infty\) with \(\theta(F_i)\in K\), take
\(\rho_i=\sqrt{X(F_i)}\). Now \(t_i=-1\) and
\(|z(p_i)|\le C_K\sqrt{1+1/X(F_i)}\), so \(p_i\) lies in a
fixed ball. Equation \eqref{eq:negative-phase-concentration}
again contradicts \(\theta(F_i)\in K\).
Thus \(X\) is bounded above on \(\{\theta\in K\}\). Together with
the bound on \(z\) and the bound on \(Y=-\theta\), this shows
that \(\{\theta\in K,\ X\ge0\}\) is bounded. It is closed in
\(L\) because \(K\) and \([0,\infty)\) are closed, so properness
of \(L\) makes it compact.
\end{proof}

\begin{lemma}\label{lem:regular-phase-level}
If \(c\) is a regular value of \(\theta\), every connected
component of \(\theta^{-1}(c)\) is noncompact.
\end{lemma}

\begin{proof}
Orient a component \(M\) by taking \(\nu=\nabla_LY/|\nabla_LY|\)
first in an oriented frame \((\nu,v_1,\ldots,v_{n-1})\) of \(L\)
along \(M\). Since \(e_X^\perp=-J\nabla_LY\) and \(\theta=c\) on \(M\),
complex multilinearity of \(\Omega\) gives
\[
 e^{-ic}\Omega(e_X,v_1,\ldots,v_{n-1})
   =\langle e_X,\nu\rangle-i|\nabla_LY| .
\]
For \(\alpha_c=-\operatorname{Im}(e^{-ic}\iota_{e_X}\Omega)\)
and inclusion \(\iota_M:M\hookrightarrow\C^n\), this is
\(\iota_M^*\alpha_c=|\nabla_LY|\operatorname{vol}_M\).
The form \(\alpha_c\) is constant of degree \(n-1\).
For the ambient radial vector field \(R\), Cartan's formula gives
\(\dd(\iota_R\alpha_c)=(n-1)\alpha_c\).
Since \(n\ge2\), \(\alpha_c\) is exact. If \(M\) were compact,
Stokes' theorem on the boundaryless level component would give
\[
 0=\int_M\iota_M^*\alpha_c=\int_M|\nabla_LY|\operatorname{vol}_M>0 .
\]
\end{proof}

\begin{proposition}\label{prop:forward-nonstatic}
If \(\theta_0\ne\theta_\delta\), the flow \(V_t\) in
Proposition~\ref{prop:weak-forward-limit} is nonstatic.
\end{proposition}

\begin{proof}
The distinct values \(\theta_0,\theta_\delta\) belong to
\(\overline{\theta(L)}\) by \eqref{eq:class-assumptions}.
As \(L\) is connected, all values between them belong to
\(\theta(L)\). Choose by Sard's theorem a regular value \(c\)
in this interval, and let \(M\) be a component of \(\theta^{-1}(c)\).
This is a closed subset of \(L\), and is noncompact by
Lemma~\ref{lem:regular-phase-level}. By properness it contains
points of arbitrarily large norm. Applying
Lemma~\ref{lem:interior-phase-localization} with \(K=\{c\}\)
gives \(X|_M\le B\) and \(|z|^2\le C_c^2(1+|X|)\) on \(M\).
Since \(Y=-c\) on \(M\), these bounds give \(X(F)\to-\infty\)
as \(|F|\to\infty\) in \(M\).
The image \(X(M)\) is an interval, so it contains all sufficiently
negative numbers.

If \(V_t\) is static, Proposition~\ref{prop:forward-initial-trace}
gives \(V_t=|P_0|+|P_\delta|\).
For all sufficiently large \(i\), choose \(F_i\in M\) with
\(X(F_i)=-\rho_i^2\) and set
\(p_i=\rho_i^{-1}(F_i+\rho_i^2e_X)\in L_1^{\rho_i}\). Then
\[
 X(p_i)=0,\qquad |z(p_i)|^2\le C_c^2(1+\rho_i^{-2}),\qquad
 Y(p_i)=-c/\rho_i,\qquad \theta_1^{\rho_i}(p_i)=c .
\]
Choose \(A\) with \(p_i\in B_A\). Writing
\(D=\{\theta_0,\theta_\delta\}\) and \(d=\operatorname{dist}(c,D)>0\),
take \(0<r<1\) with \((A+1)r/2<d/4\).
For \(x\in B_r^{L_1^{\rho_i}}(p_i)\),
\(2\theta_1^{\rho_i}=u_1^{\rho_i}-\beta_1^{\rho_i}\) gives
\[
 |\theta_1^{\rho_i}(x)-c|
 \le \frac{2\sup_{L_1^{\rho_i}\cap B_{A+r}}|u_1^{\rho_i}|+(A+r)r}{2}
 \le d/2
\]
for large \(i\) by \eqref{eq:forward-liouville-uniform-decay}.
For \(0\le\chi\in C_c^\infty\) equal to one on \(B_{A+1}\),
the intrinsic volume bound gives
\[
 \int\chi(x)\operatorname{dist}(\theta_1^{\rho_i}(x),D)^2
                \,\dd\nu_1^{\rho_i}(x)
       \ge (d/2)^2 c_{\mathrm{vol}}r^n .
\]
By Proposition~\ref{prop:weak-forward-limit},
\(|L_1^{\rho_i}|\rightharpoonup |P_0|+|P_\delta|\).
The test \((x,P)\mapsto\chi(x)\operatorname{dist}(\vartheta(P),D)^2\)
vanishes for \(P=P_0,P_\delta\), so the integral tends to zero.
This contradicts the positive lower bound.
\end{proof}

\subsection{Regularity and approximation of \texorpdfstring{\(\Sigma\)}{Sigma}}

Fix a sequence \(\rho_i\to\infty\) along which
\(|L_t^{\rho_i}|\rightharpoonup V_t\) for \(t>0\), as in
Proposition~\ref{prop:weak-forward-limit}. By
Lemma~\ref{lem:forward-axis-splitting}, \(V_t=\Sigma_t\times|\R_X|\). Set \(\Sigma=\Sigma_1\). Throughout this
subsection assume \(\theta_0\ne\theta_\delta\).

We prove that \(\Theta_\Sigma<2\) on \(\operatorname{spt}\Sigma\). For
\(m\ge2\), we use this bound, the decay of \(u_t^{\rho_i}\), and an
intrinsic ball volume estimate to prove
\[
 |\theta_1^{\rho_i}(x_i)-\theta_1^{\rho_i}(x'_i)|\longrightarrow0
\]
whenever \(x_i,x'_i\in L_1^{\rho_i}\) converge to the same point. For
\(m\ge3\), uniform continuity of \(|H_L|\) then gives decay of \(|H_L|\)
in the original scale. We use this decay and the density bound to
construct embedded exact graded Lagrangians by projecting sections of
\(L_1^{\rho_i}\).

\begin{definition}\label{def:forward-regularity}
A point \(p\in\operatorname{spt}\Sigma\) is regular if there are an
open neighborhood \(U\) of \(p\) and a smooth embedded submanifold
\(N\subset U\) with \(\Sigma\llcorner U=|N|\).
Write \(\operatorname{reg}\Sigma\) for the regular set and
\(\operatorname{Sing}\Sigma=\operatorname{spt}\Sigma\setminus
\operatorname{reg}\Sigma\). A spatial tangent cone at \(p\) is
a varifold limit of \((z\mapsto(z-p)/r_i)_\#\Sigma\) for some
\(r_i\downarrow0\).
\end{definition}

\begin{lemma}\label{lem:negative-phase-sheets}
Suppose \(\theta_0\ne\theta_\delta\). For \(j\in\{0,\delta\}\), let
\(j'\) denote the other index and set
\[
 \lambda_j(s)=\frac{s-\theta_{j'}}{\theta_j-\theta_{j'}}.
\]
For some \(0<\eta<1/2\), the sets
\[
 A_j^\rho(t)=
 \{x\in L_t^\rho:\lambda_j(\theta_t^\rho(x))>1-\eta\}
\]
partition the space-time track of \(L_t^\rho\) in each relatively
compact negative-time cylinder once \(\rho\) is sufficiently large
for that cylinder. Each family \(A_j^\rho(t)\) is a smooth proper flow in the
cylinder. As \(\rho\to\infty\), \(A_j^\rho(t)\) converges locally smoothly with
multiplicity one to \(P_j\) at negative times, including along \(\R_X\). Its
spacetime track is eventually disjoint from every compact negative-time set
disjoint from \(P_j\times(-\infty,0)\).
\end{lemma}

\begin{proof}
By Lemma~\ref{lem:end-phase-bounds}, \(\lambda_j\) takes values in
\([0,1]\) on the phase range, with \(\lambda_j(\theta_j)=1\) and
\(\lambda_j(\theta_{j'})=0\). Because it is affine, \(\lambda_j(\theta)\)
satisfies the phase heat equation. For \(a>1\), weighted Huisken
monotonicity and parabolic scaling give
\begin{equation}\label{eq:phase-wing-gaussian}
 \begin{aligned}
 \int\lambda_j(\theta_t^\rho)G^{(n)}_{y,\sigma}\,\dd\nu_t^\rho
 &\le \int\lambda_j(\theta_{t-a^2}^\rho)
             G^{(n)}_{y,\sigma+a^2}\,\dd\nu_{t-a^2}^\rho\\
 &=\int\lambda_j(\theta_\tau^{a\rho})
       G^{(n)}_{y/a,1+\sigma/a^2}\,\dd\nu_\tau^{a\rho},
 \qquad \tau=(t-a^2)/a^2 .
 \end{aligned}
\end{equation}
The cutoff argument of Lemma~\ref{lem:backward-energy} applies since
\(\lambda_j\) and its derivative are bounded on the phase interval.
As \(a\to\infty\), \(\tau\to-1\), and
\eqref{eq:backward-weighted-convergence} and the Gaussian tail bound
\eqref{eq:translator-gaussian-area-bound} give the limit
\(\int_{P_j}G^{(n)}_{0,1}\,\dd\mathcal H^n=1\) for the last integral.
Thus the weighted integral on the left is at most \(1\).

Choose \(0<\eta<1/2\) so that \((1-\eta)^{-1}<1+\varepsilon_W\),
where \(\varepsilon_W\) is White's threshold. The identities
\(L_{-s^2}^\rho=s L_{-1}^{s\rho}\) and
\(\theta_{-s^2}^\rho(sx)=\theta_{-1}^{s\rho}(x)\), together with
\eqref{eq:negative-phase-concentration}, give uniform phase
concentration near \(\{\theta_0,\theta_\delta\}\) on every relatively
compact negative-time cylinder \(U\). For large \(\rho\), the tracks of
\(A_0^\rho(t)\) and \(A_\delta^\rho(t)\) partition the track of \(L_t^\rho\) in
\(U\) into relatively open and closed subsets. Thus each \(A_j^\rho(t)\) is a
smooth proper flow in \(U\). Since
\(\mathbf 1_{A_j^\rho(t)}\le\lambda_j(\theta_t^\rho)/(1-\eta)\),
its density ratio at \((y,T)\in U\) and \(0<r<d_U(y,T)\) is bounded
by \((1-\eta)^{-1}\) times the weighted integral in
\eqref{eq:phase-wing-gaussian} at \(t=T-r^2\), \(\sigma=r^2\).
This is less than \(1+\varepsilon_W\).

Uniform phase concentration also gives
\(\mathbf 1_{A_j^\rho(t)}-\lambda_j(\theta_t^\rho)\to0\) uniformly for \((x,t)\in
U\) with \(x\in L_t^\rho\). By \eqref{eq:backward-weighted-convergence},
\(\mathcal H^n\llcorner A_j^\rho(t)\) converges locally to
\(\mathcal H^n\llcorner P_j\), uniformly on compact negative-time
intervals. For every sequence \(\rho_i\to\infty\),
Corollary~\ref{cor:white-local-convergence} gives smooth convergence
with multiplicity one near \(P_j\), and eventual absence locally off
\(P_j\). The sequence was arbitrary, and a finite cover gives absence
on each compact set in the statement.
\end{proof}

\begin{lemma}\label{lem:forward-local-smooth}
Let \(\rho_i\to\infty\) be a sequence for which \(|L_t^{\rho_i}|\rightharpoonup V_t\) for \(t>0\) as in Proposition~\ref{prop:weak-forward-limit}. Near each regular point of \(V_{t_0}\)
for \(t_0>0\), \(L_t^{\rho_i}\) converges locally smoothly with multiplicity one
in a spacetime neighborhood. If \(t_0>0\) and \(p\notin\spt V_{t_0}\), the
tracks of the rescaled flows are disjoint from a neighborhood of
\((p,t_0)\) for all sufficiently large \(i\).
At \(t_0=0\) the same conclusions hold off \(\R_X\), with the
smooth limit for \(t\le0\) given by the two initial planes.
\end{lemma}

\begin{proof}
For the given sequence write \(\nu_{i,t}=\nu_t^{\rho_i}\) and set
\[
 \nu_{\infty,t}=
 \begin{cases}
  \|V_t\|,&t>0,\\
  \mathcal H^n\!\llcorner P_0+\mathcal H^n\!\llcorner P_\delta,&t\le0.
 \end{cases}
\]
Proposition~\ref{prop:weak-forward-limit} and
\eqref{eq:backward-weighted-convergence} give
\(\nu_{i,t}\rightharpoonup\nu_{\infty,t}\) for every fixed \(t\in\R\).

If \(t_0=0\) and \(p_0\notin P_0\cup P_\delta\),
Corollary~\ref{cor:backward-off-axis-smooth} gives a neighborhood of \((p_0,0)\)
disjoint from the tracks of \(L_t^{\rho_i}\) for large \(i\).
If \(p_0\in P_j\setminus\R_X\), its proof gives the interior density
bound in a two-sided cylinder about \((p_0,0)\). The fixed-time
convergence to \(\nu_{\infty,t}\) then allows us to apply
Corollary~\ref{cor:white-local-convergence} in this cylinder. The
limiting graph over \(P_j\) is zero for \(t\le0\).

Now fix \(t_0>0\) and let \(r>0\) be small enough that
\(s_0=t_0-2r^2>0\). Put \(\lambda_r=\sqrt{s_0/t_0}\). By
\eqref{eq:weak-forward-self-similarity},
\(V_{s_0}=(D_{\lambda_r})_\# V_{t_0}\), where \(D_{\lambda_r}(x)=\lambda_r x\).
For the poles and radii
\[
 |y-p_0|\le r/2,\qquad |T-t_0|\le r^2/4,\qquad 0<\sigma\le r/2,
\]
we have \(T-s_0\ge7r^2/4>\sigma^2\). Huisken monotonicity at \((y,T)\)
gives
\[
 \mathcal F_{y,\sigma^2}(\nu_{i,T-\sigma^2})
 \le \mathcal F_{y,T-s_0}(\nu_{i,s_0}).
\]
Put \(A_r(x)=(x-p_0)/r\), and set
\[
 \widehat\nu_{i,r}=r^{-n}(A_r)_*\nu_{i,s_0},
 \qquad
 \widehat\nu_{\infty,r}=r^{-n}(A_r)_*\nu_{\infty,s_0}.
\]
With \(\xi=(y-p_0)/r\) and
\(\tau=(T-s_0)/r^2=2+(T-t_0)/r^2\), one has
\[
 (\xi,\tau)\in K:=\overline B_{1/2}\times[7/4,9/4],
 \qquad
 \mathcal F_{y,T-s_0}(\nu_{i,s_0})
       =\int G^{(n)}_{\xi,\tau}\,\dd\widehat\nu_{i,r}.
\]

For fixed \(r\), \(\widehat\nu_{i,r}\rightharpoonup\widehat\nu_{\infty,r}\).
By \eqref{eq:translator-gaussian-area-bound}, these measures have
\(\widehat\nu_{i,r}(B_u),\widehat\nu_{\infty,r}(B_u)\le C u^n\) for \(u>0\),
with \(C\) independent of \(i,r\). On \(k\le|z|<k+1\) one has
\(|z-\xi|\ge k-1/2\) and \(4\tau\le9\). Thus for either measure
\(\lambda\), and every integer \(M\ge2\),
\[
 \sup_{(\xi,\tau)\in K}\int_{|z|\ge M}G^{(n)}_{\xi,\tau}\,\dd\lambda
 \le C'\sum_{k\ge M}(k+1)^n e^{-(k-1/2)^2/9}
 =:\mathcal E(M),\qquad \mathcal E(M)\longrightarrow0 .
\]
Take \(0\le\chi_M\le1\) smooth, equal to one on \(B_M\) and supported
in \(B_{M+1}\). The map \((\xi,\tau)\mapsto\chi_M G^{(n)}_{\xi,\tau}\)
is continuous in the uniform norm by joint continuity on
\(K\times\overline B_{M+1}\). For \(\epsilon>0\) take a finite
\(\epsilon\)-net \(f_1,\ldots,f_N\) in its image. Then
\[
 \begin{aligned}
 \sup_{(\xi,\tau)\in K}
 \left|\int G^{(n)}_{\xi,\tau}\,\dd(\widehat\nu_{i,r}-\widehat\nu_{\infty,r})\right|
 &\le \max_{1\le j\le N}
       \left|\int f_j\,\dd(\widehat\nu_{i,r}-\widehat\nu_{\infty,r})\right|\\
 &\quad+2C(M+1)^n\epsilon+2\mathcal E(M).
 \end{aligned}
\]
Letting \(i\to\infty\), then \(\epsilon\downarrow0\), then
\(M\to\infty\) proves
\[
 \lim_{i\to\infty}\sup_{(\xi,\tau)\in K}
 \left|\int G^{(n)}_{\xi,\tau}\,\dd\widehat\nu_{i,r}
       -\int G^{(n)}_{\xi,\tau}\,\dd\widehat\nu_{\infty,r}\right|=0 .
\]

If \(p_0\) is regular in \(V_{t_0}\), write \(P=T_{p_0}\spt V_{t_0}\)
for the linear tangent plane. Since \(\lambda_r=1+O(r^2)\), the identity
\[
 A_r(\lambda_r x)=\lambda_r A_r(x)+(\lambda_r-1)p_0/r
\]
and the smooth multiplicity-one tangent at \(p_0\) give
\(\widehat\nu_{\infty,r}\rightharpoonup\mathcal H^n\!\llcorner P\) as
\(r\downarrow0\). The same tail and finite-net estimates apply to this
convergence. For an affine \(n\)-plane \(Q\), integration in its tangent
directions gives
\[
 \int_Q G^{(n)}_{\xi,\tau}\,\dd\mathcal H^n
   =e^{-\dist(\xi,Q)^2/(4\tau)}\le1 .
\]
Consequently, for sufficiently small \(r\),
\[
 \sup_{(\xi,\tau)\in K}\int G^{(n)}_{\xi,\tau}\,\dd\widehat\nu_{\infty,r}
 \le 1+\varepsilon_W/4 .
\]

If \(V_{t_0}=0\), self-similarity gives \(\widehat\nu_{\infty,r}=0\).
If \(p_0\notin\spt V_{t_0}\) and \(\spt V_{t_0}\ne\varnothing\), put
\(d=\dist(p_0,\spt V_{t_0})/4>0\). For small \(r\) and \(|y-p_0|\le r/2\),
one has \(\lambda_r\ge1/2\) and \(|\lambda_r^{-1}y-p_0|\le2d\), hence
\[
 \dist(y,\spt V_{s_0})
 =\lambda_r\dist(\lambda_r^{-1}y,\spt V_{t_0})\ge d.
\]
Thus \(|z-\xi|\ge d/r\) on \(\spt\widehat\nu_{\infty,r}\) and
\[
 G^{(n)}_{\xi,\tau}(z)
 \le 2^{n/2}e^{-d^2/(18r^2)}G^{(n)}_{\xi,2\tau}(z).
\]
By \eqref{eq:translator-gaussian-area-bound} and passage to the weak
limit with compact cutoffs,
\(\int G^{(n)}_{\xi,2\tau}\,\dd\widehat\nu_{\infty,r}\le2\).
Hence for sufficiently small \(r\),
\[
 \sup_{(\xi,\tau)\in K}\int G^{(n)}_{\xi,\tau}\,\dd\widehat\nu_{\infty,r}
 \le 2^{1+n/2}e^{-d^2/(18r^2)}\le\tfrac12.
\]

For this fixed \(r\), uniform Gaussian convergence and monotonicity
give, for all large \(i\) and all the indicated \((y,T,\sigma)\),
\[
 \mathcal F_{y,\sigma^2}(\nu_{i,T-\sigma^2})\le
 \begin{cases}
  1+\varepsilon_W/2,&p_0\text{ regular in }V_{t_0},\\
  3/4,&p_0\notin\spt V_{t_0}.
 \end{cases}
\]
In the second case, \(y\in L_T^{\rho_i}\) would give
\(\lim_{\sigma\downarrow0}\mathcal F_{y,\sigma^2}
(\nu_{i,T-\sigma^2})=1\), since \(L_t^{\rho_i}\) is smooth and
embedded. This proves eventual absence in the indicated cylinder.

In the regular case take
\(U=B_{r/2}(p_0)\times(t_0-r^2/4,t_0+r^2/4)\).
The density bound holds for every pole in \(U\) and every admissible
radius, since \(d_U\le r/2\). As \(\nu_{\infty,t_0}\) is the area measure of a
single smooth sheet near \(p_0\),
Corollary~\ref{cor:white-local-convergence} gives the claimed smooth
convergence with multiplicity one.
\end{proof}

\begin{corollary}\label{cor:uniform-off-axis-graphs}
Let \(K\subset P_j\setminus\R_X\) be compact.
There are a relatively compact open neighborhood \(U\) of \(K\) in
\(P_j\setminus\R_X\) and \(r,\tau>0\) such that, for all sufficiently
large \(\rho\) and \(|t|\le\tau\), the part of \(L_t^\rho\) in
\[
 U+B_r^{P_j^\perp}
   =\{x+u:x\in U,\ u\in P_j^\perp,\ |u|<r\}
\]
is a single normal graph over \(U\) with normal displacement of norm
less than \(r/2\). The displacement and all its spatial derivatives
tend uniformly to zero on compact subsets of \(U\) as
\(\rho\to\infty\) and \(t\to0\).

Along any sequence \(\rho_i\to\infty\) such that
\(|L_t^{\rho_i}|\rightharpoonup V_t\) for \(t>0\) as in
Lemma~\ref{lem:forward-local-smooth}, the graph functions converge
smoothly in space-time on compact subsets of \(U\) and uniformly on
\([-\tau,\tau]\). The limiting graph represents \(V_t\) for \(t>0\)
and is zero for \(t\le0\). If \(V_t\) is independent of the choice of
subsequence, the graphs converge as \(\rho\to\infty\).

For every compact \(K'\) disjoint from \(P_0\cup P_\delta\), we have
\(L_t^\rho\cap K'=\varnothing\) for sufficiently small \(|t|\) and large \(\rho\).
On the same time interval the slice of the limit has support disjoint from \(K'\).
\end{corollary}

\begin{proof}
Cover \(K\) by finitely many smaller base patches with closures in the
charts of Corollary~\ref{cor:backward-off-axis-smooth}, all centered at
time zero. Take \(U\) to be their union and choose \(r>0\) so that the
product tube of radius \(r\) over each smaller patch lies in its
original chart. By Corollary~\ref{cor:backward-off-axis-smooth} we may choose
\(\tau>0\) and \(\rho_0\) so that the normal displacements are less than \(r/2\)
on all these patches for \(|t|\le\tau\) and \(\rho\ge\rho_0\). Over an overlap,
both graph points lie in the same original chart and project to the
same base. This gives one graph on the union and accounts for the
entire slice in the tube.

On the smaller cylinders the graphical interior estimates used in
Corollary~\ref{cor:backward-off-axis-smooth} give smooth space-time
compactness on the common window. As in
Lemma~\ref{lem:forward-local-smooth}, the slice measures of the prescribed limit
determine every subsequential smooth limit of the graph functions. If \(V_t\) is independent of the choice of subsequence, the same
convergence holds as \(\rho\to\infty\), since
Proposition~\ref{prop:weak-forward-limit} gives a convergent
subsequence of every sequence of scales tending to infinity. For the
absence assertion, finitely many off-support cylinders of
Corollary~\ref{cor:backward-off-axis-smooth} cover the given compact
set at time zero, and the absence passes to the limit.
\end{proof}

\begin{corollary}\label{lem:forward-graphical-ends}
Outside a compact set, \(\Sigma\) is the union of normal graphs
\(z=x+h_j^\Sigma(x)\) over \(Q_j\) outside a ball,
\(j\in\{0,\delta\}\), with multiplicity one. For \(k,N\ge0\),
\begin{equation}\label{eq:forward-end-decay}
 |D^k h_j^\Sigma(x)|\le C_{k,N}|x|^{-N}.
\end{equation}
On the graph over \(Q_j\), the angle given by \(\vartheta\) tends to \(\theta_j\).
For \(m\ge2\) there are two connected ends. For \(m=1\) each
exterior consists of two rays, giving four connected ends.
\end{corollary}

\begin{proof}
Apply Corollary~\ref{cor:uniform-off-axis-graphs}
to \(\{(x,0)\in Q_j\times\R_X:1/2\le |x|\le2\}\) for each \(j\).
At \(X=0\) this gives tubes of fixed radius over the annuli in \(Q_j\). On the
compact part of the annulus outside the two tubes, the limit has empty support by
the last assertion of the corollary.
By the product structure, \(\Sigma_t\) is given in each tube by a
normal graph \(h_{j,t}(x)\) on \(1/2<|x|<2\) for small \(t>0\).
These functions extend smoothly across \(t=0\) by zero for \(t\le0\).
They satisfy \(\partial_t h=g^{ab}(Dh)\partial_{ab}h\).
In particular, all \(\partial_t^\ell D_x^kh_{j,t}\) vanish at \(t=0\)
by smoothness across zero. For \(t>0\) small and \(3/4\le|x|\le5/4\),
Taylor's formula gives
\[
 D_x^kh_{j,t}(x)=\frac1{(M-1)!}\int_0^t(t-s)^{M-1}
                  \partial_s^MD_x^kh_{j,s}(x)\,\dd s,
 \qquad |D_x^kh_{j,t}|\le C_{k,M}t^M .
\]
Dilating the graphs with \(3/4<|x|<5/4\) by \(t^{-1/2}\) gives
graphs in \(\Sigma_1\) over annuli covering both exteriors.
If two such annuli, from times \(t\) and \(t'\), share a base
point \(y\), their graph points are
\[
 z_s(y)=y+s^{-1/2}h_{j,s}(\sqrt s\,y),\qquad s\in\{t,t'\}.
\]
Both \(\sqrt t\,z_s(y)\) lie in \(\Sigma_t\) over \(\sqrt t\,y\).
Their normal displacements are \(\sqrt{t/s}\,h_{j,s}(\sqrt s\,y)\).
Since \(\sqrt{t/s}\le5/3\) and \(s\to0\) as \(|y|\to\infty\),
the Taylor bound makes both displacements tend to zero.
For large \(|y|\), both images therefore lie in the fixed tube at
time \(t\) over the same base. Its single graph gives
\(z_t(y)=z_{t'}(y)\). Denote the resulting exterior graph by
\(h_j^\Sigma\). Then
\(h_{j,t}(x)=\sqrt t\,h_j^\Sigma(x/\sqrt t)\).
Differentiate in \(x\) at fixed \(t\). For \(y\in Q_j\) with
\(s=|y|\) large, evaluate at \(t=s^{-2}\), \(x=y/s\):
\[
 |D^kh_j^\Sigma(y)|=s^{1-k}|D_x^kh_{j,s^{-2}}(y/s)|
 \le C_{k,M}s^{1-k-2M}.
\]
Choose \(2M\ge N+1-k\). If \(z\in\operatorname{spt}\Sigma\) has
large norm, take \(t=|z|^{-2}\). Then \(\sqrt t\,z\) lies in
the fixed annulus on \(\Sigma_t\), which is covered by the two
graphs. Thus all of \(\operatorname{spt}\Sigma\) outside a sufficiently large ball
lies on the two graphs. On the graph over \(Q_j\), continuity of \(\vartheta\) and
tangent-plane convergence give the limiting angle \(\theta_j\).
\end{proof}

For a locally finite measure \(\mu\) on Euclidean space with
\(\mu(B_R(p))\le C R^d\), set
\(A_p(R)=\mu(B_R(p))/(\omega_d R^d)\). Fubini's theorem gives
\begin{equation}\label{eq:gaussian-radial-average}
 \int G^{(d)}_{p,\tau}\,\dd\mu
 =\frac{\omega_d}{2(4\pi)^{d/2}}
 \int_0^\infty u^{d+1}e^{-u^2/4} A_p(\sqrt\tau\,u)\,\dd u.
\end{equation}
Indeed, write \(e^{-|x-p|^2/(4\tau)}\) as the integral of
\((R/(2\tau))e^{-R^2/(4\tau)}\) over \(R>|x-p|\), and put
\(R=\sqrt\tau\,u\). The weight on the right has integral one,
as is seen by taking \(\mu\) to be the measure of a \(d\)-plane
through \(p\).

\begin{lemma}\label{lem:forward-density-gap}
For all \(p\in\C^m\) and \(t_0>0\),
\begin{equation}\label{eq:forward-density-upper-bound}
 \Theta_{\Sigma_{t_0}}(p)\le
 \sum_{j\in\{0,\delta\}} e^{-\operatorname{dist}(p,Q_j)^2/(4t_0)}.
\end{equation}
If \(V_t\) is nonstatic for \(t>0\), then
\(\Theta_{\Sigma_{t_0}}(p)<2\) at every support point.
\end{lemma}

\begin{proof}
The product formula and the area bound for \(V_t\) give
\[
 2s\,\|\Sigma_t\|(B_s(p))
 \le\|V_t\|(B_{\sqrt2s}(p,0))\le Cs^n.
\]
Mean curvature is bounded on compact subsets of a positive slice,
so spatial monotonicity gives the existence of
\(\Theta_{\Sigma_{t_0}}(p)=\lim_{s\downarrow0}\|\Sigma_{t_0}\|(B_s(p))/(\omega_m
s^m)\) at every point.
With \(\lambda_r=\sqrt{1-r^2/t_0}\), self-similarity gives
\[
 \int G^{(m)}_{p,r^2}\,\dd\|\Sigma_{t_0-r^2}\|
 =\int G^{(m)}_{p/\lambda_r,(r/\lambda_r)^2}\,\dd\|\Sigma_{t_0}\|.
\]
After rescaling the slice about \(p\) by \(r^{-1}\), the center
is \((p/\lambda_r-p)/r=O(r)\) and the variance is
\(\lambda_r^{-2}\to1\). The kernels converge uniformly to
\(G^{(m)}_{0,1}\) on compact sets. The area bound implies that the
integrals of both kernels over \(\{|z|\ge M\}\) against the rescaled
measure tend to zero as \(M\to\infty\), uniformly for small \(r\).
Thus
\[
 \int G^{(m)}_{p,r^2}\,\dd\|\Sigma_{t_0-r^2}\|
 -\int G^{(m)}_{p,r^2}\,\dd\|\Sigma_{t_0}\|
 \xrightarrow[r\downarrow0]{}0 .
\]
By \eqref{eq:gaussian-radial-average} and dominated convergence for
\(A_p(ru)\), the second integral tends to \(\Theta_{\Sigma_{t_0}}(p)\).

Set \(\widehat p=(p,0)\in\C^m\times\C\).
For \(0<t<t_0\), Huisken monotonicity on \(L_t^{\rho_i}\) gives
\[
 \mathcal F_{\widehat p,t_0-t}(\nu_t^{\rho_i})
 \le \mathcal F_{\widehat p,t_0}(\nu_0^{\rho_i}).
\]
By Proposition~\ref{prop:weak-forward-limit},
\eqref{eq:class-assumptions}, and the uniform area bounds, the two
Gaussian integrals converge. The Gaussian in the \(\R_X\) factor
has integral one on that line. Thus
\[
 \int G^{(m)}_{p,t_0-t}\,\dd\|\Sigma_t\|
 \le\sum_{j\in\{0,\delta\}}
       e^{-\operatorname{dist}(p,Q_j)^2/(4t_0)} .
\]
Taking \(t=t_0-r^2\uparrow t_0\) gives
\eqref{eq:forward-density-upper-bound} by the density limit above.
For \(p\ne0\), the right-hand side is less than two since
\(Q_0\cap Q_\delta=\{0\}\).

At \(p=0\), put \(G_a=G^{(m)}_{0,a}\) and
\(F(a)=\int G_a\,\dd\|\Sigma_1\|\). First variation with the
field \(G_a z\), using \(H_{\Sigma_1}=z^\perp/2\), gives
\[
 \int\left(m-\frac{|z^\top|^2}{2a}\right)G_a\,\dd\|\Sigma_1\|
 =-\frac12\int |z^\perp|^2G_a\,\dd\|\Sigma_1\|.
\]
For the field \(\chi_R G_a z\), the term involving \(D\chi_R\) is bounded by \(C_a
R^m e^{-R^2/(4a)}\) on using the area bound above. Letting \(R\to\infty\) gives
the stated identity. Differentiating the kernel and using this identity yields
\[
 F'(a)=\left(\frac1{4a}+\frac1{4a^2}\right)
                 \int |z^\perp|^2G_a\,\dd\|\Sigma_1\|.
\]
If \(z^\perp=0\) \(\|\Sigma_1\|\)-almost everywhere, then
\(H_{\Sigma_t}=0\) for every \(t>0\) by dilation, and the integrated
Brakke equality from Lemma~\ref{lem:forward-axis-splitting}
makes \(\Sigma_t\) independent of \(t\). Hence \(F'(a)>0\)
for nonstatic flows. By \eqref{eq:gaussian-radial-average},
\(F(0+)=\Theta_{\Sigma_1}(0)=\Theta_{\Sigma_{t_0}}(0)\).
Self-similarity gives \(F(a)=\int G^{(m)}_{0,1}\,\dd\|\Sigma_{1/a}\|\).
The initial trace and area bound give \(F(\infty)=2\). Therefore
\(\Theta_{\Sigma_{t_0}}(0)<2\) in the nonstatic case.
\end{proof}

\begin{lemma}\label{lem:one-dimensional-cones}
Let \(C\ne0\) be a stationary integral one-dimensional cone with
\(\Theta_C(0)<2\). If a boundaryless locally integral current
\(T_C\) has \(\|T_C\|=\|C\|\), then \(C\) is a multiplicity-one
line.
\end{lemma}

\begin{proof}
Write \(C=\sum_j k_j|\R_+v_j|\), with \(v_j\) distinct unit
vectors and \(k_j\) positive integers. The sum is finite since
each ray has unit length in \(B_1\). On the interior of each ray,
\(\partial T_C=0\) makes its signed multiplicity constant, so
it is \(\epsilon_j k_j\) with \(\epsilon_j\in\{\pm1\}\).
Boundarylessness and first variation on the rays give
\begin{equation}\label{pf:sec4:curve-cone-balance}
 \partial T_C=-\Bigl(\sum_j\epsilon_j k_j\Bigr)\delta_0=0,
 \qquad
 \delta C(Z)=-\Bigl\langle\sum_j k_jv_j,Z(0)\Bigr\rangle=0 .
\end{equation}
The first identity makes \(\sum_j k_j\) even, while
\(\tfrac12\sum_j k_j=\Theta_C(0)<2\) makes it less than four.
It equals two, and the second identity forces two opposite
multiplicity-one rays.
\end{proof}

\begin{lemma}\label{lem:two-dimensional-cones}
Let \(V\ne0\) be a stationary integral two-dimensional cone with
\(\Theta_V(0)<2\). Suppose its approximate tangent planes have unit orientations
\(\xi_V\) satisfying \(\alpha(\xi_V)\ge c>0\) for a constant two-form \(\alpha\),
and that the associated integral current has zero boundary. Then \(V\) is a
multiplicity-one plane.
\end{lemma}

\begin{proof}
Fix \(p\ne0\) in the support and take a tangent cone \(C\) at \(p\).
Under a blow-up by \(\varepsilon^{-1}\), dilation by \(1+\varepsilon s\)
becomes the map \(y\mapsto y+sp+\varepsilon sy\). Passing to the
limit in the dilation invariance gives
\((y\mapsto y+sp)_\#C=C\) for all \(s\in\R\). At a rectifiable point, the rescaled
weight measures about that point still have translation invariance along \(\R p\).
The tangent measure is supported on the approximate tangent plane, so that plane
contains \(\R p\). As in Lemma~\ref{lem:forward-axis-splitting}, translation
invariance of \(\|C\|\) and coarea give
\(C=|\R p|\times K\), where \(K\) is a stationary integral
one-dimensional cone in \(p^\perp\). Stationarity of \(K\) follows
by testing \(C\) with \(h(s)Z(y')\) at \(y=s\,p/|p|+y'\), where \(Z\) is a test field in \(p^\perp\) and \(h\in C_c^\infty(\R)\) has integral one.

On two-planes admitting an orientation with \(\alpha(\xi)\ge c\),
the choice of \(\xi\) is continuous. Thus the blow-up currents
converge to the current oriented by this choice on \(C\), and its
mass is \(\|C\|\). With \(\widehat p=p/|p|\), the slice current
along \(y\cdot\widehat p\) at almost every level has mass \(\|K\|\)
by coarea and has zero boundary by the boundary formula for slices.
Its orientation satisfies
\((\iota_{\widehat p}\alpha)(\xi_K)=
\alpha(\widehat p\wedge\xi_K)\ge c\), with \(\widehat p\) placed first in the
wedge product. Stationary monotonicity gives
\[
 \Theta_K(0)=\Theta_C(0)=\Theta_V(p)
 \le\lim_{R\to\infty}\frac{\|V\|(B_R(p))}{\pi R^2}
 =\Theta_V(0)<2 .
\]
Lemma~\ref{lem:one-dimensional-cones} gives a multiplicity-one
line for \(K\). Thus \(C\) is a multiplicity-one plane and
Allard regularity makes \(V\) smooth away from zero.
Its link on the unit sphere is a smooth compact one-dimensional
submanifold. For a unit-speed parametrization \(\gamma\) of a
link component the cone has mean curvature
\(H(r\gamma)=(\gamma''+\gamma)/r\). Stationarity gives
\(\gamma''+\gamma=0\), so each component is a great circle of length \(2\pi\).
The link length is \(2\pi\Theta_V(0)<4\pi\), so exactly one
great circle occurs.
\end{proof}

\begin{lemma}\label{lem:sharp-calibrated-ball-volume}
Let \(M\subset\C^n\) be a complete embedded graded Lagrangian
without boundary, with grading \(\theta\). If \(p\in M\),
\(h>0\), and \(|\theta-\theta(p)|\le\eta<\pi/2\) on
\(B_h^M(p)\), then
\[
 \mathcal H^n(B_h^M(p))\ge(\cos\eta)^{n-1}\omega_n h^n.
\]
\end{lemma}
\begin{proof}
Set \(\alpha=\operatorname{Re}(e^{-i\theta(p)}\Omega)\) and
\(v(s)=\mathcal H^n(B_s^M(p))\). For almost every \(s\le h\),
Hopf--Rinow makes the closed intrinsic ball compact, and
coarea gives \(\mathbf M(\partial [B_s^M(p)])\le v'(s)\).
Fill this boundary by an integral current \(Q_s\) with
the sharp Euclidean current isoperimetric estimate
\cite[Theorem 10]{almgren-isoperimetric}:
\[
 \mathbf M(Q_s)\le
 \left(\frac{v'(s)}{n\omega_n^{1/n}}\right)^{n/(n-1)}.
\]
The filling may be taken compactly supported by projecting it onto
a closed ball containing the intrinsic ball. The constant form \(\alpha\)
is exact and has unit comass. Since \(\alpha(\xi_M)\ge\cos\eta\),
\[
 \cos\eta\,v(s)\le [B_s^M(p)](\alpha)=Q_s(\alpha)
 \le\mathbf M(Q_s).
\]
Thus \((v^{1/n})'(s)\ge
\omega_n^{1/n}(\cos\eta)^{(n-1)/n}\) almost everywhere.
Integrating from zero to \(h\) proves the estimate.
\end{proof}

\begin{lemma}
\label{lem:source-phase-coalescence}
Let \(m\ge2\), and let \(\rho_i\to\infty\) be such that
\(|L_t^{\rho_i}|\rightharpoonup V_t\) for \(t>0\) as in
Proposition~\ref{prop:weak-forward-limit}. Write
\(V_t=(D_{\sqrt t})_\#W\), where \(W=\Sigma\times|\R_X|\).
On \(M_i=L_1^{\rho_i}\), write \(\theta_i=\theta_1^{\rho_i}\),
\(\beta_i=\beta_1^{\rho_i}\) and \(u_i=\beta_i+2\theta_i\).
Then \(|M_i|\rightharpoonup W\),
\(\dd\beta_i=\langle Jx,\dd x\rangle|_{M_i}\), and \(u_i\to0\)
locally uniformly.
If \(x_i\in M_i\) and \(x_i\to x\), then \(x\in\spt W\).
Conversely every \(x\in\spt W\) is the limit of such a sequence.
For each \(P\in\operatorname{spt}W\), there are
\(\kappa\in(0,1/4)\) and \(r_P>0\) such that, for each
fixed \(0<r<r_P\) and \(i\ge i_0(P,r)\), the function
\[
 b_i(x)=\beta_i(x)-\langle JP,x-P\rangle
\]
satisfies
\begin{equation}\label{pf:sec4:approximate-phase-jet}
 |b_i(x)-b_i(x')|\le2r^2,
 \qquad x,x'\in M_i\cap B_{\kappa r}(P).
\end{equation}
Consequently,
\begin{equation}\label{eq:source-phase-oscillation}
 \osc_{M_i\cap B_{\kappa r}(P)}\theta_i
 \le |P|\kappa r+r^2+
              \sup_{M_i\cap B_r(P)}|u_i|.
\end{equation}
In particular, for \(x_i,x_i'\in M_i\),
\[
 x_i,x_i'\longrightarrow P
 \quad\Longrightarrow\quad
 |\theta_i(x_i)-\theta_i(x_i')|\longrightarrow0.
\]
\end{lemma}
\begin{proof}
Proposition~\ref{prop:weak-forward-limit} gives varifold convergence
at time one. The definition of the Liouville primitive gives
\(\dd\beta_i=\Lambda|_{M_i}\), and
\eqref{eq:forward-liouville-uniform-decay} gives local uniform
convergence of \(u_i\) to zero.
The common phase interval has width less than \(\pi\), so
\eqref{pf:sec4:intrinsic-volume-lower} supplies a uniform intrinsic
volume lower bound. Write the resulting lower bound as
$\operatorname{Vol}(B_d^{M_i}(x))\ge c\,d^n$, with $c>0$ uniform.
If $x_i\to P$ and $\operatorname{dist}(P,\operatorname{spt}W)>2d$,
then $B_d^{M_i}(x_i)\subset B_{2d}(P)$ for large $i$.
A nonnegative compactly supported cutoff off $\operatorname{spt}W$
that equals one on $B_{2d}(P)$ would then have integral at least
$cd^n$ against $\|M_i\|$, contradicting weak convergence to $\|W\|$.
Thus every limit of points $x_i\in M_i$ lies in $\operatorname{spt}W$.
Conversely, in each neighborhood of a point of $\operatorname{spt}W$,
a nonnegative compactly supported cutoff with positive integral
against $\|W\|$ also has positive integral against $\|M_i\|$ for
large $i$. This gives a sequence of points of $M_i$ approaching
the given point.

Fix \(P=(z,X)\in\operatorname{spt}W\). Since \(W=\Sigma\times|\R_X|\),
Lemma~\ref{lem:forward-density-gap} gives \(\Theta_W(P)=\Theta_\Sigma(z)<2\).
Choose
\[
 \Theta_W(P)<D<2,\qquad 0<\kappa<\tfrac14,
 \qquad 0<\varepsilon<\tfrac\pi2,
 \qquad 2(\cos\varepsilon)^{n-1}(1-2\kappa)^n>D.
\]
For every sufficiently small $r>0$,
$\|W\|(\overline B_r(P))\le D\omega_n r^n$. Set
\[
 b_i(x)=\beta_i(x)-\langle JP,x-P\rangle.
\]
Since \(\dd\beta_i=\Lambda|_{M_i}\), we have
\[
 \nabla b_i=(J(x-P))^\top,\qquad
 |\nabla b_i|\le|x-P|\le r
       \quad\hbox{on }M_i\cap B_r(P).
\] Given
$x_i,x_i'\in M_i\cap B_{\kappa r}(P)$, the intrinsic balls
centered at these points with radius $s=(1-2\kappa)r$ both lie
inside $B_r(P)$. A minimizing intrinsic radial path of length at most $s$ stays
inside $B_r(P)$ because $\kappa r+s=(1-\kappa)r<r$.
Along such paths $|\dd\beta_i|\le|P|+r$. Thus, with
$\eta_i(r)=\sup_{M_i\cap B_r(P)}|u_i|\to0$,
\[
 |\theta_i(y)-\theta_i(x_i)|
 \le\tfrac12|\beta_i(y)-\beta_i(x_i)|
       +\tfrac12|u_i(y)-u_i(x_i)|
 \le\frac{(|P|+r)s}{2}+\eta_i(r),
\]
and the same bound holds for the other center.
First choose $r$ small, and then $i$ large, so that this is less
than $\varepsilon$.

Lemma~\ref{lem:sharp-calibrated-ball-volume} gives
\[
 \mathcal H^n(B_s^{M_i}(x_i))\ge(\cos\varepsilon)^{n-1}\omega_n s^n,
 \qquad
 \mathcal H^n(B_s^{M_i}(x_i'))\ge(\cos\varepsilon)^{n-1}\omega_n s^n.
\]
If
$|b_i(x_i)-b_i(x_i')|>2r^2$, the two intrinsic balls must be
disjoint: paths to a point in their intersection would instead give
a difference at most $2rs\le2r^2$. Their volume lower bounds would give
\[
 \|M_i\|(\overline B_r(P))
 \ge2(\cos\varepsilon)^{n-1}\omega_n(1-2\kappa)^n r^n
       >D\omega_n r^n.
\]
For fixed \(r\), this lower bound exceeds \(D\omega_n r^n\) by a positive
constant. Weak convergence gives
\[
 \limsup_i\|M_i\|(\overline B_r(P))
       \le\|W\|(\overline B_r(P))\le D\omega_n r^n.
\]
Thus \eqref{pf:sec4:approximate-phase-jet} holds for each fixed
sufficiently small \(r\) and all large \(i\). Since
\[
 2(\theta_i(x)-\theta_i(x'))+\langle JP,x-x'\rangle
 =u_i(x)-u_i(x')-b_i(x)+b_i(x'),
\]
this gives \eqref{eq:source-phase-oscillation}. For \(x_i,x_i'\in M_i\) tending to
\(P\), first keep \(r\) fixed and let
\(i\to\infty\), then let \(r\downarrow0\). Their phase difference
therefore tends to zero.
\end{proof}

\begin{lemma}\label{lem:physical-mean-curvature-decay}
Suppose \(m\ge3\), \(L\in\mathcal T_\delta\), and \(\theta_0\ne\theta_\delta\).
Assume that \(|H_L|\) is uniformly continuous on \(L\).
For every \(B,D>0\),
\begin{equation}\label{eq:physical-mean-curvature-decay}
 \lim_{\rho\to\infty}
 \sup_{\substack{F\in L\\|X(F)+\rho^2|\le D\\|z(F)|\le B\rho}}
       |H_L(F)|=0.
\end{equation}
Here the supremum over an empty set is zero.
\end{lemma}
\begin{proof}
It suffices to consider sequences \(\rho_i\to\infty\) for which
\(|L_t^{\rho_i}|\rightharpoonup V_t=\Sigma_t\times|\R_X|\) for \(t>0\)
as in Proposition~\ref{prop:weak-forward-limit}. On
\(M_i=L_1^{\rho_i}\), define
\[
 \varepsilon_i(B,D)=
 \sup_{\substack{F\in L\\|X(F)+\rho_i^2|\le D\\|z(F)|\le B\rho_i}}
       \operatorname{osc}_{L\cap B_1(F)}\theta.
\]
Set this quantity to zero if there is no \(F\) satisfying the displayed inequalities.
We first show \(\varepsilon_i(B,D)\to0\). Otherwise choose centers \(F_i\)
satisfying \(|X(F_i)+\rho_i^2|\le D\) and \(|z(F_i)|\le B\rho_i\) and points
\(F_i',F_i''\in L\cap B_1(F_i)\) with \(|\theta(F_i')-\theta(F_i'')|\) bounded
below by a positive constant. The rescaled points
\(x_i'=(F_i'+\rho_i^2e_X)/\rho_i\) and
\(x_i''=(F_i''+\rho_i^2e_X)/\rho_i\) stay bounded and have
\(|x_i'-x_i''|\le2/\rho_i\). A subsequence converges to a common
point of \(\operatorname{spt}(\Sigma\times\R_X)\), contradicting
Lemma~\ref{lem:source-phase-coalescence}.

Fix \(\epsilon>0\). By uniform continuity, choose \(0<h<1\) such that
\[
 d_L(x,y)\le h\quad\Longrightarrow\quad
 \bigl|\,|H_L(x)|-|H_L(y)|\,\bigr|<\epsilon/2
 \qquad(x,y\in L).
\]
If such a center \(F\) has \(|H_L(F)|\ge\epsilon\),
let \(\gamma\) be the maximal integral curve of
\(\nabla_L\theta/|\nabla_L\theta|\) on \(\{|H_L|>0\}\) starting at \(F\).
If its interval of existence ends at \(T\le h\), its unit speed and
completeness give a limit \(y\in L\) with \(d_L(F,y)\le T\).
Then \(|H_L(y)|\ge\epsilon/2\) by the choice of \(h\), so the smooth
vector field extends the curve. Thus \(\gamma\) is defined on \([0,h]\).
Since \(d_L(F,\gamma(s))\le s\le h\) on this interval,
\[
 |H_L(\gamma(s))|\ge|H_L(F)|-\epsilon/2\ge\epsilon/2,
 \qquad
 \frac{\dd}{\dd s}\theta(\gamma(s))=|\nabla_L\theta(\gamma(s))|
 \ge\epsilon/2.
\]
Thus \(\theta(\gamma(h))-\theta(F)\ge\epsilon h/2\).
Since \(\gamma(h)\in L\cap B_1(F)\), any such center \(F\)
would give \(\varepsilon_i(B,D)\ge\epsilon h/2\).
For all large \(i\) this contradicts \(\varepsilon_i(B,D)\to0\).
By Proposition~\ref{prop:weak-forward-limit}, any sequence violating
the claimed decay has a subsequence along which
\(|L_t^{\rho_i}|\rightharpoonup V_t\) for \(t>0\). The preceding
argument applies to that subsequence.
\end{proof}
\begin{proposition}
\label{prop:embedded-transverse-approximation}
Suppose \(m\ge3\), \(L\in\mathcal T_\delta\), and \(\theta_0\ne\theta_\delta\).
Assume that \(|H_L|\) is uniformly continuous on \(L\).
Let \(\rho_i\to\infty\) be any sequence such that
\(|L_t^{\rho_i}|\rightharpoonup V_t=\Sigma_t\times|\R_X|\) for \(t>0\)
as in Proposition~\ref{prop:weak-forward-limit}, and write
\(M_i=\rho_i^{-1}(L+\rho_i^2e_X)\). For any choice of regular values
\(a_i\in[-\rho_i^{-1},\rho_i^{-1}]\) of \(X|_{M_i}\), the map
\[
 \operatorname{pr}_z:M_i\cap\{X=a_i\}\longrightarrow\C^m
\]
is injective over every fixed transverse ball for all sufficiently
large \(i\). After a diagonal subsequence, these sections define
smooth embedded exact graded Lagrangians \(N_i\) in balls whose
radii tend to infinity. Each \(N_i\) is relatively closed and
boundaryless in its ball.

Every accumulation point of a bounded sequence of points on \(N_i\)
belongs to \(\operatorname{spt}\Sigma\), and \(N_i\) converges smoothly with
multiplicity one near \(\operatorname{reg}\Sigma\). There are gradings
\(\theta_i^z\) and functions \(f_i:N_i\to\R\) such that
\begin{equation}\label{eq:transverse-primitive-phase}
 \dd f_i=\lambda_{0,z}|_{N_i},\qquad
 f_i+\theta_i^z\longrightarrow0
\end{equation}
uniformly on every fixed transverse ball.
\end{proposition}
\begin{proof}
If injectivity fails over \(B_B\subset\C^m\) for infinitely
many \(i\), choose distinct \(F_i,F_i'\in L\) with
\[
 X(F_i)=X(F_i')=\rho_i a_i-\rho_i^2,\qquad
 z(F_i)=z(F_i'),\qquad |z(F_i)|\le B\rho_i .
\]
Their rescaled positions on \(M_i\) differ only in \(Y\), by at
most \(w/\rho_i\), and their \(X\)-coordinates are \(a_i\to0\).
Thus a subsequence of both positions tends to a common point
\((p,0)\). Lemma~\ref{lem:source-phase-coalescence} places it in
\(\operatorname{spt}(\Sigma\times\R_X)\) and, since \(\theta=-Y\),
gives
\[
 0<d_i=|Y(F_i)-Y(F_i')|\longrightarrow0.
\]
Let \(s_i=d_L(F_i,F_i')\) and \(q_i=\min\{s_i,1\}\).
If \(s_i\le1\), a minimizing geodesic stays in
\(|X+\rho_i^2|\le2\), \(|z|\le(B+1)\rho_i\); hence \eqref{eq:physical-mean-curvature-decay} gives
\[
 d_i\le s_i\sup_{\gamma_i}|\nabla_LY|
     =s_i\sup_{\gamma_i}|H_L|=o(s_i).
\]
If \(s_i>1\), then \(d_i=o(1)=o(q_i)\). Therefore
\(d_i/q_i\to0\). Set \(\ell_i=\sqrt{d_iq_i}\). Then
\(d_i/\ell_i=\ell_i/q_i=\sqrt{d_i/q_i}\to0\) and \(\ell_i\to0\).

Write \(T_i=\rho_i^2\), \(x_i=F_i+T_ie_X\), and
\(t_i=T_i-\ell_i^2\). At time \(t_i\), the two intrinsic balls
\[
 B_{R\ell_i}^{L_{t_i}}(c_i),\quad B_{R\ell_i}^{L_{t_i}}(c_i'),
 \qquad c_i=F_i+t_ie_X,\quad c_i'=F_i'+t_ie_X,
\]
are disjoint for each fixed \(R\) and all large \(i\), since
\(2R\ell_i<s_i\). Their centers are \(o(\ell_i)\) from the
Gaussian pole \(x_i\): the two distances are \(\ell_i^2\) and
\(\sqrt{\ell_i^4+d_i^2}\).

For either center \(c_i^*\in\{c_i,c_i'\}\), set
\[
 V_i(r)=\ell_i^{-n}\mathcal H^n(B_{r\ell_i}^{L_{t_i}}(c_i^*)),
 \qquad 0\le r\le R.
\]
Since \(|\nabla_{L_{t_i}}\theta|=|H_{L_{t_i}}|\le1\), we have
\(|\theta(x)-\theta(c_i^*)|\le r\ell_i\) on this ball.
Lemma~\ref{lem:sharp-calibrated-ball-volume}
gives \(V_i(r)\ge(\cos(r\ell_i))^{n-1}\omega_n r^n\).
Radial integration by parts and \(|x-c_i^*|\le d_{L_{t_i}}(x,c_i^*)\)
then give
\[
 \int_{B_{R\ell_i}^{L_{t_i}}(c_i^*)}G^{(n)}_{c_i^*,\ell_i^2}\,\dd\mu_{t_i}
 \ge (4\pi)^{-n/2}\left[
 e^{-R^2/4}V_i(R)+\frac12\int_0^R r e^{-r^2/4}V_i(r)\,\dd r\right].
\]
As \(i\to\infty\), the right side has lower limit at least
\[
 \gamma_n(R)=(4\pi)^{-n/2}\int_{B_R(0)\subset\R^n}
                         e^{-|u|^2/4}\,\dd u.
\]
Set \(\delta_i=|x_i-c_i^*|/\ell_i\). For \(|x-c_i^*|\le R\ell_i\),
\[
 \left|\log\frac{G^{(n)}_{x_i,\ell_i^2}(x)}
                   {G^{(n)}_{c_i^*,\ell_i^2}(x)}\right|
 \le \tfrac12R\delta_i+\tfrac14\delta_i^2\longrightarrow0 .
\]
Summing over the disjoint balls yields
\[
 \liminf_{i\to\infty}
 \mathcal F_{x_i,\ell_i^2}(\mu_{T_i-\ell_i^2})\ge2\gamma_n(R).
\]

For fixed \(0<r<1\), Huisken monotonicity with terminal time \(T_i\)
and pole \(x_i\) gives
\[
 \mathcal F_{x_i,\ell_i^2}(\mu_{T_i-\ell_i^2})
 \le\mathcal F_{x_i,r^2\rho_i^2}(\mu_{(1-r^2)\rho_i^2})
\]
for all large \(i\). After scaling by \(\rho_i^{-1}\), the right
side tends to
\[
 \int G^{(m)}_{p,r^2}\,\dd\|\Sigma_{1-r^2}\|.
\]
Here \(\rho_i^{-1}x_i\to(p,0)\), the \(\R_X\) factor of the Gaussian has integral
one. The uniform area-ratio bound \eqref{eq:translator-gaussian-area-bound}
controls the Gaussian tails, so weak convergence suffices for this integral.
Taking \(i\to\infty\)
and then \(R\to\infty\) gives
\[
 2\le\int G^{(m)}_{p,r^2}\,\dd\|\Sigma_{1-r^2}\|
 \qquad(0<r<1).
\]
Letting \(r\downarrow0\) makes the right side converge to
\(D_p=\Theta_\Sigma(p)<2\) by Lemma~\ref{lem:forward-density-gap}.
The contradiction proves injectivity over every
fixed transverse ball.
Choose a regular point of \(\Sigma\) on one of the graphs in
Corollary~\ref{lem:forward-graphical-ends}. Near this point, Lemma~\ref{lem:forward-local-smooth} gives a single graph
over a product neighborhood in \(\Sigma\times\R_X\); for large
\(i\), \(X(M_i)\) therefore contains a fixed interval about zero.
Sard's theorem supplies regular values in
\([-\rho_i^{-1},\rho_i^{-1}]\). Fix any such values \(a_i\). If
transverse projection had a nonzero kernel on the level-set tangent space,
that kernel would be generated by $Je_X$. Lagrangianity would
then force $\dd X=0$ on the whole tangent space of $M_i$,
contradicting regularity of $a_i$. The projection is therefore an
immersion, and its image is Lagrangian since \((\dd X\wedge\dd
Y)|_{\{X=a_i\}}=0\). It is proper over
transverse compact sets: $X=a_i$, the original $Y$ is bounded,
and the original embedding is proper. An injective proper
immersion is embedded. For each integer \(j\) choose an
increasing index \(i_j\) for which the projection is injective
over \(B_j\), and set
\[
 N_{i_j}=\pi_z(M_{i_j}\cap\{X=a_{i_j}\})\cap B_j .
\]
This is relatively closed and boundaryless in \(B_j\).
For a bounded sequence of transverse points, its lifts have
\(X=a_{i_j}\to0\) and \(Y\to0\); Lemma~\ref{lem:source-phase-coalescence} puts the
limit of the lifts in \(\operatorname{spt}(\Sigma\times\R_X)\), so their projected
limit lies in \(\operatorname{spt}\Sigma\). Near a regular point, use
Lemma~\ref{lem:forward-local-smooth} to write \(M_i\) as a
graph over a tangent plane of \(\Sigma\times\R_X\) containing
\(e_X\). Its normal displacement has zero \(X\)-component,
so \(X=a_i\) restricts the graph to that base level.
Projection by \(\pi_z\) gives smooth convergence with multiplicity one to the
local graph of \(\Sigma\).

On \(M_i\), set \(\beta_i=\beta_1^{\rho_i}\) and
\(u_i=\beta_i+2\theta_i\). On \(X=a_i\),
\[
 \dd(\beta_i-a_iY)=\Lambda_z,
 \qquad f_i=\tfrac12(\beta_i-a_iY),
 \qquad\dd f_i=\lambda_{0,z}.
\]
Orient an orthonormal section frame so that
\[
 (v_1,\ldots,v_m,\nu),\qquad \nu=\nabla X/|\nabla X|,
\]
is positive. From
\[
 e_X=|\nabla X|\nu+e_X^\perp,\qquad e_X^\perp=-J\nabla Y,
\]
and \(\Omega_z(\dd\operatorname{pr}_zv_1,\ldots,\dd\operatorname{pr}_zv_m)
=\Omega(v_1,\ldots,v_m,e_X)\), we obtain
\begin{equation}\label{pf:sec4:transverse-phase-determinant}
 \Omega_z(\dd\operatorname{pr}_zv_1,\ldots,
                         \dd\operatorname{pr}_zv_m)
 =e^{i\theta_i}
       \bigl(|\nabla X|-i\langle\nabla Y,\nu\rangle\bigr).
\end{equation}
The last factor has positive real part. Taking its argument in \((-\pi/2,\pi/2)\)
gives the grading of \(N_i\),
\[
 \theta_i^z=\theta_i-\arctan
    \frac{\langle\nabla Y,\nabla X\rangle}{|\nabla X|^2}.
\]
On the section over \(|z|\le B\), the original points satisfy
\(|z(F)|\le B\rho_i\) and \(|X(F)+\rho_i^2|\le1\).
Let \(\eta_i(B)\) be the supremum of \(|H_L|\) on this original slab,
which tends to zero by \eqref{eq:physical-mean-curvature-decay}.
Lengths of tangential gradients of ambient coordinate functions
are unchanged under the rescaling, so
\(|\nabla Y|\le\eta_i(B)\) and \(|\nabla X|^2\ge1-\eta_i(B)^2\)
on the section. Thus for large \(i\),
\[
 |\theta_i^z-\theta_i|
 \le \frac{|\nabla Y|}{|\nabla X|}
 \le\frac{\eta_i(B)}{\sqrt{1-\eta_i(B)^2}}\longrightarrow0 .
\]
Also $u_i=\beta_i+2\theta_i\to0$ uniformly on ambient compact sets
by \eqref{eq:forward-liouville-uniform-decay}. Here \(Y\) denotes
the rescaled imaginary coordinate in \(X+iY\) on \(M_i\), so
\(Y=Y(F)/\rho_i\) and \(|Y|\le w/\rho_i\), where
\(w=\operatorname{osc}_L\theta<\pi\). Since
\(|a_i|\le\rho_i^{-1}\), we have \(|a_iY|\le w/\rho_i^2\).
Therefore
\[
 f_i+\theta_i^z
 =\tfrac12u_i-\tfrac12a_iY+(\theta_i^z-\theta_i)
 \longrightarrow0,
\]
which is \eqref{eq:transverse-primitive-phase}.
\end{proof}

\subsection{Identification of \texorpdfstring{\(\Sigma\)}{Sigma}}

We identify \(\Sigma\) under the hypotheses of
Theorem~\ref{thm:forward-identification}. For \(m\ge3\) and
\(|H_L|\) uniformly continuous on \(L\), we also rule out
\(\pi<S<(m-1)\pi\) with \(S\notin\pi\mathbb Z\).

\begin{lemma}\label{lem:low-dimensional-quotient-regularity}
If \(m\in\{1,2\}\) and \((\Sigma_t)\) is nonstationary, then
\(\Sigma=\Sigma_1\) is the multiplicity-one
varifold associated to a smooth, properly embedded, complete
self-expander admitting a grading \(\theta\) with values in \(I\).
Every tangent cone at a point of \(\spt\Sigma\) is a
multiplicity-one plane.
\end{lemma}

\begin{proof}
By Lemma~\ref{lem:forward-axis-splitting},
\(\partial S_1=0\) and \(\|S_1\|=\|\Sigma\|\). The Lagrangian angle
of each oriented approximate tangent plane of \(S_1\) has a
representative in \(I\).
For \(\theta_*=(\inf I+\sup I)/2\), the form
\(\alpha=\operatorname{Re}(e^{-i\theta_*}\dd z_1\wedge\cdots\wedge\dd z_m)\)
satisfies \(\alpha(\xi)\ge\cos(|I|/2)>0\) on its oriented planes.
Thus \(\alpha\) selects the orientation continuously on the closed
set of Lagrangian planes whose angles modulo \(\pi\) have a
representative in \(I\).

Fix \(p\in\operatorname{spt}\Sigma\). On \(r^{-1}(\Sigma-p)\cap B_R\),
the mean curvature has norm at most \(r(|p|+rR)/2\).
Allard compactness and monotonicity give stationary integral tangent
cones \(C\) with \(\Theta_C(0)=\Theta_\Sigma(p)<2\) by
Lemma~\ref{lem:forward-density-gap}. Continuity of the orientation determined by
\(\alpha\) gives convergence of the rescaled currents to a current \(T_C\) on
\(C\). Integrality of \(C\) gives \(\|T_C\|=\|C\|\), and testing against exact
forms gives \(\partial T_C=0\).
Lemmas~\ref{lem:one-dimensional-cones} and
\ref{lem:two-dimensional-cones} give a multiplicity-one plane in
dimensions one and two, respectively. Allard regularity \cite{allard}
and elliptic regularity for the expander equation give a smooth
embedded graph of multiplicity one near \(p\). The support is closed,
so it is properly embedded and complete. The inverse of \(\theta\mapsto
e^{2i\theta}\) on \(I\) gives the smooth grading.
\end{proof}

\begin{lemma}\label{lem:linked-planar-ends}
Let \(m\ge2\) and let \(N\subset\C^m\) be a smooth properly embedded
\(m\)-manifold without boundary. Suppose that outside a compact set
\(N\) consists of two ends, each a single normal graph over the exterior
of a ball in one of two transverse \(m\)-planes \(Q_0,Q_\delta\). Suppose the graph heights
\(u_e\) satisfy \(|u_e(x)|/|x|+|Du_e(x)|\to0\) on both ends.
Then both ends belong to the same component of \(N\).
\end{lemma}
\begin{proof}
For large \(R\), deform each graph on the sphere \(S_R^{2m-1}\)
to the corresponding plane link using \(x+s u_e(x)\) for
\(s\in[0,1]\). For \(x=r\omega\), orthogonality gives
\[
 \frac{\dd}{\dd r}|r\omega+s u_e(r\omega)|^2
   =2r+2s^2\langle u_e(r\omega),Du_e(r\omega)[\omega]\rangle>0
\]
for large \(r\), uniformly in \(s,\omega\).
The graph points at the starting radius have norm less than \(R\)
for sufficiently large \(R\), and their norm tends to infinity
along each ray. Thus there is one solution \(r=r(s,\omega)\) of
\(|r\omega+s u_e(r\omega)|=R\), smooth in \(s,\omega\).
The intersection is one sphere on each graph. The two spheres
remain disjoint since the graphs lie in disjoint conical
neighborhoods of the two planes. Their mod-two linking number is
therefore that of the plane links. The disks \(Q_e\cap\overline B_R\)
intersect transversely once, so this number is one.
If the ends belonged to different components, their intersections
with \(\overline B_R\) would be disjoint compact manifolds filling
the two spheres, giving mod-two intersection number zero.
\end{proof}

\subsubsection{\texorpdfstring{The case \(m\ge3\)}{The case m >= 3}}

We truncate \(N_i\) where it is graphical over \(Q_0\) and \(Q_\delta\).
We extend the two graphs so that each agrees with its base plane outside
a compact set, and compactify the resulting Lagrangians in the plumbing. Holomorphic triangles exclude the case
\(\pi<S<(m-1)\pi\), \(S\notin\pi\mathbb Z\). For \(S<\pi\), we use
holomorphic strips through prescribed boundary points to prove
\(\Sigma=|E_\delta|\).

In unitary coordinates over \(Q_e\), let \(x+ih(x)\) be the graph to be
truncated, with \(Dh\) symmetric, primitive \(f\), and grading \(\theta\). Write \(\theta_e\) for the chosen grading on \(Q_e\) and set
\[
 v(x)=\tfrac12x\cdot h(x)-f(x+ih(x))-\theta_e.
\]
Since \(\lambda_{0,z}|_{x+ih(x)}=\tfrac12(x\cdot\dd h-h\cdot\dd x)\),
we have \(Dv=h\). Choose \(\chi_A=1\) on \(B_{2A}\),
\(\chi_A=0\) outside \(B_{3A}\), and
\(|D^k\chi_A|\le C_kA^{-k}\). Use the graph \(x+iD(\chi_Av)(x)\) for the extension. Its primitive, equal to \(-\theta_e\) on the part in \(Q_e\)
with \(|x|\ge3A\), is
\begin{equation}\label{eq:flat-end-primitive}
 f^A(x+iD(\chi_Av)(x))
 =-\theta_e+\tfrac12x\cdot D(\chi_Av)(x)-(\chi_Av)(x).
\end{equation}
It equals \(f\) on the original graph where \(|x|\le2A\), and equals
\(-\theta_e\) for \(|x|\ge3A\).
For the grading \(\theta^A\) agreeing with \(\theta\) where \(\chi_A=1\),
\begin{equation}\label{eq:flat-end-phase}
 \begin{split}
 \theta^A-\theta_e&=\operatorname{tr}\arctan D^2(\chi_Av),\\
 |f^A+\theta^A|&\le
 \tfrac12|x||D(\chi_Av)|+|\chi_Av|+m|D^2(\chi_Av)|.
 \end{split}
\end{equation}
The product rule gives
\begin{equation}\label{pf:sec4:cutoff-potential-bound}
 |x|\,|D(\chi_Av)|+|\chi_Av|+|D^2(\chi_Av)|
 \le C\sup_{A\le|y|\le4A}
 \bigl(|v(y)|+|y||Dv(y)|+|y|^2|D^2v(y)|\bigr)
\end{equation}
on \(A\le|x|\le3A\). If the supremum on the right tends to zero
as \(A\to\infty\), the left-hand side tends to zero uniformly on this
annulus. If \(\theta=\theta_e+\operatorname{tr}\arctan D^2v\) on the overlap with
the original graph, \eqref{eq:flat-end-phase} defines a grading that equals
\(\theta_e\) for \(|x|\ge3A\).

\begin{lemma}\label{lem:graded-expander-cutoffs}
Assume \(m\ge3\), and let \(N_i\) be the transverse approximations
of Proposition~\ref{prop:embedded-transverse-approximation}.
For every \(\varepsilon>0\) and every sufficiently large \(A\),
all sufficiently large \(i\) admit a smooth, properly embedded,
connected, exact graded Lagrangian \(N_i^A\). To obtain it, cut
the two graphs of \(N_i\) over \(Q_0\) and \(Q_\delta\) at base radius
\(7A/4\), attach graphs that agree with the two planes outside a compact set,
and take the component containing both planar ends. The retained part
before attaching the two new graphs is a subset of \(N_i\). The grading
equals \(0\) and \(\theta_\delta\) on the planar parts over \(Q_0\) and
\(Q_\delta\), respectively. The primitive \(f_{N_i^A}\) of
\(\lambda_{0,z}|_{N_i^A}\) equals \(-\theta_e\) on the planar part over
\(Q_e\) and satisfies
\[
 \sup_{N_i^A}|f_{N_i^A}+\theta_{N_i^A}|\le\varepsilon.
\]
\end{lemma}
\begin{proof}
Choose disjoint conical neighborhoods of \(Q_0\setminus\{0\}\)
and \(Q_\delta\setminus\{0\}\) in \(\C^m\setminus\{0\}\).
For large \(A\), the graphs of \(\Sigma\) over
\(A\le |x|\le4A\) lie in these neighborhoods. Fix such an \(A\).
Smooth convergence to \(\Sigma\) over these annuli gives one graph
\(\Gamma_{i,e}=\{x+ih_{i,e}(x):A\le |x|\le4A\}\) for large \(i\), in
unitary coordinates over \(Q_e\), \(e\in\{0,\delta\}\). We claim that \(N_i\cap\{3A/2\le |z|\le
7A/2\}\subset\Gamma_{i,0}\cup\Gamma_{i,\delta}\). Otherwise a sequence of points
outside the two graphs would have a limit in \(\operatorname{spt}\Sigma\) by
Proposition~\ref{prop:embedded-transverse-approximation}. This limit lies in one
of the two graph annuli, where convergence with multiplicity one places the
sequence on the corresponding \(\Gamma_{i,e}\).
Set \(r_A=7A/4\). For large \(i\), \(N_i\) is defined on \(B_{5A}\)
and the graph heights satisfy \(\sup_{A\le |x|\le4A}|h_{i,e}(x)|\le A/2\).
Every point on \(\partial B_{3A}\) lies on one of these graphs and
satisfies
\[
 |x|^2=9A^2-|h_{i,e}(x)|^2\ge(9-1/4)A^2>r_A^2 .
\]
Deleting the graph portions with \(|x|>r_A\) from
\(N_i\cap\overline B_{3A}\) leaves a compact manifold whose only
boundary is the two graph sections at \(|x|=r_A\).
Keep all its components when attaching the two new graphs.

In unitary coordinates over \(Q_e\), write the graphs of \(N_i\) and
\(\Sigma\) over the annulus as
\(z=x+ih_{i,e}(x)\) and \(z=x+ih_{\Sigma,e}(x)\).
Lagrangianity makes each \(Dh\) symmetric. The tangent-plane
convergence and the interval \(I\), of length less than \(\pi\), give
\(\theta_i\to\theta_\Sigma\) uniformly on \(A\le |x|\le4A\) for each \(e\). By the bound for \(|\theta_i^z-\theta_i|\) in
Proposition~\ref{prop:embedded-transverse-approximation}, this difference tends to
zero there, so
\(\theta_i^z\to\theta_\Sigma\) as well.

On a graph \(x+ih(x)\), the restricted Liouville form is
\[
 \lambda_{0,z}
 =\tfrac12\bigl(x\cdot\dd h-h\cdot\dd x\bigr).
\]
Define \(v_{i,e}\) on the base annulus using the primitive \(f_i\):
\[
 v_{i,e}(x)
    =\tfrac12x\cdot h_{i,e}(x)
        -f_i(x+ih_{i,e}(x))-\theta_e .
\]
Since \(Dh_{i,e}\) is symmetric and
\(\dd f_i=\lambda_{0,z}\), differentiation gives
\(Dv_{i,e}=h_{i,e}\) and \(D^2v_{i,e}=Dh_{i,e}\). On the original
graph,
\[
 v_{i,e}
 =\tfrac12 x\cdot h_{i,e}
   +(\theta_i^z-\theta_e)-(f_i+\theta_i^z).
\]
For fixed \(A\), smooth convergence and
\eqref{eq:transverse-primitive-phase} imply
\[
 \begin{aligned}
 \limsup_{i\to\infty}\sup_{A\le|x|\le4A}
 &\bigl(|v_{i,e}|+A|Dv_{i,e}|+A^2|D^2v_{i,e}|\bigr)\\
 &\le \sup_{A\le|x|\le4A}
 \bigl(3A|h_{\Sigma,e}|+A^2|Dh_{\Sigma,e}|
                       +|\theta_\Sigma-\theta_e|\bigr).
 \end{aligned}
\]
The right-hand side tends to zero as \(A\to\infty\) by
Corollary~\ref{lem:forward-graphical-ends}. For every \(\eta>0\), the left-hand
side of \eqref{pf:sec4:cutoff-potential-bound} is at most \(\eta\) on
\(A\le|x|\le3A\) in each \(Q_e\), for all sufficiently large \(A\) and
then all sufficiently large \(i\). Attach the graphs
\(x+iD(\chi_Av_{i,e})\) at \(|x|=r_A=7A/4\). They coincide with the
original graphs for \(r_A\le|x|<2A\), so they extend the retained part of \(N_i\)
smoothly across \(|x|=r_A\). On this overlap,
\(
 \theta_i^z-\theta_e-\operatorname{tr}\arctan D^2v_{i,e}\in\pi\mathbb Z.
\)
Convergence to \(\theta_\Sigma\), together with
\(\theta_\Sigma\to\theta_e\) and \(Dh_{\Sigma,e}\to0\), makes the
absolute value less than \(\pi/2\) for large \(A\) and then large
\(i\). The integer is zero, so the extended grading is \(\theta_e\) for \(|x|\ge3A\).

For large \(A\) and then large \(i\), we have
\[
 \frac{|D(\chi_Av_{i,e})(x)|}{|x|}
 \le \frac{\eta}{|x|^2}\quad (r_A\le|x|\le3A).
\]
For \(|x|\ge3A\), \(D(\chi_Av_{i,e})=0\). Thus each new graph lies in the conical
neighbourhood of \(Q_e\) chosen above. If a point of an attachment with
\(|x|>r_A\)
lies in \(\overline B_{3A}\), then \(|z|\ge|x|>r_A>3A/2\).
Every core point in this annulus belongs to one of the graphs
\(\Gamma_{i,e}\) and has base radius at most \(r_A\). Within the same
conical neighbourhood, projection to \(Q_e\) separates the retained
and attached portions by their base radii. The two conical
neighbourhoods are disjoint. Hence each attachment is disjoint from the retained core
except along its boundary at \(|x|=r_A\). The resulting manifold is
smooth, properly embedded, and agrees with \(Q_0\cup Q_\delta\)
outside a compact set. By Lemma~\ref{lem:linked-planar-ends}, the two
ends lie in one component; retain that component as \(N_i^A\), using
\(f_i\) on the core and \eqref{eq:flat-end-primitive} on the
attachments.

On the attachments, \eqref{eq:flat-end-phase} and
\eqref{pf:sec4:cutoff-potential-bound} give
\(|f^A+\theta^A|\le(m+2)\eta\). On the unchanged core,
\eqref{eq:transverse-primitive-phase} gives convergence of
\(f_i+\theta_i^z\) to zero. Choose \(\eta\le\varepsilon/(m+2)\),
then take \(i\) sufficiently large for the core estimate. This proves
the asserted global bound.
\end{proof}

Let \(N\subset\C^m\) satisfy the hypotheses of
Proposition~\ref{prop:plumbing-input} and have primitive
\(f_N=-\theta_e\) on the planar part in \(Q_e\).
That proposition gives a compactification \(\overline N\subset M_\delta\)
in the plumbing defined in Appendix~\ref{sec:symplectic}. Choose a ball containing
\(N\setminus(Q_0\cup Q_\delta)\) and meeting both planar ends. On this ball use
\(\lambda_{M_\delta}=\lambda_{0,z}\) and the grading structure defined by the
standard complex volume form. The primitive and grading of \(\overline N\)
restrict there to \(f_N\) and \(\theta_N\). On the planar part in \(Q_e\)
outside this ball, and at \(\infty_e\), the values are \(-\theta_e\) and \(\theta_e\), respectively.
Hence
\begin{equation}\label{eq:plumbing-flat-end-bound}
 \sup_{\overline N}|f_{\overline N}+\theta_{\overline N}|
 \le\sup_N|f_N+\theta_N|.
\end{equation}
Let \(K=\phi_1(\overline N)\), with primitive and grading transported
by the Hamiltonian isotopy \(\phi_s\). For any \(\varepsilon>0\), the
Hamiltonian transport estimate \eqref{eq:hamiltonian-transport} gives
\[
 \|\phi_1^* f_K-f_{\overline N}\|_{C^0(\overline N)}\le\varepsilon,
 \qquad
 \|\phi_1^*\theta_K-\theta_{\overline N}\|_{C^0(\overline N)}
 \le\varepsilon
\]
when \(\int_0^1\|H_s\|_{C^2(W)}\,\dd s\) is sufficiently small on a
fixed compact neighborhood \(W\) of \(\overline N\). The triangle
inequality then gives
\begin{equation}\label{eq:hamiltonian-action-error}
 \sup_K|f_K+\theta_K|
 \le\sup_{\overline N}|f_{\overline N}+\theta_{\overline N}|
      +2\varepsilon.
\end{equation}

\begin{proposition}\label{prop:intermediate-distinct-phases}
If \(\pi<S<(m-1)\pi\) and \(S\notin\pi\mathbb Z\), there is no
\(L\in\mathcal T_\delta\) for which \(|H_L|\) is uniformly continuous on \(L\).
\end{proposition}

\begin{proof}
Suppose that such an \(L\) exists.
The inequalities \(\pi<S<(m-1)\pi\) imply \(m\ge3\). Since \(e^{2iS}\ne1\),
we have \(\theta_0\ne\theta_\delta\). Given any sequence \(\rho_i\to\infty\),
Proposition~\ref{prop:weak-forward-limit} and
Lemma~\ref{lem:forward-axis-splitting} give a subsequential limit
\(V_t=\Sigma_t\times|\R_X|\).
Proposition~\ref{prop:embedded-transverse-approximation} gives \(N_i\) by
projecting \(L_1^{\rho_i}\cap\{X=a_i\}\) to \(\C^m\) and restricting to expanding
balls.
Lemma~\ref{lem:graded-expander-cutoffs} and
Proposition~\ref{prop:plumbing-input} then give
\[
 \Delta:=\theta_\delta-\theta_0\in\{S-\pi,\ S-(m-1)\pi\}.
\]
Set \(\Gamma=|\Delta|>0\) and fix \(0<\varepsilon<\Gamma/6\).
For large \(A\) and then large \(i\) as in
Lemma~\ref{lem:graded-expander-cutoffs}, write \(N=N_i^A\).
On a ball containing \(N\setminus(Q_0\cup Q_\delta)\) and meeting each planar end,
use \(\lambda_{M_\delta}=\lambda_{0,z}\) and the grading structure defined by the
standard complex volume form.
Define the ordered zero sections and their gradings by
\[
 (Z_+,\theta_+)=(Z_\delta[-1],\Delta),\quad
 (Z_-,\theta_-)=(Z_0,0)
 \quad\text{if }\Delta>0,
\]
and
\[
 (Z_+,\theta_+)=(Z_0,0),\quad
 (Z_-,\theta_-)=(Z_\delta[1-m],\Delta)
 \quad\text{if }\Delta<0.
\]
Then \(\theta_+-\theta_-=\Gamma\). Proposition~\ref{prop:plumbing-input}
gives the distinguished triangle
\[
 Z_+\longrightarrow\overline N\longrightarrow Z_-
       \longrightarrow Z_+[1].
\]

By \eqref{eq:plumbing-flat-end-bound},
\(\sup_{\overline N}|f_{\overline N}+\theta_{\overline N}|\le\varepsilon\).
The zero sections \(Z_\pm\) have zero primitives and constant
gradings \(\theta_\pm\).

Fix a compact neighborhood \(W\) of \(\overline N\) in the plumbing
and an auxiliary metric. Hamiltonian transversality gives Hamiltonians
\(H_s\) supported in \(\operatorname{int}W\) with
\(\int_0^1\|H_s\|_{C^2(W)}\,\dd s\) arbitrarily small, whose time-one
image \(K=\phi_1(\overline N)\) is transverse to both zero sections.
Choose the isotopy small enough to apply
\eqref{eq:hamiltonian-action-error} with this \(\varepsilon\). Together
with the bound on \(\overline N\), it gives
\begin{equation}\label{eq:perturbed-flat-end-bound}
 \sup_K|f_K+\theta_K|\le3\varepsilon.
\end{equation}

The Hamiltonian isotopy preserves the distinguished triangle with
\(K\) in place of \(\overline N\). The three exact graded Lagrangians
are pairwise transverse. For a generic compatible \(J\) convex at
infinity, \cite[Theorem 2.16]{ijo} gives a holomorphic triangle \(u\)
with vertices \(p\in Z_+\cap K\), \(q\in K\cap Z_-\), and \(r=0\).
Its boundary runs from \(q\) to \(p\) on \(K\), and
\(\mu_{Z_+,K}(p)=\mu_{K,Z_-}(q)=0\). Let \(\alpha_j(p),\alpha_j(q)
\in(0,\pi)\) be the corresponding angles for these ordered pairs.
By \eqref{eq:intersection-index},
\[
 \theta_K(p)=\theta_++\sum_j\alpha_j(p)>\theta_+,\qquad
 \theta_K(q)=\theta_--\sum_j\alpha_j(q)<\theta_-.
\]
By \eqref{eq:perturbed-flat-end-bound},
\[
 f_K(p)\le-\theta_++3\varepsilon,\qquad
 f_K(q)\ge-\theta_--3\varepsilon.
\]
Both zero-section primitives vanish, so Stokes' theorem gives
\[
 0\le\int u^*\omega=f_K(p)-f_K(q)
      \le-\Gamma+6\varepsilon<0,
\]
a contradiction.
\end{proof}

\begin{proposition}
\label{prop:high-dimensional-forward-identification}
For \(m\ge3\) and \(S<\pi\), under the hypotheses of
Proposition~\ref{prop:embedded-transverse-approximation}, every subsequential
limit \(V_t=\Sigma_t\times|\R_X|\) for \(t>0\) satisfies
\(\Sigma=\Sigma_1=|E_\delta|\), with multiplicity one.
The limits of the grading along the graphs over \((Q_0,Q_\delta)\) are
\((0,S-\pi)\) after a common shift.
\end{proposition}
\begin{proof}
By Lemma~\ref{lem:graded-expander-cutoffs}, the grading of \(N_i^A\)
equals \(0\) and \(\theta_\delta\) on its planar parts over \(Q_0\) and
\(Q_\delta\), respectively. Proposition~\ref{prop:plumbing-input} gives
\(\theta_\delta\in\{S-\pi,S-(m-1)\pi\}\). Since \(|\theta_\delta|<\pi\)
and
\[
 S-(m-1)\pi<-(m-2)\pi\le-\pi,
\]
we have \(\theta_\delta=S-\pi\). This agrees with the limiting value
of the grading of \(E_\delta\) over \(Q_\delta\) in
Proposition~\ref{prop:transverse-model}.

Set \(\widetilde E_\delta=2^{-1/2}E_\delta\). Proposition~\ref{prop:transverse-model}
shows that \(\widetilde E_\delta\) is a connected smooth zero-Maslov
self-expander with \(H=z^\perp\), asymptotic with multiplicity one to
\(Q_0\cup Q_\delta\). Each angle \(\delta_j\) lies in \((0,\pi)\),
so the planes are transverse. The pair \(K=\{(Q_0,Q_\delta)\}\) is
compact in Lotay--Neves' open set \(G_m\) of transverse pairs, so
\cite[Theorem~3.1]{ln} gives a graph \(x+iD\psi_e(x)\) over each
\(Q_e\setminus B_R\) with
\(\|\psi_e\|_{C^2(Q_e\setminus B_R)}\le Ce^{-bR^2}\) for large \(R\).
Thus the graph function for \(E_\delta\) is
\(h_E(x)=\sqrt2D\psi_e(x/\sqrt2)\). In particular,
\(|x||h_E|+|x|^2|Dh_E|\to0\). Since \(\theta_E\to\theta_e\) and \(Dh_E\to0\)
as \(|x|\to\infty\) in \(Q_e\), the two sides of \(\theta_E-\theta_e\equiv\operatorname{tr}\arctan
Dh_E\pmod{\pi}\) tend to zero. Thus \(\theta_E-\theta_e=\operatorname{tr}\arctan
Dh_E=O(|Dh_E|)\) there for large \(|x|\).
On \(E_\delta\) we have \(f_E=-\theta_E\), so the function
\[
 v_E=\tfrac12x\cdot h_E+\theta_E-\theta_e
\]
satisfies \(Dv_E=h_E\) and
\(\sup_{A\le|x|\le4A}(|v_E|+|x||Dv_E|+|x|^2|D^2v_E|)\to0\).
For each \(e\), cut the graph of \(E_\delta\) over \(Q_e\) at base radius
\(r_A=7A/4\) and attach
\(x+iD(\chi_Av_E)(x)\) for \(|x|\ge r_A\).
Outside a fixed compact set the graphs over the two planes lie in
disjoint conical neighbourhoods. For large \(A\), the replacements lie in the same
neighbourhoods and have \(|z|\ge |x|\ge r_A\), so they avoid the
fixed compact set. On \(r_A\le |x|<2A\) the new graphs agree with the graphs of \(E_\delta\). Projection to \(Q_e\) separates the new part from the
retained graph in that neighbourhood. Each removed end meets the retained part
along one sphere \(|x|=r_A\), so the retained part is connected. Attaching the new
graphs gives a
connected exact graded \(E_\delta^A\). On the planar part over \(Q_e\),
its grading equals \(\theta_e\) and its primitive equals \(-\theta_e\),
where \((\theta_0,\theta_\delta)=(0,S-\pi)\).
Equations~\eqref{eq:flat-end-primitive} and \eqref{eq:flat-end-phase} yield
\(\sup_{E_\delta^A}|f_{E_\delta^A}+\theta_{E_\delta^A}|\le\varepsilon\)
for all sufficiently large \(A\).

Suppose \(p\in E_\delta\setminus\spt\Sigma\).
Choose \(r>0\) so that \(\overline B_{2r}(p)\cap\spt\Sigma=\varnothing\)
and Lemma~\ref{lem:boundary-area} applies to \(E_\delta\) in \(B_r(p)\)
with the standard complex structure. Write \(cr^2>0\) for its
area bound. Fix \(0<\varepsilon<cr^2/8\) and take \(A\) large enough that
\(E_\delta^A\cap\overline B_{2r}(p)=E_\delta\cap\overline B_{2r}(p)\) and that the
new graphs attached to \(N_i\) lie outside \(\overline B_{2r}(p)\). For large
\(i\), Proposition~\ref{prop:embedded-transverse-approximation} gives
\(N_i\cap\overline B_{2r}(p)=\varnothing\), hence \(N_i^A\cap\overline
B_{2r}(p)=\varnothing\). Lemma~\ref{lem:graded-expander-cutoffs} gives
\(\sup_{N_i^A}|f_{N_i^A}+\theta_{N_i^A}|\le\varepsilon\).
Choose the plumbing structure Euclidean on a ball containing
\(\overline B_{2r}(p)\), the nonflat parts of \(E_\delta^A,N_i^A\),
and a segment of each flat end. By
Proposition~\ref{prop:plumbing-input}, \(\overline E_\delta^A\)
and \(\overline N_i^A\) are compact exact graded Lagrangians
isomorphic as Fukaya objects because the gradings of \(E_\delta^A\)
and \(N_i^A\) agree on the planar parts over \(Q_0\) and \(Q_\delta\).
Their primitives and gradings satisfy
\eqref{eq:plumbing-flat-end-bound}.

Choose a compactly supported Hamiltonian isotopy \(\phi_s\) equal to
the identity on \(B_r(p)\) such that \(K_i=\phi_1(\overline E_\delta^A)\)
is transverse to \(\overline N_i^A\). The intersection locus before
perturbation is compact and disjoint from \(\overline B_{2r}(p)\),
so the perturbation can be supported outside \(\overline B_r(p)\)
and can act near the added points. Choose the perturbation small enough
to apply \eqref{eq:hamiltonian-action-error} with \(\varepsilon\). By
\eqref{eq:plumbing-flat-end-bound} for \(\overline E_\delta^A\), this gives
\(\sup_{K_i}|f_{K_i}+\theta_{K_i}|\le3\varepsilon\).
For the ordered pair \((K_i,\overline N_i^A)\) let
\(\mathcal A=f_{K_i}-f_{\overline N_i^A}\) and
\(\mu=\mu_{K_i,\overline N_i^A}\). At every intersection \(x\),
\[
 \begin{aligned}
 \mathcal A(x)
 &=\theta_{\overline N_i^A}(x)-\theta_{K_i}(x)+e_i(x)
   =\sum_j\alpha_j(x)-\pi\mu(x)+e_i(x),\\
 |e_i(x)|
 &\le |f_{K_i}(x)+\theta_{K_i}(x)|
       +|f_{\overline N_i^A}(x)+\theta_{\overline N_i^A}(x)|
 \le4\varepsilon .
 \end{aligned}
\]
Use a compatible almost complex structure convex at infinity and
standard on \(B_r(p)\). Proposition~\ref{prop:marked-strips} gives a
possibly broken strip marked at \(p\) on the \(K_i\)-boundary, with
initial limit \(a\) of degree zero and final limit \(b\) of degree \(m\). Since \(0<\alpha_j<\pi\),
\(\mathcal A(a)\ge-4\varepsilon\) and \(\mathcal A(b)\le4\varepsilon\).
We have \(K_i\cap B_r(p)=E_\delta\cap B_r(p)\) and \(\overline N_i^A\cap\overline
B_r(p)=\varnothing\). Lemma~\ref{lem:boundary-area} applied to the component
through \(p\) and the strip area formula give
\[
 cr^2\le\mathcal A(b)-\mathcal A(a)\le8\varepsilon,
\]
a contradiction. Therefore \(E_\delta\subset\spt\Sigma\).

By Lemma~\ref{lem:forward-axis-splitting}, \(\Sigma\) is integral with
\(H_\Sigma=z^\perp/2\), hence has locally bounded generalized mean curvature.
Fix \(z\in\operatorname{spt}\Sigma\), a local bound
\(|H_\Sigma|\le M\) near \(z\), and a nearby point \(y\) of positive
integer density. For small \(r\), bounded-mean-curvature monotonicity
and \(B_{r-|y-z|}(y)\subset B_r(z)\) give
\[
 \|\Sigma\|(B_r(z))\ge
 \|\Sigma\|(B_{r-|y-z|}(y))
 \ge e^{-M(r-|y-z|)}\omega_m(r-|y-z|)^m .
\]
Let \(y\to z\) and then \(r\downarrow0\) to get
\(\Theta_\Sigma(z)\ge1\). Put
\(\nu=\mathcal H^m\llcorner E_\delta\) and let
\(\mu_{\mathrm{ac}}\) be the part of \(\|\Sigma\|\) absolutely
continuous with respect to \(\nu\). For \(\nu\)-almost every \(z\),
measure differentiation gives
\[
 \frac{\dd\mu_{\mathrm{ac}}}{\dd\nu}(z)
   =\lim_{r\downarrow0}\frac{\|\Sigma\|(B_r(z))}{\nu(B_r(z))}
   =\Theta_\Sigma(z)\ge1.
\]
The rectifiable carriers of \(\Sigma\) and \(|E_\delta|\) have the
same approximate tangent at almost every point of their intersection.
Hence \(|E_\delta|\le\Sigma\) as varifolds. For \(e\in\{0,\delta\}\), write
\(h_e^E\) and \(h_e^\Sigma\) for the graph functions over \(Q_e\) outside a
large ball. For large \(|x|\) in \(Q_e\), \(x+h_e^E(x)\) belongs to
\(\operatorname{spt}\Sigma\) and lies in the conical neighbourhood of \(Q_e\).
The graph of \(\Sigma\) in that neighbourhood has exactly one point
over \(x\), so \(h_e^E(x)=h_e^\Sigma(x)\). Hence \(W=\Sigma-|E_\delta|\) is a
compactly supported nonnegative integral varifold. Subtracting the two first
variation identities for \(H=z^\perp/2\) gives the same identity for \(W\). For a
compactly supported field \(Z\) equal to \(z\) near \(\operatorname{spt}W\),
\[
 0=\delta W(Z)+\tfrac12\int
       \langle\pi_{P^\perp}z,Z\rangle\,\dd W(z,P)
  =\int\left(m+\tfrac12|\pi_{P^\perp}z|^2\right)\dd W(z,P).
\]
Thus \(W=0\), proving the asserted multiplicity-one identification.
\end{proof}

\subsubsection{\texorpdfstring{The case \(m=2\)}{The case m = 2}}

We deform \((\delta_1,\delta_2)\) to \((S/2,S/2)\) with \(S\) fixed
and use uniqueness for the pair with equal characteristic angles.

\begin{proposition}
\label{prop:two-dimensional-forward-identification}
Suppose \(m=2\), \(0<\delta_1,\delta_2<\pi\), and
\(S=\delta_1+\delta_2<\pi\). For every subsequential limit
\(V_t=\Sigma_t\times|\R_X|\) for \(t>0\), we have
\(\Sigma=\Sigma_1=|E_\delta|\). Its support
\(M=\operatorname{spt}\Sigma\) is smooth, embedded, complete, connected,
and exact, and admits a grading \(\theta\) with values in \(I\). We have
\[
 \lambda_{0,z}|_M=-\dd\theta .
\]
The limits of \(\theta\) along the graphs over \((Q_0,Q_\delta)\) are
\((0,S-\pi)\).
\end{proposition}
\begin{proof}
By Lemma~\ref{lem:low-dimensional-quotient-regularity}, \(\Sigma=|M|\) for a
smooth embedded surface \(M\) with grading \(\theta\in I\). The expander equation
gives \(\nabla_M\theta=-\tfrac12(Jz)^\top\), hence
\(\lambda_{0,z}|_M=-\dd\theta\).
By Corollary~\ref{lem:forward-graphical-ends}, the two ends are graphs over the
exteriors of balls in \(Q_0,Q_\delta\) and satisfy \eqref{eq:forward-end-decay}.
Lemma~\ref{lem:linked-planar-ends} places both in the same connected component.
Any other component would be compact, contrary to \(\Delta_M
|z|^2=2m+|z^\perp|^2>0\). Thus \(M\) is connected, exact and of zero Maslov class.

Let \(N=2^{-1/2}M\). Then \(H_N=z^\perp\), and
\(|\sqrt{2t}\,N|=\Sigma_t\rightharpoonup |Q_0|+|Q_\delta|\) as \(t\downarrow0\).

Put \(d=S/2\), \(\delta_j(s)=(1-s)\delta_j+sd\), and
\(Q(s)=Q_{\delta(s)}\) for \(0\le s\le1\). Let \(\mathcal M_s\) be
the space of smooth, connected, properly embedded Lagrangian
self-expanders \(M\) without boundary, satisfying \(H=z^\perp\)
and admitting a grading \(\theta\) with \(\operatorname{osc}_M\theta<\pi\), for
which \(|\sqrt{2t}\,M|\rightharpoonup |Q_0|+|Q(s)|\) as \(t\downarrow0\).
In particular, \(N\in\mathcal M_0\).
The pairs \((Q_0,Q(s))\) form a compact family of transverse pairs.
With respect to \(\Omega_z=\dd z_1\wedge\dd z_2\), the Lagrangian
angles of \(Q_0\) and \(Q(s)\) modulo \(\pi\) are represented by
\(0\) and \(S\), respectively. Write \(\Theta_{\Omega_z}\) for the
map \(\alpha\) in Section~\ref{subsec:lagrangian-geometry} formed using
\(\Omega_z\). Then
\[
 \Theta_{\Omega_z}(Q_0)=1,\qquad
 \Theta_{\Omega_z}(Q(s))=e^{2iS}\ne1 .
\]
At \(s=1\), the constant form
\(\dd x_1\wedge\dd x_2+\dd y_1\wedge\dd y_2\) has comass one
as the K\"ahler form of an orthogonal complex structure.
It takes the values \(1\) and \(\cos^2d+\sin^2d=1\) on the product
frames of \(Q_0=\R^2\) and \(Q(1)=e^{id}\R^2\), respectively.
Thus the sum of the two planes with these orientations is calibrated,
and the pair is excluded from \(\Lambda\) by \cite[(47)]{ln}.

For any zero-Maslov expander with these asymptotic planes, the
\(C^1\) decay of the two exterior graphs in \cite[Theorem 3.1]{ln} gives
\(\Theta_{\Omega_z}(T_qM)\to\Theta_{\Omega_z}(Q)\) along the end
asymptotic to \(Q\). On the connected part of that end outside a
sufficiently large compact set, the image lies in a proper open arc about
\(\Theta_{\Omega_z}(Q)\). On this part of the end, \(\theta\) is given by a continuous inverse of \(t\mapsto e^{2it}\) on the arc. Thus \(\theta\) tends to a representative of the angle of \(Q\) modulo \(\pi\).
Choose the grading to have limit zero on the end over \(Q_0\). The other limit \(\eta\) belongs
to \(S+\pi\mathbb Z\), and for members of \(\mathcal M_s\) the
oscillation bound gives \(\eta\in\{S,S-\pi\}\). The expander equation gives
\[
 \nabla_M\theta=-(Jz)^\top,\qquad
 \Delta_M\theta=-\operatorname{div}_M(Jz)^\top
 =-\langle Jz,H\rangle=-\langle z^\top,\nabla_M\theta\rangle.
\]
Since \(M\) is proper and \(\theta\) tends to \(0\) and \(\eta\) along
the two ends, any value outside \(I_\eta=[\min\{0,\eta\},\max\{0,\eta\}]\)
would force an interior extremum. The strong maximum principle
therefore gives \(\theta(M)\subset I_\eta\).
By Proposition~\ref{prop:transverse-model}, the phase of
\(2^{-1/2}E_{\delta(s)}\) tends to \(0\) and \(S-\pi\) along the ends
asymptotic to \(Q_0\) and \(Q(s)\), respectively. The same maximum
principle then gives \(2^{-1/2}E_{\delta(s)}\in\mathcal M_s\).

Take \(s_i\to s\) and \(M_i\in\mathcal M_{s_i}\). Choose the gradings \(\theta_i\)
with limit zero on \(Q_0\). Pass to a subsequence on which the limits on
\(Q(s_i)\) equal the same \(\eta\in\{S,S-\pi\}\). Then \(\theta_i\in I_\eta\).
By \cite[Lemma 2.4 and Theorem 3.1]{ln}, the \(M_i\) have a uniform
area bound \(\mathcal H^2(M_i\cap B_R(p))\le CR^2\) for all \(p,R\)
and two exterior graphs with a common exponential decay estimate for the graph
functions and their first derivatives.
For a graph parametrized by \(r v+h_i(rv)\),
with \(v\) a unit vector in its base plane and \(h_i\) normal to
that plane, the squared ambient norm has radial derivative
\(2r+2\langle h_i,\partial_r h_i\rangle>0\) for large \(r\).
For sufficiently large \(R\), each graph outside \(B_R\) therefore
meets \(\partial B_R\) transversely in one circle and attaches to
one component of \(M_i\cap\overline B_R\).
Since \(M_i\) is connected, \(M_i\cap B_R\) is connected.

Since \(|H_{M_i}|\le |z|\), Allard compactness gives an integral
varifold limit \(V\) of \(|M_i|\). For any compactly supported smooth
vector field \(Z\), passing to the limit in the expander first variation gives
\[
 \delta V(Z)=-\int\langle\pi_{P^\perp}z,Z(z)\rangle\,\dd V(z,P),
 \qquad H_V=z^\perp.
\]
Identify \(Q(s_i)\) with \(Q(s)\) by rotations through
\(\delta_j(s)-\delta_j(s_i)\) in the respective complex coordinate
lines. The uniform exterior estimates give subsequential smooth
convergence to two graphs with the same decay on compact subsets
of their base domains.
Outside a fixed ball, \(V\) is the sum of the multiplicity-one varifolds of these
two graphs. Their dilations
converge with multiplicity one away from zero to \(Q_0\) and \(Q(s)\),
and the quadratic area bound controls the mass near zero. Hence
\((D_{\sqrt{2t}})_\#V\rightharpoonup |Q_0|+|Q(s)|\) as \(t\downarrow0\).
If \(V\) is stationary, then \(z^\perp=0\) \(\|V\|\)-almost
everywhere. For \(\chi\in C_c^\infty(\C^2)\), testing with \(Z(z)=\chi(z)z\) gives
\(\int(2\chi+z\cdot\nabla\chi)\,\dd\|V\|=0\). Applying this identity
to \(z\mapsto\chi(\lambda z)\) for \(\lambda>0\) gives
\[
 \frac{\dd}{\dd\lambda}\int\chi\,\dd\|(D_\lambda)_\# V\|
 =\lambda\int\bigl(2\chi(\lambda z)+\lambda z\cdot\nabla\chi(\lambda z)\bigr)
                    \,\dd\|V\|(z)=0.
\]
It follows that \(\|(D_\lambda)_\#V\|=\|V\|\) for \(\lambda>0\). Letting
\(\lambda\downarrow0\) gives \(\|V\|=\mathcal H^2\llcorner Q_0+\mathcal
H^2\llcorner Q(s)\). Since integral varifolds are determined by their weight
measures, \(V=|Q_0|+|Q(s)|\).
Varifold convergence and the expander equation give
\[
 \lim_{i\to\infty}\int_{M_i\cap B_{4R}}
 \bigl(|H_{M_i}|^2+|\nabla\theta_i|^2\bigr)\,\dd\mathcal H^2=0.
\]
As in \cite[proof of Lemma 6.5(i)]{ln}, the vanishing \(L^2\) norm
of \(H_{M_i}\) allows the curvature term in the Michael--Simon
inequality to be absorbed, giving
\(\mathcal H^2(A)^{1/2}\le C\mathcal H^1(\partial A)\)
for domains \(A\) in \(M_i\cap B_{3R}\) with rectifiable boundary.
For large \(R\), \(M_i\cap B_{2R}\) is connected and the boundary of
the \(B_{3R}\) truncation lies on \(\partial B_{3R}\).
The area bound, \(\theta_i\in I_\eta\), and
\(|\nabla\theta_i|\le 3R\) on \(B_{3R}\) allow
\cite[Proposition A.1]{neves} to be applied to \(\theta_i\).
The proposition gives a constant \(\bar\theta\) after passage to a
subsequence. Taking the phase test functions \(u\mapsto\cos(2u)\)
and \(u\mapsto\sin(2u)\) and using varifold convergence gives,
for every \(\chi\in C_c^\infty(B_R)\),
\[
 0=\sum_{Q\in\{Q_0,Q(s)\}}\int_Q
       \chi\bigl(\Theta_{\Omega_z}(Q)-e^{2i\bar\theta}\bigr)
       \,\dd\mathcal H^2 .
\]
Test separately near a point of \(Q_0\setminus Q(s)\) and a point of
\(Q(s)\setminus Q_0\) to obtain
\(\Theta_{\Omega_z}(Q_0)=\Theta_{\Omega_z}(Q(s))\), a contradiction.

We next show that \(\Theta_V(p)<2\) on \(\operatorname{spt}V\).
Huisken monotonicity for the flows \(\sqrt{2t}\,M_i\) and their
two-plane initial traces, followed by varifold convergence and the
uniform area bound, gives for \(0<t<1/2\)
\[
 \int G^{(2)}_{p,1/2-t}\,\dd\|(D_{\sqrt{2t}})_\#V\|
 \le \sum_{Q\in\{Q_0,Q(s)\}} e^{-\operatorname{dist}(p,Q)^2/2}.
\]
The local bound on \(H_V\) gives the spatial density by monotonicity.
By the self-similar rescaling in the proof of
Lemma~\ref{lem:forward-density-gap}, the left side tends to
\(\Theta_V(p)\) as \(t\uparrow1/2\). For \(p\ne0\) the right side
is less than two by transversality. At the origin, set
\(G_a=G^{(2)}_{0,a}\) and \(F(a)=\int G_a\,\dd\|V\|\). Testing with \(\chi_R G_a
z\) and letting \(R\to\infty\) as in Lemma~\ref{lem:forward-density-gap} gives
\[
 \int\left(2-\frac{|z^\top|^2}{2a}\right)G_a\,\dd\|V\|
 =-\int |z^\perp|^2 G_a\,\dd\|V\|.
\]
Differentiating \(F\) and substituting this identity gives
\[
 F'(a)=\left(\frac1{2a}+\frac1{4a^2}\right)
       \int |z^\perp|^2 G_a\,\dd\|V\|>0,
\]
where strict positivity follows from nonstationarity of \(V\).
The radial Gaussian average \eqref{eq:gaussian-radial-average} gives
\(F(0+)=\Theta_V(0)\). The convergence \((D_{1/\sqrt a})_\#V\rightharpoonup
|Q_0|+|Q(s)|\) as \(a\to\infty\) and the quadratic area bound give
\(F(\infty)=2\), since
\(F(a)=\int G_1\,\dd\|(D_{1/\sqrt a})_\# V\|\). Thus \(\Theta_V(0)<2\).

Orient \(M_i\) by \(\theta_i\in I_\eta\). As in the proof of
Lemma~\ref{lem:low-dimensional-quotient-regularity}, the form
\(\alpha=\operatorname{Re}(e^{-i\theta_*}\Omega_z)\), where
\(\theta_*\) is the midpoint of \(I_\eta\), satisfies
\(\alpha(\xi)\ge\cos(|I_\eta|/2)>0\) on the oriented planes.
It selects the orientation continuously on the closed set of
Lagrangian planes \(P\) with \(\Theta_{\Omega_z}(P)\in e^{2iI_\eta}\).
Writing \(\xi(P)\) for the selected orientation, we have for each
compactly supported smooth two-form \(\beta\)
\[
 [M_i](\beta)=\int\beta_z(\xi(P))\,\dd |M_i|(z,P)
 \longrightarrow \int\beta_z(\xi(P))\,\dd V(z,P)=T(\beta).
\]
Integrality of \(V\) gives \(\|T\|=\|V\|\), and \(\partial[M_i]=0\)
gives \(\partial T=0\). The same argument on the rescalings about a point of
\(\operatorname{spt}V\) gives a current \(T_C\) with \(\|T_C\|=\|C\|\) and
\(\partial T_C=0\) for each tangent cone \(C\) of \(V\).
Each cone is stationary by
the local bound on \(H_V\) and has density less than two, so
Lemma~\ref{lem:two-dimensional-cones} gives a multiplicity-one plane.
Allard regularity \cite{allard} and elliptic regularity for
\(H_V=z^\perp\) show that \(\spt V\) is a smooth, properly embedded
self-expander and that \(V\) has multiplicity one.
Allard regularity for \(|M_i|\rightharpoonup V\),
using the uniform local mean curvature bound, gives local
single-sheeted \(C^{1,\alpha}\) graphs near \(V\). Elliptic
bootstrapping gives smooth convergence on compact sets. The same
curvature bound and monotonicity exclude additional support points
on compact sets disjoint from \(\operatorname{spt}V\).
By Lemma~\ref{lem:linked-planar-ends}, the two ends of \(\operatorname{spt}V\)
belong to the same connected component. The identity
\(\Delta_M|z|^2=4+2|z^\perp|^2\) on a smooth expander \(M\)
excludes any compact component. By smooth convergence,
\(\Theta_{\Omega_z}(T_qM)\in e^{2iI_\eta}\) for every \(q\in M\).
Since \(|I_\eta|<\pi\), inverting the restriction of \(t\mapsto e^{2it}\)
to \(I_\eta\) gives \(M\) a smooth grading with values in \(I_\eta\).
Thus the limit belongs to \(\mathcal M_s\).

The projection \((s,M)\mapsto s\) from the space of pairs
\(M\in\mathcal M_s\), with the \(C^2\) topology on compact sets,
is therefore proper. The angles of the oriented product frames of \(Q_0,Q(s)\) are
represented by \(0,S\) for all \(s\).
By \cite[Theorem 5.1]{ln}, the projection for zero-Maslov expanders
is a local homeomorphism, with one-sided neighborhoods at the endpoints.
To restrict this local homeomorphism to the spaces \(\mathcal M_s\), fix
\(M_*\in\mathcal M_{s_*}\) and a path in \(M_*\) joining points on its two ends.
Choose the endpoints far enough out that the grading at each is within \(\pi/8\)
of its limit on that end, also for the corresponding points on nearby expanders by
the uniform graph bounds. Use local graphical convergence to carry the path to
each nearby expander. Its grading, chosen to have limit zero on \(Q_0\), varies
continuously along these paths and at their endpoints. At the other endpoint it
differs by at most \(\pi/8\) from \(\eta\in S+\pi\mathbb Z\). Hence \(\eta\) is
locally constant. The maximum principle gives \(\theta(M)\subset I_\eta\) for each
nearby expander \(M\), so the restricted projection is a
local homeomorphism. Since \(2^{-1/2}E_{\delta(s)}\in\mathcal M_s\)
for every \(s\), the projection is surjective and hence a covering
of \([0,1]\). At \(s=1\), \(Q_0\) and \(Q(1)\) are
invariant under the real \(SO(2)\) action. By
\cite[Lemma 7.1]{ln}, the fibre \(\mathcal M_1\) consists of one
expander. The covering has one sheet, so \(N=2^{-1/2}E_\delta\).

Thus \(\Sigma=|E_\delta|\). The two gradings on \(E_\delta\) differ by a constant
in \(\pi\mathbb Z\). Both have limit zero at \(Q_0\), so they agree and their
limit at \(Q_\delta\) is \(S-\pi\).
\end{proof}

\subsubsection{\texorpdfstring{The case \(m=1\)}{The case m = 1}}
\label{subsec:one-dimensional-quotient}

We choose the ordered pair of planes so that \(\theta_0>\theta_\delta\).
In these coordinates we determine the two asymptotic rays of each
component of \(\operatorname{spt}\Sigma\) and prove
\(\Sigma=|E_\delta|\).

The Lagrangian angle of \(P_\delta\) is \(\delta\) modulo \(\pi\).
Since \(\theta_0=0\) and \(\theta_0,\theta_\delta\in I\), we have
\[
 \theta_\delta\equiv\delta\pmod\pi,
 \qquad |\theta_\delta|<\pi,
 \qquad
 \theta_\delta=\delta-\pi\ \hbox{or}\ \delta.
\]
If \(\theta_\delta=\delta\), apply
\(U_\delta^{-1}(z,\zeta)=(e^{-i\delta}z,\zeta)\) and take the ordered pair
\((U_\delta^{-1}P_\delta,U_\delta^{-1}P_0)\). The new transverse pair is
\((\R,e^{-i\delta}\R)=(\R,e^{i(\pi-\delta)}\R)\), and the
rotated phase \(\widetilde\theta=\theta-\delta\) has limits \(0\)
and \(-\delta\) over these planes. Translate by \(\delta e_Y\), where
\(e_Y=Je_X\), to give \(\widetilde Y=Y+\delta\) and
\(\widetilde\theta=-\widetilde Y\). In this case
\[
 \widetilde L_t^\rho=U_\delta^{-1}L_t^\rho+(\delta/\rho)e_Y .
\]
The unitary map preserves \(\lambda_0\), and translation by \(b\)
changes it by \(\dd(\tfrac12\langle Jb,x\rangle)\), so exactness is
preserved; the primitive is chosen anew in the transformed
normalization. Since \((\delta/\rho)e_Y\to0\), the factor in the new
coordinates at \(t=1\) is \(\widetilde\Sigma=(z\mapsto e^{-i\delta}z)_\#\Sigma\).
The angle \(-\delta\) orients \(e^{i(\pi-\delta)}\R\) by the unit vector
\(e^{-i\delta}=-e^{i(\pi-\delta)}\).

For the rest of this subsection, write \(\delta\) for the
characteristic angle of the ordered pair in the resulting coordinates.
In these coordinates, \((\theta_0,\theta_\delta)=(0,\delta-\pi)\).
We use these coordinates for every subsequential limit \(V_t\) on \(t>0\).
Write \(I=[\delta-\pi,0]\) and \(w=\pi-\delta<\pi\).
By Lemmas~\ref{lem:end-phase-bounds} and~\ref{lem:forward-axis-splitting}, the angle \(\vartheta(P'\oplus\R e_X)\) lies in \(I\) on the approximate tangent lines \(P'\) of \(\Sigma_t\). By
Corollary~\ref{lem:forward-graphical-ends}, the support of \(\Sigma_1\) has four
ends that are graphs over rays. Lemma~\ref{lem:forward-axis-splitting} gives
\(\Sigma_t\rightharpoonup|\R|+|e^{i\delta}\R|\) as \(t\downarrow0\) and \(\partial
S_t=0\) for \(t>0\).

\begin{proposition}\label{prop:graded-four-ray-pairing}
In the coordinates above, with \((\theta_0,\theta_\delta)=(0,\delta-\pi)\),
every time-one transverse limit is \(\Sigma=|E_\delta|\).
Its support consists of exactly two disjoint complete, smooth, embedded,
boundaryless, nonstraight curves. Its density is strictly less than
two at every point, and every spatial tangent cone is a
multiplicity-one line. As \(t\downarrow0\), the currents \(S_t\) converge to
\[
 [\R]_{+1}+[e^{i\delta}\R]_{-e^{i\delta}},
\]
and the two curve components have the following pairs of oriented asymptotic rays:
\[
 e^{i\delta}\R_+\longrightarrow\R_+,
 \qquad
 -\R_+\longrightarrow-e^{i\delta}\R_+.
\]
The two asymptotic rays of each component meet at angle \(\delta\),
and the map \(z\mapsto-z\) exchanges the components.
\end{proposition}
\begin{proof}\label{pf:sec4:curve-regularity}
\label{pf:sec4:curve-ray-pairing}
Lemma~\ref{lem:forward-density-gap} gives the density bound.
Lemma~\ref{lem:low-dimensional-quotient-regularity} gives a smooth
complete expander with multiplicity-one spatial tangent cones.

We use the orientations of the two limiting lines to determine the
ray pairing. For every compactly supported smooth one-form \(\eta\),
Lemma~\ref{lem:forward-axis-splitting} gives
\[
 \lim_{t\downarrow0}S_t(\eta)
 =\int_{\R}\eta_z(1)\,\dd\mathcal H^1
  +\int_{e^{i\delta}\R}\eta_z(-e^{i\delta})
                                            \,\dd\mathcal H^1 .
\]
Here the orientations \(1\) and \(-e^{i\delta}\)
correspond to \(0\) and \(\delta-\pi\), respectively.
Set \(\theta_c=(\delta-\pi)/2\) and write
\(e^{-i\theta_c}z=x+iy\). The tangent phase
\(\theta\in[\delta-\pi,0]\) on each oriented component gives
\[
 \frac{\dd x}{\dd s}
 =\cos(\theta-\theta_c)\ge\sin(\delta/2)>0.
\]
Completeness therefore makes each component a graph
\(y=f(x)\) over \(x\in\R\), with one end in each direction of \(x\).
Corollary~\ref{lem:forward-graphical-ends} gives four graphs over rays
outside a compact set, so there are exactly two graph components. The incoming rays
\(I_1=e^{i\delta}\R_+\), \(I_2=-\R_+\) lie at \(x\to-\infty\)
with \(y\to+\infty\) and \(y\to-\infty\), respectively.
The outgoing rays \(O_1=\R_+\), \(O_2=-e^{i\delta}\R_+\) lie at
\(x\to+\infty\) with \(y\to+\infty\) and \(y\to-\infty\),
respectively. The two graphs are disjoint, so their vertical
order is constant and the pairing is
\begin{equation}\label{pf:sec4:curve-forced-pairing}
 I_1\longmapsto O_1,\qquad I_2\longmapsto O_2 .
\end{equation}

To compare the two graphs with \(E_\delta\), write the parametrization
\eqref{eq:model-expander} for \(m=1\) as
\[
 E_\delta
 =\{\,\pm\sqrt2\lambda_1(q)e^{i\phi_1(q)}:q\in\R\,\}.
\]
By Proposition~\ref{prop:jlt-model},
\[
 \theta_a'=-b_a<0,\qquad
 \theta_a(-\infty)=0,\qquad \theta_a(+\infty)=\delta-\pi.
\]
Orient the \(+\) branch by \(-\partial_q\) and the \(-\) branch by
\(\partial_q\), so both oriented phases are \(\theta_a\in I\).
Each branch satisfies \(\dd x/\dd s\ge\sin(\delta/2)\) and is a
graph over \(\R\) by completeness. The limits
\(\phi_1(-\infty)=0\) and \(\phi_1(+\infty)=\delta\)
give the ray pairs in \eqref{pf:sec4:curve-forced-pairing}.

For a point \(z\) on a graph of either \(\Sigma\) or \(E_\delta\)
over the ray \(\R_+v_e\), set \(h_e=z-\langle z,v_e\rangle v_e\).
For \(\Sigma\), \(|h_e|\to0\) by \eqref{eq:forward-end-decay}.
For \(E_\delta\), Proposition~\ref{prop:transverse-model} gives
\[
 |h_e|=\sqrt2\lambda_1(q)\bigl|\sin(\phi_1(q)-\phi_1(\pm\infty))\bigr|
 \longrightarrow0\qquad(q\to\pm\infty).
\]
Write \(c_e+id_e=e^{-i\theta_c}v_e\), so
\(|c_e|=\sin(\delta/2)>0\). In the rotated coordinates,
\[
 y-\frac{d_e}{c_e}x
 =\operatorname{Im}(e^{-i\theta_c}h_e)
  -\frac{d_e}{c_e}\operatorname{Re}(e^{-i\theta_c}h_e)
 \longrightarrow0.
\]
Thus if \(y=f(x)\) is the graph of a component of \(\operatorname{spt}\Sigma\) and
\(y=g(x)\) is the graph of the component of \(E_\delta\) with the same two
asymptotic rays, then \(f(x)-g(x)\to0\) as \(x\to\pm\infty\).

For either graph \(y=u(x)\), the expander equation gives
\[
 \frac{u''}{(1+(u')^2)^{3/2}}
 =\frac{u-xu'}{2\sqrt{1+(u')^2}},\qquad
 u''=\tfrac12(1+(u')^2)(u-xu').
\]
If \(f-g>0\) somewhere, the preceding limit gives a positive maximum. At that point \(f'=g'\) and
\[
 (f-g)''=\tfrac12(1+(f')^2)(f-g)>0,
\]
contradicting maximality. Exchanging \(f\) and \(g\) gives \(f=g\).
Thus \(\Sigma=|E_\delta|\). The asymptotic rays of each explicit
branch meet at angle \(\delta\), and \(z\mapsto-z\) exchanges the
branches.
\end{proof}

\begin{proof}[Proof of Theorem~\ref{thm:forward-identification}]
Since \(0<S<\pi\), the Lagrangian angles of \(P_0\) and
\(P_\delta\) are distinct modulo \(\pi\).
Given \(\rho_i\to\infty\), pass to a subsequence along which
\(|L_t^{\rho_i}|\rightharpoonup V_t\) for \(t>0\) by
Proposition~\ref{prop:weak-forward-limit}.
By Lemma~\ref{lem:forward-axis-splitting}, \(V_t=\Sigma_t\times|\R_X|\). It is nonstatic by
Proposition~\ref{prop:forward-nonstatic}.
For \(m\ge3\), uniform continuity of \(|H_L|\) allows us to apply
Proposition~\ref{prop:embedded-transverse-approximation}, and
Proposition~\ref{prop:high-dimensional-forward-identification}
gives \(\Sigma=|E_\delta|\). For \(m=2\),
Proposition~\ref{prop:two-dimensional-forward-identification}
gives \(\Sigma=|E_\delta|\).
In both cases \(\theta_\delta=S-\pi\). Lemma~\ref{lem:end-phase-bounds}
then gives
\(\inf_L\theta=S-\pi\), \(\sup_L\theta=0\), and
\(\operatorname{osc}_L\theta=\pi-S\).

For \(m=1\), if \(\theta_\delta=\delta-\pi\),
Proposition~\ref{prop:graded-four-ray-pairing} gives
\(\Sigma=|E_\delta|\) in the original coordinates.
If \(\theta_\delta=\delta\), Section~\ref{subsec:one-dimensional-quotient}
applies \(U_\delta^{-1}\) and interchanges the plane labels. The ordered
angle becomes \(\pi-\delta\) and the phases become \((0,-\delta)\).
Proposition~\ref{prop:graded-four-ray-pairing} gives
\(\widetilde\Sigma=|E_{\pi-\delta}|\). Undoing the rotation gives
\(\Sigma=|e^{i\delta}E_{\pi-\delta}|\).
By Lemma~\ref{lem:end-phase-bounds} the oscillations
are \(0-(\delta-\pi)=\pi-\delta\) and \(\delta-0=\delta\),
respectively.

Thus \(V_t\) is independent of the choice of subsequence. By
Lemma~\ref{lem:forward-local-smooth}, \(L_t^{\rho_i}\) converges locally
smoothly with multiplicity one near the support of \(V_t\) for \(t>0\). For each compact subset of
\(\C^n\times(0,\infty)\) disjoint from the limiting track, the tracks
of the rescaled flows are eventually disjoint from that subset.
If either assertion failed as \(\rho\to\infty\), it would fail along
a sequence \(\rho_i\to\infty\) on a fixed compact set. For failure of smooth
convergence, fix a compact graph domain \(K\), an integer \(k\), and
\(\varepsilon>0\) for which the difference of the graph functions has \(C^k(K)\)
norm at least \(\varepsilon\). In each case the convergent
subsequence just constructed gives a contradiction.
\end{proof}

\subsection{The special Lagrangian case}

If \(\theta_0=\theta_\delta\), Lemma~\ref{lem:end-phase-bounds} gives
\(\theta\equiv0\). Thus \(L\) is special Lagrangian.

\begin{proposition}\label{prop:stationary-transverse-classification}
Suppose \(\theta_0=\theta_\delta\). Then \(m\ge2\), \(L_t=L\),
\(S\in\{\pi,(m-1)\pi\}\), and
\[
 L=N\times\R_X .
\]
The factor \(N\subset\C^m\) is a translate of a member of the following
families, with \(r>0\):
\[
 \begin{array}{ll}
 S=\pi: & r\Lawlor_\delta,\\
 S=(m-1)\pi: & r\,U_\delta^z\Lawlor_{\delta^\vee}.
 \end{array}
\]
For \(m=2\), both families occur and are distinct up to translation
and positive dilation.
\end{proposition}

\begin{proof}
Lemma~\ref{lem:end-phase-bounds} gives \(\theta\equiv0\), since
\(\theta_0=\theta_\delta=0\) in the chosen normalization.
Hence \(Y=-\theta=0\) and \(e_X^\perp=H=J\nabla\theta=0\).
The tangent vector field
\(e_X\) has unit length, so completeness of \(L\) gives its integral
curves for all real times. They are the ambient straight lines in
direction \(e_X\). Intersecting with \(X=0\) now gives the displayed
product, with \(N\) complete, properly embedded, and connected.
The restriction of \(\lambda_0\) to the section is \(\lambda_{0,z}\).
Thus if \(\dd f=\lambda_0|_L\), then
\(\dd(f|_N)=\lambda_{0,z}|_N\).
For a positive orthonormal frame \((v_1,\ldots,v_m)\) of \(N\),
\(\Omega_z(v_1,\ldots,v_m)=\Omega(v_1,\ldots,v_m,e_X)=1\). Thus \(N\) is special
Lagrangian of angle zero.
The Lagrangian angles of \(P_0\) and \(P_\delta\) are \(0\) and \(S\)
modulo \(\pi\), so \(\theta_0=\theta_\delta\) implies \(S\in\pi\mathbb Z\).
As \(0<S<m\pi\), this implies \(m\ge2\).

Take \(\psi\in C_c(\C^m\times\operatorname{Gr}(m,2m))\) and extend
\(\widetilde\psi(z,P'\oplus\R e_X)=\psi(z,P')\) continuously in the
plane variable. Choose \(\chi\in C_c^\infty(\R)\) with integral one
and \(\zeta\in C_c^\infty(\R)\) equal to one near zero. The product
identity gives
\[
 |\rho^{-1}L|\bigl(\widetilde\psi\,\chi(X)\zeta(Y)\bigr)
 =|\rho^{-1}N|(\psi).
\]
Applying \eqref{eq:class-assumptions} to this test gives
\(|\rho^{-1}N|\rightharpoonup |Q_0|+|Q_\delta|\).

Put \(\Omega_z=\dd z_1\wedge\cdots\wedge\dd z_m\). For \(m\ge3\),
orient \(N\) and the limiting planes by the common phase-zero
calibration \(\operatorname{Re}\Omega_z\). The calibrated unit
\(m\)-vector \(\xi(P)\) depends continuously on the unoriented plane
\(P\) on the set of planes admitting a unit orientation \(\xi(P)\) with
\(\operatorname{Re}\Omega_z(\xi(P))=1\). For each compactly supported smooth
\(m\)-form \(\alpha\), testing varifold convergence with
\((z,P)\mapsto\alpha_z(\xi(P))\) on this locus gives local current
convergence
\[
 [\rho^{-1}N]\rightharpoonup[Q_0]+[Q_\delta].
\]
Thus \([N]\) is a boundaryless multiplicity-one special Lagrangian
integral current with tangent cone at infinity \([Q_0]+[Q_\delta]\).
The planes are transverse since \(0<\delta_j<\pi\) for all \(j\).
By \cite[Section 5.3, Lemma 46]{lisz}, after a translation the ends
are normal graphs \(x+v_e(x)\) over the exteriors of balls in the
two planes, and for \(2-m<\sigma<0\)
\[
 |D^k v_e(x)|=O(|x|^{\sigma-k-1})\qquad(k\ge0).
\]
This is the asymptotically conical rate \(\sigma<0\) in
\cite[Definition 2.9]{ijo}. Translation preserves exactness since
\(\tau_b^*\lambda_{0,z}-\lambda_{0,z}=\tfrac12\dd\langle Jb,z\rangle\).
For this closed, embedded, exact special Lagrangian,
\cite[Theorem 4.1]{ijo} excludes \(S=k\pi\) for \(1<k<m-1\).
The same theorem and the Lawlor neck formulas of \cite[Example 3.9]{ijo}
identify \(N\) up to translation with \(r\Lawlor_\delta\) if \(S=\pi\)
and with \(r\,U_\delta^z\Lawlor_{\delta^\vee}\) if \(S=(m-1)\pi\),
for some \(r>0\).

For \(m=2\), we have \(S=\pi\). We write \(N\) as a graph over
each \(Q_e\) outside a ball in order to apply the complex-analytic
classification. Let
\(\mathcal A=\{x:3/4<|x|<5/2\}\) in each limiting plane. Apply Allard
regularity to \(R^{-1}N\) in finitely many balls covering
\(\overline{\mathcal A}\) and disjoint from the other plane. The
varifolds are stationary and converge with multiplicity one in those
balls. For all sufficiently large \(R\), the smaller graph charts
cover \(\overline{\mathcal A}\) in the base and give a single normal
graph \(x+ih_{e,R}(x)\) on \(\mathcal A\), with \(h_{e,R}\to0\) in
\(C^1\). At a common base point, the graph points in overlapping charts lie on the
same local graph once their normal displacements are small, so they agree. Every
point of \(R^{-1}N\) with \(1\le|z|\le2\) lies on one of these two graphs for
large \(R\).
An additional sequence would have a limit outside these charts and
away from the two planes, in contradiction with the lower mass bound
from stationary monotonicity in a ball about that limit.

If \(x\in R\mathcal A\cap R'\mathcal A\), then
\(3/10<R'/R<10/3\). After division by \(R\), the two points of
\(N\) have the same base \(x/R\) and normal graph values
\[
 h_{e,R}(x/R),\qquad (R'/R)h_{e,R'}(x/R').
\]
Both values tend uniformly to zero as the radii tend to infinity,
so the two points lie in the same single-sheeted chart and agree.
Thus the dyadic annuli glue to a graph \(x+ih_e(x)\) on the entire
exterior of each plane, and these two graphs contain all of \(N\) for sufficiently large \(|z|\).
In these coordinates \(h_{e,R}(x)=R^{-1}h_e(Rx)\), so
\(h_e=o(|x|)\) and \(Dh_e=o(1)\).

In the complex coordinates
\(x_1+ix_2,y_1-iy_2\), the K\"ahler form is
\(\operatorname{Re}\Omega_z\) and the holomorphic symplectic form is
\(\Upsilon=\omega_z-i\operatorname{Im}\Omega_z\). The form \(\operatorname{Re}\Omega_z\)
calibrates \(N,Q_0,Q_\delta\) at phase zero, so all three are complex
curves in this structure. On either end, choose a complex coordinate
\(w\) on the base line and use its orthogonal normal complex line.
The orthogonal projection restricts to a
biholomorphism onto \(\{|w|>R\}\) by the graph construction.
Thus the normal graph function \(h(w)\) is holomorphic, with
\(h(w)=o(|w|)\). At \(t=1/w=0\), the function \(t h(1/t)\)
has a removable singularity with value zero, so \(h(1/t)\)
extends holomorphically as well. Adjoining \(t=0\) to each end
gives a connected compact Riemann surface \(\overline N\).

Choose complex linear coordinates \((u,v)\) along \(Q_0,Q_\delta\)
with \(\Upsilon=\dd u\wedge\dd v\). At the two added points,
the linear coordinate change from the respective normal graphs gives
\[
 \begin{array}{ll}
 Q_0      & u=\kappa_0/t+O(1),\quad v=b+O(t),\\
 Q_\delta & v=\kappa_\delta/t+O(1),\quad u=a+O(t),
 \end{array}
 \qquad \kappa_0\kappa_\delta\ne0.
\]
Here \(t\) is the reciprocal base coordinate on the indicated end.
The product \((u-a)(v-b)\) has removable singularities at both
points, so it is constant on \(\overline N\).
\[
 (u-a)(v-b)=c\quad\hbox{on }N.
\]
If \(c=0\), then the product of the holomorphic functions \(u-a\) and
\(v-b\) vanishes identically on the connected curve \(N\), so one
factor vanishes identically. This would put \(N\) in one affine complex
line, contradicting \(|R^{-1}N|\rightharpoonup |Q_0|+|Q_\delta|\).
Therefore \(c\ne0\). The inclusion into the connected smooth
curve \(\{(u-a)(v-b)=c\}\) is open by the inverse function theorem
and closed by properness of \(N\). Thus \(N=\{(u-a)(v-b)=c\}\).

The radial primitive of \(\omega_z\) is
\[
 \lambda_{\rm rad}=\tfrac12\operatorname{Re}(u\,\dd v-v\,\dd u),
 \qquad \dd\lambda_{\rm rad}=\omega_z.
\]
In the original ambient coordinates this is
\(\lambda_{0,z}=\tfrac12\iota_{\mathcal R}\omega_z\), where
\(\mathcal R\) is the radial vector field. Translations change
\(\lambda_{\rm rad}\) by an exact form. After centering the curve at
\((a,b)\), its equation is \(uv=c\).
Then \(v=c/u\), so
\[
 \lambda_{\rm rad}|_N
 =\operatorname{Re}\!\left(-c\frac{\dd u}{u}\right),
 \qquad
 \int_{|u|=1}\lambda_{\rm rad}
 =\operatorname{Re}(-2\pi i c)=2\pi\operatorname{Im}c.
\]
Exactness of \(N\) therefore gives \(c\in\R\setminus\{0\}\).

For \(m=2\), \(S=\pi\) implies
\(\delta^\vee=(\pi-\delta_1,\pi-\delta_2)=(\delta_2,\delta_1)\).
Corollary~\ref{cor:lawlor-neck} gives the exact special Lagrangians
\(\Lawlor_\delta\) and \(U_\delta^z\Lawlor_{\delta^\vee}\), with the same
two-plane cone. Applying the preceding classification to each gives
equations \((u-a)(v-b)=c\) with real nonzero \(c\).
Let \(P_{\rm swap}(z_1,z_2)=(z_2,z_1)\) and
\(T=U_\delta^zP_{\rm swap}\). Permuting the parameters in the
explicit Lawlor parametrization and using the normalized condition
\(\sum_j a_j=1\) gives
\[
 P_{\rm swap}\Lawlor_\delta=\Lawlor_{\delta^\vee},
 \qquad T\Lawlor_\delta=U_\delta^z\Lawlor_{\delta^\vee}.
\]
Since \(T(z_1,z_2)=(e^{i\delta_1}z_2,e^{i\delta_2}z_1)\),
\[
 TQ_0=Q_\delta,\qquad T^2=e^{iS}I=-I,\qquad TQ_\delta=Q_0 .
\]
Moreover, \(\det_{\C}T=(e^{iS})(-1)=1\), so \(T\in SU(2)\) preserves
\(\omega_z\) and \(\Omega_z\), hence the rotated complex structure and
\(\Upsilon\). Since \(T\) exchanges the two complex axes, it has the form
\[
 T(u,v)=(\alpha v,\beta u),\qquad -\alpha\beta=1.
\]
If the first family is given by \((u-a)(v-b)=c\), then its image
under \(T(u,v)=(\alpha v,\beta u)\) is
\[
 (u-\alpha b)(v-\beta a)=\alpha\beta c=-c.
\]
The two Lawlor neck families have constants \(c\) and \(-c\).
A translation changes \((a,b)\) but leaves \(c\) fixed, while a
positive dilation by \(r\) changes \(c\) to
\(r^2c\). As \(r>0\) varies, these families give all nonzero real
values of \(c\), and they are distinct up to translation and positive
dilation.
\end{proof}

\section{Asymptotic structure of translators}\label{sec:asymptotic}

We use the smooth convergence of \(L_t^\rho\) to
\(\sqrt t\,E_\delta\times\R_X\) for \(t>0\) to prove that
\(\Pi=(p,q):L\to D=\R^m\times(0,w)\) is proper, where \(w=\pi-S\),
and that \(L\) is the graph of an exact one-form over the complement
of a compact subset of \(D\). We then choose a translation in \(X\)
and a primitive on \(L\) so that the difference between the potentials
for this graph and the graph of \(\JLT_\delta\) tends to zero at infinity.

\begin{theorem}\label{thm:asymptotic-structure}
Let \(\delta\in(0,\pi)^m\), \(S=\sum_{j=1}^m\delta_j<\pi\), and
\(w=\pi-S\). Let \(L\in\mathcal T_\delta\) satisfy
\(\osc_L\theta=w\) and \((\theta_0,\theta_\delta)=(0,-w)\).
Use the normalization \(q=Y=-\theta\). Suppose that
\[
 L_t^\rho\longrightarrow\sqrt t\,E_\delta\times\R_X
 \qquad\text{as }\rho\to\infty
\]
locally smoothly with multiplicity one on \(\C^n\times(0,\infty)\).
Then there exists \(z_c\in\C^m\) such that, in the coordinates
\[
 p+iv=e^{-i\delta/2}(z-z_c),\qquad
 e^{-i\delta/2}=\operatorname{diag}(e^{-i\delta_1/2},\ldots,e^{-i\delta_m/2}),
\]
the projection \(\Pi=(p,q):L\to D=\R^m\times(0,w)\) is proper.
There is a compact set \(K\subset D\) such that \(\Pi\) restricts to
a diffeomorphism \(\Pi^{-1}(D\setminus K)\to D\setminus K\). In the cotangent
coordinates \((p,q;v,-X)\), \(\Pi^{-1}(D\setminus K)\) is the graph of an exact
one-form over \(D\setminus K\).

Let \(g\) be the function in \eqref{eq:model-strip-potential}, so that
\(\JLT_\delta\) is the graph of \(\dd g\) over \(D\) in these cotangent
coordinates. For a primitive \(\beta\) of \(\Lambda|_L\) in the centered
coordinates, set
\begin{equation}\label{eq:global-strip-primitive}
 U=\frac{p\cdot v-Xq-\beta}{2},\qquad
 \mathcal R=U-g\circ\Pi\quad\text{on }L.
\end{equation}
There are a translation \(X\mapsto X+a\) and a choice of primitive
\(\beta\) in the resulting coordinates such that
\begin{equation}\label{eq:asymptotic-relative-potential}
 \mathcal R\in C_0(L),
\end{equation}
where \(C_0(L)\) is the space of continuous functions on \(L\) vanishing
at infinity.
\end{theorem}

\subsection{Two graphs over subsets of
\texorpdfstring{\(P_0\) and \(P_\delta\)}{P0 and Pdelta}}

For sufficiently large \(X_0\), we write \(L\cap\{X>X_0\}\) as
the disjoint union of two graphs, one over each
\(Q_e\times(X_0,\infty)\), \(e\in\{0,w\}\), with \(Q_w=Q_\delta\).
We extend these graphs to larger domains and estimate \(\partial_Xq\)
at fixed \(p\).

Lemma~\ref{lem:end-phase-bounds} gives \(\inf_L q=0\) and
\(\sup_L q=w\). Since \(q=-\theta\),
Proposition~\ref{prop:translator-identities} gives \(\mathcal Dq=0\).
The strong maximum principle therefore gives \(0<q<w\).

Write \(P_e=Q_e\times\R_X\). The graph over
\(Q_e\times(X_0,\infty)\) with height tending to \(e\) is written as
\begin{equation}\label{eq:positive-wing-graph}
 F_e(p_e,X)=\bigl(p_e+h_e(p_e,X),\,
                   X+i(e+k_e(p_e,X))\bigr),
 \qquad p_e\in Q_e,\quad h_e(p_e,X)\in Q_e^\perp.
\end{equation}
Put \(f_e=|q-e|\) on \(L\), and write \(G_e=(h_e,k_e)\) for the
normal displacement on a graph of the form \eqref{eq:positive-wing-graph}.
Use the same notation for \(q\) and \(f_e\) pulled back by \(F_e\).
Then \(k_0=f_0\) and \(k_w=-f_w\), so bounds for \(D^kG_e\)
control both \(D^kh_e\) and \(D^kf_e\).

\begin{proposition}\label{prop:positive-wings}
For some \(X_0>0\), \(L\cap\{X>X_0\}\) is the disjoint
union of two normal graphs \(F_e\) as in \eqref{eq:positive-wing-graph},
one over each \(Q_e\times(X_0,\infty)\), \(e\in\{0,w\}\).
There are \(b_e\in Q_e^\perp\) and \(C<\infty\)
such that
\begin{equation}\label{eq:positive-wing-estimate}
 |h_e(p_e,X)-b_e|+|k_e(p_e,X)|+|H(F_e(p_e,X))|
 \le C e^{-X} \qquad(p_e\in Q_e,\ X>X_0).
\end{equation}
\end{proposition}
\begin{proof}\label{pf:sec5:positive-wings}
By Lemma~\ref{lem:negative-phase-sheets}, for some \(0<\eta<1/2\), the
intersections \(L_t^\rho\cap\{\theta_t^\rho\in I_e\}\), where \(I_e=\{s:|s+e|<\eta
w\}\), converge locally smoothly with multiplicity one to \(P_e\) at negative
times, including along \(\R_X\).

For any \(F_i=(z_i,X_i+iY_i)\in L\) with \(X_i\to+\infty\), put
\(\rho_i=\max\{|z_i|,\sqrt{X_i}\}\) and \(t_i=-X_i/\rho_i^2\).
Then
\[
 \rho_i^{-1}(F_i+\rho_i^2t_i e_X)=(z_i/\rho_i,iY_i/\rho_i)
       \in L_{t_i}^{\rho_i}.
\]
After taking a subsequence, these points and \(t_i\in[-1,0)\) converge.
If \(t_i\to t_*<0\), use this convergence on the intersections with
\(\{\theta_{t_i}^{\rho_i}\in I_e\}\). If
\(t_i\to0\), then \(|z_i|/\rho_i\to1\), and
Corollary~\ref{cor:backward-off-axis-smooth} gives single-sheeted
convergence off \(\R_X\). In either case, after passing to a
subsequence, the tangent planes converge to some \(P_e\) and \(\theta(F_i)\to-e\). Consequently,
\begin{equation}\label{eq:positive-wing-plane-convergence}
 \lim_{R\to\infty}\sup_{L\cap\{X\ge R\}}\min_e|\theta+e|=0,
 \qquad
 \lim_{R\to\infty}\sup_{\substack{F\in L,\ X(F)\ge R\\
                                   \theta(F)\in I_e}}
       \|\pi_{T_FL}-\pi_{P_e}\|=0.
\end{equation}
The rescaled graphs are defined over base balls of a fixed radius and have uniform
\(C^k\) bounds there. A rescaled graph function \(\bar u\) gives \(u(x)=\rho\bar
u(x/\rho)\) after undoing the dilation in translated base coordinates. Hence the
graph functions on \(L\) satisfy \(\|D^\ell u\|\le C_\ell\rho^{1-\ell}\) on unit
base balls
for every integer \(\ell\ge1\).

By \eqref{eq:positive-wing-plane-convergence}, choose \(X_0\) so
that all phases for \(X\ge X_0\) lie in compact
subintervals of the \(I_e\) and
\(\|\pi_{T_FL}-\pi_{P_e}\|\le1/2\) on \(L\cap\{X\ge X_0,\ \theta\in I_e\}\).
For fixed \(A\ge X_0\), set
\[
 S_{e,A}=\{F\in L:X(F)=A,\ \theta(F)\in I_e\}.
\]
The tangent-plane bound makes \(\pi_{Q_e}z:S_{e,A}\to Q_e\) a local
diffeomorphism. Along a sequence with \(|z|\to\infty\), rescaling by \(|z|\) at time \(-A/|z|^2\) gives
\(\operatorname{dist}(z,Q_e)=o(|z|)\), and hence
\[
 |\pi_{Q_e}z|^2=|z|^2-\operatorname{dist}(z,Q_e)^2
                 \ge |z|^2/2
\]
for large \(|z|\). Since \(Y\) is bounded and \(S_{e,A}\) is closed in
\(L\cap\{X=A\}\), properness of \(L\) now gives properness of
\(\pi_{Q_e}z:S_{e,A}\to Q_e\).
Choose \(p_*\in Q_e\setminus\{0\}\) and use
Corollary~\ref{cor:uniform-off-axis-graphs}
near \((p_*,0)\in P_e\). At time \(-A/\rho^2\) undoing the scaling and translation
at time \(-A/\rho^2\) gives a point in \(S_{e,A}\) with \(\pi_{Q_e}z=\rho p_*\);
its phase belongs to \(I_e\) by tangent-plane convergence. For any such
preimage \(F=(z,A+iY)\), the \(Q_e\) component of \(z\) is
\(\rho p_*\) and its normal component is \(o(|z|)\), so \(z/\rho\to p_*\).
Since \(Y\) is bounded, for all large \(\rho\) every preimage maps
into the fixed tube over \((p_*,0)\) in the same time slice.
The single graph in the tube shows that \(\rho p_*\) has exactly
one preimage under the projection. The number of preimages under a
proper local diffeomorphism is locally constant. Since \(Q_e\) is
connected, every point has exactly one preimage. The local inverses
of \((\pi_{Q_e}z,X)\) agree on overlaps and give the graphs
\(F_e\) in \eqref{eq:positive-wing-graph}, smooth in \((p_e,X)\).

For a tangent vector \(\xi=(u,DG_eu)\), if
\(\|\pi_{TL}-\pi_{P_e}\|\le\varepsilon<1\), then
\[
 |DG_eu|=|\pi_{P_e^\perp}\xi|
 \le\varepsilon\bigl(|u|^2+|DG_eu|^2\bigr)^{1/2},
 \qquad
 \|DG_e\|\le\frac{\varepsilon}{\sqrt{1-\varepsilon^2}}.
\]
Thus the slopes are uniformly bounded and
\(\sup_{p_e}|D_{p_e}G_e(p_e,X)|\to0\) as \(X\to+\infty\).
Write \(h_e=Jv_e\) with \(v_e\in Q_e\). The Lagrangian condition on
\(\partial_{p_j}F_e,\partial_XF_e\) gives
\(\partial_X(v_e)_j=\partial_{p_j}q\), hence
\(\partial_Xh_e=J D_{p_e}q\).

By Lemma~\ref{lem:end-phase-bounds}, \(-e\) is an endpoint of the range
of \(\theta\), so \(q-e\) has fixed sign on the graph \(F_e\). Thus
\(f_e=|q-e|\) satisfies \(\mathcal D f_e=0\). Proposition~\ref{prop:translator-identities} gives
\(\mathcal D X=1\) and \(|\nabla X|^2=1-|H_L|^2\), whence
\[
 \mathcal D(e^{-X})=-|H_L|^2e^{-X}.
\]
Along every sequence escaping to infinity on \(F_e\), \(f_e\to0\): use
\eqref{eq:positive-wing-plane-convergence} if \(X\to+\infty\). If \(X\) stays
bounded and \(|z|\to\infty\), use Corollary~\ref{cor:backward-off-axis-smooth} at
scales \(|z|\) and times \(-X/|z|^2\to0\).
With \(C=e^{X_0}\osc_L\theta\), the function \(f_e-Ce^{-X}\) is
nonpositive at \(X=X_0\), has nonpositive upper limit at infinity, and
\[
 \mathcal D(f_e-Ce^{-X})=C|H_L|^2e^{-X}\ge0.
\]
The maximum principle gives \(f_e\le Ce^{-X}\). Interior gradient
estimates for \(\mathcal D\theta=0\) on unit graph balls then give
\[
 |H_L(F_e(p_e,X))|=|\nabla\theta(F_e(p_e,X))|
 \le C\sup_{B_1(p_e,X)}|\theta\circ F_e+e|
 \le C'e^{-X},\qquad X\ge X_0+2.
\]
The uniform slope bound makes base and intrinsic gradients comparable.
Since \(k_e=q-e\) and \(\partial_Xh_e=J D_{p_e}q\), the same gradient
estimate gives \(|\partial_XG_e|\le Ce^{-X}\). Increase \(X_0\) by two
for these estimates. For \(T>X\),
\[
 \sup_{p_e}|G_e(p_e,T)-G_e(p_e,X)|
 \le C\int_X^T e^{-s}\,\dd s\le Ce^{-X}.
\]
Letting \(T\to\infty\) shows that
\(G_e^\infty(p_e)=\lim_{X\to\infty}G_e(p_e,X)\) exists uniformly and
\(|G_e^\infty-G_e(p_e,X)|\le Ce^{-X}\). For any \(p_e,p'_e\in Q_e\),
\[
 |G_e^\infty(p_e)-G_e^\infty(p'_e)|
 \le 2Ce^{-X}+|p_e-p'_e|\sup_{Q_e}|D_{p_e}G_e(\cdot,X)|
 \longrightarrow0.
\]
So \(G_e^\infty\) is constant, and \(|k_e|\le Ce^{-X}\) makes it
\((b_e,0)\). This proves \eqref{eq:positive-wing-estimate}.
\end{proof}

Since \(Q_0\oplus Q_w=\C^m\), there are unique
\(u_0\in Q_0\) and \(u_w\in Q_w\) such that
\(u_0-u_w=b_w-b_0\). Their common affine point is
\(z_c=b_0+u_0=b_w+u_w\). Translating by \(-z_c\) sends the limiting
affine planes \(b_e+Q_e\) to \(Q_e\). The displacement in the
rescaled flows is \(-z_c/\rho\), so the blow-downs are unchanged.
From here on, \(z\) denotes the centered transverse coordinate,
so \(p+iv=e^{-i\delta/2}z\) and \(\Pi=(p,q)\) is the projection to \(D\).

\begin{lemma}\label{lem:wing-graph-continuation}
For some \(R<\infty\) and \(\eta>0\), each centered graph \(F_e\)
extends as a single normal graph over
\[
 \Omega_e
 =\{(p_e,X):X>X_0\}
   \cup\{(p_e,X):|p_e|>R,\ X>-\eta|p_e|^2\},
 \qquad e\in\{0,w\}.
\]
If \(F_i=(z_i,X_i+iY_i)\in L\) satisfies \(|z_i|\to\infty\) and
\(X_i/|z_i|^2\to0\), then for all large \(i\) it lies on one of these
graphs with base coordinate satisfying \(|p_{e_i,i}|/|z_i|\to1\).

For each \(M\ge0\) and each \(\varepsilon>0\), there is \(R_{M,\varepsilon}\)
such that every \(F=(z,X+iY)\in L\) satisfying
\[
 |z|>R_{M,\varepsilon},\qquad X\ge-M|z|
\]
lies on one of these graphs. If \(X\le X_0\), its graph base coordinate
satisfies
\[
 \left|\frac{|p_e|}{|z|}-1\right|<\varepsilon .
\]
\end{lemma}

\begin{proof}
Use coordinates translated by \(-z_c\), as described after
Proposition~\ref{prop:positive-wings},
so that \(b_e=0\). Fix \(e\in\{0,w\}\) and take the compact base set
\[
 A_e=\{(P,\xi):P\in Q_e,\ 1/2\le |P|\le2,\ |\xi|\le1\}
 \subset P_e .
\]
Corollary~\ref{cor:uniform-off-axis-graphs}
gives a tube of fixed normal radius \(r\) over a neighborhood of \(A_e\)
and a time window \(|t|\le2\eta\). In the tube \(L_t^\rho\) is one graph with
normal displacement less than \(r/2\) for all sufficiently large \(\rho\).
By the same corollary and the convergence for \(t>0\) assumed in
Theorem~\ref{thm:asymptotic-structure}, the graph functions converge
smoothly as \(\rho\to\infty\). The limit is \(P_e\) for \(t\le0\) and
the graph of \(\sqrt t\,E_\delta\times\R_X\) in the tube over \(A_e\)
for \(t>0\). Write
\[
 \bar F_{e,\rho}(P,\xi,t)
 =\bigl(P+\bar h_{e,\rho}(P,\xi,t),\,
        \xi+i(e/\rho+\bar k_{e,\rho}(P,\xi,t))\bigr),
 \qquad \bar h_{e,\rho}\in Q_e^\perp .
\]

Undoing the dilation and translation sends a point of this chart
to \(\rho\bar F_{e,\rho}(P,\xi,t)-\rho^2t e_X\) on \(L\).
Its base coordinates on \(L\) are \((\rho P,\rho\xi-\rho^2t)\).
For a given base point \((p_e,X)\), set \(\xi=0\),
\(t=-X/\rho^2\), and \(P=p_e/\rho\). At fixed \(\rho\), this gives
the smooth graph
\[
 F_{e,\rho}(p_e,X)
 =\rho\bar F_{e,\rho}(P,0,t)+X e_X
 =\bigl(p_e+\rho\bar h_{e,\rho}(P,0,t),\,
        X+i(e+\rho\bar k_{e,\rho}(P,0,t))\bigr)\in L
\]
on \(\rho/2<|p_e|<2\rho,\ |X|<\eta\rho^2\).
For \(|p_e|>R\) and \(|X|<\eta|p_e|^2\), set \(F_e(p_e,X)=F_{e,|p_e|}(p_e,X)\).

Near a base point \((p_e^*,X^*)\), keep \(\rho=|p_e^*|\) fixed.
Shrink the base neighborhood so it lies in the patch for this
fixed scale. At a nearby point \((p_e,X)\) set \(\rho'=|p_e|\). To compare
\(F_{e,\rho'}(p_e,X)\) and \(F_{e,\rho}(p_e,X)\), view both points in
\(L_{-X/\rho^2}^\rho\). For the first point this changes the scale from \(\rho'\)
to \(\rho\), multiplying its normal displacement by \(\rho'/\rho\). Its base
coordinates are \((p_e/\rho,0)\), and its displacement is at most
\((\rho'/\rho)r/2<r\) when the base neighborhood is small enough. Thus both points
belong to the same graph over \((p_e/\rho,0)\) at time \(-X/\rho^2\). Hence
\(F_{e,\rho'}=F_{e,\rho}\) there, so \(F_e\) is smooth.

Increase \(R\) so that \(X_0<\eta R^2\). On
\(X_0<X<\eta|p_e|^2\) the positive-\(X\) graph of
Proposition~\ref{prop:positive-wings} has displacement at most
\(Ce^{-X}\) by \eqref{eq:positive-wing-estimate}. At scale
\(\rho=|p_e|\) its rescaled displacement is at most
\(Ce^{-X}/\rho\), so it is in the same tube over \((p_e/\rho,0)\)
at time \(-X/\rho^2\). The two graph values therefore agree on this
overlap as well. The union of the two base domains is
\(\Omega_e\).

Take a sequence \(F_i=(z_i,X_i+iY_i)\in L\) with
\[
 r_i=|z_i|\to\infty,\qquad X_i\le X_0,\qquad X_i/r_i^2\to0 .
\]
At scale \(r_i\) and time \(-X_i/r_i^2\to0\), the points
\((z_i/r_i,iY_i/r_i)\) have a subsequential limit \((P_\infty,0)\)
with \(|P_\infty|=1\). By Corollary~\ref{cor:uniform-off-axis-graphs},
\(P_\infty\in Q_e\) for some \(e\in\{0,w\}\). The tangent planes converge to
\(Q_e\times\R_X\), and \(\theta\in[-w,0]\) gives \(q(F_i)\to e\). Put
\(p_{e,i}=\pi_{Q_e}z_i\) and
\(\ell_i=|p_{e,i}|\). Then \(\ell_i/r_i\to1\).
At scale \(\ell_i\), these points approach \((P_\infty,0)\in A_e\)
at time \(-X_i/\ell_i^2\to0\). Thus for large \(i\) they are in the
fixed tube over \((p_{e,i}/\ell_i,0)\), so the uniqueness of the graph point gives
\(F_i=F_e(p_{e,i},X_i)\). Near this base point we can keep the scale
\(\ell_i\) fixed. Differentiating in \(p_e\) with \(X\) fixed gives
\[
 D_{p_e}h_e(p_{e,i},X_i)
  =D_P\bar h_{e,\ell_i}(p_{e,i}/\ell_i,0,-X_i/\ell_i^2)\to0 .
\]
Any subsequence with \(X_i\le X_0\) has a further subsequence to which
the same argument applies. Thus for all sufficiently large indices
with \(X_i\le X_0\), \(F_i\) lies on one of the graphs \(F_{e_i}\)
and \(|p_{e_i,i}|/|z_i|\to1\) along those indices.
When \(X_i>X_0\), the points lie on the
positive-\(X\) graphs and the bounded displacement in
Proposition~\ref{prop:positive-wings} gives the same ratio. For fixed
\(M\), a sequence with \(-M|z_i|\le X_i\le X_0\) satisfies
\(X_i/|z_i|^2\to0\). This proves that the graph inclusion and
the projection estimate hold uniformly in that region.
\end{proof}

\begin{lemma}\label{lem:wing-transverse-localization}
Write \(d_{\rm par}(p_e,X)=\sqrt{|p_e|^2+X^2}+X\).
For some \(d_*,C>0\), the set \(\{d_{\rm par}\ge d_*\}\) is contained
in each graph domain \(\Omega_e\), and
\[
 0<f_e(p_e,X)\le C e^{-d_{\rm par}(p_e,X)/2}
 \qquad\text{on \(\Omega_e\)}.
\]

For every \(M\ge0\), there are \(r_M,C_M,c_M>0\) such that
\[
 \min\{q(F),w-q(F)\}+|\nabla_Lq(F)|
 \le C_M e^{-c_M|z(F)|}
\]
whenever \(F\in L\), \(|z(F)|>r_M\), and \(X(F)\ge-M|z(F)|\).

With Euclidean derivatives in \((p_e,X)\), for each \(M\ge0\) and
integer \(k\ge0\) there are \(C_{k,M},r_{k,M}\) such that
\[
 |D^kG_e(p_e,X)|\le C_{k,M}e^{-d_{\rm par}(p_e,X)/2},
 \qquad |p_e|>r_{k,M},\quad X\ge-M|p_e|,
\]
For each \(k\ge0\), there are \(X_k,C_k,c_k>0\) such that
\begin{equation}\label{eq:wing-double-exponential}
 |D^kG_e(p_e,X)|\le C_k\min\{e^{-X},e^{-c_k|p_e|}\},
 \qquad X\ge X_k,
\end{equation}
with constants depending on \(L\) and the fixed parameters in each
estimate.
\end{lemma}

\begin{proof}\label{pf:sec5:transverse-localization}
Write \(\ell=|p_e|\), \(r=|(p_e,X)|\), and \(d=d_{\rm par}\).
For \(d\ge d_*>0\) we have
\[
 X=\frac d2-\frac{\ell^2}{2d}\ge\frac{d_*}{2}-\frac{\ell^2}{2d_*}.
\]
Take \(R_{\rm graph}\) and \(\eta_{\rm graph}\) from
Lemma~\ref{lem:wing-graph-continuation}. Choose \(d_*\) so that
\(d_*/2-R_{\rm graph}^2/(2d_*)>X_0\) and
\(1/(2d_*)<\eta_{\rm graph}\). If \(\ell\le R_{\rm graph}\), the
display gives \(X>X_0\), and otherwise it gives
\(X>-\eta_{\rm graph}\ell^2\). Thus \(\{d\ge d_*\}\subset\Omega_e\).

In the base coordinates \(x=(p_e,X)\), write
\(A=(I+(DG_e)^{\mathsf T}DG_e)^{-1}\le I\)
for the inverse graph metric. Since \(\mathcal Dp_e=0\) and
\(\mathcal DX=1\), the drift Laplacian in these coordinates is
\(\mathscr L=A:D^2+\partial_X\). The function \(f_e=|q-e|\) is
\(\mathscr L\)-harmonic because it is affine in \(q\) on \(0<q<w\).
For \(d>0\),
\[
 D^2d=|x|^{-1}(I-x\otimes x/|x|^2)\ge0,\qquad |Dd|^2=2d_X.
\]
Together with \(0<A\le I\), this gives
\[
 \begin{aligned}
 e^{d/2}\mathscr L(e^{-d/2})
 &=\tfrac14 A[Dd,Dd]-\tfrac12 A:D^2d-\tfrac12d_X\le0,\\
 e^{X/2}\mathscr L(e^{-X/2})
 &=A^{XX}/4-1/2\le-1/4 .
 \end{aligned}
\]

On the boundary \(d=d_*\) of the comparison region \(\{d>d_*\}\),
take \(C=w e^{d_*/2}\), so \(f_e\le Ce^{-d/2}\) there. For
\(\varepsilon>0\), put \(u=f_e-Ce^{-d/2}-\varepsilon e^{-X/2}\).
Along sequences escaping to infinity, if \(X\to+\infty\) then
\(f_e\to0\) by \eqref{eq:positive-wing-estimate}. If \(X\) stays
bounded and \(\ell\to\infty\), the graph at scale \(\ell\) and
time \(-X/\ell^2\) converges smoothly to \(P_e\) by
Lemma~\ref{lem:wing-graph-continuation}, so \(\theta\in[-w,0]\) gives \(q\to e\).
If \(X\to-\infty\), we have \(u\le w-\varepsilon e^{-X/2}\to-\infty\).
Consequently \(\limsup u\le0\) at infinity. A positive maximum
would occur in the interior, where
\(\mathscr L u\ge\tfrac14\varepsilon e^{-X/2}>0\) excludes it.
Letting \(\varepsilon\downarrow0\) proves the phase bound on
\(\{d\ge d_*\}\). For points of \(\Omega_e\) with \(d\le d_*\),
the same bound follows from \(f_e\le w\).

Fix \(M\ge0\). For \(X\ge-M\ell\) and large \(\ell\), unit base
balls lie in the graph domain and have uniform ellipticity and
coefficient bounds by the charts in
Proposition~\ref{prop:positive-wings} and
Lemma~\ref{lem:wing-graph-continuation}. Since \(|Dd|\le2\),
interior estimates \cite[Theorem 6.2]{gilbargtrudinger}, iterated by
differentiating the equation, give
\[
 |D^k f_e|\le C_{k,M} e^{-d/2}\qquad(X\ge-M\ell)
\]
for every fixed \(k\) and large \(\ell\).
Integrate \(\partial_Xh_e=J D_{p_e}q\) from the proof of
Proposition~\ref{prop:positive-wings} along fixed \(p_e\). Since
\(h_e\to0\) as \(X\to+\infty\) and
\(d_X\ge\delta_M:=1-M/\sqrt{1+M^2}>0\) along each integration ray,
\[
 |h_e(p_e,X)|\le C_M\int_X^\infty e^{-d(p_e,s)/2}\,\dd s
            \le \frac{2C_M}{\delta_M}e^{-d(p_e,X)/2}.
\]
The coordinate \(h_e\) also satisfies \(\mathscr Lh_e=0\).
For \(X\ge-M\ell\) and large \(\ell\), the unit base ball lies in \(\{(p'_e,X'):
X'\ge-(M+1)|p'_e|\}\). Applying the same interior
estimates with the bound above gives \(|D^kh_e|\le C_{k,M}e^{-d/2}\).
Together the component estimates give the bound for \(D^kG_e\).

In the sector \(X\ge-M\ell\), \(d\ge(\sqrt{1+M^2}-M)\ell\).
Lemma~\ref{lem:wing-graph-continuation} covers every point with
\(|z|\) large and \(X\ge-M|z|\). There \(\ell\asymp|z|\),
by the projection ratio for \(X\le X_0\) and the bound on
\(h_e\) from Proposition~\ref{prop:positive-wings} for \(X>X_0\).
The estimates for \(X\ge-M|p_e|\), with \(M\) increased by a fixed factor, bound
\(f_e\) and \(|D f_e|\) by \(Ce^{-c_M|z|}\).
Since \(\min\{q,w-q\}\le f_e\) and \(A\le I\), these imply the
bound on \(\min\{q,w-q\}+|\nabla_Lq|\).
For \(X\ge0\) and large \(\ell\), the sector estimate with \(M=0\)
gives \eqref{eq:wing-double-exponential}, since \(d\ge\max\{2X,\ell\}\).
For bounded \(\ell\), apply the same interior estimates using
\eqref{eq:positive-wing-estimate} on the centered
graphs, increasing \(X_k\) and the constants as needed.
\end{proof}

We estimate \(DG_e\) and the inverse graph metric for large \(d_{\rm par}\).
These bounds give an estimate for \(\left.\partial_Xq\right|_p\), which
we use to prove that \(\Pi\circ F_e\) has full rank for large \(d_{\rm par}\).

\begin{lemma}\label{lem:wing-parabolic-derivatives}
Write \(x=(p_e,X)\), \(r=|x|\), \(d=d_{\rm par}(x)=r+X\), and let
\(A=(I+(DG_e)^{\mathsf T}DG_e)^{-1}\) be the inverse graph metric.
For some \(d_0,C>0\), on \(\{d\ge d_0\}\subset\Omega_e\) we have
\begin{equation}\label{eq:end-inverse-metric-decay}
 |DG_e|\le Ce^{-d/2},\qquad \|A-I\|\le Ce^{-d}.
\end{equation}
\end{lemma}

\begin{proof}
For \(d>0\), put \(s=\sqrt{r/d}\), \(k=sDd(x)\), and
\[
 \mathbf y=(P,b),\qquad x'=x+(sP,sb-s^2t),\qquad
 a=sb-s^2t,\qquad \Delta=d(x')-d.
\]
Then \(|k|^2=2\). Subtracting \(d^2-2Xd=|p_e|^2\) at the two
points gives
\[
 \Delta\left(1+\frac{\Delta-2a}{2r}\right)
   = k\cdot\mathbf y-t+\frac{|P|^2}{2d}.
\]
On any fixed parabolic cylinder in \((\mathbf y,t)\), the
\(2\)-Lipschitz bound for \(d\) gives \(|\Delta|+|a|=O(s+s^2)\).
Since \(s\ge1/\sqrt2\) and \(s^2/r=1/d\), the factor in
parentheses is \(1+O(d^{-1})\), so
\[
 d(x')-d(x)=k\cdot\mathbf y-t+O(d^{-1})
\]
uniformly on that cylinder. In particular, \(d(x')=d+O(1)\), so,
for sufficiently large \(d\), the entire cylinder maps into
\(\{d_{\rm par}\ge d_*\}\) from Lemma~\ref{lem:wing-transverse-localization}.

The coefficients \(A(x')\) are uniformly elliptic with uniform
parabolic H\"older bounds on each fixed cylinder. For \(X\) sufficiently
large relative to that cylinder, \(s\le1\), and all points of the
cylinder lie in the region \(X>X_0\) where the uniform graphical
estimates of Proposition~\ref{prop:positive-wings} apply. It remains to consider
centers with \(X\) bounded above.
Write \(\ell=|p_e|\). As \(d\to\infty\), \(d\le\ell+2\max\{X,0\}\)
gives \(\ell\to\infty\). Also,
\[
 \frac{\max\{-X,0\}}{\ell^2}\le \frac1{2d},\qquad
 \frac{s}{\ell}=\frac1{d\sqrt{2-d/r}}=O(d^{-1}),
\]
where the last bound uses \(d/r=1+X/r\le1+o(1)\).
Thus \(X/\ell^2\to0\). In the \(\ell\)-scale charts of
Lemma~\ref{lem:wing-graph-continuation}, the rescaled displacement
over \((P',B)\) at time \(T\) is
\(\ell^{-1}G_e(\ell P',\ell B-\ell^2T)\).
Its spatial derivative is \(DG_e(\ell P',\ell B-\ell^2T)\).
The inverse metric in these charts therefore has uniform
space-time derivative bounds on a fixed neighborhood of
\(\{|P'|=1,\ B=0,\ T=0\}\). The coefficients \(A(x')\) are obtained
from this metric at
\[
 \left(p_e/\ell+(s/\ell)P,\ (s/\ell)b,\ -X/\ell^2+(s/\ell)^2t\right).
\]
On the chosen cylinder these three coordinates remain in a fixed neighborhood of
\(\{|P'|=1,\ B=0,\ T=0\}\) for all large \(d\). The substitution has bounded
derivatives there, giving uniform parabolic H\"older bounds for \(A(x')\).

For \(v(\mathbf y,t)=f_e(x')\) we have \(D_{\mathbf y}^2v=s^2D^2f_e(x')\)
and \(v_t=-s^2\partial_X f_e(x')\). Thus \(\mathscr L f_e=0\) gives
\(v_t=A(x'):D_{\mathbf y}^2v\). By
Lemma~\ref{lem:wing-transverse-localization} and \(d(x')=d+O(1)\),
we have \(|v|\le Ce^{-d/2}\) on a fixed cylinder about the origin.
Interior parabolic estimates \cite[Chapter IV, \S10]{lsu} give
\[
 |D_{p_e}f_e(x)|\le Cs^{-1}e^{-d/2},\qquad
 |D^2_{p_e}f_e(x)|+|\partial_X f_e(x)|\le Cs^{-2}e^{-d/2}.
\]
Choose \(d_0\) large enough for these estimates. At fixed \(p_e\),
the ray toward \(X=+\infty\) remains in \(\{d\ge d_0\}\), since
\(\partial_Xd=d/r=s^{-2}>0\). By Proposition~\ref{prop:positive-wings}
and its proof, \(\partial_Xh_e=\pm J D_{p_e}f_e\) and
\(D_{p_e}h_e\to0\) as \(X\to+\infty\). Integrating the differentiated
identity gives
\[
 |D_{p_e}h_e(p_e,X)|
 \le C\int_X^\infty \partial_{X'}d(p_e,X')\,e^{-d(p_e,X')/2}\,
       \dd X'
 =2Ce^{-d(p_e,X)/2}.
\]
The first-derivative estimates for \(f_e\) control \(Dk_e\) and
\(\partial_Xh_e\), since \(s^{-1}\le\sqrt2\). This gives
\(|DG_e|\le Ce^{-d/2}\), and
\(A-I=-A(DG_e)^{\mathsf T}DG_e\) gives \(\|A-I\|\le Ce^{-d}\).
\end{proof}

\begin{proposition}\label{prop:end-axial-derivative}
Let \(r,d\) be as in Lemma~\ref{lem:wing-parabolic-derivatives} and
let \(p=\operatorname{Re}(e^{-i\delta/2}z)\) in the centered
coordinates fixed after Proposition~\ref{prop:positive-wings}.
For each \(e\in\{0,w\}\), as \(d\to\infty\) in \(\Omega_e\),
\begin{equation}\label{eq:wing-centered-axial-derivative}
 \left.\partial_X\log f_e\right|_p
   =-\frac{d}{2r}(1+o(1)),
 \qquad |D_{p_e}\log f_e|=O\!\left(\sqrt{d/r}\right).
\end{equation}
The map \((p_e,X)\mapsto(p,q)\) has full rank for all sufficiently
large \(d\).
\end{proposition}

\begin{proof}
We have \(\mathscr L f_e=0\) for
\(\mathscr L=A:D^2+\partial_X\). The identities \(|Dd|^2=2d/r\),
\(\Delta d=m/r\), and \(d_X=d/r\) give
\[
 (\Delta+\partial_X)\phi(d)=\frac{T\phi}{r},
 \qquad T\phi=2d\phi''+(m+d)\phi'.
\]
Fix \(K>m\) and set \(\phi_0(d)=d^{-m/2}e^{-d/2}\) and
\(\phi_1(d)=\phi_0(d)(1-K/d)\). Differentiation gives
\[
 \frac{T\phi_0}{\phi_0}=\frac{m}{d},\qquad
 \frac{T\phi_1}{\phi_0}=\frac{m-K}{d}-\frac{2K(m+2)}{d^2}.
\]
For \(j=0,1\), \(|\phi_j'|+|\phi_j''|\le C\phi_0\) at large \(d\).
Using \(\operatorname{tr}D^2d=m/r\), \(D^2d\ge0\), and
\eqref{eq:end-inverse-metric-decay}, we obtain
\[
 \big|(A-I):D^2(\phi_j(d))\big|
 \le C(d+m)e^{-d}\frac{\phi_0(d)}{r}.
\]
Choose \(d_0>2K\) sufficiently large that
\(\mathscr L\phi_1\le0\le\mathscr L\phi_0\) on \(\{d\ge d_0\}\)
and \(t_0=1/(2d_0)\) lies in the time interval of the graph charts
of Lemma~\ref{lem:wing-graph-continuation}.

There is a positive lower bound for \(f_e\) on \(d=d_0\).
On bounded \(|p_e|\) this follows from compactness and \(f_e>0\).
On the unbounded part, at scale \(\ell=|p_e|\) the rescaled
time is
\[
 -X/\ell^2=\frac{1}{2d_0}-\frac{d_0}{2\ell^2}.
\]
At points with \(d=d_0\) and \(P=p_e/\ell\), the rescaled graphs
near \((P,0)\in P_e\) converge smoothly to the graph of
\(\sqrt{t_0}\,E_\delta\times\R_X\) over a neighbourhood of \((P,0)\)
in \(P_e\).
The gradings belong to \([-w,0]\), where the angle modulo \(\pi\) has a unique
representative. Thus \(f_e\) converges uniformly
on \(|P|=1\) to \(|q_*(P)-e|\), where \(-q_*(P)\) is the phase
of the limiting graph at the point over \((P,0)\).
By continuity and \(0<q_*(P)<w\), this limit has a positive minimum.

Choose \(c_1,c_2>0\) so that \(c_1\phi_0\le f_e\le c_2\phi_1\)
on \(d=d_0\). For \(\varepsilon>0\), the functions
\[
 c_1\phi_0-f_e-\varepsilon e^{-X/2},
 \qquad f_e-c_2\phi_1-\varepsilon e^{-X/2}
\]
each satisfy \(\mathscr L U\ge\varepsilon e^{-X/2}/4>0\), where
\(U\) denotes either function. This follows from the estimate for
\(\mathscr L(e^{-X/2})\) in the proof of
Lemma~\ref{lem:wing-transverse-localization}. Both differences tend
to \(-\infty\) along escaping sequences with \(X\to-\infty\).
Along escaping sequences with \(X\) bounded below, \(d\to\infty\)
and \(f_e,\phi_0,\phi_1\to0\). Thus a positive supremum would be
attained in the interior. The maximum principle and
\(\varepsilon\downarrow0\) give
\begin{equation}\label{eq:end-phase-two-sided}
 c\,\phi_0(d)\le f_e\le C\,\phi_0(d)\qquad(d\ge d_0).
\end{equation}

Take \(x_i=(p_{e,i},X_i)\) with \(d_i=d(x_i)\to\infty\), and use
\(s_i=\sqrt{|x_i|/d_i}\), \(k_i=s_iDd(x_i)\), and \(x_i'\) from the
rescaling in the proof of Lemma~\ref{lem:wing-parabolic-derivatives}.
Passing to a subsequence, we may assume \(k_i\to k\). Then \(|k|^2=2\) and
\(\Delta_i=d(x_i')-d_i\to k\cdot\mathbf y-t\) locally uniformly.
The normalized function \(U_i(\mathbf y,t)=f_e(x_i')/f_e(x_i)\)
satisfies \((U_i)_t=A(x_i'):D_{\mathbf y}^2 U_i\) on each fixed
cylinder for all large \(i\). The same uniform coefficient bounds
hold, and \(A(x_i')\to I\) there by \eqref{eq:end-inverse-metric-decay}.

By \eqref{eq:end-phase-two-sided}, \(U_i\) lies between \(c/C\)
and \(C/c\) times the ratio
\[
 \frac{\phi_0(d_i+\Delta_i)}{\phi_0(d_i)}
   =(1+\Delta_i/d_i)^{-m/2}e^{-\Delta_i/2}
   \longrightarrow e^{-k\cdot\mathbf y/2+t/2}
\]
locally uniformly. In particular, \(U_i\) is locally uniformly bounded.
Interior parabolic estimates \cite[Chapter IV, \S10]{lsu}
give subsequential local convergence with the spatial derivatives
through order two and the time derivative. A limit \(U\) satisfies
\(U_t=\Delta_{\mathbf y}U\), \(U(0,0)=1\), and
\[
 \frac c C e^{-k\cdot\mathbf y/2+t/2}\le U(\mathbf y,t)
               \le\frac C c e^{-k\cdot\mathbf y/2+t/2}
 \qquad(\mathbf y\in\R^{m+1},\ t\in\R).
\]
Set \(V=e^{k\cdot\mathbf y/2-t/2}U\). Since \(|k|^2=2\),
\(V_t=\Delta V-k\cdot D_{\mathbf y}V\), so
\(V(\mathbf y+kt,t)\) is a bounded entire heat solution.
Its gradient at any point is bounded by \(C/R\) times its supremum
on a backward cylinder of radius \(R\). Letting \(R\to\infty\) shows that
\(V(\mathbf y+kt,t)\) has zero spatial gradient. Its time derivative is then zero
by the heat equation.
Thus \(U=e^{-k\cdot\mathbf y/2+t/2}\).

At \((\mathbf y,t)=(0,0)\) the time and transverse derivatives give
\[
 -s_i^2\left.\partial_X\log f_e\right|_{p_e}(x_i)\longrightarrow\tfrac12,
 \qquad |D_{p_e}\log f_e(x_i)|=O(s_i^{-1}).
\]
The argument applies to a subsequence of every sequence with
\(d_i\to\infty\), so these estimates hold as \(d\to\infty\).

Let \(C_e:Q_e\to\R^m\) and \(S_e:Q_e^\perp\to\R^m\) be the
restrictions of \(z\mapsto\operatorname{Re}(e^{-i\delta/2}z)\).
For the graph parametrized by \(F_e\), we have \(z=p_e+h_e(p_e,X)\) and
\[
 p=C_ep_e+S_eh_e(p_e,X).
\]
In the standard
orthonormal bases of \(Q_0\) and \(Q_w\), \(C_e\) is diagonal with
entries \(\cos(\delta_j/2)>0\). Thus \eqref{eq:end-inverse-metric-decay}
implies that
\((D_{p_e}p)^{-1}\) is uniformly bounded for large \(d\).
Since \(\partial_Xh_e=J D_{p_e}q\),
\[
 \begin{aligned}
 \left.\partial_X\log f_e\right|_p-\left.\partial_X\log f_e\right|_{p_e}
    &=-D_{p_e}\log f_e\,(D_{p_e}p)^{-1}S_e\partial_Xh_e\\
    &=O\!\left(\frac{|D_{p_e}f_e|^2}{f_e}\right)=O(f_e d/r)=o(d/r).
 \end{aligned}
\]
This proves \eqref{eq:wing-centered-axial-derivative}. Since
\(q=e\pm f_e\), \(\left.\partial_Xq\right|_p\ne0\) for large \(d\).
The determinant of \(D_{(p_e,X)}(p,q)\) is
\(\det(D_{p_e}p)\left.\partial_Xq\right|_p\), so it is nonzero.
\end{proof}

\subsection{The graph over \texorpdfstring{\(D\setminus K\)}{D minus K}}

We compute \(\dd U\) in the cotangent coordinates \((p,q;v,-X)\) and
prove that \(\Pi\) is proper. We then find a compact \(K\subset D\) such that
each fiber over \(D\setminus K\) consists of one regular point.

Let \(z_{\mathrm{orig}}\) denote the transverse coordinate before
the translation \(z=z_{\mathrm{orig}}-z_c\). Write
\(\Lambda_{\mathrm{orig}}\) and \(\Lambda_{\mathrm c}\) for twice the
radial Liouville forms in the original and centered coordinates.
For \(\tau_{-z_c}(z_{\mathrm{orig}},X+iY)=(z_{\mathrm{orig}}-z_c,X+iY)\),
the radial formula gives
\[
 \tau_{-z_c}^*\Lambda_{\mathrm c}
   =\Lambda_{\mathrm{orig}}-\dd\langle Jz_c,z_{\mathrm{orig}}\rangle.
\]
Thus a primitive \(\beta_{\mathrm{orig}}\) of \(\Lambda_{\mathrm{orig}}\)
on the original \(L\) induces the centered primitive
\[
 \beta_{\mathrm c}\circ\tau_{-z_c}
 =\beta_{\mathrm{orig}}-\langle Jz_c,z_{\mathrm{orig}}\rangle.
\]
In the centered coordinates write \(\Lambda=\Lambda_{\mathrm c}\)
and \(\beta=\beta_{\mathrm c}\).

\begin{lemma}\label{def:strip-coordinates}
In the centered cotangent coordinates \((p,q;v,-X)\), set
\[
 \lambda_{\mathrm{cot}}=-v\cdot\dd p+X\,\dd q.
\]
Then \(\omega=\dd\lambda_{\mathrm{cot}}\), and \(U\) in
\eqref{eq:global-strip-primitive} satisfies
\(\dd U=-\lambda_{\mathrm{cot}}|_L\) for every primitive \(\beta\)
of \(\Lambda|_L\). Under the parametrization \(b\mapsto(b,\dd u_b)\)
of a graph over an open subset of \(D\), \(\lambda_{\mathrm{cot}}\)
pulls back to \(-\dd u\).
\end{lemma}
\begin{proof}
\label{pf:sec5:global-coordinates}
The coordinates \((p,q)+i(v,-X)\) are unitary after centering, so
\[
 \omega=\sum_j\dd p_j\wedge\dd v_j+\dd X\wedge\dd q
       =\dd\lambda_{\mathrm{cot}},\qquad
 2\lambda_0=p\cdot\dd v-v\cdot\dd p+X\,\dd q-q\,\dd X.
\]
Subtracting the cotangent form gives
\[
 \lambda_0-\lambda_{\mathrm{cot}}
 =\tfrac12\bigl(p\cdot\dd v+v\cdot\dd p-X\,\dd q-q\,\dd X\bigr)
 =\tfrac12\dd(p\cdot v-Xq).
\]
On \(L\) we have \(\lambda_0|_L=\dd\beta/2\), hence
\(\lambda_{\mathrm{cot}}|_L=\tfrac12\dd(\beta-p\cdot v+Xq)=-\dd U\).
On \(\operatorname{graph}(\dd u)\) the fibre coordinates are
\((v,-X)=(u_p,u_q)\), so \(\lambda_{\mathrm{cot}}|_{\operatorname{graph}(\dd u)}
=-u_p\cdot\dd p-u_q\,\dd q=-\dd u\).
\end{proof}

By \eqref{eq:model-strip-potential}, \(g_p(p,q)=B(q)p\).
The following rescaling will be used to prove
Lemma~\ref{lem:strip-far-field-bounds} and to bound the critical set of \(\Pi\).
Write \(X^-=\max\{-X,0\}\) and \(X^+=\max\{X,0\}\). If
\(F_i=(z_i,X_i+iY_i)\in L\) escapes every ambient compact set with
\(X_i\le A\) for some \(A>0\), set
\[
 \rho_i=\max\{|z_i|,\sqrt{X_i^-}\},\qquad
 t_i=-X_i/\rho_i^2,\qquad
 Z_i=\rho_i^{-1}(z_i,iY_i)\in L_{t_i}^{\rho_i}.
\]
Since \(Y_i\) is bounded, \(\rho_i\to\infty\) and
\(t_i\in[-A/\rho_i^2,1]\). Pass to a subsequence so that
\((Z_i,t_i)\to((z_*,0),t_*)\), with \(t_*\in[0,1]\).
If \(t_*=0\), then \(\rho_i=|z_i|\) eventually and \(|z_*|=1\).
Lemma~\ref{lem:forward-local-smooth} gives \(z_*\in Q_e\) and its limiting angle is \(-q_*=-e\) for one \(e\in\{0,w\}\).
If \(t_*>0\), the smooth convergence assumed in
Theorem~\ref{thm:asymptotic-structure} gives
\(z_*\in\sqrt{t_*}E_\delta\) with phase \(-q_*\). Write
\(y(q)\) for the inverse of \(q=-\theta_a(y)\).
By \eqref{eq:model-expander},
\[
 |z_*|^2=2t_*\sum_j\lambda_j(y(q_*))^2\xi_j^2
       \ge2t_*\min_j a_j^{-1}>0,\qquad \xi\in S^{m-1}.
\]
Let \((p_*,v_*)\) be the centered coordinates of \(z_*\).
The formula \eqref{eq:model-expander} for \(t_*>0\) and the endpoint
values of \(B\) for \(t_*=0\) give \(v_*=B(q_*)p_*\) and
\(|p_*|\ge c_*|z_*|>0\), where
\(c_*=\min_j\cos(\delta_j/2)\). Smooth convergence of the tangent planes gives \(q(F_i)\to q_*\), since \(\theta(F_i)=-q(F_i)\in[-w,0]\).

\begin{lemma}
\label{lem:strip-far-field-bounds}
\[
 \lim_{R\to\infty}
 \sup_{\substack{x\in L\\|p(x)|\ge R}}
 \frac{|v(x)-B(q(x))p(x)|}{|p(x)|}=0.
\]
For each fixed \(r_0<\infty\), the function \(|v|+X^-\) is bounded
on \(L\cap\{|p|\le r_0\}\).
There is also a constant \(C\) for which
\[
 X^+\le C+\log^+\!\frac1{\min\{q,w-q\}}=:K_X(q),
 \qquad K_X\in L^1(0,w).
\]
\end{lemma}
\begin{proof}\label{pf:sec5:strip-far-field-bounds}
Choose \(A>0\) so that \eqref{eq:wing-double-exponential}
with \(k=0\) applies for \(X\ge A\) and both \(e=0,w\). On \(Q_e\),
\(|p|\ge c_*|z|\) and \(v=B(e)p\). For \(X\ge A\), write
\(z=p_e+h_e\). The displacement is bounded, so
\(|p|\asymp|p_e|\) for large \(|p|\), and
\[
 |v-B(q)p|\le C|h_e|+\|B(q)-B(e)\|\,|p|.
\]
The decay of \(h_e,q-e\) and continuity of \(B\) give \(o(|p|)\)
uniformly for \(X\ge A\). Bounded displacement also gives
\(|v|\le C(1+|p|)\) there, and \(X^-=0\).

For an escaping sequence \(F_i\) with \(X_i\le A\), use the
subsequential limits of \(Z_i\) and \(q(F_i)\) above. By linearity
of \(p,v\) in \(z\) and continuity of \(B\),
\[
 \frac{p(F_i)}{\rho_i}\to p_*\ne0,\qquad
 \frac{v(F_i)-B(q(F_i))p(F_i)}{\rho_i}\to0.
\]
Dividing the second expression by \(|p(F_i)|/\rho_i\to |p_*|>0\)
proves the asserted limit of \(|v-B(q)p|/|p|\), since every sequence with
\(|p|\to\infty\) and \(X\le A\) admits such a subsequence.
The first limit also excludes escape with bounded \(|p|\).
If \(|v|+X^-\) were unbounded on a set with bounded \(|p|\), an escaping
sequence would result, contradicting that exclusion. Finally,
\eqref{eq:positive-wing-estimate} gives
\(\min\{q,w-q\}\le C_0e^{-X}\) for \(X\ge A\), hence the stated
logarithmic height bound. Increase \(C\) to cover \(X\le A\).
Its integrability follows from
\(\int_0^\epsilon\log(1/t)\,\dd t
=\epsilon(1+\log(1/\epsilon))\).
\end{proof}

\begin{samepage}
\begin{lemma}\label{lem:strip-proper-projection}
The map \(\Pi:L\to D\) is proper.
\end{lemma}
\begin{proof}
For compact \(C\subset D\), choose \(R<\infty\) and
\(\epsilon\in(0,w/2)\) such that
\(C\subset\{|p|\le R,\ \epsilon\le q\le w-\epsilon\}\).
Lemma~\ref{lem:strip-far-field-bounds} bounds \(|v|+X^-\) and
\(X^+\) on \(\Pi^{-1}(C)\), so all ambient coordinates are bounded.
Since the embedding of \(L\) is proper and \(\Pi^{-1}(C)\) is closed,
this preimage is compact.
\end{proof}
\end{samepage}

\begin{proposition}\label{prop:strip-projection}\label{cor:strip-exterior-graph}
The proper map \(\Pi:L\to D\) has a compact critical set and
satisfies \(|\deg\Pi|=1\). There are \(r_{\mathrm c}<\infty\) and
\(0<\epsilon<w/2\) such that, for
\[
 K=\{(p,q):|p|\le r_{\mathrm c},\ \epsilon\le q\le w-\epsilon\},
\]
the restriction \(\Pi:\Pi^{-1}(D\setminus K)\to D\setminus K\)
is a diffeomorphism.
\end{proposition}
\begin{proof}\label{pf:sec5:strip-projection}
For \(\rho>0\), set
\[
 \mathcal C_\rho=\{(x,t):x\in L_t^\rho,\ X(x)=0\},
 \qquad \Psi_\rho(x,t)=(p(x),-\theta_t^\rho(x)).
\]
The map \(\iota_\rho(F)=(\rho^{-1}(z(F),iY(F)),-X(F)/\rho^2)\)
is a diffeomorphism from \(L\) to \(\mathcal C_\rho\), with
\[
 (\Psi_\rho\circ\iota_\rho)(F)=(p(F)/\rho,q(F)).
\]
The spacetime track of \((\sqrt t\,E_\delta\times\R_X)_{t>0}\)
is transverse to \(X=0\), since \(e_X\) is tangent to it. On its intersection with
\(X=0\), the map to the centered transverse coordinate and
negative phase is
\begin{equation}\label{pf:sec5:model-projection-map}
 \begin{gathered}
 (\xi,\tau,y)\longmapsto
 \left(\sqrt{\tau}\,(\alpha_j(q(y))\xi_j)_{j=1}^m,q(y)\right),
 \qquad (\xi,\tau,y)\in S^{m-1}\times(0,\infty)\times\R,\\
 \alpha_j(q)=\sqrt2\,\lambda_j(y(q))\cos\varphi_j^*(q)>0 .
 \end{gathered}
\end{equation}
Since \(q(y)\) maps diffeomorphically onto \((0,w)\), the inverse
at \((P,q)\), \(P\ne0\), is
\begin{equation}\label{qp:sec5s:model-projection-inverse}
 y=y(q),\qquad
 \tau=\sum_j\frac{P_j^2}{\alpha_j(q)^2},\qquad
 \xi_j=\frac{P_j}{\sqrt{\tau}\,\alpha_j(q)}.
\end{equation}
The explicit inverse shows that the map in
\eqref{pf:sec5:model-projection-map} is a local diffeomorphism.

Suppose \(F_i\in\Crit\Pi\) escapes every compact subset of \(L\).
If a subsequence has \(X_i\to+\infty\), then
\(F_i=F_{e_i}(p_{e_i,i},X_i)\) with \(d_{\rm par}\ge2X_i\to\infty\), contrary
to Proposition~\ref{prop:end-axial-derivative}. We may therefore
assume \(X_i\) is bounded above and use the preceding rescaling.
If \(t_*>0\), smooth multiplicity-one convergence of the flow tracks
and transversality to \(X=0\) give \(C^1\) convergence of \(\Psi_{\rho_i}\) in
local graph coordinates on \(\mathcal C_{\rho_i}\) to the map
\eqref{pf:sec5:model-projection-map}. The full rank
of the limit then contradicts
\(F_i\in\Crit\Pi\). If \(t_*=0\), then \(\rho_i=|z_i|\) eventually,
so \(X_i/|z_i|^2\to0\). By Lemma~\ref{lem:wing-graph-continuation},
\(F_i=F_{e_i}(p_{e_i,i},X_i)\) with \(|p_{e_i,i}|/|z_i|\to1\). Hence
\[
 d_{\rm par}(p_{e_i,i},X_i)
 \ge\frac{|p_{e_i,i}|^2}{|p_{e_i,i}|+2X_i^-}\longrightarrow\infty.
\]
Proposition~\ref{prop:end-axial-derivative} again gives full rank,
a contradiction. Thus the critical set is compact.

Choose \(r_{\mathrm c},\epsilon\) so that
\(\Pi(\Crit\Pi)\subset\operatorname{int}K\).
Over \(D\setminus K\), \(\Pi\) is a proper local diffeomorphism,
so the number of preimages is locally constant. The two bands
\(0<q<\epsilon\) and \(w-\epsilon<q<w\) are connected and are joined
by each vertical segment \(\{p\}\times(0,w)\) with
\(|p|>r_{\mathrm c}\). Every point outside the bands lies on such a
segment. Hence \(D\setminus K\) is connected.

It remains to count one fiber. Consider \((0,q)\) as \(q\downarrow0\).
For its preimages, Lemma~\ref{lem:strip-far-field-bounds} bounds
\(|v|+X^-\). A sequence with \(X\) bounded above would therefore remain
in a compact ambient set and converge, by properness of the embedding,
to a point of \(L\) with \(q=0\), which is impossible. Hence for
sufficiently small \(q\), all preimages have large \(X\), and
\eqref{eq:positive-wing-estimate} places them in the image of \(F_0\)
with \(X>X_0\).
There,
\[
 p=C_0p_0+S_0h_0(p_0,X),
\]
where \(C_0,S_0\) are the restrictions of
\(\operatorname{Re}(e^{-i\delta/2}\cdot)\) to \(Q_0,Q_0^\perp\).
The map \(C_0\) is invertible, and
\(\|C_0^{-1}S_0D_{p_0}h_0\|_\infty\to0\) by
\eqref{eq:wing-double-exponential}. For fixed \((p,X)\) with \(X\)
large, \(p_0\mapsto C_0^{-1}(p-S_0h_0(p_0,X))\) is a contraction
of \(Q_0\) with a unique fixed point. For \(p=0\),
write this solution as \(p_0(X)\) and set
\(Q(X)=q(F_0(p_0(X),X))\). Then \(Q(X)\to0\) and
\(Q'(X)=\left.\partial_Xq\right|_{p=0}<0\) by
Proposition~\ref{prop:end-axial-derivative}. Hence \(Q\) maps \((X_*,\infty)\)
bijectively onto \((0,Q(X_*))\) for sufficiently large \(X_*\). For sufficiently
small \(q>0\), every preimage of \((0,q)\) has \(X>X_*\), so the fiber consists of
one regular point.
Local constancy gives one point in every fiber over
\(D\setminus K\), and the signed count at \((0,q)\) gives absolute
degree one.
\end{proof}

Use the inverse projection \(\Pi^{-1}:D\setminus K\to L\) from
Proposition~\ref{prop:strip-projection} to define \(f=U\circ\Pi^{-1}\).
Pulling back \(\dd U\) in Lemma~\ref{def:strip-coordinates} gives
\[
 f_p=v\circ\Pi^{-1},\qquad f_q=-X\circ\Pi^{-1}.
\]
Thus \(\Pi^{-1}(D\setminus K)=\operatorname{graph}(\dd f)\) in the
cotangent coordinates.

\begin{lemma}\label{lem:strip-graph-phase}
On \(D\setminus K\), \(f\) satisfies
\begin{equation}\label{eq:strip-phase-equation}
 \operatorname{tr}\arctan D^2_{p,q}f=\frac w2-q,
\end{equation}
where \(\operatorname{tr}\arctan H\) denotes the sum of the principal
arctangents of the eigenvalues of the symmetric matrix \(H\).
\end{lemma}
\begin{proof}
Use the unitary coordinates \(p_j+iv_j=e^{-i\delta_j/2}z_j\)
and rotate the last complex coordinate from \(X+iq\) to \(q-iX\).
The grading in the original coordinates is \(-q\), and these rotations add
\(-S/2-\pi/2\). The graph in base coordinates \((p,q)\) has
fiber coordinates \((v,-X)=\nabla f\), so \(\operatorname{tr}\arctan D^2f\) is
congruent modulo \(\pi\) to
\[
 -q-\frac{S+\pi}{2}\equiv\frac w2-q\pmod{\pi}.
\]
It remains to determine the integer multiple of \(\pi\).

Evaluate the phase along \(F_0(0,X)\) as \(X\to+\infty\).
Here \(q\to0\), so the points project into \(D\setminus K\) for large
\(X\). By \eqref{eq:wing-double-exponential}, the transverse
differential of \(p\) on this graph converges to the invertible map
\(\operatorname{Re}(e^{-i\delta/2}\,\cdot)|_{Q_0}\).
Use \((p,X)\) as local coordinates and put
\[
 A=D_pv,\qquad b=\partial_Xv,\qquad c=\partial_Xq.
\]
The Lagrangian condition gives \(b=\nabla_pq\).
Proposition~\ref{prop:end-axial-derivative} gives \(c<0\) for
large \(X\), since \(f_0=q\) on this graph.

In the local \((p,X)\) coordinates define
\(\widetilde f(p,X)=f(p,q(p,X))+Xq(p,X)\). Since \(f_q=-X\),
\(D\widetilde f=(v,q)\). Put \(T=D^2\widetilde f\), \(H=D^2f\), and
\(J_{pq}=\partial(p,q)/\partial(p,X)\). Then
\[
 T=\begin{pmatrix} A&b\\b^{\mathsf T}&c\end{pmatrix},\qquad
 J_{pq}=\begin{pmatrix}I_m&0\\ b^{\mathsf T}&c\end{pmatrix}.
\]
The rotation from \(X+iq\) to \(q-iX\) gives
\[
 (I+iH)J_{pq}=\operatorname{diag}(I_m,-i)(I+iT),\qquad
 \det(I+iH)=\frac{-i}{c}\det(I+iT).
\]
For any real symmetric \(T\) with \(c\ne0\), the rotated
Lagrangian graph is again a graph, since \(J_{pq}\) is invertible.
Its Hessian \(H\) depends continuously on \(T\) by the matrix
identity. Thus \(\operatorname{tr}\arctan H-\operatorname{tr}\arctan T\)
is continuous on each of the connected sets \(c>0\) and \(c<0\).
The determinant fixes it modulo \(2\pi\).
For \(T=\operatorname{diag}(0,\ldots,0,c)\), the rotated graph
has \(H=\operatorname{diag}(0,\ldots,0,-1/c)\). Since
\(\arctan(-1/c)-\arctan c=-\tfrac{\pi}{2}\operatorname{sgn}c\),
we obtain
\begin{equation}\label{pf:sec5:strip-branch-hessian}
 \operatorname{tr}\arctan H
 =\operatorname{tr}\arctan T-\tfrac\pi2\operatorname{sgn}c .
\end{equation}

In the original \((p_0,X)\) coordinates, \eqref{eq:wing-double-exponential}
gives \(D_{p_0}p\to C_0\), \(D_{p_0}v\to B(0)C_0\), and vanishing
\(X\)-derivatives of \(p,v,q\), where
\(C_0=\operatorname{Re}(e^{-i\delta/2}\,\cdot)|_{Q_0}\).
Consequently \(T\to\operatorname{diag}(B(0),0)\) in the local
\((p,X)\) coordinates. Since \(c<0\) along this path,
\eqref{pf:sec5:strip-branch-hessian} gives
\[
 \lim_{X\to\infty}\operatorname{tr}\arctan D^2f
 =\sum_j\arctan B_j(0)+\frac\pi2=\frac w2.
\]
The exterior \(D\setminus K\) is connected, and the continuous
difference between the two sides of \eqref{eq:strip-phase-equation}
belongs to \(\pi\mathbb Z\). Its limit along \(F_0\) as \(X\to+\infty\)
is zero, so it
vanishes throughout \(D\setminus K\).
\end{proof}

\subsection{Vanishing of \texorpdfstring{\(\mathcal R\)}{R} at infinity}

We choose the normalization so that \(f(p,e)=g(p,e)\) for \(e=0,w\). We prove
\(f-g\to0\) in the joint limits \(|p|\to\infty,\ q\to e\), then use these limits
to control \(f-g\) on closed subintervals of \(0<q<w\).

\begin{proposition}\label{prop:strip-boundary-normalization}
Fix the additive constant of \(g\) and use its continuous extension to \(q=0,w\)
from Proposition~\ref{prop:model-strip}. After a translation in \(X\) and a choice
of the additive constant of \(U\), \(f=U\circ\Pi^{-1}\) has boundary traces
\[
 \lim_{q\downarrow0}f(p,q)=g(p,0),\qquad \lim_{q\uparrow w}f(p,q)=g(p,w)
\]
locally uniformly in \(p\). For every \(p\) such that
\(\{p\}\times(0,w)\subset D\setminus K\),
\begin{equation}\label{eq:strip-boundary-control}
 \begin{aligned}
 f(p,q)-g(p,w)&\le\int_q^w K_X(t)\,\dd t,\\
 f(p,q)-g(p,0)&\ge-\int_0^q K_X(t)\,\dd t.
 \end{aligned}
\end{equation}
Here \(K_X\in L^1(0,w)\) is the height bound in
Lemma~\ref{lem:strip-far-field-bounds}, enlarged by a constant after
the translation so that \(X^+\le K_X(q)\).
\end{proposition}
\begin{proof}
Before translating, Lemma~\ref{lem:strip-far-field-bounds} gives
\[
 |f_q(p,q)|=|X(p,q)|\le K_X^0(q)+C_R
 \qquad((p,q)\in D\setminus K,\ |p|\le R).
\]
Here \(K_X^0\in L^1(0,w)\). For some \(\varepsilon>0\), the sets
\(0<q<\varepsilon\) and \(w-\varepsilon<q<w\) lie in \(D\setminus K\). Integrating
the bound there gives one-sided limits of \(f(p,q)\) at \(q=0,w\), uniformly for
\(|p|\le R\).

For \(|p|\le R\) and \(q\to e\), we also have \(X(p,q)\to+\infty\)
uniformly. Indeed, if \(X\) were bounded above along a sequence,
the bounds on \(|v|+X^-\) would put its preimages in a compact
ambient set. Properness of \(L\) would give a point with \(q=e\),
contrary to \(0<q<w\).

The points with bounded \(p\) and \(q\to e\) therefore lie on
\(F_e\) for large \(X\), by Proposition~\ref{prop:positive-wings}.
The linear map \(z\mapsto v-B(e)p\) vanishes on \(Q_e\), so
\[
 |f_p(p,q)-B(e)p|=|v-B(e)p|\le C|h_e|\le C'e^{-X}.
\]
Since \(g_p(p,q)=B(q)p\), the limit of \(f_p-g_p\) is zero locally
uniformly as \(q\to e\). Choose \(\varepsilon>0\) so that the band
\(0<|q-e|<\varepsilon\) in \(D\) lies in \(D\setminus K\). In this band,
\[
 f(p,q)-g(p,q)-f(0,q)+g(0,q)
   =\int_0^1 (f_p-g_p)(sp,q)\cdot p\,\dd s\longrightarrow0 .
\]
Thus \(f(p,e)=g(p,e)+c_e\), where \(c_e=f(0,e)-g(0,e)\).

To make the two differences \(f(p,e)-g(p,e)\) vanish, set
\[
 a=\frac{c_w-c_0}{w},\qquad X'=X+a,\qquad
 \Lambda'=\Lambda+a\,\dd q,\qquad \beta'=\beta+aq+2c_0.
\]
Then \(\dd\beta'=\Lambda'|_L\). By \eqref{eq:global-strip-primitive}, after translation we have
\[
 U'=U-aq-c_0,\qquad \dd U'=v\cdot\dd p-X'\,\dd q.
\]
The trace difference is now \(c_e-ae-c_0=0\) at both edges.
Drop the primes in these formulas and set \(K_X=K_X^0+|a|\). If \(\{p\}\times(0,w)\subset D\setminus K\),
choose \(R>|p|\). Then \(|X(p,q)|\le K_X(q)+C_R\) for all \(q\in(0,w)\).
Integrating \(f_q=-X\) from either edge gives
\[
 \begin{aligned}
 f(p,q)-g(p,w)&=\int_q^w X(p,t)\,\dd t
                 \le\int_q^w K_X(t)\,\dd t,\\
 f(p,q)-g(p,0)&=-\int_0^q X(p,t)\,\dd t
                 \ge-\int_0^q K_X(t)\,\dd t.
 \end{aligned}
\]
\end{proof}

On \(D\setminus K\), write \(\mathcal R_D=\mathcal R\circ\Pi^{-1}=f-g\).

\begin{lemma}\label{lem:relative-potential-bounded}
With the normalization of Proposition~\ref{prop:strip-boundary-normalization},
\(\mathcal R\) is bounded on \(L\).
\end{lemma}
\begin{proof}
Fix \(r_0>r_{\mathrm c}\). The boundary traces in
Proposition~\ref{prop:strip-boundary-normalization} extend \(\mathcal R_D=f-g\)
continuously to \(q=0,w\). In particular,
\[
 M_0=\sup_{|p|=r_0,\ 0\le q\le w}|\mathcal R_D(p,q)|<\infty .
\]
Since \(D_p\mathcal R_D=v-B(q)p\), Lemma~\ref{lem:strip-far-field-bounds}
bounds the radial derivative by \(\nu |p|\) outside some radius
\(R_\nu>r_0\), for every \(\nu>0\), uniformly in \(q\).
Integrating from \(R_\nu\) along each ray gives
\[
 \sup_{0\le q\le w}|\mathcal R_D(p,q)|
     \le C_\nu+\tfrac{\nu}{2}|p|^2\quad (|p|\ge R_\nu).
\]
Thus \(\mathcal R_D=o(|p|^2)\) uniformly for \(q\in[0,w]\).

For \(0<\sigma<w\), compare the two functions on
\(\{|p|\ge r_0,\ 0\le q\le w-\sigma\}\)
\[
 F_\sigma=f(p,q)-g(p,q+\sigma),\qquad
 G_\sigma=g(p,q)-f(p,q+\sigma).
\]
Let \(\omega_h\) be the modulus of continuity of \(h\) on \([0,w]\), and
put
\[
 \kappa_\sigma=\min_{j,\,0\le q\le w-\sigma}
             \bigl(B_j(q+\sigma)-B_j(q)\bigr)>0,\qquad
 E_\sigma=\omega_h(\sigma)+\int_0^\sigma K_X(t)\,\dd t
                            +\int_{w-\sigma}^w K_X(t)\,\dd t .
\]
Here \(\kappa_\sigma>0\) follows from strict monotonicity and
\(E_\sigma\to0\) follows from continuity and integrability.
By \eqref{eq:model-strip-potential},
\[
 g(p,q)-g(p,q+\sigma)
       \le -\tfrac{\kappa_\sigma}{2}|p|^2+\omega_h(\sigma).
\]
Adding \(\mathcal R_D(p,q)\) to the left side gives \(F_\sigma\), and
adding \(-\mathcal R_D(p,q+\sigma)\) gives \(G_\sigma\). Hence both
are at most \(M_0+E_\sigma\) on \(|p|=r_0\), and tend uniformly
to \(-\infty\) as \(|p|\to\infty\). The preceding bound on
\(g(p,q)-g(p,q+\sigma)\) and \eqref{eq:strip-boundary-control} give
\[
 \begin{aligned}
 F_\sigma(p,0)&\le \omega_h(\sigma),&
 F_\sigma(p,w-\sigma)&\le\int_{w-\sigma}^wK_X(t)\,\dd t,\\
 G_\sigma(p,0)&\le\int_0^\sigma K_X(t)\,\dd t,&
 G_\sigma(p,w-\sigma)&\le\omega_h(\sigma).
 \end{aligned}
\]
Thus both functions are at most \(M_0+E_\sigma\) on the boundary of
\(\{r_0<|p|<R,\ 0<q<w-\sigma\}\) for sufficiently large \(R\). By
\eqref{eq:strip-phase-equation} and Proposition~\ref{prop:model-strip}, the
Hessians of the terms in \(F_\sigma\) satisfy
\[
 \operatorname{tr}\arctan D^2f(p,q)
 -\operatorname{tr}\arctan D^2g(p,q+\sigma)=\sigma .
\]
The same identity with \(f\) and \(g\) exchanged holds for \(G_\sigma\). At an interior maximum the
Hessian of the first term is no larger than that of the second.
This contradicts monotonicity of \(\operatorname{tr}\arctan\) in the
matrix order, which follows from
\[
 D(\operatorname{tr}\arctan)_H(N)
   =\operatorname{tr}\bigl((I+H^2)^{-1}N\bigr)\ge0\quad(N\ge0).
\]
Consequently \(F_\sigma,G_\sigma\le M_0+E_\sigma\) for \(|p|\ge r_0\).
Letting \(\sigma\downarrow0\) gives \(|\mathcal R_D|\le M_0\) there.
For bounded \(p\), the locally uniform boundary traces control
\(\mathcal R\) near \(q=0,w\). The rest of this region lies over a
compact subset of \(D\), whose preimage is compact by properness
of \(\Pi\). Continuity bounds \(\mathcal R\) on that preimage.
\end{proof}

\begin{lemma}\label{lem:relative-potential-endpoint-decay}
With the normalization of Proposition~\ref{prop:strip-boundary-normalization},
\begin{equation}\label{qp:sec5s:joint-endpoint-limit}
 |p_\nu|\to\infty,\quad q_\nu\to e\in\{0,w\},\quad
 (p_\nu,q_\nu)\in D\setminus K
 \quad\Longrightarrow\quad
 \mathcal R_D(p_\nu,q_\nu)\to0 .
\end{equation}
\end{lemma}

\begin{proof}
Near each of \(q=0,w\), we first invert \(X=-f_q\) and \(X=-g_q\).
The difference of the partial Legendre transforms of \(f\) and \(g\)
in \(q\) satisfies a linear elliptic equation in \((p,X)\). We use the
resulting estimate at \(X=-f_q(p,q)\) and \(X=-g_q(p,q)\) to
bound \(f(p,q)-g(p,q)\).

Set \(M=\sup_L|\mathcal R|<\infty\), by
Lemma~\ref{lem:relative-potential-bounded}. Fix \(e\in\{0,w\}\).
For \(|p|\) large, the fiber \(\{p\}\times(0,w)\) lies in
\(D\setminus K\), so \(f\) is defined on it and
\(\mathcal R_D=f-g\).

Use \(p=C_ep_e+S_eh_e(p_e,X)\), with \(C_e,S_e\) as in the
proof of Proposition~\ref{prop:end-axial-derivative}.
We first construct \((p,X)\) coordinates on the image of \(F_e\) for
\(|p|\) large and \(X\ge-2\eta|p|^2\).
After the translation of Proposition~\ref{prop:strip-boundary-normalization},
the graphs of Lemma~\ref{lem:wing-graph-continuation} still extend over
\(|p_e|>R\), \(X>-\eta_0|p_e|^2\), after decreasing \(\eta_0\) and
increasing \(R\). The estimate \(f_e\le Ce^{-d_{\rm par}/2}\) from
Lemma~\ref{lem:wing-transverse-localization} holds on this smaller
domain after changing \(C\), since a fixed translation \(X\mapsto X+a\)
changes \(d_{\rm par}\) by at most \(2|a|\). The translation tends to
zero in dilated coordinates and preserves the smooth convergence for \(t>0\).
For \(|P|=1\), set \(z(P,q)=e^{i\delta/2}(P+iB(q)P)\) for \(0\le q\le w\).
Let \(e'\) be the other endpoint. The vectors \(z(P,e')\) lie in
\(Q_{e'}\setminus\{0\}\), so their distances from \(Q_e\) have a
positive minimum \(d_e\). Set \(p_e^0=C_e^{-1}p\) and fix a small \(c>0\). On
\(\overline B_{c|p_e^0|}(p_e^0)\subset Q_e\) we have
\(|p_e|\asymp|p|\). Thus, for sufficiently small \(\eta>0\) and large
\(|p|\), this ball at height \(X\) lies in \(\{|p_e|>R,\ X>-\eta_0|p_e|^2\}\).
At scale \(\rho=|p_e|\), the rescaled time is \(t=-X/\rho^2\).
Enlarge \(X_0\) if necessary. For every \(\varepsilon_0>0\), smooth
convergence through \(t=0\) away from the axis, together with the
derivative estimates of Lemma~\ref{lem:wing-transverse-localization}
for \(X>X_0\), lets us choose \(\eta\) small and then \(|p|\) large
so that, uniformly on this ball and for \(X\ge-2\eta|p|^2\),
\[
 |h_e|\le\varepsilon_0|p|,\qquad
 \|D_{p_e}h_e\|\le\varepsilon_0.
\]
For fixed \((p,X)\), solve for \(p_e\) as a fixed point of
\[
 \Phi(p_e)=p_e^0-C_e^{-1}S_eh_e(p_e,X).
\]
Choose \(\varepsilon_0<d_e/3\) and small enough relative to \(c\) and
\(C_e^{-1}S_e\) that \(\|D\Phi\|\le1/2\) and
\(|\Phi(p_e^0)-p_e^0|<c|p_e^0|/2\). Hence \(\Phi\) maps the ball
into itself and has a unique fixed point. Write it as \(p_e(p,X)\), and
set \(q_f(p,X)=q(F_e(p_e(p,X),X))\). For \(|p|>r_{\rm c}\),
Proposition~\ref{prop:strip-projection} gives full rank of
\((p,X)\mapsto(p,q_f)\), whose determinant is \((q_f)_X\).
At fixed \(p\), \(q_f\in(0,w)\) and \(q_f\to e\) as \(X\to+\infty\).
Continuity and nonvanishing of \((q_f)_X\) therefore give
\begin{equation}\label{qp:sec5s:end-graph-sign}
 (q_f)_X<0\quad(e=0),\qquad (q_f)_X>0\quad(e=w).
\end{equation}

On the intersection of \(\sqrt t\,E_\delta\times\R_X\) with \(X=0\),
the inverse map
\eqref{qp:sec5s:model-projection-inverse} gives
\begin{equation}\label{qp:sec5s:model-end-track}
 t(P,q)=\frac12P^{\mathsf T}B'(q)P,\qquad
 t_q(P,q)=\frac12P^{\mathsf T}B''(q)P.
\end{equation}
Differentiating \(B_j'\) from Proposition~\ref{prop:model-strip} gives
\begin{equation}\label{qp:sec5s:end-phase-sign}
 B_j''(q)=\frac{2\sec^2\varphi_j^*(q)}{(y(q)^2+a_j^{-1})^2}
       \left(\tan\varphi_j^*(q)-\frac{y(q)}{b_a(y(q))}\right).
\end{equation}
Choose \(\epsilon\in(0,w/2)\) so that \(y<0\) and \(B_j''>0\) on
\((0,\epsilon]\), and \(y>0\) and \(B_j''<0\) on
\([w-\epsilon,w)\). These signs follow from
\(y/b_a(y)\to\pm\infty\) as \(y\to\pm\infty\). For \(|P|=1\),
\(t(P,q)\) tends to zero at both endpoints and is bounded below by
\[
 c_\epsilon=\tfrac12\min_{j,\,q\in[\epsilon,w-\epsilon]}B_j'(q)>0
\]
on the interior interval. Decrease \(\eta\) so that \(2\eta<c_\epsilon\).
For each \(0<t\le2\eta\), \eqref{qp:sec5s:model-end-track} has one
solution \(q_{\Sigma,e}(P,t)\) adjacent to each endpoint, with
\(\partial_tq_{\Sigma,e}=1/t_q\). The root \(q_{\Sigma,e'}(P,t)\) tends to
\(e'\) uniformly in \(|P|=1\) as \(t\downarrow0\), since \(B'\) is
uniformly positive definite on each closed subinterval of \((0,w)\).
Decrease \(\eta\) so that for \(0<t\le2\eta\) we have
\(\operatorname{dist}(z(P,q_{\Sigma,e'}(P,t)),Q_e)>\varepsilon_0\).

On \(\JLT_\delta\), the height
\(X_*(p,q)=\tfrac12y(q)^2-\tfrac12p^{\mathsf T}B'(q)p\) satisfies
\[
 \partial_qX_*=
 \frac{y(q)}{b_a(y(q))}-\frac12p^{\mathsf T}B''(q)p.
\]
It is strictly decreasing on \((0,\epsilon]\) and strictly increasing
on \([w-\epsilon,w)\). It tends to \(+\infty\) as \(q\to e\), and at
\(q=\epsilon,w-\epsilon\) it is at most \(-2\eta|p|^2\) for large
\(|p|\), since \(c_\epsilon>2\eta\). Inverting on the interval adjacent to \(e\) defines \(q_g(p,X)\)
for \(X\ge-2\eta|p|^2\), with \((q_g)_X<0\) for \(e=0\)
and \((q_g)_X>0\) for \(e=w\).
For \(\ell\in\{f,g\}\) and \(q\) in the range of the corresponding map
\(X\mapsto q_\ell(p,X)\), its inverse is \(X_\ell(p,q)=-\ell_q(p,q)\).
Indeed, \(f_q=-X\) on \(\operatorname{graph}(\dd f)\) and \(g_q=-X_*\)
on \(\operatorname{graph}(\dd g)\).

For each fixed \(\tau\in(0,2\eta]\), uniformly for \(|P|=1\),
\[
 q_\ell(\rho P,-\tau\rho^2)\longrightarrow q_{\Sigma,e}(P,\tau),
 \qquad \ell\in\{f,g\},\qquad \rho\to\infty .
\]
For \(f\), the points of \(F_e\) at \((p,X)=(\rho P,-\tau\rho^2)\)
have \(|p_e|\asymp\rho\) and
\(\operatorname{dist}(z/\rho,Q_e)\le\varepsilon_0\). After translation
and dilation they lie at \(X=0\) on \(L_\tau^\rho\). By smooth
convergence, for any \(P_i\to P\) and \(\rho_i\to\infty\), a limit of
these points lies on the model at time \(\tau\), has transverse
coordinate \(z(P,q)\), and has phase \(-q\).
Thus \(t(P,q)=\tau\) and \(\operatorname{dist}(z(P,q),Q_e)\le\varepsilon_0\).
The distance estimate for \(q_{\Sigma,e'}\) implies that \(q=q_{\Sigma,e}(P,\tau)\). This identifies every subsequential phase
limit, and continuity of \(q_{\Sigma,e}(\cdot,\tau)\) on the unit
sphere gives uniform convergence for \(f\).

For \(g\), the defining equation is
\(t(P,q)-y(q)^2/(2\rho^2)=\tau\). The roots lie in the interval
adjacent to \(e\) and stay a uniform distance from \(e\), since
\(t(P,q)\ge\tau\) at the roots and \(t(P,q)\to0\) uniformly as \(q\to e\). Every limit is therefore the unique root
\(q_{\Sigma,e}(P,\tau)\) in that interval. Compactness of the unit
sphere again gives uniform convergence.

Fix \(\tau_0\in(0,2\eta)\). Convergence at time \(\tau_0\) gives
\(\epsilon_1\in(0,\epsilon)\) such that, for all large \(|p|\),
\[
 |q_\ell(p,-\tau_0|p|^2)-e|>\epsilon_1
 \qquad(\ell\in\{f,g\},\ e\in\{0,w\}).
\]
Since each branch is strictly monotone and tends to \(e\) as \(X\to+\infty\),
the range of \(q_\ell(p,\cdot)\) on \(X\ge-\tau_0|p|^2\) contains
\(\{q\in(0,w):0<|q-e|<\epsilon_1\}\) for all sufficiently large \(|p|\).
Now suppose \(|p_\nu|\to\infty\) and \(q_\nu\to e\). For every
fixed \(\tau\in(0,2\eta)\), the same uniform convergence gives
\[
 \liminf_{\nu\to\infty}|q_\ell(p_\nu,-\tau|p_\nu|^2)-e|
 \ge\min_{|P|=1}|q_{\Sigma,e}(P,\tau)-e|>0 .
\]
Thus \(q_\nu\) eventually lies between \(q_\ell(p_\nu,-\tau|p_\nu|^2)\)
and \(e\), so its inverse height \(X_\ell^\nu=-\ell_q(p_\nu,q_\nu)\)
satisfies \(X_\ell^\nu>-\tau|p_\nu|^2\). Since \(\tau\) is arbitrary,
\[
 (X_\ell^\nu)^-=o(|p_\nu|^2),\qquad \ell\in\{f,g\}.
\]

Put
\[
 \kappa=\frac12\min_j
    \min\{B_j(\epsilon_1)-B_j(0),\,B_j(w)-B_j(w-\epsilon_1)\}>0
\]
and choose \(0<\eta_1<\tau_0\) with \(\eta_1w<\kappa\).
For \(\ell\in\{f,g\}\), let \(J_{\ell,X}(q)=\ell(p,q)+Xq\) on
\([0,w]\), using the continuous boundary traces from
Propositions~\ref{prop:model-strip} and
\ref{prop:strip-boundary-normalization}. If \(X\ge-\eta_1|p|^2\),
the formula for \(g\), \(B_j'>0\), and \(|f-g|\le M\) give
\[
 \begin{aligned}
 J_{\ell,X}(q)-J_{\ell,X}(0)&\ge
 (\kappa-\eta_1w)|p|^2-M-\osc_{[0,w]}h &&(q\ge\epsilon_1),\\
 J_{\ell,X}(q)-J_{\ell,X}(w)&\le
 -(\kappa-\eta_1w)|p|^2+M+\osc_{[0,w]}h &&(q\le w-\epsilon_1).
 \end{aligned}
\]
Here \(f(p,e)=g(p,e)\). For large \(|p|\), the minimum lies in
\([0,\epsilon_1)\) and the maximum in \((w-\epsilon_1,w]\).
As \(q\to e\), \(X_\ell(p,q)\to+\infty\), so \(J_{\ell,X}'<0\)
sufficiently close to the endpoint. This excludes \(0\) from the
minimum and \(w\) from the maximum. Differentiating
\(q_\ell(p,X_\ell(p,q))=q\) at fixed \(p\), for \(0<|q-e|<\epsilon_1\), gives
\[
 \ell_{qq}(p,q)=-\frac{1}{(q_\ell)_X(p,X_\ell(p,q))}.
\]
Thus \(J_{\ell,X}\) is strictly convex on \((0,\epsilon_1)\) and strictly concave
on \((w-\epsilon_1,w)\). Its minimum and maximum occur at the respective solutions
\(q=q_\ell(p,X)\) of \(J_{\ell,X}'(q)=0\).

For \(X\ge-\eta_1|p|^2\), define
\begin{equation}\label{qp:sec5s:partial-legendre}
 \begin{aligned}
 \widetilde f(p,X)&=f(p,q_f(p,X))+Xq_f(p,X),\\
 \widetilde g(p,X)&=g(p,q_g(p,X))+Xq_g(p,X),\\
 W(p,X)&=\widetilde f(p,X)-\widetilde g(p,X).
 \end{aligned}
\end{equation}
The identity \(\ell_q(p,q_\ell(p,X))=-X\) gives
\begin{equation}\label{qp:sec5s:partial-legendre-differential}
 D_{p,X}\widetilde f=(v_f,q_f),\qquad
 D_{p,X}\widetilde g=(v_g,q_g).
\end{equation}
Because \(\widetilde f,\widetilde g\) are both minima for \(e=0\) and
both maxima for \(e=w\), over the same interval \([0,w]\),
\begin{equation}\label{qp:sec5s:legendre-bound}
 |W(p,X)|
 \le\sup_{q\in[0,w]}|f(p,q)-g(p,q)|
 \le M\qquad(X\ge-\eta_1|p|^2).
\end{equation}

By \eqref{qp:sec5s:end-graph-sign}, for the fixed \(e\) the derivatives
\(\partial_Xq_f\) and \(\partial_Xq_g\) have the same sign. Apply
\eqref{pf:sec5:strip-branch-hessian} to each transform. Evaluating
\(\operatorname{tr}\arctan D^2 f=w/2-q\) at \((p,q_f)\) and
\(\operatorname{tr}\arctan D^2 g=w/2-q\) at \((p,q_g)\), and cancelling the common
sign term in \eqref{pf:sec5:strip-branch-hessian}, gives
\[
 \operatorname{tr}\arctan D^2\widetilde f
 -\operatorname{tr}\arctan D^2\widetilde g
 =-(q_f-q_g)=-\partial_XW.
\]
Linearization gives
\begin{equation}\label{pf:sec5:relative-end-equation}
 \begin{gathered}
 \mathscr LW=0,\qquad
 \mathscr L=\widetilde A:D^2+\partial_X,\qquad 0<\widetilde A\le I,\\
 \widetilde A=\int_0^1(I+H_s^2)^{-1}\,\dd s,\qquad
 H_s=(1-s)D^2\widetilde g+sD^2\widetilde f.
 \end{gathered}
\end{equation}
In these coordinates on the image of \(F_e\), we have
\(|p_e|\asymp|p|\). For \(X\ge0\),
Lemma~\ref{lem:wing-transverse-localization} and
\(d_{\rm par}\ge\max\{2X,|p_e|\}\) give
\[
 |q_f(p,X)-e|\le C\min\{e^{-X},e^{-c|p|}\}.
\]
For \(q_g\), write \(y=y(q_g(p,X))\) and
\(a_* =\max_j a_j^{-1}\). The formula for \(X_*\) and
\(B_j'\ge(y^2+a_*)^{-1}\) give
\[
 y^2\ge2X+\frac{|p|^2}{y^2+a_*}.
\]
For \(X\ge0\) this implies \(y^2\ge2X\) and \(y^2\ge c|p|\)
for large \(|p|\). Integrate \(\dd q/\dd y=b_a(y)\) towards the limit \(q=e\) to obtain
\(|q_g-e|\le Ce^{-y^2/2}\). The bounds on \(y^2\) therefore give
\(|q_g-e|\le C\min\{e^{-X},e^{-c|p|}\}\).

For fixed \(p\), the equalities \(f(p,e)=g(p,e)\) give
\(f(p,q_f(p,X)),g(p,q_g(p,X))\to g(p,e)\) as \(X\to\infty\).
The estimates above give \(X(q_f-q_g)\to0\), so \(W\to0\), and
\(\partial_XW=q_f-q_g\) yields
\begin{equation}\label{qp:sec5s:legendre-integral}
 W(p,X)=-\int_X^\infty(q_f(p,s)-q_g(p,s))\,\dd s.
\end{equation}
In particular,
\[
 |W(p,X)|\le C\min\{e^{-X},e^{-c|p|/2-X/2}\}\qquad(X\ge0),
\]
using \(\min\{e^{-s},e^{-c|p|}\}\le e^{-c|p|/2-s/2}\).
For any fixed \(A>0\), Lemma~\ref{lem:wing-transverse-localization}
gives \(q_f(p,s)\to e\) uniformly for \(-A\le s\le0\) as
\(|p|\to\infty\).
For \(q_g\), \(y^2\ge 2X+|p|^2/(y^2+a_*)\) gives
\((y^2+2A)(y^2+a_*)\ge|p|^2\) on this interval, so \(y^2\to\infty\)
uniformly there and \(q_g\to e\). Splitting
\eqref{qp:sec5s:legendre-integral} at zero therefore gives \(W\to0\)
along every escaping sequence for which \(X\) is bounded below.

Put \(d_{\rm c}(p,X)=\sqrt{|p|^2+X^2}+X\) and choose
\(d_1>1/(2\eta_1)\). For large \(R\), the closure of
\(\{|p|>R,\ d_{\rm c}>d_1\}\) lies in the domain where
\eqref{qp:sec5s:legendre-bound} holds, since
\[
 d_{\rm c}\ge d_1
 \quad\Longleftrightarrow\quad
 X\ge d_1/2-|p|^2/(2d_1).
\]
Since \(D^2d_{\rm c}\ge0\) and \(|Dd_{\rm c}|^2=2\partial_Xd_{\rm c}\),
the computation in Lemma~\ref{lem:wing-transverse-localization}
applied to \(\widetilde A\) gives
\[
 \mathscr L(e^{-d_{\rm c}/2})\le0,\qquad
 \mathscr L(e^{-X/2})\le-\tfrac14e^{-X/2}.
\]
On \(d_{\rm c}=d_1\), use \(|W|\le M\). On \(|p|=R, X\ge0\),
use \(|W|\le Ce^{-X}\) and \(d_{\rm c}-2X\le R\). Enlarge \(C\) on the compact set
\(\{|p|=R,\ d_1/2-R^2/(2d_1)\le X\le0\}\). Then
\(|W|\le Ce^{-d_{\rm c}/2}\) on the boundary. For \(\varepsilon>0\),
each function \(U=\pm W-Ce^{-d_{\rm c}/2}-\varepsilon e^{-X/2}\)
satisfies \(\mathscr L U>0\). Their upper limits at infinity
are nonpositive: as \(X\to-\infty\), we have \(U\le M-\varepsilon
e^{-X/2}\to-\infty\). Along escaping sequences
with \(X\) bounded below, \(W\to0\) by the integral estimate. The
maximum principle and \(\varepsilon\downarrow0\) therefore give
\begin{equation}\label{qp:sec5s:relative-end-decay}
 |W(p,X)|\le Ce^{-d_{\rm c}(p,X)/2}
       \qquad(|p|\ge R,\ d_{\rm c}(p,X)\ge d_1).
\end{equation}

Let \(|p_\nu|\to\infty\), \(q_\nu\to e\), and set
\(X_\ell^\nu=-\ell_q(p_\nu,q_\nu)\) for \(\ell\in\{f,g\}\).
The uniform limit at time \(\tau_0\), strict monotonicity, and \(q_\ell(p,X)\to
e\) as \(X\to+\infty\) show that \(q_\nu\) is in the range of
\(q_\ell(p_\nu,\cdot)\) for all sufficiently large \(\nu\). Hence
\(q_\ell(p_\nu,X_\ell^\nu)=q_\nu\), and the inverse height bound above gives
\((X_\ell^\nu)^-=o(|p_\nu|^2)\). For \(X\le0\),
\(d_{\rm c}\ge|p|^2/(|p|+2X^-)\), and for \(X\ge0\),
\(d_{\rm c}\ge|p|\). Hence \(d_{\rm c}(p_\nu,X_\ell^\nu)\to\infty\)
for both \(\ell=f,g\). By \eqref{qp:sec5s:relative-end-decay},
\begin{equation}\label{qp:sec5s:legendre-return}
 W(p_\nu,X_f^\nu)\to0,\qquad W(p_\nu,X_g^\nu)\to0.
\end{equation}
For large \(\nu\), the segment joining \(X_f^\nu\) and \(X_g^\nu\)
lies in \(X\ge-\eta_1|p_\nu|^2\). On it set
\(F_\ell(X)=\widetilde\ell(p_\nu,X)-Xq_\nu\). Then
\(F_\ell'(X)=q_\ell(p_\nu,X)-q_\nu\) and
\(F_\ell''(X)=\partial_Xq_\ell(p_\nu,X)\). Thus
\(F_\ell(X_\ell^\nu)=\ell(p_\nu,q_\nu)\) is a maximum for \(e=0\)
and a minimum for \(e=w\). Since \(F_f(X)-F_g(X)=W(p_\nu,X)\),
these extrema give
\[
 \begin{array}{ll}
 W(p_\nu,X_g^\nu)\le\mathcal R_D(p_\nu,q_\nu)\le W(p_\nu,X_f^\nu),
     &e=0,\\
 W(p_\nu,X_f^\nu)\le\mathcal R_D(p_\nu,q_\nu)\le W(p_\nu,X_g^\nu),
     &e=w.
 \end{array}
\]
Equation~\eqref{qp:sec5s:legendre-return} proves the limit in
\eqref{qp:sec5s:joint-endpoint-limit}.
\end{proof}

\begin{lemma}\label{lem:relative-potential-interior-decay}
For every compact
\(C\subset(\R^m\setminus\{0\})\times(0,w)\),
\[
 \lim_{\rho\to\infty}\sup_{(P,q)\in C}
       |\mathcal R_D(\rho P,q)|=0 .
\]
\end{lemma}

\begin{proof}
Suppose the assertion fails. Then there are \(\varepsilon_0>0\),
\((P_i,q_i)\in C\), and \(\rho_i\to\infty\) such that
\(|\mathcal R_D(\rho_iP_i,q_i)|\ge\varepsilon_0\). After passing to
a subsequence, choose \(s\in\{1,-1\}\) with
\(s\mathcal R_D(\rho_iP_i,q_i)\ge\varepsilon_0\).
Let \(I\Subset(0,w)\) contain the \(q\)-projection of \(C\).
By Lemma~\ref{lem:relative-potential-endpoint-decay}, for some
\(\eta_0>0\) and \(R_1\) we have
\(|\mathcal R_D(p,q)|<\varepsilon_0/16\) on
\(\{|p|\ge R_1,\ \min(q,w-q)<\eta_0\}\).
Choose \(0<a<b<w\) with \(I\subset(a,b)\) and
\(\max(a,w-b)<\eta_0\). For \(|p|\ge R_1\),
\[
 |\mathcal R_D(p,a)|+|\mathcal R_D(p,b)|<\varepsilon_0/8.
\]
Set
\[
 S_*=\lim_{R\to\infty}\sup_{\substack{|p|\ge R\\a\le q\le b}}
                 s\mathcal R_D(p,q).
\]
Here \(S_*\ge\varepsilon_0\) because \(|\rho_iP_i|\to\infty\), and
\(S_*<\infty\) by Lemma~\ref{lem:relative-potential-bounded}.
Choose \((p_i,\bar q_i)\) with \(|p_i|\to\infty\),
\(\bar q_i\in[a,b]\), and \(s\mathcal R_D(p_i,\bar q_i)\to S_*\).
Put \(r_i=|p_i|\).
For any fixed \(\ell\ge1\), \(s\mathcal R_D\) on \(|p|=r_i e^{\pm \ell}\), \(a\le
q\le b\), is at most
\(S_*+o_i(1)\), uniformly in \(q\). Choose \(\kappa>0\) so that
\(\kappa(b-a)^2/4\le S_*/8\), and set
\[
 \Psi_i(p,q)=\kappa(q-a)(b-q)
       +\frac{S_*}{2\ell^2}\left(\log\frac{|p|}{r_i}\right)^2
\]
on the annulus \(\mathcal A_i=\{r_i e^{-\ell}\le|p|\le r_i e^\ell,\
a\le q\le b\}\).
At \((p_i,\bar q_i)\), on \(q=a,b\), and on \(|p|=r_i e^{\pm\ell}\), respectively, the estimates are
\[
 \begin{aligned}
 (s\mathcal R_D-\Psi_i)(p_i,\bar q_i)&\ge 7S_*/8-o_i(1),\\
 \sup_{\substack{(p,q)\in\mathcal A_i\\q\in\{a,b\}}}(s\mathcal R_D-\Psi_i)&\le S_*/8,\\
 \sup_{\substack{(p,q)\in\mathcal A_i\\|p|\in\{r_i e^{-\ell},r_i e^\ell\}}}(s\mathcal R_D-\Psi_i)
     &\le S_*/2+o_i(1).
 \end{aligned}
\]
Thus \(s\mathcal R_D-\Psi_i\) attains an interior maximum at some
\((p,q)\). Set \(r=|p|\), \(P=p/r\), and \(t=\log(r/r_i)\). Then
\[
 \partial_{qq}\Psi_i=-2\kappa,\qquad
 \partial_{pq}\Psi_i=0,\qquad
 D^2_{pp}\Psi_i=\frac{S_*}{\ell^2r^2}
             \bigl(tI_m+(1-2t)P\otimes P\bigr).
\]
Since \(|t|\le\ell\), we have
\(\|D^2_{pp}\Psi_i\|\le C_m S_*/(\ell r^2)\).

For all sufficiently large \(i\), these annuli lie outside \(K\), so
\(F(D^2f)=F(D^2g)=w/2-q\), where
\(F(H)=\operatorname{tr}\arctan H\). For \(0\le \tau\le1\), put
\[
 H_\tau=D^2g(p,q)+s\tau D^2\Psi_i(p,q),\qquad
 A_\tau=(I+H_\tau^2)^{-1}.
\]
In block form
\(H_\tau=\left(\begin{smallmatrix}C_\tau&\zeta\\\zeta^{\mathsf T}&d_\tau\end{smallmatrix}\right)\),
where \(C_\tau=B(q)+s\tau D^2_{pp}\Psi_i\), \(\zeta=B'(q)p\), and
\(d_\tau=\tfrac12p^{\mathsf T}B''(q)p+h''(q)-2s\tau\kappa\).
For each fixed \(\ell\), \(\|D^2_{pp}\Psi_i\|\le1\) on \(\mathcal A_i\)
for large \(i\). Thus \(\|C_\tau\|\) is bounded by
\(\sup_{[a,b]}\|B\|+1\). On \([a,b]\), \(B'\) is uniformly positive
definite and \(B''\) and \(h''\) are bounded. Thus
\(|\zeta|=|B'(q)p|\asymp r\) and \(|d_\tau|=O(r^2)\).
The Schur complement of \(I+iC_\tau\) in \(I+iH_\tau\) is
\[
 \sigma_\tau=1+id_\tau+\zeta^{\mathsf T}(I+iC_\tau)^{-1}\zeta .
\]
The block bounds imply
\[
 \operatorname{Re}\sigma_\tau
 =1+\zeta^{\mathsf T}(I+C_\tau^2)^{-1}\zeta\ge c_1r^2,\qquad
 |\sigma_\tau|\le C_1r^2,
\]
with \(c_1,C_1\) independent of \(\ell\), once \(i\) is large
enough for that \(\ell\). Since \(A_\tau=\operatorname{Re}(I+iH_\tau)^{-1}\),
\[
 (A_\tau)_{qq}=\frac{\operatorname{Re}\sigma_\tau}{|\sigma_\tau|^2}
 \ge c_0r^{-2},\qquad c_0=c_1/C_1^2.
\]
Since \(0<A_\tau\le I\) and \(\Psi_{pq}=0\),
\[
 A_\tau:D^2\Psi_i\le (C_m S_*/\ell-2\kappa c_0)r^{-2}<0
\]
for sufficiently large \(\ell\) and then sufficiently large \(i\).

At the maximum, \(s(D^2f-D^2g)\le D^2\Psi_i\).
By matrix monotonicity and the derivative formula in
Lemma~\ref{lem:relative-potential-bounded},
\[
 0=s\bigl(F(D^2f)-F(D^2g)\bigr)
 \le s\bigl(F(H_1)-F(H_0)\bigr)
 =\int_0^1 A_\tau:D^2\Psi_i\,\dd\tau<0.
\]
This contradiction proves the asserted uniform decay on \(C\).
\end{proof}

\begin{proposition}
\label{prop:relative-potential-decay}
With the normalization of Proposition~\ref{prop:strip-boundary-normalization},
\(\mathcal R\in C_0(L)\).
\end{proposition}
\begin{proof}\label{pf:sec5:relative-potential-decay}
Let \(x_j\in L\) leave every compact subset of \(L\). By properness,
\((p_j,q_j)=\Pi(x_j)\) leaves every compact subset of \(D\). For large \(j\),
\((p_j,q_j)\in D\setminus K\), so \(\mathcal R(x_j)=\mathcal R_D(p_j,q_j)\).
If \(|\mathcal R_D|\) stayed bounded below by a positive constant
along such a sequence, pass to a subsequence with \(q_j\to q_\infty\)
and with \(|p_j|\) bounded or tending to infinity.

For bounded \(|p_j|\), escape gives \(q_\infty\in\{0,w\}\), and the
locally uniform boundary traces in
Proposition~\ref{prop:strip-boundary-normalization} give
\(\mathcal R_D(p_j,q_j)\to0\). For \(|p_j|\to\infty\) and
\(q_\infty\in\{0,w\}\), apply \eqref{qp:sec5s:joint-endpoint-limit}.
For \(|p_j|\to\infty\) and \(q_\infty\in(0,w)\), apply
Lemma~\ref{lem:relative-potential-interior-decay} to
\((p_j/|p_j|,q_j)\) and \(\rho_j=|p_j|\). These cases give the
contradiction.
\end{proof}

\begin{proof}[Proof of Theorem~\ref{thm:asymptotic-structure}]
\label{pf:sec5:asymptotic-structure}
Take \(z_c\) to be the intersection of the affine planes from
Proposition~\ref{prop:positive-wings}.
Lemma~\ref{lem:strip-proper-projection} gives properness of \(\Pi\), and
Proposition~\ref{prop:strip-projection} gives the diffeomorphism
\(\Pi^{-1}(D\setminus K)\to D\setminus K\).
By Lemma~\ref{def:strip-coordinates},
\(\Pi^{-1}(D\setminus K)=\operatorname{graph}(\dd f)\) for
\(f=U\circ\Pi^{-1}\).
Proposition~\ref{prop:strip-boundary-normalization}
chooses the translation \(X\mapsto X+a\) and the additive constant of \(U\), and
Proposition~\ref{prop:relative-potential-decay} gives
\(\mathcal R\in C_0(L)\) in that normalization.
\end{proof}

\section{Proof of the classification theorem}\label{sec:rigidity}

We prove Theorem~\ref{thm:classification}\textup{(i)} by applying Floer
theory to closed exact Lagrangians in \(T^*S^n\). We then deduce
parts \textup{(ii)} and \textup{(iii)} from the results of
Section~\ref{sec:parabolic}.

For the next two propositions, let \(L\) satisfy the hypotheses of
Theorem~\ref{thm:asymptotic-structure}. We use the cotangent coordinates
\((p,q;v,-X)\) and the choice of \(\beta\) for which \(\mathcal R\in C_0(L)\).

Put \(b=(p,q)\). The fibre translation
\((b;v,-X)\mapsto(b;(v,-X)-\dd g_b)\) sends \(\JLT_\delta\)
to the zero section and the graph of \(\dd f\)
to the graph of \(\dd\mathcal R_D\). Under this map the Liouville
form pulls back on \(L\), by Lemma~\ref{def:strip-coordinates}, to
\[
 \lambda_{\mathrm{cot}}|_L+\dd(g\circ\Pi)
 =-\dd U+\dd(g\circ\Pi)=-\dd\mathcal R.
\]
Identify \(D\) with \(S^n\setminus\{\infty\}\) by a fixed
diffeomorphism and apply its cotangent lift, which preserves the
Liouville form. Write \(Z\) for the zero section of \(T^*S^n\), with
its chosen grading. Since \(T^*D\) is contractible, the cotangent
lift admits a graded lift. We choose it to send the zero grading
of the zero section of \(T^*D\) to the grading of \(Z\) over \(D\).
Write \(\Xi:L\to T^*S^n\) for the map given by the fibre translation
and the cotangent lift, and \(\widehat L=\Xi(L)\). Denote the base
projection by \(\pi\), using the identification to view subsets of
\(D\) as subsets of \(S^n\).

\begin{proposition}\label{prop:closed-truncations}
Let \(K\subset D\) be the compact set in
Theorem~\ref{thm:asymptotic-structure}. There are an exhaustion
\(K_j\Subset\operatorname{int}K_{j+1}\Subset D\) with
\(K\subset\operatorname{int}K_1\), numbers \(\varepsilon_j\downarrow0\)
and closed embedded exact graded Lagrangians \(L_j\subset T^*S^n\)
such that
\[
 L_j\cap\pi^{-1}(K_j)=\widehat L\cap\pi^{-1}(K_j),\qquad
 \sup_{L\setminus\Pi^{-1}(K_j)}|\mathcal R|\le\varepsilon_j .
\]
For each \(j\), choose \(\chi_j\in C_c^\infty(D,[0,1])\) equal to
one near \(K_j\). Over \(D\setminus K_j\), the submanifold \(L_j\)
is the graph of \(\dd(\chi_j\mathcal R_D)\) in the cotangent
coordinates on \(D\), and \(L_j=Z\) near the fibre at \(\infty\).
The primitive \(F_j\) of \(\lambda_{\mathrm{cot}}|_{L_j}\) satisfies
\[
 F_j(\Xi(x))=-\mathcal R(x)\quad\text{if }\Pi(x)\in K_j,
 \qquad
 F_j=-(\chi_j\mathcal R_D)\circ\pi\quad\text{over }D\setminus K_j .
\]
It is zero near \(\infty\). In particular,
\[
 |F_j|\le\varepsilon_j
 \quad\text{on }L_j\setminus\pi^{-1}(K_j).
\]
The grading agrees with that of \(Z\) near \(\infty\), so
Proposition~\ref{prop:cotangent-floer} applies with grading shift zero.
\end{proposition}
\begin{proof}\label{pf:sec6:closed-truncations}
Fix \(\varepsilon_j\downarrow0\) with \(\varepsilon_j>0\).
Since \(\mathcal R\in C_0(L)\), the sets
\(A_j=\{x\in L:|\mathcal R(x)|\ge\varepsilon_j\}\) are compact.
Choose a compact exhaustion \(K_j\) with
\[
 K\cup\Pi(A_j)\subset\operatorname{int}K_j .
\]
Over \(K_j\) retain \(\widehat L\cap\pi^{-1}(K_j)\), which is
compact by properness of \(\Pi\). Over \(D\setminus K_j\), take the graph of
\(\dd(\chi_j\mathcal R_D)\). There is a neighborhood of
\(\partial K_j\) in \(D\setminus K\) on which \(\chi_j=1\), so there
\[
 \dd(\chi_j\mathcal R_D)
 =\chi_j\dd\mathcal R_D+\mathcal R_D\dd\chi_j
 =\dd\mathcal R_D.
\]
The two pieces agree as graphs near \(\partial K_j\) and have disjoint base
projections away from this neighborhood, so their union is smooth and embedded.
The graph of \(\dd(\chi_j\mathcal R_D)\) agrees with \(Z\) outside
\(\operatorname{supp}\chi_j\), so it extends smoothly by the zero
section at \(\infty\). The result is compact, since
\(\widehat L\cap\pi^{-1}(K_j)\) is compact and the other part is a graph over
\(S^n\setminus\operatorname{int}K_j\). The map from \(\widehat L\) to
\(L_j\cap\pi^{-1}(D)\) that is the identity over \(K_j\) and sends each graph
point over \(D\setminus K_j\) to the graph point with the same base coordinate is
a diffeomorphism.
Adding the point over \(\infty\) gives a connected \(L_j\).

On the graph,
\[
 \lambda_{\mathrm{cot}}|_{\operatorname{graph}\dd(\chi_j\mathcal R_D)}
 =-\dd(\chi_j\mathcal R_D).
\]
Near \(\partial K_j\) we have \(\chi_j=1\) and \(\mathcal R_D\circ\Pi=\mathcal
R\). Since \(\pi\circ\Xi=\Pi\) under the identification of \(D\) with
\(S^n\setminus\{\infty\}\), the two formulas for \(F_j\) agree there. The exterior
bound is
\[
 |F_j|\le|\mathcal R_D|\le\varepsilon_j\quad\text{over }D\setminus K_j,
 \qquad F_j=0\quad\text{near }\infty.
\]

In the unitary coordinates \((p,q)+i(v,-X)\),
\eqref{eq:strip-phase-equation} gives the
grading \(\tr\arctan D^2 f\) on \(\operatorname{graph}(\dd f)\). Along the fibre
translation
\((b;\xi)\mapsto(b;\xi-s\,\dd g_b)\), \(0\le s\le1\), the grading is
\(\tr\arctan(D^2 f-sD^2g)\). At \(s=1\) this is
\(\tr\arctan D^2\mathcal R_D\). For \(\operatorname{graph}(\dd g)\), the grading
along this translation is \(\tr\arctan((1-s)D^2g)\), which vanishes at \(s=1\).
The grading on \(\operatorname{graph}(\dd(\chi_j\mathcal R_D))\) is \(\tr\arctan
D^2(\chi_j\mathcal R_D)\). This agrees with \(\tr\arctan D^2\mathcal R_D\) near
\(\partial K_j\) and extends by the
grading of \(Z\) near \(\infty\) after the cotangent lift.
The cotangent fibre at \(\infty\) intersects both \(L_j\) and \(Z\)
once, and the two graded tangent planes there coincide. With the same grading on
the fibre for both intersections, their degrees agree.
Proposition~\ref{prop:cotangent-floer} gives \(k=0\).

\end{proof}

\begin{proposition}\label{prop:displaced-model}
For the truncations \(L_j\) of Proposition~\ref{prop:closed-truncations},
there are \(h_j\in C^\infty(S^n)\) with \(\|h_j\|_{C^1}\to0\)
such that \(Z_j=\operatorname{graph}(\dd h_j)\) is transverse
to \(L_j\). The graph is graded Hamiltonian isotopic to \(Z\).
Every intersection over \(K_j\) has degree strictly between \(0\)
and \(n\) in the order \((L_j,Z_j)\).
\end{proposition}

\begin{proof}\label{pf:sec6:displaced-model}
Fix \(j\). Choose open sets \(K_j\subset U_j\Subset V_j\Subset W_j\Subset D\)
with \(\chi_j=1\) near \(\overline W_j\), and take
\(\eta_j\in C_c^\infty(W_j)\) equal to one near \(\overline V_j\).
On \(\Pi^{-1}(W_j)\) consider the map
\[
 (z,X+iY)\longmapsto (v,-X)-\dd g_{(p,q)}\in\R^n .
\]
By Sard's theorem it has regular values \(a_j\in\R^n\)
arbitrarily close to zero. Put \(\ell_j(b)=a_j\cdot b\) for \(b=(p,q)\in D\), and extend
\(h_j^0=\eta_j\ell_j\) by zero.
Over \(\overline V_j\) the intersections are the points in the inverse image of
\(a_j\) under the displayed map, viewed in \(T^*S^n\) by \(\Xi\). The kernel of
its
differential is the intersection of the two tangent spaces,
so these intersections are transverse.

Cover \(S^n\setminus V_j\) by finitely many charts disjoint from
\(\overline U_j\). Choose linear coordinate functions multiplied by cutoffs so
that their differentials at \(b\) span \(T_b^*S^n\) for every \(b\in S^n\setminus
V_j\). Parametric transversality gives a linear
combination \(k_j\) of these functions with arbitrarily small
coefficients that makes \(\operatorname{graph}(\dd(h_j^0+k_j))\)
transverse to \(L_j\) there. Choose the coefficients small enough
to preserve transversality over \(\overline V_j\), where this
condition is open by compactness. Choose \(a_j\) and the coefficients
so that \(\|h_j\|_{C^1}\le1/j\) for \(h_j=h_j^0+k_j\).
Then \(h_j=\ell_j\) on \(U_j\).
The path \(\operatorname{graph}(t\dd h_j)\), \(0\le t\le1\),
is generated by \(h_j\circ\pi\) multiplied by a compactly
supported fibre cutoff equal to one near the path. We use the
grading transported from \(Z\) along this path.

The grading of \(L\) in the unitary coordinates \((p,q)+i(v,-X)\) and
\(\Theta(q)=w/2-q\) differ by a constant in \(\pi\mathbb Z\)
on connected \(L\). Equation~\eqref{eq:strip-phase-equation}
shows that they agree on \(\operatorname{graph}(\dd f)\), so they agree on all of \(L\).
The truncation uses this grading over \(K_j\).
Undoing the cotangent lift and adding back \(\dd g\) sends
\(\operatorname{graph}(t\dd h_j)\) over \(K_j\) to
\(\operatorname{graph}(\dd(g+t\ell_j))\). Since \(D^2(g+t\ell_j)=D^2g\), the
transported grading is \(\Theta(q)\). Thus the two gradings agree at each
intersection over \(K_j\). In the unitary coordinates \((p,q)+i(v,-X)\),
\eqref{eq:intersection-index} therefore gives
\begin{equation}\label{pf:sec6:core-index}
 \mu_{L_j,Z_j}=\frac{\alpha_1+\cdots+\alpha_n}{\pi}\in(0,n),
 \qquad 0<\alpha_i<\pi .
\end{equation}
\end{proof}

\begin{theorem}
\label{thm:forward-rigidity}
Let \(n=m+1\ge2\), \(S<\pi\), and \(L\in\mathcal T_\delta\), with \(\osc_L\theta=\pi-S\) and \((\theta_0,\theta_\delta)=(0,S-\pi)\).
Suppose
\[
 \rho^{-1}(L+\rho^2t e_X)
 \longrightarrow \sqrt t\,E_\delta\times\R_X
 \qquad(\rho\to\infty,\ t>0)
\]
smoothly with multiplicity one on compact subsets of \(\{t>0\}\). Then
\(L=\JLT_\delta+b\) for some \(b\in\C^n\).
\end{theorem}

\begin{proof}
\label{pf:sec6:forward-rigidity}
Put \(w=\pi-S\). The values \(\theta_0=0\) and \(\theta_\delta=-w\) belong to \(\overline{\theta(L)}\). Since \(\osc_L\theta=w\), we have
\(\sup_L\theta=0\) and \(\inf_L\theta=-w\).
By Proposition~\ref{prop:translator-identities},
\(\theta+Y=c\) for a constant \(c\). Translate by \(-cJe_X\) to
obtain \(Y=-\theta\). This translation preserves exactness since
for \(\tau_b(x)=x+b\) one has
\(\tau_b^*\Lambda-\Lambda=\dd\langle Jb,x\rangle\). Its displacement
after dilation is \(-cJe_X/\rho\), so it preserves the spatial
blow-down and the assumed smooth convergence for \(t>0\).
Apply Theorem~\ref{thm:asymptotic-structure} with the translations and
primitive normalization specified there. Since \(\mathcal R\in C_0(L)\),
Proposition~\ref{prop:closed-truncations} gives the sequence \(L_j\)
with \(\varepsilon_j\downarrow0\). Take \(Z_j=\operatorname{graph}(\dd h_j)\)
from Proposition~\ref{prop:displaced-model}, with primitive \(-h_j\)
for the cotangent Liouville form. At an intersection
\(x\in L_j\cap Z_j\) with \(\pi(x)\notin K_j\),
\begin{equation}\label{pf:sec6:exterior-action}
 \mathcal A_{L_j,Z_j}(x)=F_j(x)+h_j(\pi(x)),
 \qquad
 |\mathcal A_{L_j,Z_j}(x)|\le\varepsilon_j+\|h_j\|_\infty .
\end{equation}

Suppose \(x\in\widehat L\setminus Z\). Choose a small Darboux ball
\(B_r(x)\) whose closure lies over \(D\), is disjoint from \(Z\),
with \(\widehat L\) a single smooth embedded graph near \(\overline B_r(x)\).
For large \(j\), its base projection lies in \(\operatorname{int}K_j\).
Then \(L_j\cap B_r(x)=\widehat L\cap B_r(x)\), and
\(Z_j\cap\overline B_r(x)=\varnothing\) since \(\|h_j\|_{C^1}\to0\).
Choose a compatible almost complex structure convex at infinity and
fix it for all \(j\). By Proposition~\ref{prop:cotangent-floer},
\(L_j\) and \(Z\) are isomorphic as graded Fukaya objects. Since \(Z_j\) is
graded Hamiltonian isotopic to \(Z\), Proposition~\ref{prop:marked-strips}
gives a possibly broken strip with boundary on \((L_j,Z_j)\) that
has a component that passes through \(x\) on the \(L_j\) boundary.
Its initial and final limits \(a,b\) have degrees \(0,n\) in the order
\((L_j,Z_j)\), so both
lie over \(S^n\setminus K_j\). The component through \(x\) is nonconstant
since \(x\notin Z_j\). Both limits of this component are in \(L_j\cap Z_j\)
and hence outside \(\overline B_r(x)\). Its boundary in
\(B_r(x)\) lies on \(L_j\cap B_r(x)=\widehat L\cap B_r(x)\).
Lemma~\ref{lem:boundary-area} gives the lower bound \(cr^2\),
independent of \(j\). Summing \eqref{eq:strip-energy} over the
components cancels the intermediate actions and gives
\[
 0<cr^2\le\sum_u\int u^*\omega
 =\mathcal A_{L_j,Z_j}(b)-\mathcal A_{L_j,Z_j}(a)
 \le 2(\varepsilon_j+\|h_j\|_\infty)\longrightarrow0 .
\]
Thus \(\widehat L\subset Z\). Its projection is proper by
Theorem~\ref{thm:asymptotic-structure} and is a local diffeomorphism
because \(\widehat L\) and \(Z\) have the same dimension.
Its image is nonempty, open and closed in \(D\), so it equals \(D\).
There is one point in each fibre of \(Z\to D\), hence
\(\widehat L=Z|_D\).
Undo the cotangent lift and the subtraction of \(\dd g\). In
\((p,q;v,-X)\) coordinates the image of \(L\) is therefore
\[
 \bigl\{(p,q;v,-X)=(p,q;g_p,g_q):(p,q)\in D\bigr\}.
\]
Proposition~\ref{prop:model-strip} identifies this graph with
\(\JLT_\delta\). Restoring the ambient translations gives
\(L=\JLT_\delta+b\) for some \(b\in\C^n\).
\end{proof}

\begin{proof}[Proof of Theorem~\ref{thm:classification}\textup{(i)}]
\label{pf:sec6:high-rigidity}
Ambient translations preserve the grading, the intrinsic distance
and the mean curvature norm. For \(\tau_b(x)=x+b\),
\[
 \tau_b^*\lambda_0-\lambda_0
 =\dd\bigl(\omega(b,\operatorname{id}_{\C^n})/2\bigr),
 \qquad
 \rho^{-1}\tau_b(L)=\rho^{-1} L+\rho^{-1}b .
\]
Thus exactness and the spatial blow-down persist under translation.

For \(m\ge2\) and \(S<\pi\), normalize \(\theta_0=0\).
Theorem~\ref{thm:forward-identification} gives
\[
 (\theta_0,\theta_\delta)=(0,S-\pi),\qquad
 \operatorname{osc}_L\theta=\pi-S<\pi,
\]
and the convergence \eqref{eq:whole-forward-identification} required by
Theorem~\ref{thm:forward-rigidity}. That theorem yields
\(L=\JLT_\delta+b\).

Conversely, Propositions~\ref{prop:jlt-model} and
\ref{prop:jlt-spatial-blowdown} give \(\JLT_\delta\in\mathcal T_\delta\)
with \(\operatorname{osc}_{\JLT_\delta}\theta=\pi-S<\pi\).
By the curvature bound in Proposition~\ref{prop:jlt-curvature},
its mean curvature norm is uniformly continuous.

For \(m\ge2\) and \(S>(m-1)\pi\), we have \(S^\vee=m\pi-S<\pi\).
The map \(U_\delta^{-1}\) fixes \(e_X\), sends \((P_\delta,P_0)\) to
\((P_0,P_{\delta^\vee})\), and commutes with dilations.
Since \(U_\delta^*\lambda_0=\lambda_0\) and
\(U_\delta^*\Omega=e^{iS}\Omega\), the map gives a bijection from
\(\mathcal T_\delta\) to \(\mathcal T_{\delta^\vee}\).
It preserves the intrinsic distance and the mean curvature norm,
so the uniform continuity hypothesis also holds for \(U_\delta^{-1}L\)
when \(m\ge3\). Applying the preceding case and rotating back gives
\(L=U_\delta\JLT_{\delta^\vee}+b\). The grading under \(U_\delta^{-1}\) is
\(\theta-S\). Its difference from the first to the second plane of
\((P_0,P_{\delta^\vee})\) is \((\theta_0-S)-(\theta_\delta-S)=S^\vee-\pi\). Thus
\[
 \theta_\delta-\theta_0=-(S^\vee-\pi)
     =S-(m-1)\pi=\osc_L\theta .
\]
The same bijection shows that every translate of
\(U_\delta\JLT_{\delta^\vee}\) satisfies the hypotheses of part \textup{(i)}.

\label{pf:sec6:surface-rigidity}
For \(m=1\), identify \(\delta\) with its only component and normalize
\(\theta_0=0\). Theorem~\ref{thm:forward-identification}
gives \(\theta_\delta\in\{\delta-\pi,\delta\}\).

If \(\theta_\delta=\delta-\pi\), then
\(L_t^\rho\to\sqrt t\,E_\delta\times\R_X\) as \(\rho\to\infty\)
for \(t>0\). Theorem~\ref{thm:forward-rigidity}
gives \(L=\JLT_\delta+b\), and the phase oscillation is \(\pi-\delta\).

If \(\theta_\delta=\delta\), apply \(U_\delta^{-1}\) to the ordered pair
\((P_\delta,P_0)\) as in Section~\ref{subsec:one-dimensional-quotient}.
In these coordinates the characteristic angle is \(\pi-\delta\),
the phases satisfy \((\widetilde\theta_0,\widetilde\theta_{\pi-\delta})=(0,-\delta)\),
and the rescaled flow converges to
\(\sqrt t\,E_{\pi-\delta}\times\R_X\) for \(t>0\). Theorem~\ref{thm:forward-rigidity}
gives \(\JLT_{\pi-\delta}+b\) in these coordinates. Undoing the
coordinate change gives \(L=U_\delta\JLT_{\pi-\delta}+b\), with
phase oscillation \(\delta\).

Propositions~\ref{prop:jlt-model}--\ref{prop:jlt-spatial-blowdown} and the fixed unitary map show that
both families belong to \(\mathcal T_\delta\).

The difference \(\theta_\delta-\theta_0\) is unchanged by
translation or by adding a common multiple of \(\pi\) to the grading.
Its values in the two cases are the distinct real numbers
\(\delta-\pi\) and \(\delta\). Thus the two families are distinct for
every \(0<\delta<\pi\).
\end{proof}

\begin{proof}[Proof of Theorem~\ref{thm:classification}\textup{(ii)} and \textup{(iii)}]
If \(S\in\pi\mathbb Z\), take \(L\in\mathcal T_\delta\).
The Lagrangian angles of \(P_0\) and \(P_\delta\) agree modulo \(\pi\).
Since \(\theta_0,\theta_\delta\in I\), \(\theta_\delta-\theta_0\in\pi\mathbb Z\)
and \(|I|<\pi\) give \(\theta_\delta=\theta_0\).
Proposition~\ref{prop:stationary-transverse-classification} excludes
the multiples of \(\pi\) strictly between \(\pi\) and \((m-1)\pi\)
and identifies the stationary families at the two boundary values.
When \(m=2\), the families are disjoint. Conversely, the product of
the Lawlor neck \(r\Lawlor_\eta\) from Corollary~\ref{cor:lawlor-neck}
with \(\R_X\) has \(H=e_X^\perp=0\) and constant phase. Its Liouville
form is pulled back from the exact form on \(r\Lawlor_\eta\), and
the product formula for varifolds gives blow-down \(|P_0|+|P_\eta|\).
For \(S=\pi\) use \(\eta=\delta\). For \(S=(m-1)\pi\) use
\(\eta=\delta^\vee\) and apply \(U_\delta\), which maps the limiting
planes to \(P_\delta,P_0\).

If \(\pi<S<(m-1)\pi\) and \(S\notin\pi\mathbb Z\), then
Proposition~\ref{prop:intermediate-distinct-phases} excludes \(L\)
under the uniform continuity assumption in part \textup{(iii)}.
\end{proof}

\appendix
\section{Floer theory}\label{sec:symplectic}

For background on Lagrangian Floer theory and Fukaya categories in the
exact setting, see Seidel~\cite[Part~II]{seidel-fukaya} and
Imagi--Joyce--Oliveira dos Santos~\cite[\S2.5]{ijo}.
We use \(\mathbb F_2\) coefficients throughout the Floer theory.

Let \((M^{2d},\omega=\dd\lambda)\) be a finite-type symplectic
Calabi--Yau Liouville manifold. Fix a compatible almost complex structure
and a nowhere-zero section \(\sigma\) of the square of its complex
canonical bundle. The associated grading structure has phase map
\[
 \alpha(P)=\frac{\sigma(\xi^{\otimes2})}{|\sigma(\xi^{\otimes2})|},
\]
where \(\xi\) is either unit generator of \(\bigwedge^d P\) for a
Lagrangian plane \(P\). Let \(K_0,K_1\subset M\) be closed, embedded,
exact Lagrangians with gradings \(\theta_{K_i}\) satisfying
\(e^{2i\theta_{K_i}(x)}=\alpha(T_xK_i)\) as in
Section~\ref{subsec:lagrangian-geometry}.

At a transverse intersection \(x\), choose unitary tangent coordinates in which
\[
 T_xK_0=\R^d,\qquad T_xK_1=\prod_{j=1}^d e^{i\alpha_j}\R,\qquad
 0<\alpha_j<\pi.
\]
With the convention of \cite[\S2.2]{ijo}, the degree of \(x\) for the
ordered pair \((K_0,K_1)\) is
\begin{equation}\label{eq:intersection-index}
 \mu_{K_0,K_1}(x)
 =\frac{\sum_{j=1}^d\alpha_j+\theta_{K_0}(x)-\theta_{K_1}(x)}{\pi}.
\end{equation}
Reversing the order replaces each \(\alpha_j\) by \(\pi-\alpha_j\).
Writing \(K[k]\) for \(K\) with grading \(\theta_K+k\pi\), we have
\[
 \begin{aligned}
 \mu_{K_1,K_0}(x)&=d-\mu_{K_0,K_1}(x),\\
 \mu_{K_0[k_0],K_1[k_1]}(x)&=\mu_{K_0,K_1}(x)+k_0-k_1.
 \end{aligned}
\]

Fix primitives \(\dd f_i=\lambda|_{K_i}\) and set
\begin{equation}\label{eq:action-convention}
 \mathcal A_{K_0,K_1}(x)=f_0(x)-f_1(x).
\end{equation}
Reversing the order changes the sign of the action. The action is
unchanged under a grading shift and under a simultaneous change
\(\lambda\mapsto\lambda+\dd\chi\), \(f_i\mapsto f_i+\chi|_{K_i}\).

For \(a,b\in K_0\cap K_1\), a strip from \(a\) to \(b\) is a smooth
nonconstant map \(u:\R\times[0,1]\to M\) of finite area satisfying
\[
 \begin{gathered}
 \partial_su+J_t(u)\partial_tu=0,\qquad
 u(s,0)\in K_0,\qquad u(s,1)\in K_1,\\
 \lim_{s\to-\infty}u(s,\cdot)=a,\qquad
 \lim_{s\to+\infty}u(s,\cdot)=b.
 \end{gathered}
\]
Here \(J_t\) is compatible with \(\omega\) and agrees outside a compact
set with a fixed almost complex structure convex at infinity. Both limits are
uniform in \(t\).
The oriented boundary runs from \(a\) to \(b\) on \(K_0\) and from
\(b\) to \(a\) on \(K_1\). Stokes' theorem gives
\begin{equation}\label{eq:strip-energy}
 E(u)=\int u^*\omega
 = f_0(b)-f_0(a)+f_1(a)-f_1(b)
 =\mathcal A_{K_0,K_1}(b)-\mathcal A_{K_0,K_1}(a).
\end{equation}

Let \(CF_k(K_0,K_1)\) be generated by the intersections of degree
\(k\). Write \(\mu=\mu_{K_0,K_1}\) and let \(\mathcal M(a,b)\) be
the moduli space of strips from \(a\) to \(b\) modulo translation in
\(s\). For regular strip data, its dimension is \(\mu(b)-\mu(a)-1\).
The maximum principle confines the strips to a compact set, and
exactness excludes nonconstant sphere bubbles and disc bubbles with
boundary on either \(K_i\). Every nonconstant component of a broken
strip has positive index difference by regularity. Thus when \(\mu(b)-\mu(a)=1\),
Floer compactness gives a compact zero-dimensional moduli space \(\mathcal
M(a,b)\), hence a finite set. Set \(N(a,b)=\#\mathcal M(a,b)\bmod 2\) and define
\[
 \partial b=\sum_{\mu(a)=\mu(b)-1}N(a,b)\,a.
\]
By \eqref{eq:strip-energy}, \(\partial\) lowers both degree and
action. When \(\mu(b)-\mu(a)=2\), compactness and gluing identify the
boundary of the compactified one-dimensional moduli space as
\[
 \partial\overline{\mathcal M}(a,b)
 =\coprod_{\mu(c)=\mu(a)+1}
      \mathcal M(a,c)\times\mathcal M(c,b).
\]
Counting its boundary points modulo two gives
\[
 (\partial^2 b)_a
 =\sum_{\mu(c)=\mu(a)+1}N(a,c)N(c,b)=0,
\]
where \((\partial^2 b)_a\) is the coefficient of \(a\).
The homology is \(HF_*(K_0,K_1)\). The dual cochain complex
\(CF^k(K_0,K_1)=CF_k(K_0,K_1)^\vee\) computes \(HF^*(K_0,K_1)\).
Denoting the dual generators by the same letters, its differential is
\[
 \partial^\vee a=\sum_{\mu(b)=\mu(a)+1}N(a,b)\,b.
\]
It raises both degree and action. The unfiltered groups \(HF_*(K_0,K_1)\) and
\(HF^*(K_0,K_1)\) are invariant
under changes of regular Floer data and under Hamiltonian isotopy with
transported gradings. For a nontransverse pair one computes them after
a transverse Hamiltonian perturbation.

In the derived Fukaya category the composition
\[
 HF^j(K_1,K_2)\otimes HF^i(K_0,K_1)
 \longrightarrow HF^{i+j}(K_0,K_2)
\]
is induced by counts of holomorphic triangles on Floer cochains.
The unit \(1_K\) corresponds to \(1\in H^0(K;\mathbb F_2)\) under
\(HF^*(K,K)\cong H^*(K;\mathbb F_2)\). An isomorphism of graded
objects is represented by inverse degree-zero classes
\(\alpha\in HF^0(K_0,K_1)\) and \(\beta\in HF^0(K_1,K_0)\) with
\[
 \beta\circ\alpha=1_{K_0},\qquad \alpha\circ\beta=1_{K_1}.
\]
Hamiltonian isotopy with transported grading gives such an
isomorphism. See \cite[\S2.5]{ijo} and \cite{joyce-bridgeland}.

We need a version of \cite[Theorem~2.15(b)]{ijo} in which the strip
passes through a prescribed point on the boundary.

\begin{proposition}\label{prop:marked-strips}
Let \(K_0,K_1\) be closed, embedded, exact graded transverse
Lagrangians in a symplectic Calabi--Yau Liouville \(2d\)-manifold,
isomorphic as graded Fukaya objects. Fix a compatible \(J\) convex at
infinity and a point \(p\in K_j\setminus K_{1-j}\), where
\(j\in\{0,1\}\). There is a possibly broken \(J\)-holomorphic strip
with boundary on the ordered pair \((K_0,K_1)\), and one of its components \(u\)
satisfies \(u(0,j)=p\) after choosing its \(s\)-translation. Let \(a\) be the limit of the first component as \(s\to-\infty\) and
\(b\) the limit of the last component as \(s\to+\infty\). Then
\[
 \mu_{K_0,K_1}(a)=0,\qquad \mu_{K_0,K_1}(b)=d,
\]
and its total area is \(\mathcal A_{K_0,K_1}(b)-\mathcal A_{K_0,K_1}(a)\).
\end{proposition}

\begin{proof}
For \(j=0\), choose degree-zero Floer cocycles representing the inverse
classes \(\alpha,\beta\) above. Apply the point-constrained count for
\(\beta\circ\alpha=1_{K_0}\) from
\cite[proof of Proposition~44 and \textup{(235)}]{lisz}. For generic
\(p_\nu\in K_0\) and regular domain-dependent compatible almost complex
structures \(J_\nu\), this gives a strip \(u_\nu\) with \(u_\nu(0,0)=p_\nu\).
The limits \(a_\nu,b_\nu\) of \(u_\nu\) as \(s\to-\infty,+\infty\)
occur in the cocycles for \(\alpha,\beta\), respectively. Hence
\[
 \mu_{K_0,K_1}(a_\nu)=0,\qquad \mu_{K_1,K_0}(b_\nu)=0,
 \qquad \mu_{K_0,K_1}(b_\nu)=d-\mu_{K_1,K_0}(b_\nu)=d.
\]

Choose \(p_\nu\to p\) and \(J_\nu\to J\) smoothly and uniformly in
the strip variables, with \(J_\nu=J\) outside a fixed compact set. By Stokes'
theorem, each \(J_\nu\)-holomorphic strip satisfies
\eqref{eq:strip-energy}. Writing
\(\mathcal A=\mathcal A_{K_0,K_1}\), we have
\[
 0\le E(u_\nu)\le
 \max_{K_0\cap K_1}\mathcal A-\min_{K_0\cap K_1}\mathcal A.
\]
Since \(J_\nu=J\) outside a fixed compact set and \(J\) is convex at infinity, the maximum principle confines all
images to a fixed compact set. Exactness excludes
nonconstant sphere bubbles and disc bubbles on a single \(K_i\).
Since \(K_0\cap K_1\) is finite, pass to a subsequence with
\(a_\nu=a\), \(b_\nu=b\). Floer compactness gives a possibly broken
\(J\)-holomorphic strip from \(a\) to \(b\).
Both limits of each component belong to \(K_0\cap K_1\). Since
\(p\in K_0\setminus K_1\), the component through \(p\) is nonconstant.

For \(j=1\), apply the preceding argument to \((K_1,K_0)\).
Reverse the order of the components and precompose each with
\((s,t)\mapsto(-s,1-t)\). This puts the mark on \(t=1\) and exchanges the limits at
\(s=-\infty\) and \(s=+\infty\). By \(\mu_{K_0,K_1}=d-\mu_{K_1,K_0}\),
the degrees in the original order are \(0\) at \(s=-\infty\) and
\(d\) at \(s=+\infty\). In either case, the action differences in
\eqref{eq:strip-energy} telescope over the components.
\end{proof}

\begin{samepage}
\begin{lemma}\label{lem:boundary-area}
Let \(K\) be a smooth embedded Lagrangian through \(p\), and \(J\) a
compatible almost complex structure. For sufficiently small \(r>0\),
suppose a nonconstant finite-energy \(J\)-holomorphic strip passes
through \(p\) on its boundary, its limits as \(s\to\pm\infty\) lie
outside \(\overline B_r(p)\), and its boundary in \(\overline B_r(p)\)
lies on \(K\). Then the area of the strip in \(B_r(p)\) is at least \(cr^2\),
where \(c>0\) depends only on the local ambient data and the
\(C^{1,\alpha}\) geometry of \(K\) in the ball.
\end{lemma}
\end{samepage}

This is the boundary monotonicity estimate of \cite[Lemma 45]{lisz}.
In Proposition~\ref{prop:marked-strips}, if
\(\overline B_r(p)\cap K_{1-j}=\varnothing\), both limits of the marked
component lie outside \(\overline B_r(p)\) since they belong to
\(K_0\cap K_1\). Its area is at least \(cr^2\) by the lemma and at most
the total area of the broken strip. Thus
\[
 cr^2\le\mathcal A_{K_0,K_1}(b)-\mathcal A_{K_0,K_1}(a).
\]
For fixed \(K_j\) and \(J\) in the ball, the constant is independent
of \(K_{1-j}\).

We compactify the Lagrangians that agree outside a compact set with
the planes \(Q_0,Q_\delta\), as constructed in Section~\ref{sec:parabolic}.
The plumbing is determined by these planes from \eqref{eq:plane-pair}.
Write \(S=\sum_{j=1}^m\delta_j\). In the coordinates
\[
 x_j=\operatorname{Re}z_j-\cot(\delta_j)\operatorname{Im}z_j,\qquad
 y_j=\operatorname{Im}z_j
\]
the symplectic form is \(\sum_j\dd x_j\wedge\dd y_j\), and the planes
are \(\{y=0\}\) and \(\{x=0\}\), respectively. For \(e=0,\delta\),
let \(S_e=Q_e\cup\{\infty_e\}\) be the one-point compactification.
The plumbing \(M_\delta=T^*S_0\#T^*S_\delta\) is obtained by gluing
the cotangent charts over \(Q_0,Q_\delta\) by
\((x,y)\mapsto(y,-x)\) in base and fibre coordinates. The complement
of the common \(\C^m\) chart is \(F_0\sqcup F_\delta\), where
\(F_e=T_{\infty_e}^*S_e\). The zero section \(Z_e\) restricts to
\(Q_e\) in this chart. See \cite[Example 2.12]{ijo}.

\begin{proposition}\label{prop:plumbing-input}
Let \(m\ge3\) and let \(N\subset\C^m\) be a connected, properly
embedded exact graded Lagrangian that coincides outside a compact set
with one sheet on each of \(Q_0\) and \(Q_\delta\). Then
\(\overline N=N\cup\{\infty_0,\infty_\delta\}\) is a closed, embedded,
exact graded Lagrangian in \(M_\delta\) and meets each \(F_e\) once
and transversely. Normalize the grading on the planar part of \(N\) in \(Q_0\) to zero
and give \(Z_0,Z_\delta\) the constant gradings \(0,S\), respectively.
On the planar part in \(Q_\delta\), the grading is \(S-\pi\) or \(S-(m-1)\pi\).
The respective distinguished triangles are
\[
 Z_\delta[-1]\longrightarrow\overline N\longrightarrow Z_0
       \longrightarrow Z_\delta,\qquad
 Z_0\longrightarrow\overline N\longrightarrow Z_\delta[1-m]
       \longrightarrow Z_0[1].
\]
All three morphisms in each triangle are nonzero. After normalizing the grading on
\(Q_0\) to zero, compactifications with the same grading on \(Q_\delta\) are
isomorphic in the derived Fukaya category of the plumbing.
\end{proposition}

\begin{proof}
Near each \(\infty_e\), \(\overline N\) agrees with \(Z_e\), so it is
smooth there and meets \(F_e\) transversely. The plumbing Liouville
form \(\lambda_{M_\delta}\) vanishes on both zero sections. In the
common chart write
\(\lambda_{M_\delta}=\lambda_{0,z}+\dd\psi\) with \(\psi(0)=0\).
Since both forms vanish on \(Q_e\), we have \(\psi|_{Q_e}=0\).
If \(\dd f_N=\lambda_{0,z}|_N\), then \(f_N+\psi|_N\) extends
across each \(\infty_e\) by the constant value of \(f_N\) on the planar
part of \(N\) in \(Q_e\). In particular, if \(f_N=-\theta_e\) there,
the extended primitive takes the value \(-\theta_e\) at \(\infty_e\).

In \cite[Example 2.12]{ijo}, one can choose \(\lambda_{M_\delta}=\lambda_{0,z}\)
and the phase map from the standard complex volume form on a ball containing
\(N\setminus(Q_0\cup Q_\delta)\) and meeting both planar ends. On each end the
grading
extends, since it differs from the grading of \(Z_e\) by a constant
multiple of \(\pi\) on the overlap. On that ball the primitive and grading of
\(\overline N\) restrict to \(f_N\) and \(\theta_N\).

The conclusions about the gradings on the planar parts, the distinguished
triangles and the isomorphism classes follow from \cite[Theorem 2.17 and Corollary 2.18]{ijo}.
Indeed, the unique intersection of the zero sections has degree \(0\)
for \((Z_0,Z_\delta)\) and \(m\) for \((Z_\delta,Z_0)\). By
\eqref{eq:intersection-index}, a degree-one morphism in the order
\((Z_0,Z_\delta[k])\) requires \(-k=1\), and in the order \((Z_\delta[k],Z_0)\)
requires \(m+k=1\). These give the shifts \(-1\) and \(1-m\),
respectively.
\end{proof}

To apply the holomorphic triangle theorem \cite[Theorem~2.16]{ijo}
in the proof of Proposition~\ref{prop:intermediate-distinct-phases},
we perturb the compactified section \(\overline N\) by a Hamiltonian
isotopy so that it is transverse to both zero sections. We record how
the perturbation changes the primitive and grading.

Let \((M,\omega=\dd\lambda)\) be an exact symplectic manifold with a
grading structure, and let \(K\subset M\) be an exact graded
Lagrangian with \(\dd f_K=\lambda|_K\). Let \(\phi_t\) be the
Hamiltonian isotopy generated by \(H_t\), with
\(\phi_0=\operatorname{id}\) and \(\iota_{X_{H_t}}\omega=-\dd H_t\).
For \(K_t=\phi_t(K)\), choose the grading continuously in \(t\) by
\[
 e^{2i\theta_{K_t}(\phi_t(x))}=\alpha(D\phi_t(T_xK)),
 \qquad \theta_{K_0}(x)=\theta_K(x).
\]
By Cartan's formula,
\(\mathcal L_{X_{H_t}}\lambda=\dd(\lambda(X_{H_t})-H_t)\).
We choose the primitive on \(K_t\) by
\[
 f_{K_t}\circ\phi_t=f_K+\int_0^t
 (\lambda(X_{H_s})-H_s)\circ\phi_s\,\dd s.
\]
If \(H_t\) vanishes on an open set \(U\) for all \(t\), then
\(\phi_t|_U=\operatorname{id}|_U\), \(f_{K_t}=f_K\) on \(K\cap U\),
and \(\theta_{K_t}=\theta_K\) there.

For compact \(K\), fix a compact neighborhood \(W\) of \(K\) and an
auxiliary metric. Set \(\eta=\int_0^1\|H_t\|_{C^2(W)}\,\dd t\).
The bound \(\|X_{H_t}\|_{C^0(W)}\le C\|H_t\|_{C^1(W)}\) gives length
at most \(C\eta\) for each trajectory from \(K\) up to its first
exit from \(W\). For small \(\eta\), the trajectories therefore stay
in \(W\), and the primitive formula gives
\(\|f_{K_t}\circ\phi_t-f_K\|_{C^0(K)}\le C\eta\).
For the grading, the linearized flow equation in local coordinates is
\[
 \partial_t D\phi_t=(DX_{H_t}\circ\phi_t)D\phi_t,\qquad D\phi_0=I.
\]
Since \(\|DX_{H_t}\|_{C^0(W)}\le C\|H_t\|_{C^2(W)}\),
Gr\"onwall's inequality bounds \(D\phi_t-I\) by \(C\eta\), uniformly
in \(t\in[0,1]\). The point \((\phi_t(x),D\phi_t(T_xK))\) in the Lagrangian
Grassmannian bundle lies within \(C\eta\) of \((x,T_xK)\). Since \(\alpha\) is
smooth,
\[
 \left|\frac{\alpha(D\phi_t(T_xK))}{\alpha(T_xK)}-1\right|
 \le C\eta\qquad (x\in K,\ 0\le t\le1).
\]
The ratio stays in an arc about \(1\) for small \(\eta\). Half its
continuous argument starting at zero is the change in grading,
so
\begin{equation}\label{eq:hamiltonian-transport}
 \sup_{0\le t\le1}\left(
 \|f_{K_t}\circ\phi_t-f_K\|_{C^0(K)}
 +\|\theta_{K_t}\circ\phi_t-\theta_K\|_{C^0(K)}\right)\le C\eta .
\end{equation}

\begin{proposition}\label{prop:cotangent-floer}
Let \(K\) be a closed, embedded, exact graded Lagrangian in \(T^*S^d\),
where \(d\ge2\), and let \(Z\) be the zero section. Then \(K\) is
isomorphic to \(Z[k]\) as a Fukaya object for some \(k\in\mathbb Z\).
If a fixed graded cotangent fibre \(F\) meets \(K\) and \(Z\)
transversely at single points \(x_K\) and \(x_Z\), respectively, then
\[
 k=\mu_{K,F}(x_K)-\mu_{Z,F}(x_Z).
\]
In particular, equal degrees give \(K\simeq Z\) and
\(HF^*(K,Z)\cong H^*(S^d;\mathbb F_2)\) as graded groups.
\end{proposition}

\begin{proof}
By \cite[Appendix C, Lemma C.1]{abouzaid-nearby}, following
\cite{fss-nearby}, \(K\) is equivalent up to grading shift to the
zero section equipped with a rank-one local system in the wrapped
Fukaya category. The local system is trivial because \(S^d\) is simply
connected, so \(K\simeq Z[k]\) for some \(k\in\mathbb Z\).
The compact Fukaya category embeds fully faithfully in the wrapped
category, so the isomorphism also holds in the compact category.
The cotangent fibre \(F\) is an object of the wrapped category, and the
isomorphism induces a graded isomorphism
\[
 HW^*(K,F)\cong HW^*(Z[k],F).
\]
Since \(K\) and \(Z\) are compact, these groups can be computed with
wrapping Hamiltonians that vanish near \(K\cup Z\). Their complexes
have the single generators \(x_K\) and \(x_Z\), respectively. Using the
shift convention following \eqref{eq:intersection-index}, we obtain
\[
 \mu_{K,F}(x_K)=\mu_{Z[k],F}(x_Z)=\mu_{Z,F}(x_Z)+k.
\]
If the two unshifted degrees agree, then \(k=0\) and
\[
 HF^*(K,Z)\cong HF^*(Z,Z)\cong H^*(S^d;\mathbb F_2).
\]
\end{proof}

\phantomsection
\section*{Acknowledgments}

I would like to thank my advisor, Professor Jiayu Li, for suggesting the
problem studied in this paper and for many helpful discussions.

\phantomsection
\section*{Declaration of AI use}

During the preparation of this manuscript, ChatGPT was used to help develop
possible approaches to the proof of Theorem~\ref{thm:asymptotic-structure}
and to assist in polishing the English exposition. The author has carefully
reviewed and verified all mathematical arguments in the manuscript and takes
full responsibility for its accuracy and completeness.

\end{document}